\documentclass[11pt,leqno]{amsart}
\usepackage[T1]{fontenc}
\usepackage{lmodern,mathtools,amssymb,microtype}
\usepackage[a4paper,textwidth=151mm,textheight=238mm,centering]{geometry}
\usepackage{graphicx}
\usepackage[hidelinks]{hyperref}
\hypersetup{pdftitle={Free and Constrained Willmore Minimizers of High Genus in the 3-Sphere},pdfauthor={Lynn Heller and Sebastian Heller},bookmarksdepth=3,bookmarksopen=false,pdfsubject={Free and constrained Willmore minimization in high genus in the three-sphere}}
\newtheorem{theorem}{Theorem}[section]
\newtheorem{proposition}[theorem]{Proposition}
\newtheorem{lemma}[theorem]{Lemma}
\newtheorem{corollary}[theorem]{Corollary}
\theoremstyle{definition}\newtheorem{definition}[theorem]{Definition}
\theoremstyle{remark}

\allowdisplaybreaks[2]
\newcommand{\roomforproof}{\par\ifdim\dimexpr\pagegoal-\pagetotal\relax<9\baselineskip\newpage\fi}
\makeatletter
\renewcommand{\subsection}{\@startsection{subsection}{2}{\z@}%
  {1.0\linespacing\@plus.3\linespacing}{.35\linespacing}{\normalfont\bfseries}}
\makeatother
\newcommand{\topic}[1]{\par\noindent\textit{#1}\enspace}
\providecommand{\R}{\mathbb R}
\providecommand{\dd}{\,d}
\providecommand{\osc}{\operatorname{osc}}
\providecommand{\dist}{\operatorname{dist}}
\providecommand{\supp}{\operatorname{supp}}
\providecommand{\tr}{\operatorname{tr}}
\providecommand{\proj}{\mathsf P}
\providecommand{\im}{\operatorname{Im}}
\providecommand{\re}{\operatorname{Re}}
\providecommand{\Div}{\operatorname{div}}
\providecommand{\Lip}{\operatorname{Lip}}
\providecommand{\HH}{\mathbf h}
\providecommand{\tv}{\mathrm{TV}}
\providecommand{\dP}{\,dA_P}
\providecommand{\slope}{\mathcal L}
\providecommand{\diag}{\operatorname{diag}}
\providecommand{\Flux}{\mathcal F}
\newcommand{\ip}[2]{\langle #1,#2\rangle}
\title[Free and constrained Willmore minimizers]{Free and Constrained Willmore Minimizers\\ of High Genus in the 3-Sphere}
\author{Lynn Heller}
\author{Sebastian Heller}
\date{}
\begin{document}
\begin{abstract}
We show that for all sufficiently large $g$, the Lawson surface $\xi_{1,g}\subset S^3$ minimizes the Willmore energy among compact surfaces of genus~$g$ in 3-space. For each such $g$, this minimum is strictly greater than that in any lower genus. Up to choosing $g$ larger, we also show that the family of constant mean curvature immersions $f^g_\varphi\colon\Sigma_{g,\varphi}\to S^3$ for $\varphi\in(0,\pi/2)$, constructed in~\cite{CHHT}, minimizes the Willmore energy in the respective conformal classes.
\end{abstract}
\maketitle
\noindent\hfill\begin{minipage}{.82\linewidth}
\small\tableofcontents
\end{minipage}\hfill\mbox{}\par
\setlength{\normalparindent}{0pt}
\setlength{\parindent}{0pt}
\setlength{\parskip}{\medskipamount}

\begingroup
\linespread{0.94}\selectfont
\setlength{\parskip}{3pt plus 1pt minus 1pt}
\section{Introduction}\label{sec:intro}

We consider conformal immersions $f\colon\Sigma_g\to S^3$ of compact Riemann surfaces of genus~$g$ into the round $3$-sphere. The Willmore energy of $f$ is given by
\begin{equation}\label{eq:Willmore}
 \mathcal W(f)=\int_{\Sigma_g}(H^2+1)\,dA ,
\end{equation}
where $H$ denotes the mean curvature of $f$ and $dA$ the induced area form. We denote by $\beta_g$ the infimum of $\mathcal W$ over all such immersions, allowing the conformal structure on $\Sigma_g$ to vary. The Willmore problem asks which immersions attain $\beta_g$.
The Willmore functional is invariant under conformal changes of the ambient metric. Thus, in the study of the Willmore problem, it makes no difference which constant curvature target space is chosen. A minimal surface in a space form is a critical point of $\mathcal W$ under arbitrary variations, and surfaces of constant mean curvature (CMC) are critical under variations preserving the conformal class.

In genus zero the minimum of $\mathcal W$ is $4\pi$ and is attained only by round spheres. In genus one, Willmore~\cite{Willmore} conjectured that the minimum is $2\pi^2$, the area of the Clifford torus. Marques-Neves~\cite{MN} resolved the conjecture by proving that $\mathcal W(f)\ge 2\pi^2$ for every closed immersed surface of positive genus in $S^3$, with equality only for the Clifford torus up to M\"obius transformations. In a recent preprint, Ni-Wang~\cite{NW} extended the genus-one result to arbitrary codimension.

Lawson~\cite{Lawson} constructed embedded minimal surfaces $\xi_{m,k}\subset S^3$ of genus~$g=mk$. For $m=1$ this construction gives a surface $\xi_{1,g}$ in each genus $g\ge1$, with $\xi_{1,1}$ the Clifford torus. Kusner~\cite{Kusner} showed that
\[
 \mathcal W(\xi_{1,g})=\operatorname{Area}(\xi_{1,g})<8\pi
\]
and conjectured that $\xi_{1,g}$ minimizes $\mathcal W$ in genus~$g$.

\roomforproof
The Li-Yau inequality~\cite{LY}
\[
 \mathcal W(f)\ge 4\pi\,\# f^{-1}(p)\qquad\text{for all }p\in S^3
\]
implies that every immersion of Willmore energy less than $8\pi$ is an embedding. Thus it suffices to consider embeddings in every genus.

Simon~\cite{Simon} proved the existence of a Willmore minimizer for $g=1$ and reduced the existence problem for $g\ge2$ to a strict subadditivity inequality. Bauer-Kuwert~\cite{BK} established this inequality by a connected sum construction. In the large genus limit, Kuwert-Li-Sch\"atzle~\cite{KLS} proved that the minimum Willmore energy tends to $8\pi$.

In joint work with Traizet~\cite{HHT}, we obtained the asymptotic expansion
\begin{equation}\label{eq:Lawson}
 \operatorname{Area}(\xi_{1,g})
 =8\pi\left(1-\frac{\log 2}{2g+2}+O(g^{-3})\right).
\end{equation}
For a minimizer $f_g\colon\Sigma_g\to S^3$ we have $\beta_g=\mathcal W(f_g)\le\operatorname{Area}(\xi_{1,g})$. It follows from~\eqref{eq:Lawson} that
\begin{equation}\label{eq:lowerD}
 \liminf_{g\to\infty}(g+1)\big(8\pi-\mathcal W(f_g)\big)\ge4\pi\log 2 .
\end{equation}

In a recent preprint, Kusner-Wang~\cite{KusnerWangStability} established the strong Willmore stability of $\xi_{1,g}$ for $g\ge2$. Hence $\xi_{1,g}$ is a strict local minimizer of the Willmore energy up to M\"obius transformations. Kusner-L\"u-Wang showed in~\cite[Theorem~1.1]{KusnerLuWang} that $\xi_{1,g}$ is the unique minimizer up to M\"obius transformations among closed embedded surfaces of genus~$g$ invariant under one of three symmetry groups of order $8(g+1)$. Our first result removes the symmetry assumption for sufficiently large genus.

\begin{theorem}\label{thm:main}
For $g$ sufficiently large, the Lawson surface $\xi_{1,g}$ is, up to M\"obius transformations, the unique minimizer of the Willmore energy among all closed immersed surfaces of genus $g$ in $S^3$.
\end{theorem}

In view of Theorem~\ref{thm:main} and the stability and symmetry results above, we expect that Kusner's conjecture holds in every genus $g\ge1$, with $\xi_{1,g}$ the unique minimizer up to M\"obius transformations.

K\"uhnel and Pinkall~\cite[p.~446]{KP} asked whether $\beta_g$ increases with $g$. We show that for sufficiently large $g$, $\beta_g$ exceeds the Willmore minimum in every lower genus.

\begin{corollary}[Monotonicity in the genus]\label{cor:monotonicity}
For every sufficiently large $g$ we have $\beta_h<\beta_g$ for all $0\le h<g$. Moreover,
\[
 \lim_{g\to\infty}g^2(\beta_{g+1}-\beta_g)=4\pi\log 2 .
\]
\end{corollary}

In proving Theorem~\ref{thm:main} we must show that a minimizer is M\"obius equivalent to a minimal surface in $S^3$. This does not follow from the Willmore equation alone. In forthcoming work~\cite{HHWillmore} we prove the existence of closed non-isothermic Willmore immersions in every sufficiently large genus.
Figure~\ref{fig:cyclic} shows a numerical candidate for $g=6$, a case left open by our proof.

For the immersions we construct in high genus, the mean curvature spheres span $\R^{4,1}$, which rules out minimality in any space form~\cite[\S\,13.2]{BC}. By Li-Yau, their self-intersections force $\mathcal W\ge8\pi$, whereas $\beta_g<8\pi$.

\begin{figure}[!ht]
\centering
\includegraphics[width=.94\linewidth]{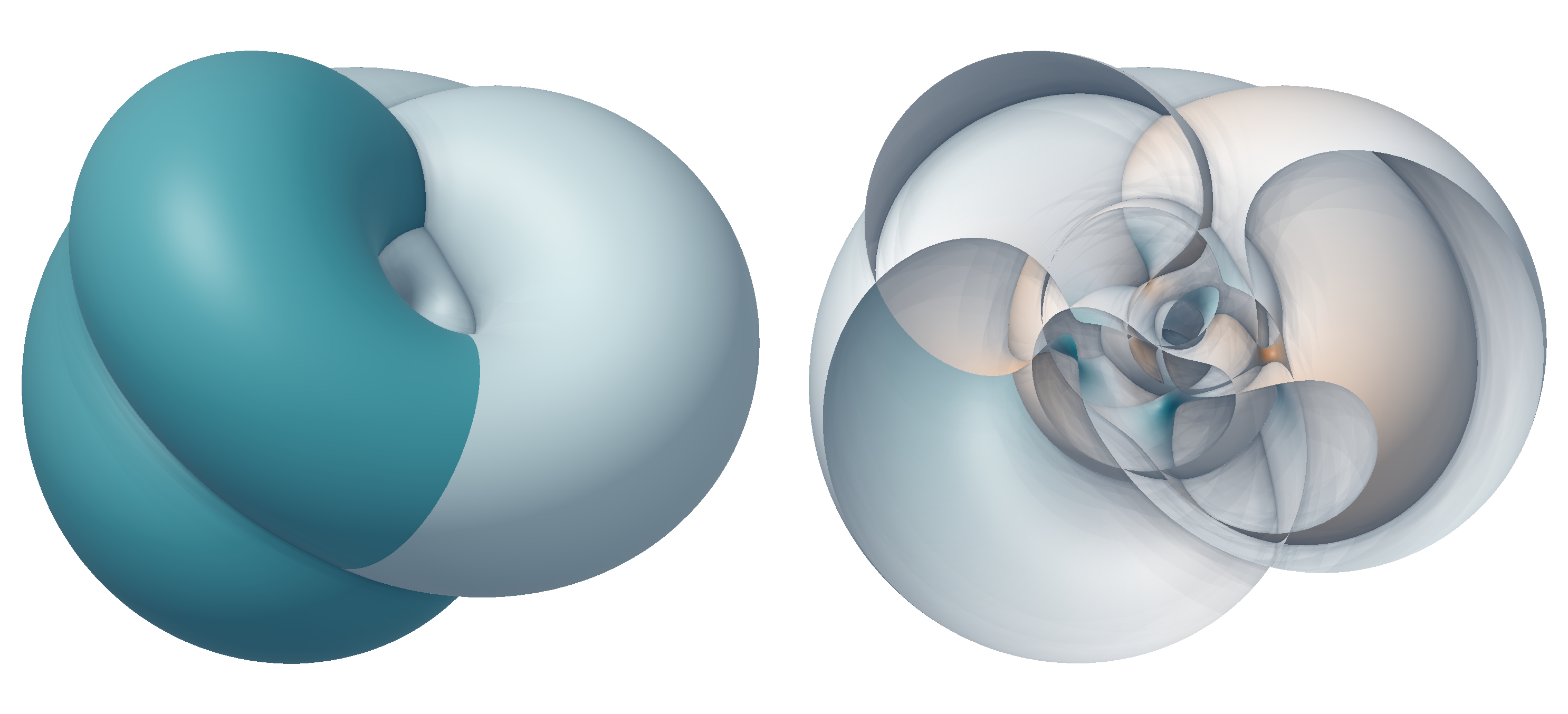}
\caption{A non-isothermic Willmore immersion of genus six in stereographic projection. On the left, darker shading marks one of the five fundamental domains. On the right, a cutaway reveals the self-intersections. The colours indicate mean curvature in~$S^3$.}
\label{fig:cyclic}
\end{figure}

A more refined problem is to minimize $\mathcal W$ in a prescribed conformal class. In this \emph{constrained Willmore problem} the competitors are all conformal immersions $f\colon\Sigma_g\to S^3$ of a fixed compact Riemann surface $\Sigma_g$.

Every rectangular conformal class $\mathbb C/(\mathbb Z+ib\mathbb Z)$, $b\ge1$, is realized by a homogeneous CMC torus of Willmore energy $\pi^2(b+b^{-1})$. The square conformal class $b=1$ corresponds to the Clifford torus. At $b=\sqrt3$ the two-lobed Delaunay tori bifurcate from the homogeneous tori. Along this branch the energy increases to $8\pi$ as $b\to\infty$ and the tori converge to a doubly covered sphere. The two-lobe conjecture~\cite{HP} asserts that the homogeneous tori minimize the Willmore energy in their respective conformal classes for $1\le b\le\sqrt3$ and the two-lobed Delaunay tori for $b>\sqrt3$. The two-lobed Delaunay tori are stable under variations preserving the conformal class~\cite{HHN}.

Ndiaye-Sch\"atzle~\cite{NSrect,NSarb} proved the conjecture for rectangular conformal classes close to the square. For nonrectangular classes Heller-Ndiaye~\cite{HNTori} showed that for each $b\ne1$ sufficiently close to $1$ there exists $a_b>0$ such that the $(1,2)$-equivariant tori of intrinsic period one minimize $\mathcal W$ in the classes $a+ib$ for $0<a<a_b$.

\roomforproof
In higher genus, Kusner-Wang~\cite[Theorems~4.1 and~4.7]{KusnerWangStability} show that each embedded Lawson surface $\xi_{m,k}$ uniquely minimizes $\mathcal W$ in its conformal class up to M\"obius transformations. Building on Choe-Soret~\cite{CS}, they prove that the coordinate functions span the first eigenspace. Their argument also uses the conformal area inequality~\cite{LY} and rigidity in the equality case~\cite{MR}.

For all sufficiently large $g$, the complete family of conformal CMC embeddings constructed in~\cite[Theorem~1]{CHHT},
\[
 f^g_\varphi\colon\Sigma_{g,\varphi}\longrightarrow S^3,\qquad
 0<\varphi<\pi/2 ,
\]
provides a higher genus analogue of the two-lobed family of tori. The Riemann surfaces $\Sigma_{g,\varphi}$ are cyclic covers of the Riemann sphere of degree $g+1$ branched over the vertices $\pm e^{i\varphi},\pm e^{-i\varphi}$ of a rectangle. The double cover branched over the same four points is a rectangular torus. For $\varphi=\pi/4$ the rectangle is a square and $f^g_{\pi/4}$ parametrizes the Lawson surface $\xi_{1,g}$.

As $\varphi$ tends to either endpoint, the surfaces converge to a doubly covered great sphere with $2g+2$ branch points. The Willmore energy of $f^g_\varphi$ is symmetric about $\pi/4$ and decreases strictly from $8\pi$ to $\operatorname{Area}(\xi_{1,g})$ as $\varphi$ increases from $0$ to $\pi/4$. In particular, the Lawson surface minimizes $\mathcal W$ within the family.
Since $\mathcal W(f^g_\varphi)<8\pi$, the minimum in each of these conformal classes is attained by a smooth embedding. In this paper we prove the higher genus analogue of the two-lobe conjecture by showing that $f^g_\varphi$ itself realizes this minimum.

\begin{theorem}\label{thm:prescribed}
There exists $g_0\in\mathbb N$ such that for $g\ge g_0$ and $0<\varphi<\pi/2$, the immersion $f^g_\varphi$ minimizes $\mathcal W$ among conformal immersions of $\Sigma_{g,\varphi}$ into $S^3$. Every minimizer is of the form $A\circ f^g_\varphi$ for a M\"obius transformation $A$ of $S^3$.
\end{theorem}

\linespread{1.04}\selectfont
\setlength{\parskip}{5pt plus 1pt minus 1pt}
\subsection*{Strategy of the proof}\label{sec:strategy}
In \textbf{Section~\ref{sec:limit}} we study Willmore minimizers as $g\to\infty$. After stereographic projection we rescale about a point of maximal curvature $|\mathrm{II}|$. A subsequence converges to a complete, properly embedded minimal surface in $\R^3$ of density two at infinity (Lemma~\ref{lem:normhn}), hence a catenoid or a singly periodic Scherk surface by a recent preprint of Bi~\cite[Theorem~1.1]{Bi}. Dilations by suitable factors tending to zero give two planes through the origin, possibly coincident. Inverse stereographic projection takes them to great spheres. We center the compact surfaces by M\"obius transformations so that $|\mathrm{II}^{\circ}|^2\,dA$ has zero first moment. If this requires unbounded dilations, the Euclidean limit at the new scale is stationary and has a point of density two. Equality in the monotonicity formula again gives two planes. In both cases centering forces both spheres in the varifold limit to be great.

If the spheres coincide, we show in \textbf{Section~\ref{sec:catenoids}} that catenoidal necks join the two sheets. We control the rotation of the approximating planes even when the necks cluster and their radii differ by arbitrarily large factors (Proposition~\ref{D-prop:compare}). The projection onto the limiting sphere folds along a circle at each neck. Cutting along these $m$ circles gives two spheres, each with $m$ boundary circles. Thus $2-2g=2(2-m)$, so $m=g+1$ (Theorem~\ref{D-thm:main}). Divided by the sum of the waist radii, the separation of the sheets converges to the absolute value of a linear coordinate vanishing on an equator (Lemma~\ref{D-lem:newprofile}).

In \textbf{Section~\ref{sec:pressure}} we measure the deficit in the rotational flux across each meridian relative to two copies of the sphere. We call the normalized deficit the \emph{pressure}. It converges uniformly in longitude to $p_{\rm reg}+2\rho$, where $p_{\rm reg}$ is the contribution of the limiting graph heights and $\rho$ is the density of the angular Dirichlet energy concentrated on the equator. The first variation identities and Cauchy--Schwarz give
\[
 4\int_\Gamma |(\sqrt\rho)'|^2\,d\theta\le\int_\Gamma\rho\,d\theta
\]
on the equator $\Gamma$. If $\rho$ vanished at two distinct points, the Dirichlet inequality on each of the two intervening arcs would force $\rho\equiv0$.

\roomforproof
To relate the pressure to individual necks, we rescale the half-difference of the graph heights near longitudes tending to $\theta_0$. We choose the scale using the local Dirichlet integral. The planar limit $F$ has divergence-free stress tensor, so $Q=(F_x-\mathrm i F_y)^2$ is entire. Since $\int_{B_R}|Q|=O(R^2)$, the mean value inequality gives $|Q|\le C$ on $\mathbb C$. The Schwarz lemma applied to $Q-Q(z_0)$ on $B_R(z_0)$ gives $|Q'(z_0)|\le 2C/R$. Letting $R\to\infty$ shows that $Q$ is constant. The asymptotic slopes give $Q=-1/4$ and, since $\Delta F\ge0$, we obtain
\[
 F(x,y)=A_0+\tfrac12|y-h| .
\]
The stress tensor depends only on $\nabla F$. To recover the minimum $A_0$, we evaluate the pressure on shrinking arcs about $\theta_0$. The regular contributions cancel, leaving $A_0=\lambda_0\rho(\theta_0)$, where $\lambda_0$ is the limiting ratio of the global energy scale to the local one.

Local energy estimates now rule out $\rho\equiv0$. Let $\tau_i$ be the waist radius of the neck at longitude $\theta_i$ and $T=\sum_i\tau_i$. The logarithmic growth of the catenoid, Lemma~\ref{P-lem:sub} on neighboring necks and the Lawson comparison give, uniformly in~$i$,
\[
 \rho(\theta_i)\le C(g+1)T\tau_i\log(1/T)+o(1).
\]
If a fixed positive fraction of the necks lay on a closed arc where $\rho>0$, the smallest waist radius there would be at most $CT/(g+1)$. The right hand side would then tend to zero, a contradiction. Thus the neck centers would concentrate at the only possible zero of $\rho$, contrary to Proposition~\ref{prop:seven}. 
This excludes a doubly covered sphere.

The limiting spheres therefore intersect in a great circle. In \textbf{Section~\ref{sec:transverse}} we determine the local Scherk period from the longitude flux. If the limiting period vanished at any point, the normalized curvature measure would concentrate there, contradicting centering. The period is therefore positive and the curvature density proportional to its reciprocal. The area comparison with $\xi_{1,g}$ then shows that the spheres meet orthogonally and the period is constant (Proposition~\ref{C-thm:row}). The centers lie within $C/(g+1)$ of the circle (Proposition~\ref{prop:displacement}). In \textbf{Section~\ref{C-sec:fit}} we fit a Scherk surface locally by the implicit function theorem. We vary three translations, three rotations, the scale and the opening angle to make the rescaled graph height orthogonal to the eight corresponding Jacobi fields with respect to a fixed weight. In \textbf{Section~\ref{C-sec:correct}} we subtract the heights of the Scherk ends and estimate the second derivatives of the difference to control the sum of the approximation errors.

\textbf{Section~\ref{sec:comparison}} completes the proof of Theorem~\ref{thm:main}. To show that $f$ is M\"obius equivalent to a minimal surface, we seek $a\in\R^4$ such that $H=a\cdot(N+Hf)$, where $N$ is the unit normal (Theorem~\ref{A-thm:weak}). If the difference is nonzero, we divide it by its supremum norm. On each Scherk limit we obtain a linear combination of the normal components of three translations. The end values and moment conditions eliminate both transverse terms. Since the normal component of axial translation decays on all four ends, we use an equation on the intersection circle and three moment conditions to show that its coefficient vanishes (Lemma~\ref{A-lem:tests}). To compare the areas at finite genus, we first adjust the two intersecting reference spheres. In \textbf{Section~\ref{B-sec:flux}} we use the implicit function theorem to make each graph height orthogonal to the first spherical harmonics for a fixed weight. The longitude function on the minimal surface has $2g+2$ saddles. We mark the $g+1$ where the normal points towards increasing longitude and match them in cyclic order with those on $\xi_{1,g}$. The normalized displacement gives a Jacobi field describing changes in angle and spacing (Lemma~\ref{B-lem:field}). Comparing opposite ends fixes the angle to first order. By Lemma~\ref{B-lem:relativeflux} the largest and smallest normalized deviations from equal spacing have the same limit, necessarily zero since the deviations sum to zero. Proposition~\ref{B-prop:area} then identifies the minimizer.

\newpage
In \textbf{Section~\ref{sec:prescribed}} we prove Theorem~\ref{thm:prescribed}. The degree-two projection decomposes $\Sigma_{g,\varphi}$ into four hemispheres. In \textbf{Section~\ref{CMC-domain}} we use the spectral gap on the round sphere (\textbf{Section~\ref{sec:pressure}}) to approximate the coordinates of a centered immersion in $H^1$ by first spherical harmonics that agree on the equator (Lemma~\ref{CMC-gap}). For $\varphi$ in a compact subinterval of $(0,\pi/2)$, conformality fixes the angle between the limiting hemispheres and its linearization leaves only infinitesimal rotations (\textbf{Section~\ref{sec:constrained}}). On each of the four disks, cyclic symmetry forces the Hopf differential of the CMC immersion to vanish to order at least $g-1$ at the center. The Schwarz lemma then gives exponential decay of its coefficient away from the equator. At $\varphi=\pi/4$ our comparison gives a second proof for large $g$ that $\xi_{1,g}$ minimizes $\mathcal W$ in its conformal class.

Near either endpoint we may take the rectangular modulus $b\to\infty$ by symmetry. The domain develops $n=g+1$ cylinders of length $\pi b$. In \textbf{Section~\ref{sec:parameter}} we express $\mathcal W(f^g_\varphi)$ in terms of $b$. For $b/n\to0$, \textbf{Section~\ref{sec:geo}} gives an upper bound for $8\pi-\mathcal W$ which $f^g_\varphi$ attains to leading order. In \textbf{Section~\ref{sec:nearend}} we compare the energies directly. The axial and angular derivatives of the first growing Fourier mode have equal $L^2$ norms on each circle. If $b/n$ stays bounded away from zero, we compare the averages of the immersion over circles near opposite ends of each cylinder. This shows that the four limiting maps agree on the equator (\textbf{Section~\ref{sec:tail}}). We center each sheet and compare its area with $4\pi$ to show that the rescaled mean axial flux has a nonzero limit. Conformality then forces both sheets to converge to the same great sphere. In \textbf{Section~\ref{sec:tailrel}} we finish the comparison on a cylinder where the errors in both Fourier expansions tend to zero.

In \textbf{Section~\ref{sec:extremal}} we ask whether $f^g_\varphi$ still minimizes $\mathcal W$ if we fix only one conformal invariant. For $b>\sqrt3$ the two-lobed Delaunay torus of modulus $ib$ is conjectured to minimize $\mathcal W$ among all tori of modulus $a+ib$ with $b$ fixed. Fixing $b$ amounts to fixing the least extremal length of an essential simple closed curve, namely $1/b$. In genus $g$ we minimize the extremal length over systems of $g+1$ disjoint, pairwise nonhomotopic essential simple closed curves. On $\Sigma_{g,\varphi}$ this minimum is $2(g+1)/b$ for $b\ge1$. For each sufficiently large $g$ and all $b\ge b_g$, we spread the $g+1$ necks over the sphere and adjust their radii to obtain the same minimum extremal length but strictly lower Willmore energy.

\subsection*{Use of AI and Acknowledgement}
The \hyperref[sec:strategy]{proof strategy outlined above} builds on ideas we set out in a 2016 grant application. Around 2020, the first author and Cheikh Ndiaye discussed whether Willmore minimizers converge to two spheres as the genus tends to infinity. In \textbf{Section~\ref{sec:normalization}} we draw on their unpublished notes from those discussions. We used OpenAI's ChatGPT and Codex to help us work through the details of the proofs, check references and revise the exposition. We take full responsibility for the content of this paper.
\par\endgroup
\clearpage

\section{The large-genus limit and the blow-up models}\label{sec:limit}
We determine the varifold limits of Willmore minimizers in $S^3$ as the genus tends to infinity and classify the limits obtained by rescaling at points of maximum curvature.

\subsection{Varifold convergence and local regularity}\label{sec:compactness}\label{sec:varifolds}
Near a regular point of multiplicity one, local curvature bounds give smooth convergence of the immersions in suitable coordinates.

\begin{definition}
Let $\mathcal P$ be the unit round sphere $S^3$ or Euclidean space $\R^3$. For a smooth conformal immersion $f\colon\Sigma\to\mathcal P$ of a Riemann surface, write $h=f^*g_{\mathcal P}$ and $dA=dA_f=dA_h$. Choose a smooth unit normal $N$ in $\mathcal P$. For $v,w\in T_p\Sigma$ set
\[
 \mathrm{II}(v,w)=-\langle dN(v),df(w)\rangle,\qquad
 H=\tfrac12\tr_h\mathrm{II},\qquad \mathrm{II}^\circ=\mathrm{II}-Hh.
\]
To regard $\mathrm{II}$ and $\mathrm{II}^\circ$ as endomorphisms we raise one index with $h$. We use $\Delta_h=\Div_h\nabla_h$. An immersion is \emph{Willmore} if it is critical for $\mathcal W$ under all smooth compactly supported variations.
\end{definition}

With these conventions $\Delta_h f=2HN-2f$ in $S^3\subset\R^4$ and $\Delta_h f=2HN$ in $\R^3$. For a compactly supported normal variation in either space,
\begin{equation}\label{eq:firstvariationH}
 D\mathcal W_f[\psi N]=\int_\Sigma\psi\big(\Delta_h H+|\mathrm{II}^\circ|_h^2 H\big)\,dA_h .
\end{equation}
Indeed, for ambient sectional curvature $k$, $\dot H=\tfrac12(\Delta_h\psi+(|\mathrm{II}|^2+2k)\psi)$ and $\dot{dA}=-2H\psi\,dA$. Differentiating $\int(H^2+k)\,dA$ and integrating by parts gives~\eqref{eq:firstvariationH}. Thus the Willmore equation is
\begin{equation}\label{eq:WillmoreEquation}
 \Delta_h H+|\mathrm{II}^\circ|_h^2 H=0 .
\end{equation}

\begin{definition}[Curvature measure and centering]\label{def:curvmeasure}
For a smooth conformal immersion $f\colon\Sigma_g\to S^3$, $g\ge1$, define the Radon measure $Q_f$ on $S^3$ by
\[
 Q_f(B)=\frac{1}{8\pi}\int_{f^{-1}(B)}|\mathrm{II}^\circ|_h^2\,dA_h
 \qquad (B\subset S^3 \text{ Borel}).
\]
We call $f$ \emph{centered} if its normalized curvature measure $\omega_f$ satisfies
\begin{equation}\label{eq:centerintro}
 \omega_f=\frac{Q_f}{Q_f(S^3)},\qquad \int_{S^3}x\,d\omega_f(x)=0 .
\end{equation}
\end{definition}

Gauss--Bonnet and $|\mathrm{II}^\circ|^2=2(1+H^2-K_h)$ give $Q_f(S^3)=g-1+\mathcal W(f)/(4\pi)$. Multiplying the ambient metric by $e^{2u}$ multiplies the trace-free shape operator by $e^{-u}$ and the area form by $e^{2u}$. Thus $Q_{\Phi\circ f}=\Phi_\#Q_f$ and $\omega_{\Phi\circ f}=\Phi_\#\omega_f$ for a conformal diffeomorphism $\Phi$ of $S^3$. For an embedding with image $M$ we also write $Q_M,\omega_M$. In a stereographic chart we may therefore compute $Q_f$ with the induced Euclidean metric.

\begin{definition}[Varifold convergence]\label{def:varifold}
Let $U\subset\mathcal P$ be open and $G_2(U)$ the bundle of unoriented two-planes in $T\mathcal P|_U$. A two-varifold $V$ in $U$ is a positive Radon measure on $G_2(U)$. Its projection to $U$ is the weight measure $\|V\|$. A smooth proper conformal immersion $f\colon\Sigma\to U$ induces the varifold
\[
 |f|(\phi)=\int_\Sigma\phi(f(p),df_p(T_p\Sigma))\,dA_{f^*g_{\mathcal P}}(p),
 \qquad \phi\in C_c(G_2(U)).
\]
For an embedded surface $M$ we denote the varifold of its inclusion by $|M|$. Convergence $V_j\rightharpoonup V$ means weak convergence against $C_c(G_2(U))$. For the weight measures the test space is $C_c(U)$. A $C^1$ diffeomorphism $\Psi\colon U\to U'$ acts by
\[
 (\Psi_\# V)(\phi)=
 \int_{G_2(U)}\phi\big(\Psi(x),d\Psi_x(P)\big)\,J_2(d\Psi_x|_P)\,dV(x,P),
\]
where $J_2$ is the area Jacobian. For an ordinary measure the pushforward has no Jacobian factor.
\end{definition}

\begin{definition}[Local convergence of embedded surfaces]
Let $f_j\colon\Sigma_j\to U$ be smooth proper conformal embeddings of Riemann surfaces. We say that $M_j=f_j(\Sigma_j)$ converges locally as a closed set to $S=\supp\|V\|$ if every limit in $U$ of points $x_{j_k}\in M_{j_k}$ belongs to $S$ and every point of $S$ is a limit of points $x_j\in M_j$. On the regular part of $S$, \emph{smooth convergence with multiplicity one} means that near each relatively compact coordinate disk $D$ the images are eventually single normal graphs of the form
\[
 p\longmapsto\exp_p(u_j(p)N(p)),\qquad
 u_j\in C^\infty(D),\qquad u_j\longrightarrow0\ \text{in } C^k_{\rm loc}(D)
 \quad\text{for every }k\ge0.
\]
We may shrink the disk and its neighborhood once, independently of $j$. For rescaled surfaces we use the same definition in the rescaled coordinates.
\end{definition}

\subsubsection{Stationary limits and density}\label{sec:stationary}
We classify the stationary cones of density at most two that arise as limits of embedded surfaces without boundary.

\begin{definition}[First variation and cyclicity]
The first variation of $V$ on $Y\in C_c^1(U,T\mathcal P)$ is
\[
 \delta V(Y)=\int_{G_2(U)}\Div_P Y(x)\,dV(x,P),
\]
where the divergence is the trace of the covariant derivative on $P$. The varifold is \emph{stationary} if $\delta V=0$. It is \emph{integral} if it is given by a countably two-rectifiable set, its approximate tangent planes and a positive integer multiplicity almost everywhere. It is \emph{cyclic} if the associated flat chain modulo two has zero boundary in $U$.
\end{definition}

Let $f\colon\Sigma\to U$ be a smooth proper conformal embedding without boundary in $U$, and set $M=f(\Sigma)$. For $\mathbf H_f=H_fN_f$ we have $\delta|M|(Y)=-2\int_M\mathbf H_f\cdot Y\,dA$. In the ambient Euclidean space the trace mean curvature vector is $\HH_f=\Delta_h f$. Omitting the subscript $f$, we obtain for $K\Subset U$
\[
 \|\delta(|M|)\|(K)\le
 \operatorname{Area}(M\cap K)^{1/2}
 \left(\int_{M\cap K}|\HH|^2\,dA\right)^{1/2}
\]
in Euclidean coordinates. By Allard~\cite{Allard}, local uniform bounds on mass and first variation give subsequential compactness of integral varifolds. White~\cite[Theorem~3.3]{White} ensures that cyclicity passes to the limit, since the associated chains have zero boundary. Both results apply locally on expanding domains.

For a stationary two-varifold $V$ in $\R^3$ write
\[
 \Theta^2(V,x)=\lim_{r\downarrow0}\frac{\|V\|(B_r(x))}{\pi r^2},
 \qquad \Theta_\infty(V)=\lim_{R\to\infty}\frac{\|V\|(B_R(0))}{\pi R^2}.
\]
Monotonicity ensures that both limits exist. The second may be $+\infty$. A tangent cone at $x$ is a varifold limit of $(D_{x,r})_\# V$ as $r\downarrow0$, where $D_{x,r}(y)=(y-x)/r$. A cone at infinity is defined in the same way with $x=0$ and $r\to\infty$.

\begin{lemma}\label{lem:normcone}
A nonzero cyclic stationary integral two-cone in $\R^3$ of density at most two at the vertex is a multiplicity-one plane or a sum of two planes, counted with multiplicity. A cyclic stationary integral two-varifold in an open subset of $\R^3$ is smooth of multiplicity one at every support point of density less than two.
\end{lemma}

\begin{proof}
Put the vertex at the origin. By homogeneity, every tangent cone at a point $y\ne0$ of the support splits off the line $\R y$. The factor in $y^\perp$ consists of rays with integral multiplicities. Count each ray with its multiplicity. By stationarity the unit directions sum to zero. A slice perpendicular to $\R y$ is cyclic, so the number of rays is even. This number is twice the density at $y$, hence at most four by monotonicity.
If there are two rays at every such point, they are opposite. Allard's regularity theorem then applies away from the origin. The link is a disjoint union of embedded geodesics on $S^2$, hence a single great circle. Otherwise some $y\ne0$ has density two. The density at $y$ thus equals the density at infinity. Equality in the monotonicity formula implies homogeneity about $y$ as well as about the origin, hence translation invariance along $\R y$. Its four transverse unit directions occur in opposite pairs, since a nonzero sum of two unit vectors in a plane determines the unordered pair. In particular, at a point of density less than two every tangent cone is a multiplicity-one plane. Such a point is regular by Allard's theorem.
\end{proof}

\subsubsection{Monotonicity and smooth convergence}\label{sec:localconvergence}

We use the first variation to compare area ratios on nested balls.
Let $f\colon\Sigma\to\R^n$ be a smooth proper conformal immersion of a Riemann surface, possibly with boundary. Write $h=f^*g_{\rm eucl}$, $\mu=f_\# dA_h$ and $\HH=\Delta_h f$. All integrals over balls count the sheets of $f$ with their multiplicities. For $x\in\R^n$ and $z=f-x$ put
\begin{equation}\label{eq:normsimon}
 \Theta_x(r)=\frac{\mu(B_r(x))}{r^2}
  +\frac{1}{2r^2}\int_{B_r(x)}\HH\cdot z\,d\mu
  +\frac1{16}\int_{B_r(x)}|\HH|^2\,d\mu .
\end{equation}
At an interior image point $x$ with $m$ preimages the limit of this unnormalized ratio as $r\downarrow0$ is $m\pi$. Each immersed disk contributes $\pi$ to the limiting area ratio, and the two curvature terms tend to zero. The monotonicity formula of Simon~\cite{Simon} gives, at continuity radii $0<r<R$ with no boundary in $\overline B_R(x)$,
\[
 \Theta_x(R)-\Theta_x(r)=
 \int_{B_R(x)\setminus B_r(x)}
 \left|\frac{z^\perp}{|z|^2}+\frac{\HH}{4}\right|^2\,d\mu .
\]
To obtain the identity, insert the Lipschitz field $((\max\{r,|z|\})^{-2}-R^{-2})_+z$ in the first variation and complete the square. For a smooth immersion $f\colon\Sigma\to\R^3$ of a closed Riemann surface we have $\Theta_x(\infty)=\mathcal W(f)/4$, since $\mathcal W(f)=\frac14\int|\HH|^2\,d\mu$.
We also need the area estimate
\begin{equation}\label{eq:normarea}
 \mu(B_r(x))\le\mathcal W(f)\,r^2
\end{equation}
where $\mu$ is the Euclidean area measure of the stereographic projection of a smooth immersion $f\colon\Sigma\to S^3$ of a closed surface. The pole may lie on the image. Compose $D_{x,r}$ with inverse stereographic projection. The resulting area density on $B_r(x)$ is $4r^{-2}(1+|z/r|^2)^{-2}\ge r^{-2}$, and the total spherical area is at most $\mathcal W(f)$.

For an immersion into $\R^n$ or $S^3$ let $k$ be the ambient sectional curvature. If $\zeta$ is smooth with compact support in the interior and $\|H\|_{L^2(\supp\zeta)}$ is sufficiently small, then in the induced metric
\begin{equation}\label{D-eq:sobolev}
 \|\zeta\|_2\le C(\|\nabla\zeta\|_1+k\|\zeta\|_1),\qquad
 \|\zeta\|_4^2\le C\|\zeta\|_2(\|\nabla\zeta\|_2+k\|\zeta\|_2).
\end{equation}
We take the mean curvature vector to be half the trace of the second fundamental form and denote its length by $|H|$. Apply Michael-Simon~\cite{MS} in Euclidean space and absorb the term involving $H$ by Cauchy--Schwarz. In $S^3\subset\R^4$ the radial component gives the additional $L^1$ term. Applying the first inequality to $\zeta^2$ gives the second.

\begin{lemma}\label{lem:normregular}
Let $U$ be open in $\mathcal P=\R^3$ or $S^3$. For each $k$ let $\Sigma_k$ be a Riemann surface without boundary and
\[
 f_k\colon\Sigma_k\longrightarrow U
\]
a smooth proper conformal Willmore embedding. Write $h_k=f_k^*g_{\mathcal P}$, $dA_k=dA_{h_k}$, $H_k=H_{f_k}$ and $\mu_k=(f_k)_\# dA_k$. Suppose that $|f_k|\rightharpoonup V$ as Radon measures on $G_2(U)$ and, for every $K\Subset U$,
\begin{equation}\label{eq:localhyp}
 \int_{f_k^{-1}(K)} |H_k|^2\,dA_k\longrightarrow0,\qquad
 \sup_k\sup_{\substack{x\in K\\0<r<r_K}}\frac{\mu_k(B_r(x))}{r^2}\le C_K .
\end{equation}
Here $C_K,r_K>0$ are independent of $k$, and $B_r(x)$ is an ambient Euclidean ball, also for $S^3\subset\R^4$.
Then $V$ is integral, cyclic and stationary in $U$ for the metric of $\mathcal P$, and $f_k(\Sigma_k)$ converges locally as a closed set to $\supp\|V\|$. At each regular point $x$ of multiplicity one there are a disk $D\subset\mathbb C$, a conformal minimal embedding $f_\infty\colon D\to U$ parametrizing a neighborhood of $x$ in $\supp\|V\|$ and, for large $k$, smooth embeddings $\psi_k\colon D\to\Sigma_k$ such that
\begin{equation}\label{eq:localmaps}
 f_k\circ\psi_k=\exp_{f_\infty}(u_k N_\infty),\qquad
 u_k\to0,\quad f_k\circ\psi_k\to f_\infty
 \quad\text{in }C^\infty_{\rm loc}(D).
\end{equation}
Here $N_\infty$ is a smooth unit normal along $f_\infty$. The graphs exhaust the images near $x$. The maps $\psi_k$ are induced by normal projection and need not be conformal.
\end{lemma}

\begin{proof}
Fix $K\Subset U$ and a compact neighborhood $K'\Subset U$ of $K$. Write
\[
 a_k=\|H_k\|_{L^2(f_k^{-1}(K'),dA_k)},\qquad
 b=\begin{cases}0&\text{if }\mathcal P=\R^3,\\1&\text{if }\mathcal P=S^3.\end{cases}
\]
For $Y\in C_c^1(U,T\mathcal P)$ supported in $K'$,
\[
 \big|\delta(|f_k|)(Y)\big|\le 2\|Y\|_\infty\,\mu_k(K')^{1/2}a_k\to0 .
\]
Thus $V$ is stationary in $\mathcal P$. The local mass and first variation bounds, together with the absence of boundary, imply integrality and cyclicity as in Section~\ref{sec:stationary}.

For $x\in K$ and $0<r\le R$ sufficiently small the Euclidean trace mean curvature vector satisfies
\[
 \|\HH_k\|_{L^2(B_r(x),\mu_k)}
 \le 2a_k+2b\,\mu_k(B_r(x))^{1/2}
 \le 2a_k+2b\sqrt{C_K}\,r .
\]
Let $\Theta_{k,x}$ denote \eqref{eq:normsimon} for $f_k$. By Cauchy--Schwarz,
\begin{align}
 \left|\Theta_{k,x}(r)-\frac{\mu_k(B_r(x))}{r^2}\right|
 &\le \frac{\mu_k(B_r(x))^{1/2}}{2r}\|\HH_k\|_{L^2(B_r(x),\mu_k)}
       +\frac1{16}\|\HH_k\|_{L^2(B_r(x),\mu_k)}^2 \notag\\
 &\le C(a_k+bR) .\label{eq:ratioerror}
\end{align}
Here we have taken $a_k,R\le1$. Applying monotonicity at continuity radii and then approximating arbitrary radii, we obtain
\begin{equation}\label{eq:tworadii}
 \frac{\mu_k(B_r(x))}{r^2}
 \le\frac{\mu_k(B_R(x))}{R^2}+2C(a_k+bR),
 \qquad 0<r<R .
\end{equation}
At $x_k\in f_k(\Sigma_k)\cap K$ the left side tends to $\pi$ as $r\downarrow0$. If $x_k\to x$, then for every sufficiently small $R>0$,
\[
 \|V\|(\overline B_{2R}(x))\ge\limsup_k\mu_k(B_R(x_k))\ge \pi R^2/2.
\]
Conversely, $\liminf_k\mu_k(B_R(x))\ge\|V\|(B_R(x))>0$ for $x\in\supp\|V\|$. This proves convergence of supports.

\topic{The curvature bound.}
Take $\overline B_{2r_0}(x)\cap\mathcal P\subset K$ meeting the support only in a smooth disk of multiplicity one. We claim that
\begin{equation}\label{eq:regularcurv}
 \sup_k\ \sup_{f_k^{-1}(B_{r_0}(x))} |\mathrm{II}_{f_k}|_{h_k}<\infty .
\end{equation}
Otherwise, by properness we can choose $p_k\in\Sigma_k$ maximizing
$(2r_0-|f_k(p)-x|)_+\,|\mathrm{II}_{f_k}(p)|_{h_k}$. After extraction put
\begin{gather*}
 x_k=f_k(p_k)\to x_*\in\supp\|V\|\cap\overline B_{2r_0}(x),\\
 d_k=2r_0-|x_k-x|,\qquad
 s_k=|\mathrm{II}_{f_k}(p_k)|^{-1},\qquad d_k/s_k\to\infty .
\end{gather*}
Define $\widetilde f_k=D_{x_k,s_k}\circ f_k\colon\Sigma_k\to D_{x_k,s_k}(U)$. Use the metric induced from Euclidean space on the rescaled ambient manifold. For $|f_k(p)-x_k|<d_k/2$ maximality gives
\[
 |\mathrm{II}_{\widetilde f_k}(p)|=s_k|\mathrm{II}_{f_k}(p)|
 \le\frac{d_k}{2r_0-|f_k(p)-x|}\le2,\qquad
 |\mathrm{II}_{\widetilde f_k}(p_k)|=1 .
\]
On every fixed ball the rescaled ambient metrics converge smoothly to the Euclidean metric of a three-plane. By scale invariance the $L^2$ norm of the rescaled scalar mean curvature $\widetilde H_k$ there is at most $a_k$.

\topic{Estimates on a graphical disk.}
In ambient normal coordinates the sheet through zero is a graph $(y,v_k(y))$ over its tangent plane on a fixed disk $D_{2\rho}$. Indeed, lift radial segments by tangent projection. While the normal turns by less than $\pi/4$ the inverse differential has norm at most two for large $k$. The curvature bound keeps the turning angle below $\pi/4$ for $\rho$ small, and properness continues each lift. The graph formula gives
\[
 v_k(0)=0,\quad Dv_k(0)=0,\quad \|Dv_k\|_\infty\le1,\qquad
 \|D^2v_k\|_\infty\le C(1+\|\mathrm{II}_{\widetilde f_k}\|_\infty)\le C' .
\]
The induced metrics are uniformly elliptic and bounded in $C^{0,1}$. For $p>2$ we have $\|\widetilde H_k\|_{L^p}^p\le C_p a_k^2$. For $0<\alpha<1-2/p$, interior estimates for \eqref{eq:WillmoreEquation} give
\begin{align}
 \|\widetilde H_k\|_{C^{1,\alpha}(D_{3\rho/2})}
 &\le C_p\|\widetilde H_k\|_{W^{2,p}(D_{3\rho/2})}\notag\\
 &\le C_{p,\rho}\big(1+\|\mathrm{II}_{\widetilde f_k}^{\circ}\|_\infty^2\big)
           \|\widetilde H_k\|_{L^p(D_{2\rho})}\to0 .
 \label{eq:ellipticH}
\end{align}
The graph equation
\[
 A_k^{ij}(y,v_k,Dv_k)\partial_{ij}v_k=B_k(y,v_k,Dv_k,\widetilde H_k)
\]
is uniformly elliptic with bounded $C^{0,\alpha}$ coefficients. Thus
$\|v_k\|_{C^{2,\alpha}(D_\rho)}\le C_\rho(1+\|\widetilde H_k\|_{C^{0,\alpha}(D_{3\rho/2})})$.
Alternating the two estimates on smaller disks gives uniform $C^{m,\alpha}(D_{\rho/2})$ bounds for every $m$. A subsequence converges smoothly there to a minimal graph $P\subset\R^3$ with $|\mathrm{II}_P(0)|=1$.

\topic{The density at the blow-up point.}
For $L>0$ small enough that $\overline B_L$ misses the boundary of $P$, and for each fixed continuity radius $R$ of $\|V\|$ at $x_*$, \eqref{eq:tworadii} yields
\[
 \frac{\mathcal H^2(P\cap B_L)}{L^2}
 \le\liminf_k\frac{\mu_k(B_{Ls_k}(x_k))}{(Ls_k)^2}
 \le\frac{\|V\|(B_R(x_*))}{R^2}+2CbR .
\]
The first inequality uses only the sheet through zero. For the second, bound the moving balls by balls about $x_*$ of radii $R\pm|x_k-x_*|$. As $R\downarrow0$ the right side tends to $\pi$ by multiplicity one. Monotonicity on $P$ gives the reverse bound, with equality only for a planar disk. This contradicts $|\mathrm{II}_P(0)|=1$ and proves \eqref{eq:regularcurv}.
Without rescaling, the same estimates give smooth convergence of the local graphs along a subsequence. Two sheets over a fixed smaller disk would contradict multiplicity one. After shrinking the disk, nearest point projection $\pi_\infty$ is a diffeomorphism on the local sheet. In conformal coordinates $f_\infty$ on the limiting disk we take $\psi_k=(\pi_\infty\circ f_k)^{-1}\circ f_\infty$. Every convergent subsequence of graph heights has limit zero, so~\eqref{eq:localmaps} holds for the full sequence.
\end{proof}

\subsection{The limiting spheres}\label{sec:normalization}
We show that the limit consists of two great spheres counted with multiplicity.

\begin{definition}\label{def:minimum}
Let $\beta_g$ be the infimum of $\mathcal W(f)$ over smooth conformal immersions $f\colon\Sigma_g\to S^3$ of compact Riemann surfaces of genus $g$. A \emph{minimizer of genus $g$} attains $\beta_g$.
\end{definition}

By~\cite{KLS}, $\beta_g\to8\pi$. Let $g_j\to\infty$ and let $f_j\colon\Sigma_{g_j}\to S^3$ be smooth conformal immersions with $\mathcal W(f_j)=\beta_{g_j}$. By~\eqref{eq:Lawson} and Li-Yau~\cite{LY} we may assume that all $f_j$ are embeddings.

\begin{theorem}\label{thm:normalization}
There exist conformal diffeomorphisms $\Phi_j$ of $S^3$ for which $Z_j=\Phi_j(f_j(\Sigma_{g_j}))$ is centered. For every such choice
\[
 \operatorname{Area}(Z_j)\to8\pi,\qquad
 \int_{Z_j}H^2\,dA\to0 .
\]
Every subsequence admits a further subsequence such that
\[
 |Z_j|\rightharpoonup |S_1|+|S_2|\ \text{on }G_2(S^3),\qquad
 \omega_{Z_j}\rightharpoonup\sigma\ \text{as measures on }S^3 ,
\]
where $S_1,S_2$ are great spheres, possibly coincident. The supports converge in Hausdorff distance to $S_1\cup S_2$. If $S_1\ne S_2$, the convergence is smooth with multiplicity one off $S_1\cap S_2$. The probability measure $\sigma$ satisfies
\[
 \supp\sigma\subset S_1\cap S_2,\qquad \int x\,d\sigma=0,\qquad
 \sigma(\{x\})\le\tfrac12\quad (x\in S^3).
\]
\end{theorem}

\subsubsection{Rescaling at a point of maximum curvature}\label{sec:maxcurvature}

We exclude concentration of the squared mean curvature to prove that the rescaled limit is minimal.
Let $\pi_j\colon S^3\setminus\{q_j\}\to\R^3$ be stereographic projections with $q_j\notin f_j(\Sigma_{g_j})$. For each $j$ choose $b_j>0$ so that $\widehat f_j=b_j\pi_j\circ f_j\colon\Sigma_{g_j}\to\R^3$ has area one. Choose $p_j\in\Sigma_{g_j}$ with
\[
 \lambda_j=|\mathrm{II}_{\widehat f_j}(p_j)|=\max_{\Sigma_{g_j}}|\mathrm{II}_{\widehat f_j}|.
\]
Define the Euclidean blow-ups by
\[
 \widetilde f_j\colon\Sigma_{g_j}\to\R^3,\qquad
 \widetilde f_j(p)=\lambda_j\big(\widehat f_j(p)-\widehat f_j(p_j)\big),\qquad
 L_j=\widetilde f_j(\Sigma_{g_j}).
\]

\begin{lemma}\label{lem:normhn}
After passage to a subsequence, $L_j$ converges smoothly with multiplicity one on compact subsets of $\R^3$ to a connected, complete, properly embedded nonflat minimal surface $L$ without boundary and with $\Theta_\infty(|L|)=2$.
\end{lemma}

\begin{proof}
The Gauss equation and the area normalization give
\[
 \lambda_j^2\ge\int_{\Sigma_{g_j}}|\mathrm{II}_{\widehat f_j}|^2\,dA_{\widehat f_j}
 =4\beta_{g_j}+8\pi(g_j-1)\to\infty .
\]
On $L_j$ the curvature is bounded by one and equals one at the origin.

\topic{The limiting measures.}
Put $\mu_j=\mathcal H^2\lfloor L_j$ and let $\HH_j$ denote the Euclidean trace mean curvature vector. By \eqref{eq:normarea} and $\frac14\int|\HH_j|^2\,d\mu_j=\beta_{g_j}$ we may extract simultaneous weak limits
\[
 |L_j|\rightharpoonup V,\qquad
 \eta_j:=\tfrac14|\HH_j|^2\mu_j\rightharpoonup\eta,\qquad
 \HH_j\mu_j\rightharpoonup \HH\mu,\qquad \mu=\|V\| .
\]
The three test spaces are respectively $C_c(G_2(\R^3))$, $C_c(\R^3)$ and $C_c(\R^3,\R^3)$. In particular $\eta(\R^3)\le8\pi$. For a compactly supported continuous vector field $Y$, Cauchy--Schwarz bounds the limiting pairing by $2\sqrt{\eta(\R^3)}\|Y\|_{L^2(\mu)}$. This gives the indicated representation with $\HH\in L^2(\mu,\R^3)$. Applying the same estimate with a nonnegative weight gives $|\HH|^2\mu\le4\eta$. The first variation identifies $\HH$ as the generalized mean curvature of $V$. The limit is integral and cyclic by the compactness results in Section~\ref{sec:stationary}. We retain the measure $\eta$ in the argument below. At this stage we have neither identified it with $\tfrac14|\HH|^2\mu$ nor determined the multiplicity of $V$.

We claim that
\begin{equation}\label{eq:norminfinity}
 \theta=\lim_{R\to\infty}\frac{\mu(B_R(0))}{\pi R^2}
 \quad\text{exists},\qquad 0<\theta,\qquad
 \theta+\frac{\eta(\R^3)}{4\pi}\le 2 .
\end{equation}
At common continuity radii of $\mu$ and $\eta$, passage to the limit in \eqref{eq:normsimon} gives a nondecreasing function
\[
 \frac{\mu(B_R)}{R^2}+
 \frac{1}{2R^2}\int_{B_R}\HH\cdot x\,d\mu+
 \frac14\eta(B_R)\le \lim_j\frac{\beta_{g_j}}4=2\pi .
\]
Here $B_R=B_R(0)$. To pass to the limit in the middle term, approximate the indicator of $B_R$ by continuous cutoffs. On a shell $E$ about $\partial B_R$ the total variation of $\HH_j\mu_j$ is at most $2\sqrt{\mu_j(E)\eta_j(E)}$. Taking closed shells and then letting their widths tend to zero gives the assertion.

For $0<A<R$, split the middle integral at radius $A$. By $|\HH|^2\mu\le4\eta$ and the area bound,
\begin{align*}
 \frac1{2R^2}\left|\int_{B_R}\HH\cdot x\,d\mu\right|
 &\le \frac{A}{R^2}\sqrt{\mu(B_A)\eta(B_A)}
   +\frac1R\sqrt{\mu(B_R)\eta(\R^3\setminus B_A)}\\
 &\le C(A/R)^2+C\sqrt{\eta(\R^3\setminus B_A)} .
\end{align*}
Let $R\to\infty$ and then $A\to\infty$. This proves existence and the upper bound in~\eqref{eq:norminfinity} at continuity radii, hence at all radii by comparison with neighboring balls.

To see positivity, fix $R$ large. Since $L_j$ is connected, contains zero and has area $\lambda_j^2\to\infty$, the area bound gives $y_j\in L_j\cap\partial B_R$ for large $j$. For $r\le R/2$ the error terms of \eqref{eq:normsimon} about $y_j$ are bounded by $C(\eta_j(A_R)^{1/2}+\eta_j(A_R))$, where $A_R=\overline B_{3R/2}\setminus B_{R/2}$. Since $\limsup_j\eta_j(A_R)\le\eta(A_R)\to0$ as $R\to\infty$, comparison with the density at $y_j$ yields
\[
 \liminf_j\mu_j(B_{2R})\ge(\pi-o_R(1))R^2/4 .
\]
Choosing $2R$ to be a continuity radius, we conclude that $\theta>0$.

Let $R_k\to\infty$. The varifolds $V_k=(D_{0,R_k})_\# V$ have locally bounded mass and first variation. For $0<s<L$ we have
\[
 \|\delta V_k\|(B_s)\le\frac{2}{R_k}\sqrt{\mu(B_{sR_k})\eta(B_{sR_k})}\le Cs,\qquad
 \|\delta V_k\|(B_L\setminus B_s)\le CL\sqrt{\eta(\R^3\setminus B_{sR_k})}.
\]
Taking $k\to\infty$ and then $s\downarrow0$ gives $\|\delta V_k\|(B_L)\to0$. Every subsequential limit $C$ is thus integral, cyclic and stationary, including at the origin. Its masses satisfy $\|C\|(B_s)=\pi\theta s^2$, first at continuity radii and then for all $s>0$. Equality in monotonicity makes $C$ a cone.

\topic{Vanishing of the bending measure.}
Suppose $\eta(\R^3)>0$. Then $\theta<2$. Pass to a subsequence along which $V_k$ converges to a cone $C$. By Lemma~\ref{lem:normcone} this cone is a multiplicity-one plane $P$. Fix a ball $B$ of positive $\eta$-measure with $\eta(\partial B)=0$. Choose $j(k)$ increasing so that
\[
 \eta_{j(k)}(B)\ge c>0,\quad g_{j(k)}\ge k R_k^2,\quad
 |R_k^{-1}L_{j(k)}|\rightharpoonup |P|
 \quad\text{in }\{1/2<|x|<3\},
\]
and the bending integrals on this annulus tend to zero. Indeed, pull back a cutoff equal to one on the closed annulus and supported in $\{1/3<|x|<4\}$ by $D_{0,R_k}$. Its integral against $\eta$ tends to zero as $k\to\infty$. For each $k$ choose $j(k)$ using weak convergence of $\eta_j$ and a countable dense family of varifold tests.
By~\eqref{eq:normarea}, the rescaled immersions $R_k^{-1}\widetilde f_{j(k)}$ satisfy~\eqref{eq:localhyp} there. Lemma~\ref{lem:normregular} gives a single graph over $5/4\le |x|\le5/2$ in $P$ with height $v_k\to0$ in $C^2$. Write $\pi_P$ for orthogonal projection onto $P$ and put
\[
 D=\{x\in\R^3:|\pi_P x|\le2,\ |x|\le5/2\}.
\]
The spherical part of $\partial D$ lies at distance at least $3/2$ from $P$, so the rescaled surfaces miss it for large $k$. By convergence of the supports and the single graph description, the cylindrical part meets the surface transversely in exactly one circle, the graph of $v_k$ over $|\pi_P x|=2$. The circle has a connected collar on each side. Every component of the cut surface must meet the circle, since otherwise it would be a separate component of the original surface. Hence there is exactly one piece on each side.

We keep the exterior and fill the circle inside $D$ with the graph of $\chi v_k$, extended by zero on the inner disk. Here $\chi$ is a smooth radial cutoff equal to one near radius two and zero for radii at most $3/2$. The filling agrees with the original graph in a collar of the circle and meets the retained piece only along their common boundary. On $A=\{3/2<|x|<2\}\subset P$, the graph formula for the mean curvature gives
\[
 \int_{\operatorname{graph}(\chi v_k|_A)}H^2\,dA
 \le C\int_A |D^2(\chi v_k)|^2\,dx
 \le C_\chi\|v_k\|_{C^2(\overline A)}^2=o(1).
\]
The inner disk is flat. This estimate is unchanged on scaling back by $R_k$.

Before division by $R_k$, the removed region contains $B\cap L_{j(k)}$ and lies in $B_{3R_k}$. Denote the removed surface by $F_k$ and its genus by $h_k$. The graph estimate gives $\int_{\partial F_k}|k_g|\,ds\le C$, where $k_g$ is the geodesic curvature. Since $2|K|\le|\mathrm{II}|^2\le1$ and $F_k$ has one boundary curve, Gauss--Bonnet gives
\[
 2\pi|1-2h_k|
 \le\tfrac12\operatorname{Area}(F_k)+\int_{\partial F_k}|k_g|\,ds
 \le C(1+R_k^2).
\]
Consequently $g'_k=g_{j(k)}-h_k\ge kR_k^2-C(1+R_k^2)\to\infty$. Stereographic compactification of the competitor gives
\[
 \beta_{g'_k}\le\beta_{g_{j(k)}}-c+o(1),
\]
contradicting the limit of Kuwert-Li-Sch\"atzle~\cite{KLS} for both sequences of genera. Thus $\eta=0$.

For each compact set $K$ we now have $\limsup_j\eta_j(K)\le\eta(K)=0$. The curvature bound and the local graph estimates in the proof of Lemma~\ref{lem:normregular} therefore give smooth convergence of individual sheets to minimal graphs. On each smaller compact set the sheets extend across disks of uniformly positive radius. The local area bound therefore permits only finitely many sheets there. Transverse intersections would persist on $L_j$. At a point of tangency the approximating graphs are ordered. By the strong maximum principle the limiting sheets coincide locally. Consequently the support is a locally finite union of disjoint smooth properly embedded minimal surfaces with locally constant integer multiplicities.
The sheet through zero retains $|\mathrm{II}(0)|=1$ by smooth convergence. Its component is complete by properness. Count this component once. It is stationary and cyclic, as are its cones at infinity. If its density at infinity were less than two, Lemma~\ref{lem:normcone} would force its cone at infinity to be a multiplicity-one plane. Equality in the monotonicity formula would then make the component planar, a contradiction. The component thus accounts for the full density two in~\eqref{eq:norminfinity}. Any further component or additional multiplicity would contribute at least one more.
\end{proof}

Bi~\cite[Theorem~1.1]{Bi} now implies that $L$ is a catenoid or a singly periodic Scherk surface.

\subsubsection{The limit in the three-sphere}\label{sec:roundlimit}
Compactifying the two planes of a cone at infinity gives two round spheres. We use the first moment of the curvature measure to show that both spheres are great.

\begin{proof}[Proof of Theorem~\ref{thm:normalization}]
For $a\in B^4$ put $\rho_a=\sqrt{1-|a|^2}$. The map
\begin{equation}\label{eq:Fa}
 F_a(p)=\frac{\rho_a p+\big((a\cdot p)/(1+\rho_a)-1\big)a}{1-a\cdot p},
 \qquad p\in S^3 ,
\end{equation}
has inverse $F_{-a}$ by substitution and length factor $\rho_a/(1-a\cdot p)$ by differentiation. As $a\to e\in S^3$, $F_{-a}(p)\to e$ for $p\ne-e$. For any nonatomic probability measure $\omega$ on $S^3$, the map $a\mapsto\int F_{-a}\dd\omega$ thus extends continuously to $\overline B^4$ as the identity on the boundary. It has a zero by Hersch's argument~\cite{Hersch}. Apply this argument to the normalized curvature measures $\omega_{f_j}$ defined in~\eqref{eq:centerintro}. Fix any resulting sequence $Z_j$ of centered images. Any weak limit $\sigma$ of the centered measures has zero first moment, so $0=\int x\cdot e\dd\sigma\ge2\sigma(\{e\})-1$.

\topic{Compactification of a cone at infinity.}
Starting with an arbitrary subsequence, take a Euclidean limit $L$ as in Lemma~\ref{lem:normhn}. By monotonicity for stationary varifolds and Lemma~\ref{lem:normcone}, there is a sequence $R_k\to\infty$ for which
\[
 |R_k^{-1}L|\rightharpoonup |P_1|+|P_2|\quad\text{in }\R^3
\]
for planes through the origin, allowing $P_1=P_2$. For each fixed $R_k$ we have local convergence of $R_k^{-1}L_j$ to $R_k^{-1}L$ as $j\to\infty$. Choose $j(k)$ increasing so that $R_k^{-1}L_{j(k)}$ has the same limit as $R_k^{-1}L$ and $R_k/\lambda_{j(k)}\to0$. Indeed, $\lambda_j\to\infty$, so the latter requirement is compatible with convergence on any prescribed compact set. In the coordinates of $\widehat f_{j(k)}$, a unit ball about the rescaled origin therefore corresponds to a ball of radius $R_k/\lambda_{j(k)}$ about $\widehat f_{j(k)}(p_{j(k)})$. We must still determine the limit of the centered images $Z_j$. Let
\[
 \iota\colon\R^3\to S^3\setminus\{p_\infty\},\qquad
 \iota(y)=\frac{(2y,|y|^2-1)}{1+|y|^2},\qquad p_\infty=(0,0,0,1).
\]
Set $f_k^\circ=\iota\circ(R_k^{-1}\widetilde f_{j(k)})\colon\Sigma_{g_{j(k)}}\to S^3$. Relabel by $j$ and write $Y_j=f_j^\circ(\Sigma_{g_j})$. On $S^3\setminus\{p_\infty\}$ the varifold pushforward gives the sum of the two great spheres $S_i=\iota(P_i)\cup\{p_\infty\}$. Their total area is $8\pi$, whereas
\[
 \operatorname{Area}(Y_j)\le\mathcal W(f_j^\circ)=\beta_{g_j}\longrightarrow8\pi .
\]
Thus every subsequential limit on $G_2(S^3)$ has zero mass over $p_\infty$. It follows that
\begin{equation}\label{eq:normroundpair}
 |Y_j|\rightharpoonup |S_1|+|S_2|\quad\text{in }S^3,\qquad
 \int_{Y_j}H^2\,dA\to0 .
\end{equation}
The quadratic area bound in round balls follows from \eqref{eq:normarea} in uniformly bounded stereographic charts. Lemma~\ref{lem:normregular} gives convergence of supports, and smooth convergence off $S_1\cap S_2$ if the spheres are distinct. On any compact subset disjoint from $S_1\cap S_2$ the measures $Q_{Y_j}$ consequently have uniformly bounded mass. Since $Q_{Y_j}(S^3)\sim g_j$, every weak limit of $\omega_{Y_j}$ is supported on $S_1\cap S_2$.

\topic{Passage to the centered sequence.}
The changes of coordinates used to obtain $Y_j$ extend to conformal diffeomorphisms of $S^3$. Thus $Z_j=\Psi_j(Y_j)$ for some conformal diffeomorphisms $\Psi_j$. Pass to a subsequence such that $\omega_{Z_j}\rightharpoonup\sigma$. There are isometries $J_j,K_j$ of $S^3$ and numbers $\ell_j\ge1$ such that
\[
 K_j^{-1}\circ\Psi_j\circ J_j^{-1}(\iota(y))=\iota(\ell_j y).
\]
Indeed, in the ball model one first sends the image of the origin to zero. The remaining map is orthogonal, and rotating the axis of the first map to the polar axis gives the displayed dilation. Interchanging its poles replaces $\ell_j$ by $1/\ell_j$. Pass to a further subsequence with $J_j\to J$, $K_j\to K$ and $\ell_j\to\ell\in[1,\infty]$.

If $\ell<\infty$, the maps $\Psi_j$ converge smoothly to a conformal diffeomorphism $\Psi$. The limit of $|Z_j|$ is the sum of the two image spheres. Since $\omega_{Z_j}=(\Psi_j)_\#\omega_{Y_j}$ and $\Psi_j\to\Psi$ smoothly, $\sigma$ is supported on the intersection of the two image spheres. Each sphere $\{x\in S^3:x\cdot e=b\}$ carrying $\sigma$ satisfies $b=\int x\cdot e\dd\sigma=0$. Both spheres are therefore great.

Suppose now that $\ell_j\to\infty$. Replace $f_j^\circ,Y_j,Z_j$ by $J_j\circ f_j^\circ,J_jY_j,K_j^{-1}Z_j$, respectively. The limit spheres in \eqref{eq:normroundpair} become $JS_i$ and the limit probability becomes $(K^{-1})_\#\sigma$, which is still centered. We use the same symbols for the rotated data. Thus $Z_j$ is obtained from $Y_j$ by the displayed dilation.

On $\Sigma'_j=\Sigma_{g_j}\setminus(f^\circ_j)^{-1}(\{p_\infty\})$ consider the proper conformal Willmore embeddings
\[
 f_j^{\rm e}=\iota^{-1}\circ f_j^\circ\colon\Sigma'_j\to\R^3,\qquad
 \widetilde f_j^{\rm e}=\ell_j f_j^{\rm e}\colon\Sigma'_j\to\R^3 .
\]
Write $A_j,\widetilde A_j$ for their images, $\mu_j,\widetilde\mu_j$ for the Euclidean area measures and $\HH_j,\widetilde{\HH}_j$ for the trace mean curvature vectors. In the chart, $\iota^*g_{S^3}=e^{2u}g_{\rm eucl}$ with $e^u=2/(1+|y|^2)$. On $B_\delta$, $|Du|\le C\delta$. Since $e^uH_{\rm round}=H_{\rm eucl}-N_{\rm eucl}(u)$, \eqref{eq:normarea} gives
\[
 \int_{B_\delta}|\HH_j|^2\,d\mu_j
 \le C\int_{Y_j} H^2\,dA+C\delta^4 .
\]
For each fixed $R$ this gives
\[
 \int_{B_R}|\widetilde{\HH}_j|^2\,d\widetilde\mu_j
 =\int_{B_{R/\ell_j}}|\HH_j|^2\,d\mu_j
 \le C\big(\beta_{g_j}-\operatorname{Area}(Y_j)\big)+C(R/\ell_j)^4\to0 .
\]
By \eqref{eq:normarea}, $\widetilde\mu_j(B_r(x))\le8\pi r^2$ for all $x\in\R^3$ and $r>0$. Local weak compactness gives a subsequence of $|\widetilde f_j^{\rm e}|$ converging on $G_2(\R^3)$ to a varifold $V$. By Lemma~\ref{lem:normregular}, $V$ is stationary, integral and cyclic.

For fixed small $\delta$ and large $j$, compare radii $R/\ell_j$ and $\delta$ in \eqref{eq:normsimon} on $A_j$. At continuity radii the preceding estimate and Cauchy--Schwarz give
\[
 \frac{\|V\|(B_R)}{R^2}\le\limsup_j\frac{\mu_j(B_\delta)}{\delta^2}+C\delta^2.
\]
For fixed $\delta$ the outer area converges by~\eqref{eq:normroundpair} at continuity radii. As $\delta\downarrow0$, each sphere contributes $\pi$ to the limiting Euclidean area ratio if it passes through the chart origin and zero otherwise. Hence $\Theta_\infty(V)\le2$.

Since $\sigma(\{p_\infty\})\le1/2$, there is $R$ with $\sigma(\iota(B_R))>1/3$. Weak convergence on this open set gives $\liminf_j\omega_{Z_j}(\iota(B_R))>1/3$. By conformal invariance, for large $j$ we have
\[
 Q_{\widetilde A_j}(B_R)
 =\left(g_j-1+\frac{\beta_{g_j}}{4\pi}\right)\omega_{Z_j}(\iota(B_R))
 \ge \tfrac13(g_j-1).
\]
If the density were less than two throughout $\supp\|V\|\cap\overline B_R$, every point of this compact set would be regular by Lemma~\ref{lem:normcone}. A finite covering, convergence of supports and Lemma~\ref{lem:normregular} would then imply $|\mathrm{II}|\le C_R$ on $\widetilde A_j\cap B_R$ for large $j$. Thus
\[
 Q_{\widetilde A_j}(B_R)\le (8\pi)^{-1} C_R^2\widetilde\mu_j(B_R)\le C_R^2R^2 ,
\]
contradicting $g_j\to\infty$. Thus some $x\in\overline B_R$ has density at least two. Since the density at infinity is independent of the center, monotonicity gives
\[
 2\le\Theta^2(V,x)\le\frac{\|V\|(B_r(x))}{\pi r^2}\le\Theta_\infty(V)\le2
 \qquad (r>0).
\]
Equality at every radius makes $V$ a cone about $x$. By Lemma~\ref{lem:normcone} it is a sum of two affine planes through $x$.
For distinct planes the convergence is smooth off their intersection. For coincident planes the supports converge to the common plane. As in the argument after \eqref{eq:normroundpair}, the part of $\sigma$ in the chart is carried by both planes. Their compactifications both contain $p_\infty$ and therefore carry all of $\sigma$. They are great spheres by the first moment condition. Their combined area $8\pi$ again excludes any additional mass at $p_\infty$.
We have proved in both cases that every subsequence admits a further subsequence along which the area tends to $8\pi$. Thus the full sequence has this limit. Since $\beta_{g_j}\to8\pi$, the integral of $H^2$ tends to zero. Applying Lemma~\ref{lem:normregular} in $S^3$ extends the conclusions about the supports and smooth convergence to the pole.
\end{proof}

\section{Catenoidal necks and their distribution}\label{sec:catenoids}
For a sequence converging to a doubly covered sphere, we estimate the rotation of the two approximating planes on all scales between each catenoidal waist and a fixed radius. This estimate gives a graphical description of the sheets away from the necks. The folds of the projection determine the number of necks.
\subsection{Convergence to a doubly covered sphere}\label{D-sec:statement}
Fix a unit vector $e\in\R^4$ and put $P=S^3\cap e^\perp$. Let $f_j\colon\Sigma_{g_j}\to S^3$ be smooth conformal embeddings of closed connected surfaces, critical for $\mathcal W$, and set $M_j=f_j(\Sigma_{g_j})$. Assume
\begin{equation}\label{D-eq:setting}
 |M_j|\rightharpoonup 2|P|,\qquad
 \mathcal W(f_j)\le8\pi .
\end{equation}
Testing varifold convergence with the constant function gives $\operatorname{Area}(M_j)\to8\pi$. In the round metric,
\begin{equation}\label{eq:deficit}
 0\le \|H_{f_j}\|_{L^2(dA_{f_j})}^2
 =\mathcal W(f_j)-\operatorname{Area}(f_j)
 \le8\pi-\operatorname{Area}(f_j)\to0 .
\end{equation}
We write $\|H\|_2$ for the $L^2$ norm of the spherical mean curvature in the chosen coordinates.

\begin{definition}
Off the poles $\pm e$, put $u=f\cdot e$, $a=\sqrt{1-u^2}$, $p=(f-ue)/a$ and $\ell=\operatorname{arctanh}u$. Then $(p,\ell)\in P\times\R$ are conformal product coordinates. We denote the geodesic disk in $P$ of radius $s$ about $p$ by $B_s(p)$.
\end{definition}

\begin{theorem}[Catenoidal decomposition]\label{D-thm:main}
Assume \eqref{D-eq:setting}. After passage to a subsequence the following assertions hold.
\begin{enumerate}
\item For any marked sequence $x_j\in M_j$ with $x_j\to p_0\in P$ there are scales $\lambda_j\downarrow0$ and a further subsequence such that the dilations about $x_j$ by $\lambda_j^{-1}$ converge smoothly on compact sets to a catenoid with axis normal to $T_{p_0}P$ or to two distinct planes parallel to $T_{p_0}P$. In the same centered conformal coordinates, every dilation by $r_j^{-1}$ with $\lambda_j/r_j\to0$ and $r_j\to0$ converges as a varifold to $2|T_{p_0}P|$.
\item There are $g_j+1$ disjoint annular collars with centers $p_i\in P$, waist radii $\tau_i>0$ and height offsets $\ell_i$. In local parametrizations and orthonormal coordinates on $T_{p_i}P$,
\begin{equation}\label{D-eq:neck}
 \frac{1}{\tau_i}\left(\exp_{p_i}^{-1}p,\ell-\ell_i\right)
 \longrightarrow(\cosh y\cos\theta,\cosh y\sin\theta,y)
\end{equation}
in $C^2$ on $\{(\theta,y)\in S^1\times\R:|y|\le L\}$ for each fixed $L$, uniformly over the collars. For every fixed $K\ge3$, the disks $B_{K\tau_i}(p_i)$ are pairwise disjoint for large $j$. Above their complement $M_j$ consists of two ordered graphs. The upper limit of their maximum slope as $j\to\infty$ tends to zero as $K\to\infty$. Moreover $\sum_i\tau_i\to0$.
\end{enumerate}
\end{theorem}

\subsubsection{Area ratios and transition scales}\label{D-sec:compact}
In stereographic coordinates we use a corrected area ratio to estimate the radial tilt and the mean curvature on nested balls.
For a chosen $a_j\in S^3$ let $\pi_{a_j}\colon S^3\setminus\{-a_j\}\to T_{a_j}S^3\simeq\R^3$ be stereographic projection scaled so that $\pi_{a_j}(a_j)=0$ and $d\pi_{a_j}|_{a_j}$ is an isometry. The Euclidean immersions at scale $r_j>0$ are
\[
 f_{j,r_j}=r_j^{-1}\pi_{a_j}\circ f_j\colon
 \Sigma_{g_j}\setminus f_j^{-1}(\{-a_j\})\longrightarrow\R^3 .
\]
In each unscaled chart let $f=f_{j,1}$, let $N$ be its Euclidean unit normal and put $\mu=f_\# dA_f$, $\HH=\Delta_{f^*g_{\rm eucl}}f$. All balls below are centered at zero. The spherical Willmore energy is denoted by $\mathcal W(f_j)$ even when the pole belongs to the surface.

\begin{definition}
For a chart radius $r>0$ define
\begin{align}
 d(r)&=2\pi-r^{-2}\mu(B_r)-\frac{1}{2r^2}\int_{B_r}\HH\cdot f\dd\mu,
 & q(r)&=r^{-4}\int_{B_r}(f\cdot N)^2\dd\mu,\label{D-eq:d}\\
 \eta(r)&=\int_{B_r}(|f|/r)^{1/2}|\HH|^2\dd\mu,\qquad
 \sigma(r)=r^{-1/3}\|\HH\|_{L^{3/2}(B_r,\mu)} .\label{D-eq:weighted}
\end{align}
Thus $\sigma(r)$ is the $L^{3/2}$ norm of the Euclidean mean curvature vector on the unit ball after dilation by $r^{-1}$.
\end{definition}
The same definitions apply to centers off the surface. All formulas at exceptional radii use one-sided limits from continuity radii when needed.

\begin{lemma}\label{D-lem:compact}
The chart immersions have uniform quadratic area growth. Their corrected area ratios satisfy
\begin{align}
 d(r)&\ge\frac{8\pi-\mathcal W(f_j)}4+\tfrac1{16}\int_{B_r}|\HH|^2\dd\mu
   +\int_{\R^3\setminus B_r}
       \left|\frac{f^\perp}{|f|^2}+\frac{\HH}{4}\right|^2\dd\mu ,
       \label{D-eq:credit}\\
 \sigma(r)^2&\le C\eta(r).\label{D-eq:holder}
\end{align}
Here the exterior integral uses the Euclidean surface with any pole omitted. For fixed $\Lambda>1$,
\begin{equation}\label{D-eq:q}
 q(R)\le\Lambda^{-4}q(r)+2(d(r)-d(R))+
 \tfrac14\int_{B_R\setminus B_r}|\HH|^2\dd\mu,
 \qquad R=\Lambda r .
\end{equation}
At shrinking scales about moving centers, every nonzero subsequential varifold limit is stationary, integral and cyclic modulo two, with density at infinity at most two. The supports converge locally and the immersions converge smoothly on regular disks of multiplicity one.
\end{lemma}
\begin{proof}
The corrected ratio \eqref{eq:normsimon} equals $2\pi-d(r)+\frac1{16}\int_{B_r}|\HH|^2\dd\mu$. Expanding its increment gives
\begin{equation}\label{D-eq:mono}
 d(r)-d(R)=
 \int_{B_R\setminus B_r}\left(\frac{|f^\perp|^2}{|f|^4}
             +\frac{\HH\cdot f}{2|f|^2}\right)\dd\mu .
\end{equation}
For a pole off $M_j$ the corrected ratio tends at infinity to $\mathcal W(f_j)/4$. Its increment from $r$ to infinity gives equality in \eqref{D-eq:credit}. Approximate a pole on $M_j$ by exterior poles and use lower semicontinuity of the exterior integral. The integrand in \eqref{D-eq:mono} is at least $|f^\perp|^2/(2|f|^4)-|\HH|^2/8$, proving \eqref{D-eq:q}. In units $r=1$, H\"older gives
\[
 \int_{B_1}|\HH|^{3/2}\dd\mu
 \le\eta(1)^{3/4}\left(\int_{B_1}|f|^{-3/2}\dd\mu\right)^{1/4}.
\]
The last integral is bounded on dyadic annuli by \eqref{eq:normarea}, proving \eqref{D-eq:holder}.

For any $r_j\downarrow0$ and each fixed $L>0$, write $\mu_{j,r_j}=\|\,|f_{j,r_j}|\,\|$. By the conformal change of mean curvature and \eqref{eq:normarea},
\[
 \mu_{j,r_j}(B_L)\le 8\pi L^2,\qquad
 \int_{B_L}|\HH_{j,r_j}|^2\,d\mu_{j,r_j}
 =\int_{B_{Lr_j}}|\HH|^2\,d\mu
 \le C\big(\|H_{f_j}\|_2^2+(Lr_j)^2\big)\to0 .
\]
Here $H_{f_j}$ is the spherical mean curvature. By the same area estimate for balls with arbitrary centers, \eqref{eq:localhyp} holds on every compact subset of $\R^3$. Thus subsequences converge weakly on $G_2(\R^3)$ to stationary integral cyclic varifolds. Since $d(Lr_j)\ge0$, the mixed term in its definition tends to zero by Cauchy--Schwarz and the limiting area ratio is at most $2\pi$. Lemma~\ref{lem:normregular} gives convergence of supports and \eqref{eq:localmaps} on every regular disk of multiplicity one. On $S^3$ the same conclusion follows from \eqref{eq:deficit} and \eqref{eq:normarea} in fixed charts.

\end{proof}

\begin{lemma}\label{D-lem:transition}
Assume \eqref{D-eq:setting}. For every sequence $x_j\in M_j$ with $x_j\to p_0\in P$ there is a scale $\lambda_j\downarrow0$ at which each subsequential limit is a pair of distinct affine planes, a catenoid or a singly periodic Scherk surface. Every limit at scales $\lambda_j\ll r_j\ll1$ consists of two planes through the origin, counted with multiplicity.
\end{lemma}
\begin{proof}
At a point of density two the density equals that at infinity. Equality in the monotonicity formula then forces the limit to be a cone with vertex at this point, hence a pair of planes by Lemma~\ref{lem:normcone}. If there is no such point, every tangent cone on the support is a multiplicity-one plane. The support is thus locally a single smooth sheet without boundary. Each connected component is closed in $\R^3$, hence properly embedded and complete. It is cyclic, and each of its cones at infinity has density one or two by the same lemma. A component of density one is a plane by monotonicity centered on it. A nonflat component therefore has density two at infinity. It exhausts the limit, since each additional component would contribute at least one. Bi~\cite[Theorem~1.1]{Bi} now identifies this component as a catenoid or a singly periodic Scherk surface.

Choose a nonnegative smooth radial cutoff supported in the unit ball with integral one on a central plane. At a marked point its integral against the dilated area measure tends to one as the radius decreases to zero with $j$ fixed. By \eqref{D-eq:setting} it tends to two along a sufficiently slowly shrinking choice of radii. Continuity gives an intervening radius $\lambda_j$ with integral $3/2$. Support convergence puts the origin in the limit. The cutoff excludes a single plane and a coincident pair, and every remaining possibility has density two at infinity. For $\lambda_j\ll r_j\ll1$ and fixed $t,L>0$, compare the corrected ratios at $L\lambda_j$ and $t r_j$. The local curvature terms tend to zero. First send $j\to\infty$ and then $L\to\infty$. The limit at scale $r_j$ has area $2\pi t^2$ in $B_t$ at every continuity radius. Equality in monotonicity gives two central planes.
\end{proof}

\subsection{Excess decay near a plane of multiplicity two}\label{D-sec:comparison}
We estimate the excess relative to a pair of planes uniformly as the angle between them tends to zero.

\begin{definition}
Dilate the surface by $R^{-1}$ and choose orthonormal coordinates $(x,h,z)$ with base coordinate $\xi=(x,z)$. Write $\pi f=\xi$, $D_s=\{|\xi|<s\}$ and $Z_s=\{|\xi|<s,\ |h|<s\}$. For the pair $C_k=\{h=kx\}\cup\{h=-kx\}$, counted with multiplicity at $k=0$, define the tilt
\[
 T_k=N_z^2+\frac{(|N_x|-k|N_h|)^2}{1+k^2}.
\]
Thus $T_k$ is the smaller squared sine of the two angles between the tangent plane and the planes of $C_k$. Denote the dilated varifold by $V$. The comparison error $F(R)$ is $d(R)$ plus the infimum of
\begin{equation}\label{D-eq:F}
 \int_{Z_1}T_k\dd\mu+
 \|V-\Gamma\|_{\tv,Z_1}
 +\sum_{\pm}\int_{D_1}\big|u_\pm\mp k|x|\big|^2\dd\xi
\end{equation}
over all such frames, $0\le k\le1/10$ and ordered Lipschitz graphs $u_+\ge u_-$ on $D_1$ with $|u_\pm|\le1/2$ and $\Lip u_\pm\le1$. Here $\Gamma$ is the sum of their graph varifolds. The norm is the total variation on the Grassmann bundle over $Z_1$. The ordered heights of $C_k$ are $k|x|$ and $-k|x|$.
\end{definition}

\begin{proposition}[Local comparison]\label{D-prop:compare}
Assume \eqref{D-eq:setting} and fix $\Lambda=2^{16}$. There are constants $C,R_0>0$ and a weak varifold neighborhood $\mathcal U$ of the multiplicity-two planes through zero in $B_4$ with the following property. For all sufficiently large $j$, every dilation of $M_j$ with $0<R<R_0$ and $V\in\mathcal U$ satisfies
\begin{equation}\label{D-eq:compare}
 \boxed{\displaystyle F(R/\Lambda)\le\tfrac12 F(R)+Cq(R)+C\eta(R).}
\end{equation}
The estimate also holds along sequences of bounded chart radii for which the dilates converge to a multiplicity-two plane through zero, the local $L^2$ norms of $\HH$ tend to zero, and the area bounds, \eqref{D-eq:credit} and the compactness conclusions of Lemma~\ref{D-lem:compact} hold under further rescaling.
\end{proposition}

To prove Proposition~\ref{D-prop:compare} by contradiction, we rescale the errors of two ordered graphs.

\subsubsection{Lipschitz approximation by two ordered graphs}\label{D-sub:fiber}
We adapt Bi~\cite[Propositions~6.4 and~7.2]{Bi} to dilates $V_j$ in $Z=D\times(-a,a)$, where $D$ is a disk. Assume $V_j\rightharpoonup2|\{h=0\}|$ in $Z$, $\supp\|V_j\|\cap Z\subset\{|h|\le a_j\}$ with $a_j\to0$, and $\|\HH_j\|_{L^2(Z)}\to0$. Use the area bounds and compactness of Lemma~\ref{D-lem:compact} also at shrinking scales about interior points. By \eqref{eq:normsimon}, every sufficiently small ball $B_s$ centered on the surface in a compact subcylinder has area at least $cs^2$.
Fix a disk $D'\Subset D$, put $Z'=D'\times(-a,a)$ and choose a Lipschitz bound $L>0$. For $k=k_j\to0$ and all sufficiently large $j$, two ordered $L$-Lipschitz graphs agree with the entire fiber above every point of $D'\setminus E$. With $\Gamma$ their sum and $\mu=\|V_j\|$, we claim
\begin{equation}\label{D-eq:good}
 |E|+\mu(Z'\cap\pi^{-1}E)+\|V_j-\Gamma\|_{\tv,Z'}
 \le C\int_Z T_k^2\dd\mu .
\end{equation}
The constant depends on the cylinders and the prescribed Lipschitz bound. All columns in the argument are restricted to $Z$.

Choose $t_0>0$ with $10t_0<\dist(D',\partial D)$. Call $\xi\in D'$ good if
\[
 \int_{Z\cap\pi^{-1}D_t(\xi)}T_0\dd\mu\le\delta t^2
 \qquad(0<t\le t_0),\qquad T_0=|\pi N|^2.
\]
For small $\delta$ the area of the column divided by $\pi t^2$ differs from two by at most $1/4$ as long as the tilt test holds from $t_0$ down to $t$. Otherwise let $\delta\downarrow0$ and take the first radius of failure, starting from $t_0$. These radii tend to zero by varifold convergence. The corresponding ratios tend to $7/4$ or $9/4$, since on any cylindrical side carrying positive surface area we have $T_0=1$ almost everywhere and the jump in the ratio is $O(\delta)$.
Rescale by the reciprocal of this radius. Each larger fixed column has bounded mass. Over the disk of radius $3/2$ choose a maximal family of surface points with heights at least one apart. The disjoint balls of radius $1/4$ about these points lie in the column of radius two. Each contains a uniformly positive area of the surface, so their number is bounded. After passing to a subsequence, group together the heights that stay a bounded distance apart and translate each group vertically. By Lemma~\ref{D-lem:compact} and the tilt test the limits have horizontal tangent planes almost everywhere. By stationarity each limit is invariant under horizontal translations. It is integral, hence a sum of horizontal planes with integer multiplicities. None of these planes charges the lateral boundary of the unit cylinder. Summing over the groups gives an integer for the limiting ratio, a contradiction.

At a point on a good fiber the limit of the tilt integral on small balls gives $T_0\le\delta/\pi$. Thus each intersection is transverse, and the column ratio at zero is the sum of the weights $|N_h|^{-1}=1+O(\delta)$. The interval $[7/4,9/4]$ forces exactly two intersections. If the ordered heights on good fibers failed the prescribed Lipschitz bound for arbitrarily small $\delta$, dilate by the separation of two such fibers. Separations bounded below are excluded by $a_j\to0$. At shrinking separations the preceding grouping gives either a double horizontal plane or two simple horizontal planes, possibly in separate groups. Support convergence in the first case and smooth convergence in the second make each difference of corresponding ordered heights $o(1)$ in the dilated coordinates, a contradiction.
Extend both heights with this Lipschitz bound, order them and truncate to $[-a_j,a_j]$. At each bad point choose a failing radius $t$ greater than half the supremum of the failing radii. The column over $D_{5t}$ has area $O(t^2)$ by the preceding ratio estimate, or by convergence at fixed scales. Since $T_0\le C(T_k+k^2)$ and $k\to0$, Cauchy--Schwarz gives $\int_{Z\cap\pi^{-1}D_t}T_k^2\dd\mu\ge c_\delta t^2$. Select disjoint disks whose fivefold enlargements cover the bad set $E$. Summing bounds both $|E|$ and the surface area over $E$. On the agreement set the tangent planes agree almost everywhere, and the two graphs have area at most $C|E|$ over $E$. This proves \eqref{D-eq:good}.

\subsubsection{Normalization of the excess}\label{D-sub:failure}

If \eqref{D-eq:compare} fails for every neighborhood and constant, choose $j\to\infty$, $R\to0$ with dilates converging to a double plane and
\begin{equation}\label{D-eq:fail}
 \beta^2=F(R/\Lambda)>0,\qquad F(R)\le2\beta^2,\qquad
 q(R)+\eta(R)=o(\beta^2).
\end{equation}
At both fixed relative radii, \eqref{D-eq:good}, support convergence and $d\to0$ imply $\beta\to0$. Choose a frame and graphs within $\beta^2$ of the infimum at $R$. Uniform compactness of the graphs and the total variation bound identify their limiting support with the double plane. The height term then gives $k\to0$ and convergence of the horizontal plane to that plane.
After passage to a subsequence, either $k=O(\beta)$ or $\beta/k\to0$. In the first case we rescale both heights by $\beta^{-1}$. In the second the sheets separate away from the intersection line, where tilt and mass may concentrate.
Work in units of $R$ and write $\sigma=\sigma(R)$. On $|\xi|\le7/8$ insert a vertical cutoff supported in $|h|<1/4$ and equal to one for $|h|\le1/8$. By convergence of supports, the cutoff is constant near the surface for large $j$. The test functions are supported in $B_1$. Equations \eqref{D-eq:credit}, \eqref{D-eq:holder} and \eqref{D-eq:fail} give
\begin{equation}\label{D-eq:budget}
 \|\HH\|_{L^2(B_1)}=O(\beta),\qquad
 \||f|^{1/4}\HH\|_{L^2(B_1)}+\sigma+\|f\cdot N\|_{L^2(B_1)}=o(\beta).
\end{equation}
The first bound follows from $d(R)\le F(R)$ and \eqref{D-eq:credit}. The weighted bound gives $\|\HH\|_2=o(\beta)$ on each fixed annulus away from the origin.

Set $a_*=k+\beta$. On the unit cylinder
\begin{equation}\label{D-eq:slab}
 \int(h^2+|\pi N|^2)\dd\mu\le Ca_*^2,\qquad
 \sup_{Z_{3/4}}|h|\le Ca_* .
\end{equation}
The integral bound follows from~\eqref{D-eq:F}. For the supremum choose cutoffs on disks decreasing from $D_{7/8}$ to $D_{3/4}$. Take the vertical cutoffs constant near the part of the surface in the slab. Applying the Euclidean estimate~\eqref{D-eq:sobolev} to $\zeta^2$ and $|\zeta|^3$, we find $\|\zeta\|_6^2\le C\|\zeta\|_2^{2/3}\|\nabla \zeta\|_2^{4/3}$. Now $w=|h|+\sigma$ satisfies $\Delta_M w\ge-bw$ with $\|b\|_{3/2}\le1$, taking $b=|\HH|/\sigma$ and the usual limiting convention. For $p\ge2$ test with $\chi^2 w^{p-1}$ and put $\zeta=\chi w^{p/2}$. Integration by parts and Cauchy--Schwarz give
\[
 \|\nabla\zeta\|_2^2\le Cp^2\left(\int|\nabla\chi|^2w^p\,d\mu+\int b\zeta^2\,d\mu\right).
\]
By H\"older's inequality and the preceding $L^6$ estimate,
\[
 Cp^2\int b\zeta^2\,d\mu
 \le C'p^2\|\zeta\|_2^{2/3}\|\nabla\zeta\|_2^{4/3}
 \le\tfrac12\|\nabla\zeta\|_2^2+C''p^6\|\zeta\|_2^2 .
\]
Absorb the gradient term on the left. Iteration with $p$ doubled and nested cutoffs proves the claim. By \eqref{D-eq:good} we may replace the original approximations locally with small Lipschitz graphs clamped to this slab. Their total variation error is $O(\beta^2)$ since $T_k\le1$.
The old and new graph varifolds differ by $O(\beta^2)$ in total variation over interior disks. Their projections, disintegrated with respect to base area, have two atoms with weights at least one, counted with multiplicity. Distinct ordered height pairs have fiberwise total variation at least one. They therefore disagree on a set of area $O(\beta^2)$. The height error remains $O(\beta)$ in $L^2$. If both pairs have height $O(k)$, their $L^2$ distance is $O(k\beta)$.

\subsection{Compactness of the rescaled heights}\label{D-sec:heights}
The vertical equation determines the weak limit of the mean height. Where the sheets separate, truncation gives convergence of the quadratic gradient terms.

\subsubsection{Limits at the scale of the height}\label{D-sub:height}
Fix an interior point of the base and let $a\asymp k+\beta$. By \eqref{D-eq:slab} and the exceptional area bound, $(u_++u_-)/(2a)$ is locally bounded in $W^{1,2}$. Pass to a weak $W^{1,2}_{\rm loc}$ and strong $L^2_{\rm loc}$ limit $m$. For a compactly supported base test $K$, the equation $\Delta_M h=\HH_h$ and integration by parts give
\begin{align}
 \int\Delta K\dd\mu&=\int D^2K(\pi N,\pi N)\dd\mu
                       -\int \HH\cdot DK\dd\mu,\label{D-eq:kernel}\\
 \int h\Delta K\dd\mu&=\int h D^2K(\pi N,\pi N)\dd\mu
             +\int (K\HH_h-h\HH\cdot DK)\dd\mu .\notag
\end{align}
The vertical cutoff is constant on the surface. Divide the second identity by $a$. The curvature terms are $O(\sigma/a)=o(1)$ for fixed $K$. The tilt term tends to zero by \eqref{D-eq:slab}. The graph area factors differ from one by $O(a^2)$ in $L^1$, and the exceptional columns have area $O(\beta^2)$. Hence $\int m\Delta K=0$.

For $\xi_j\to\xi$ on an interior disk, translate the base point to $\xi_j$ and dilate by $1/a$. We show that the limit comprises two horizontal planes counted with multiplicity, with mean height $m(\xi)$. Test $\Delta_M h=\HH_h$ with $h\chi^2$, where $\chi$ decreases logarithmically between radii $s$ and $c$ about $(\xi_j,0)$. Quadratic area growth bounds $\int|D\chi|^2\,d\mu$ by $C/\log(c/s)$. Consequently
\begin{equation}\label{D-eq:log}
 \int_{B_s}|\pi N|^2\dd\mu
 \le\frac{Ca^2}{\log(c/s)}+Ca\sigma,\qquad 0<s<c/2 .
\end{equation}
Thus every such limit is horizontal. To count heights and compute their mean, take in \eqref{D-eq:kernel} the radial compactly supported solution of $\Delta K=\eta_a-\eta_d$ centered at $\xi_j$, where $\eta_t$ is a smooth radial probability kernel of radius $t$ and $d$ is fixed and small. Radial integration gives
\[
 |D^2 K|\le C(a+|\xi-\xi_j|)^{-2},\quad |DK|\le C/a,\quad
 |K|\le C(1+|\log(a+|\xi-\xi_j|)|).
\]
Split the support of $K$ at base radius $\sqrt a$. By \eqref{D-eq:slab} the inner column lies in $B_{2\sqrt a}((\xi_j,0))$. The Hessian is bounded by $C/a^2$ there and by $C/a$ in the outer column. Thus \eqref{D-eq:log} and \eqref{D-eq:slab} give, uniformly in $\xi_j$,
\[
 \int |D^2K|\,|\pi N|^2\dd\mu
 \le C\left(\frac1{\log(c/(2\sqrt a))}+\frac{\sigma}{a}+a\right)=o(1),
\]
since $\sigma=o(\beta)$ and $a\asymp k+\beta$. In the height identity the extra factor $|h|\le Ca$ gives $o(a)$. The remaining errors contribute $O(\sigma/a)=o(1)$ and $O(\sigma)=o(a)$, respectively. For the second bound we estimate the integral of the logarithmic kernel directly. In the slab the mass over $D_t(\xi_j)$ is at most $C(t+a)^2$ by quadratic area growth. Summation over dyadic rings down to $a$ and the last disk gives $\|K\|_{L^3(\mu)}\le C$, so $\int |K||\HH|\dd\mu=O(\sigma)$. The term with $h DK$ has the same bound. The two convolutions at radius $a$ thus converge, after normalizing the height by $a$, to $2$ and $2m(\xi)$ by harmonicity. The slab bound precludes loss in height.
In particular, suppose a fiber contains a point with $|h-am(\xi)|\ge\delta a$ for some fixed $\delta>0$. The two limiting planes are then distinct. By Lemma~\ref{D-lem:compact}, in a smaller neighborhood of the fiber the surface consists of two smooth sheets of slope $o(1)$. Up to an error of $o(a)$, the other height lies on the opposite side of the mean.

\subsubsection{Truncation and strong convergence}\label{D-sub:trunc}

We truncate the heights where the sheets separate to obtain strong convergence of their gradients. Put $G(p)=p/\sqrt{1+|p|^2}$. On an interior disk take an affine function $l$ satisfying $l(\xi)\ge am(\xi)+\delta a$ for a fixed $\delta>0$. Retain the upper graph wherever $h>l$ and put $v=l$ elsewhere. The separated-plane conclusion applies also at contact, so $v$ is locally Lipschitz and
\begin{equation}\label{D-eq:clip}
 \Div G(Dv)=\lambda+\zeta,\qquad \lambda\ge0,\qquad
 \|\zeta\|_{3/2}\le C\sigma .
\end{equation}
Near contact, $v$ is the maximum of a smooth graph $h$ and an affine threshold $l$. In the divergence of $G(Dl)+\mathbf{1}_{h>l}(G(Dh)-G(Dl))$, replace the indicator by a smooth increasing approximation. Since $G$ is monotone, the term in which the derivative falls on this approximation is nonnegative. Its limit is the measure $\lambda$ supported on the contact set. On the active graph $\zeta\dd\xi=\HH_h\dd\mu$, with the corresponding sign for $-h$, giving the stated bound.

We use the estimate of Bi~\cite[Lemma~6.15]{Bi} in the following form. Suppose $w_j\rightharpoonup w$ in $W^{1,2}_{\rm loc}$, $A_j\to I$ in $L^\infty_{\rm loc}$ and $\Div(A_jDw_j)\ge \zeta_j$, $\|\zeta_j\|_{3/2}=o(1)$ locally. Then
\begin{equation}\label{D-eq:tracefree}
 (Dw_j\otimes Dw_j)_0\to(Dw\otimes Dw)_0
 \quad\text{in distributions}.
\end{equation}
The subscript denotes the trace-free part. On a smaller disk solve $\Div(A_j Dp_j)=\zeta_j$ with zero boundary data. Ellipticity and $W^{1,2}_0\hookrightarrow L^3$ give $\|Dp_j\|_2=o(1)$. Thus $w_j-p_j$ has the same weak limit as $w_j$ and satisfies $\Div(A_jD(w_j-p_j))\ge0$. Apply the cited lemma to $w_j-p_j$. By Cauchy--Schwarz the subtraction changes the tensor in~\eqref{D-eq:tracefree} by $o(1)$ in $L^1$. If the radial derivatives converge strongly in $L^2_{\rm loc}$, then the full gradients converge strongly away from zero by the identity
\[
 |\xi|^2|Dw_j|^2=2(\xi\cdot Dw_j)^2-2(Dw_j\otimes Dw_j)_0(\xi,\xi).
\]
In the applications $w_j$ is the truncated height minus an affine function, divided by $\beta$. The coefficient is the integral of $DG$ on the segment joining the two gradients, and the forcing is $O(\sigma/\beta)$. For each fixed clipping threshold the slopes on the active sheets are $o(1)$ uniformly on compact subsets by the separated-plane argument above. On the plateau the affine slope is $O(k+\beta)$, which also tends to zero. Thus the coefficient matrices converge to the identity in $L^\infty_{\rm loc}$.

\subsection{The case of small opening}\label{D-sec:small}
Suppose $k=O(\beta)$ and take $a=\beta$. Write the weak $W^{1,2}$ and strong $L^2$ limits of $u_\pm/\beta$ as $m\pm v$, $v\ge0$. Where the graphs agree with the surface, $h-\xi\cdot Dh$ is $f\cdot N$ times a bounded signed factor. The exceptional set contributes $O(\beta^2)$ in $L^1$ before division. Thus \eqref{D-eq:fail} implies
\[
 \xi\cdot Dm=m,\qquad \xi\cdot Dv=v .
\]
The harmonic function $m$ is linear. For the upper side take the maximum of $\delta$ and $h_{\rm top}/\beta-m$, assigning $\delta$ where the active graph is absent. Its limit in $L^2$ is $\max(v,\delta)$. Its radial derivative is the function itself on the active set up to $o(1)$ in $L^2$, and zero elsewhere. This converges strongly since $\{v=\delta\}$ has area zero for $\delta>0$ by homogeneity. The gradient is bounded in $L^2$ by \eqref{D-eq:slab}. Equations \eqref{D-eq:clip}--\eqref{D-eq:tracefree} give strong convergence of its gradient away from zero. Apply the same argument on the lower side with $-h$.

For $l=h-\beta m$ test $\Delta_M l$ with a fixed squared cutoff times $l$ clipped to $[-\delta\beta,\delta\beta]$. The cutoff term is bounded by $C\delta\beta\|\nabla_M l\|_2$ and the forcing by $C\delta\beta\sigma$. Hence locally
\begin{equation}\label{D-eq:middle}
 \int_{|l|\le\delta\beta}|\nabla_M l|^2\dd\mu\le C\delta\beta^2.
\end{equation}
Off this strip the slopes are $o(1)$, so \eqref{D-eq:slab} and \eqref{D-eq:middle} imply $\int T_0^2=o(\beta^2)$ by letting $\delta\downarrow0$. In the strip use $T_0\le2|\nabla_M l|^2+C\beta^2$ before squaring. Renew the approximations by \eqref{D-eq:good}, now with exceptional area and total variation error $o(\beta^2)$. Their normalized limits are unchanged. On good fibers the gradients relative to the affine mean agree on the active sets with those just studied. For fixed $\delta$ an upper height below the mean by $\delta\beta$ is impossible by the two-plane limit, and likewise on the lower side. Thus the strip contributes at most $C\delta$ in the normalized Dirichlet integral. There is no loss at zero by \eqref{D-eq:log}. We obtain
\begin{equation}\label{D-eq:strong}
 u_\pm/\beta\longrightarrow m\pm v\quad\text{in }W^{1,2}_{\rm loc}.
\end{equation}

The horizontal first variation on a graph uses the matrix
\begin{equation}\label{D-eq:B}
 B(p)=\sqrt{1+|p|^2}\,I-p\otimes G(p).
\end{equation}
Divide the horizontal equation by $\beta^2$ after removing the constant matrix. The improved total variation bound reduces the geometric errors to $o(1)$. Before dividing, we estimate the horizontal curvature term against a fixed test function by
\begin{equation}\label{D-eq:smallpair}
 \int|\HH|\,|\pi N|\dd\mu=o(\beta^2).
\end{equation}
Outside $B_s$ use \eqref{D-eq:budget} and \eqref{D-eq:slab}. Inside $B_s$ use the $O(\beta)$ curvature norm and \eqref{D-eq:log} with $a=\beta$. Send $s$ to zero after taking the sequence limit. The horizontal component of $\HH$ has norm $|\HH|\,|\pi N|$. The expansion $B(p)=I-(p\otimes p)_0+O(|p|^4)$ and \eqref{D-eq:strong} give $\Div(Dv\otimes Dv)_0=0$, since $Dm$ is constant. Thus $(v_x-iv_z)^2$ is holomorphic and homogeneous of degree zero, hence constant. Consequently $Dv=\pm b$ almost everywhere for a fixed vector $b$. Euler's identity and $v\ge0$ give $v=|b\cdot\xi|$.
Use the improved comparison pair $h=\beta(m\pm b\cdot\xi)$. Its height error and integrated tilt on smaller cylinders are $o(\beta^2)$ by \eqref{D-eq:strong}. For each smooth compactly supported radial $\psi$ there,
\begin{equation}\label{D-eq:mass}
 \int\psi\dd(\mu-\|C_{\rm new}\|)=o(\beta^2).
\end{equation}
On the slab $\partial_h\psi=O(\beta)$. The linear height error therefore contributes $o(\beta^2)$, as does the difference of the area factors by Cauchy--Schwarz and \eqref{D-eq:strong}. The exceptional area is $o(\beta^2)$.

\subsection{Opening larger than the height error}\label{D-sec:large}
For $\beta/k\to0$ we estimate the tilt near the intersection line by adapting the concentration argument of Bi~\cite[Lemmas~7.11--7.12]{Bi}.

\subsubsection{Fitting the two planes}\label{D-sub:refit}
We use the vertical and horizontal first variations to estimate the mean height and the separation of the two graphs.
Write $b=(u_++u_-)/2$ and $d=(u_+-u_-)/2$. For the sum of the two graphs the vertical and horizontal first variations, with fluxes $G$ and $B$ from Section~\ref{D-sub:trunc} and \eqref{D-eq:B}, have errors bounded on an interior test $\psi$ by
\begin{equation}\label{D-eq:error}
 C\beta^2\|D\psi\|_\infty+C\sigma\|\psi\|_\infty .
\end{equation}
The first term bounds the error from replacing $V$ by $\Gamma$ and the second bounds the mean curvature term. For a fixed horizontal test the curvature term is at most $C(k\sigma+\beta^2)=o(k\beta)$ by $|\pi N|\le C(k+\sqrt{T_k})$ and \eqref{D-eq:budget}.
For a vertical test we use the sharper estimate
\[
 \left|\int\psi(\pi f)\HH_h\dd\mu\right|
 \le C\beta\big(\|\psi\|_2^2+\beta^2\|\psi\|_\infty^2\big)^{1/2}.
\]
On agreement fibers the graph area factors are bounded. The exceptional columns have mass $O(\beta^2)$, so $\int|\psi\circ\pi|^2\,d\mu\le C\|\psi\|_2^2+C\beta^2\|\psi\|_\infty^2$. Cauchy--Schwarz and \eqref{D-eq:budget} give the estimate. For a Lipschitz base test, mollify with a uniform gradient bound. The graph fluxes converge by dominated convergence on the base, and the total variation error remains bounded by \eqref{D-eq:error}.

We have $\|b\|_2+\|d-k|x|\|_2\le C\beta$. Since $G$ is odd,
\[
 G(Du_+)+G(Du_-)=\mathcal A_jDb,\qquad
 \mathcal A_j=2\int_0^1DG(-Du_-+2sDb)\dd s .
\]
The matrices $\mathcal A_j$ are uniformly elliptic. For an interior cutoff $\chi$, $\psi=\chi^2b$ satisfies $\|D\psi\|_\infty\le C_\chi$, $\|\psi\|_2=O(\beta)$ and $\|\psi\|_\infty=O(k)$. The total variation error and the vertical curvature pairing are both $O(\beta^2)$. Testing with $\psi$ and absorbing the mixed term gives
\begin{equation}\label{D-eq:meangrad}
 \int\chi^2|Db|^2\dd\xi
 \le C_\chi\beta^2+C\int b^2|D\chi|^2\dd\xi
 \le C_\chi'\beta^2 .
\end{equation}
Since $Du_\pm\to0$ in measure and are uniformly bounded, $\mathcal A_j\to2I$ strongly in every finite $L^p$ on interior disks. Divide the vertical equation by $\beta$ and test against a fixed smooth function. By~\eqref{D-eq:error} every weak limit $b_0$ of $b/\beta$ is harmonic. As above, the estimate for $f\cdot N$ implies $\xi\cdot Db_0=b_0$. Thus $b_0$ is homogeneous of degree one and hence linear.

For each gradient $p=Du_\pm$ choose its sign so the first component of $\widehat p$ is nonnegative. Put $A_j=\sum_\pm(\widehat p-ke_x)/\beta$. This is bounded in $L^2$ by $T_k$ and the exceptional set estimate. Taylor expand the even matrix $B$ at $ke_x$, subtract its constant part and divide the horizontal equation by $k\beta$. The integrated Taylor error is $O(\beta/k)$, and the linearization divided by $k$ tends to the negative of the trace-free matrix with first row $(A_x,A_z)$ and second row $(A_z,-A_x)$, where $A$ is the weak limit. Its divergence is zero. Thus $A_x-iA_z$ is holomorphic across $x=0$.
On each compact disk off $x=0$ one has
\begin{equation}\label{D-eq:away}
 \sum_\pm\|D(u_\pm\mp k|x|)\|_2\le C\beta .
\end{equation}
For example, on $x>4\delta$, test the equation for $l=h-kx$ with $\chi^2 l\,\eta(h/k)$, where $\eta$ vanishes below $\delta$ and equals one above $2\delta$. On the support of $\eta$ the integral of $l^2$ is $O(\beta^2)$ by the distance to the pair. In the transition region $|l|\ge2\delta k$, so $\int k^2\le C_\delta\beta^2$ there. The differentiated height cutoff contributes $C_\delta\int_{\rm transition}(T_k+k^2)$ by \eqref{D-eq:slab}. The mean curvature term is bounded by $C\|l\|_{2;\supp\eta}\|\HH\|_{2;\supp\eta}=o(\beta^2)$ on this fixed region away from the origin. Here the norms are restricted also to the base cutoff. This gives the bound above the transition. On the remaining part of the good upper graph the area is $O_\delta(\beta^2/k^2)$ by its ordered height error, and $|Du_+-ke_x|^2\le C(T_k+k^2)$. The exceptional area is $O(\beta^2)$. Reflection gives the other estimates.

Now $\eta_j=\operatorname{sgn}(x)(d-k|x|)/\beta$ is bounded in $L^2$ and converges strongly locally away from the axis after extraction. There $A=2D\eta_0$ for the limit. Indeed the wrong sign set has area $O(\beta^2/k^2)$ by \eqref{D-eq:away}, giving $O(\beta/k)$ error in $L^1$ after normalization. The radial equation gives $\xi\cdot D\eta_0=\eta_0$ off the axis. Thus the holomorphic field $A_x-iA_z$ is homogeneous of degree zero on each side and constant across both. Euler's identity fixes both additive constants to zero. Hence $\eta_0$ is one linear function.

Replace the two planes by $h=\beta b_0\pm(kx+\beta\eta_0)$ and use their bisector coordinates. The bisector turns by $O(\beta)$ and the axis in the base by $O(\beta/k)$. The new opening is $k+O(\beta)$, again denoted by $k$. Each plane normal changes by $O(\beta)$, so the integrated tilt remains $O(\beta^2)$.
On a smaller disk the projection of each graph to the new base is uniformly bi-Lipschitz. Write the rotation as $\xi'=B\xi+q h$, $h'=p\cdot\xi+d_0 h$. If $h=L_i\xi$ is the $i$th fitted plane and $h'=L'_i\xi'$ its new equation, then
\[
 h'-L'_i\xi'=(d_0-L'_i q)(h-L_i\xi).
\]
The two factors $d_0-L'_i q$ are positive and bounded above and below. The signed errors relative to the upper and lower envelopes are the minimum and the maximum of the two signed errors, respectively. Their absolute values therefore change by at most a fixed factor. Change variables on each graph separately and then reorder, which can only decrease the sum of squared errors. This gives $O(\beta)$ in $L^2$ and $o(\beta)$ locally off the new axis, since compact subsets off the axis stay away from the old axis. Replacing the graphs by those of \eqref{D-eq:good} changes the heights by $O(k\beta)$ in $L^2$, since both pairs lie in a slab of width $O(k)$ and disagree on a set of area $O(\beta^2)$.

For the mean $b$ in the new coordinates we have $\|b\|_2=O(\beta)$ and $\|V-\Gamma\|_{\tv}=O(\beta^2)$. Rotating the coordinates leaves each norm in~\eqref{D-eq:budget} unchanged. The vertical test $\chi^2b$ therefore gives \eqref{D-eq:meangrad} on the new base, including its exceptional columns. Thus $b/\beta$ is locally precompact in $L^2$. The fitted envelopes have zero mean, so every limit vanishes off the axis and hence almost everywhere.

\subsubsection{Tilt away from the intersection line}\label{D-sub:away}

Work on a disk in $x>4\delta$ in the new coordinates. Let $h_+$ be the top height clipped from below at $\delta k$ and $h_-$ the bottom height clipped from above at $-\delta k$. Section~\ref{D-sub:height} applies with $a=k$ and $m=0$. Consequently $w=(h_+-kx)/\beta$ tends to zero in $L^2$ and is bounded in $W^{1,2}$ by \eqref{D-eq:away} and the preceding cutoff argument. For the $L^2$ assertion the exceptional area contributes $O(k^2)$ after normalization. On the active set $\xi\cdot Dw=w+o_{L^2}(1)$ by \eqref{D-eq:fail}, and on the plateau $|\xi\cdot Dw|\le C|w|$. Section~\ref{D-sub:trunc} gives strong gradient convergence, and likewise for the lower height.
In \eqref{D-eq:clip} the measure for $h_+$ satisfies $k\lambda(D)=o(\beta^2)$ on every smaller disk. Indeed on its support $h_+-kx\le-3\delta k$. Test with $\chi^2(h_+-kx)$, subtracting the constant plane flux. By strong convergence the Dirichlet term is bounded by $C\beta^2\|w\|_{W^{1,2}}^2=o(\beta^2)$. The forcing on the active graph contributes at most $C\beta\|w\|_2\|\HH\|_2=o(\beta^2)$ there. The same holds for the lower graph with its positive contact measure $\lambda_-$. Choose a slightly larger enclosing circle on which $h_-<-\delta k<\delta k<h_+$ by the strong estimates divided by $k$, coarea and one-dimensional Sobolev embedding. On this circle both graphs lie on the surface.

Let $D$ be the enclosed disk, $P_\pm$ the outward conormal fluxes of $h$ on the two boundary curves, and $U_\pm$ the portions of the surface over $D$ with $\pm h>\delta k$. The latter are the active graphs since the limiting mean is zero. Integration of the clipped equations gives
\[
 P_+=\lambda_+(D)+\int_{U_+}\HH_h\dd\mu,\qquad
 P_-=-\lambda_-(D)+\int_{U_-}\HH_h\dd\mu .
\]
The conormal flux of the height on a graph is $G(Dh_\pm)\cdot n\dd s$ in base variables. The lower contact term changes sign because \eqref{D-eq:clip} applies to $-h_-$ and $G$ is odd. Test the equation $\Delta_M h=\HH_h$ by $h$ clipped to $[-\delta k,\delta k]$. The boundary term is $\delta k(P_+-P_-)$. Its two active curvature integrals cancel those in the interior, leaving
\[
 \int_{|h|<\delta k}T_0\dd\mu
 =\delta k(\lambda_++\lambda_-)(D)
   -\int_{|h|\le\delta k}h\,\HH_h\dd\mu .
\]
Here all integrals are over $D$. The strip has area $O_\delta(\beta^2/k^2)$ by the distance to the pair and total variation. The last term is therefore $o(\beta^2)$ by the annular $L^2$ bound in \eqref{D-eq:budget}. We obtain
\begin{equation}\label{D-eq:strip}
 \int_{|h|<\delta k}T_0\dd\mu=o(\beta^2)
\end{equation}
locally over this region.

Call a fiber exceptional if its count differs from two or if some point on it satisfies $|N_h|\le1/2$. Over an interior disk off the axis, the column of radius $5k$ about each exceptional fiber lies in $|h|<\delta k$ for large $j$. Otherwise dilate by $1/k$ about a sequence of such fibers. By Section~\ref{D-sub:height} the slab bound and the mean-height estimate give two horizontal limiting levels of mean zero. A point in the column with $|h|\ge\delta k$ forces these levels to be distinct. Multiplicity-one regularity at both levels and support convergence then give exactly two points with $|N_h|>1/2$ on the central fiber, a contradiction.
Take a maximal $k$-separated set of exceptional base points. Rescale these columns by $1/k$ and apply \eqref{D-eq:good} with tilt $T_0$ on the inner unit disks. The constants are uniform since any sequence of these rescaled columns has a subsequence converging to the horizontal plane with multiplicity two. Every exceptional fiber belongs to the bad set by the tilt test. The larger disks have bounded overlap. By \eqref{D-eq:strip} these exceptional fibers contribute $o(\beta^2)$ in base and surface area.
On each remaining fiber there is at most one point in each active region by Section~\ref{D-sub:height}. If the fiber meets the strip, one clipped height therefore has error at least $c_\delta k$. The squared height error on the base is $o(\beta^2)$, and the area factor on these fibers is bounded by four. Hence $k^2$ times their surface area is $o(\beta^2)$. It follows that $\int T_k=o(\beta^2)$ locally off the axis.

For any compactly supported test $\psi$ off the axis depending only on $(\sqrt{x^2+h^2},z)$ we also have
\begin{equation}\label{D-eq:offmass}
 \int\psi\dd(\mu-\|C_k\|)=o(\beta^2).
\end{equation}
Passing to the clipped graphs contributes $o(\beta^2)$. On fibers with the prescribed number of points, the error in replacing area in the strip by projected area is bounded by a constant times $\int_{\rm strip}T_0\dd\mu$. Since $\psi$ is radial in $(x,h)$, it changes by $O(k^2)$. This contributes $o(\beta^2)$ by the improved bound for $k^2$ times the strip area. The remaining fibers contribute $o(\beta^2)$ by the preceding estimate. For a clipped graph $v$ over the plane $h=px$, $p=\pm k$, the Taylor remainder contributes $o(\beta^2)$ by strong convergence. The linear term integrates to zero since $\psi_h=p\psi_x$ on that plane, making it $\frac{p}{\sqrt{1+p^2}}\partial_x[\psi(x,px,z)(v-px)]$.

\subsubsection{Radial mass near the intersection line}\label{D-sub:axis}

Bi's test function converts the possible concentration of $N_z^2$ into an excess of radial mass. Set $r=(x^2+h^2)^{1/2}$ and $S=xN_x+hN_h$. For a smooth nonnegative cutoff $\psi=F_0(r,z)=\phi(\sqrt{r^2+z^2})$ supported in a small ball about the origin put
\[
 c=\tfrac23(zF_0+r^2\partial_z F_0),\qquad
 b=\chi(r)\int_0^1(F_0-c_z)(tr,z)\dd t,\qquad Y=(bx,bh,c).
\]
Choose $\chi$ even, one near zero and supported so $Y$ is an interior test. Then
\[
 \Div_M Y=b+rb_r+c_z+(b-c_z)N_z^2
              -(b_z+c_r/r)SN_z-(b_r/r)S^2 .
\]
Near the axis the first three terms sum to $F_0$. After substitution $S=f\cdot N-zN_z$, the coefficient of $N_z^2$ is
\[
 b-c_z+z(b_z+c_r/r)-z^2 b_r/r .
\]
By radiality in all three variables, at $r=0$ we have $zF_{0,rr}=F_{0,z}$. Differentiating the formulas for $b,c$ there gives
\[
 \begin{aligned}
 3(b-c_z)&=-F_0-4zF_{0,z},\\
 3(b_z+c_r/r)&=5F_{0,z}-2zF_{0,zz},\qquad
 3b_r/r=F_{0,rr}-2F_{0,zz}.
 \end{aligned}
\]
The coefficient is therefore $-F_0/3$ on the axis. Terms containing $f\cdot N$ contribute $o(\beta^2)$ by \eqref{D-eq:fail} and $\int N_z^2\dd\mu=O(\beta^2)$. The measures $N_z^2\mu/\beta^2$ concentrate on the axis by Section~\ref{D-sub:away}. The curvature term also contributes $o(\beta^2)$ since
\[
 |Y\cdot N|\le C|f\cdot N|+C|f||N_z|
\]
Here $c-zb=O(|f|)$. Pair the first term with $\|\HH\|_2=O(\beta)$ and the second with the weighted curvature norm in \eqref{D-eq:budget}. On the support of $b+rb_r+c_z-F_0$, the test is away from the axis and depends only on $(r,z)$, so \eqref{D-eq:offmass} applies. Subtracting the stationary first variation on $C_k$ gives
\begin{equation}\label{D-eq:axis}
 \int\psi\dd(\mu-\|C_k\|)=\tfrac13\int\psi N_z^2\dd\mu+o(\beta^2).
\end{equation}
For nonincreasing radial $\psi$ the left side is at most $o(\beta^2)$, because at all interior radii $t$,
\[
 \mu(B_t)-2\pi t^2=-t^2 d(tR)-\tfrac12\int_{B_t}\HH\cdot f\dd\mu,\quad
 \sup_{0<t<1}\left|\int_{B_t}\HH\cdot f\dd\mu\right|=o(\beta^2).
\]
Use normality and \eqref{D-eq:budget}, then integrate in layers. Thus locally $\int(N_z^2+S^2)\dd\mu=o(\beta^2)$ and \eqref{D-eq:mass} holds for such tests.

\topic{Recovering the unweighted curvature at the center.}
Choose a nonincreasing smooth radial cutoff whose derivative is strictly negative on a fixed closed interval $I\Subset(0,1)$ within the preceding estimates. Layer integration and \eqref{D-eq:mass} give $\int_I d(tR)\,dt=o(\beta^2)$, since $d\ge0$ and the mixed term above is uniformly $o(\beta^2)$. Hence $d(t_jR)=o(\beta^2)$ for some $t_j\in I$. Equation \eqref{D-eq:credit} controls the unweighted curvature inside $B_{t_j}$, and the weighted curvature bound applies on $B_1\setminus B_{t_j}$. Thus
\begin{equation}\label{D-eq:recover}
             \|\HH\|_{L^2(B_1)}=o(\beta).
\end{equation}
Put $w=(u_\pm\mp k|x|)/\beta$. On the good set, $S$ gives $\|w-xw_x\|_2=o(1)$. On the bad set, $|w|\le Ck/\beta$, $|Dw|\le C/\beta$ and the area is $O(\beta^2)$. Its contribution to $\int\chi w(w-xw_x)$ is therefore $O(k^2+k)=o(1)$. For a rectangular cutoff with $\chi_x$ supported away from the axis, integration by parts gives
\[
 \tfrac32\int\chi w^2=\int\chi w(w-xw_x)-\tfrac12\int x\chi_x w^2 .
\]
After we adjust the two planes, $w$ tends to zero in $L^2$ on compact sets away from the intersection line. Since $\chi_x$ is supported on such a set, the last term tends to zero. Thus $w$ tends to zero in $L^2$ also on rectangles meeting the intersection line.

\subsubsection{The remaining tilt}\label{D-sub:remaining}
We now estimate the part of the tilt not controlled by the radial mass estimate. On a slightly larger interior cylinder write $\mu_k=T_k\mu$ and $\lambda=N_z^2\mu$. Their masses are $O(\beta^2)$ and $o(\beta^2)$ respectively. Outside a set of $\mu_k$-mass $o(\beta^2)$ we have $\lambda(B)\le o(1)\mu_k(B)$ for all balls centered there and contained in the larger cylinder. Indeed, if $\lambda$ has mass $e_j\beta^2$ on the larger cylinder, take threshold $\sqrt{e_j}$. A Besicovitch subcover of the balls violating this threshold bounds the exceptional $\mu_k$-mass by $C\sqrt{e_j}\beta^2$, with the zero-mass case immediate.
Fix $\alpha>0$ and consider the remaining points with $T_0\ge\alpha$. Take the largest radius $s$ with $\mu_k(B_s)\ge\pi\alpha s^2/4$, using closed balls. It exists by smoothness, is $O_\alpha(\beta)$, and larger balls satisfy the reverse bound. Dilating by $s$ gives a limit with $e_z$ tangent almost everywhere. Stationarity implies translation invariance along $z$, by testing with multiples of $e_z$. By the classification in the proof of Lemma~\ref{D-lem:transition}, this leaves only one or two affine planes. Applying the tilt bound on larger balls and sending their radius to infinity gives $\sum T_0(P_i)\le\alpha/4$. Each limiting plane has $T_0\le\alpha/4$, so the area with $T_0\ge\alpha$ in the dilated unit ball tends uniformly to zero by varifold convergence.
On the initially discarded set, $T_0\ge\alpha$ implies $T_k\ge c\alpha$ for large $j$, so its high-tilt area is also $o(\beta^2)$. A bounded overlap covering by the chosen balls shows that this high tilt set has area $o(\beta^2)$. Let $\alpha\downarrow0$, using $T_k\le2T_0+2k^2$. It follows that
\begin{equation}\label{D-eq:tv}
 \int T_k^2\dd\mu=o(\beta^2),\qquad
 \|V-\Gamma\|_{\tv}+|\text{bad base}|+\mu(\text{bad columns})=o(\beta^2)
\end{equation}
locally, for the new graphs obtained from~\eqref{D-eq:good}. The same height estimates hold.

Write $b=(u_++u_-)/2$ and $d=(u_+-u_-)/2$. The height bound implies $\|b\|_2=o(\beta)$. In the vertical test $\chi^2b$, the total variation error is $o(\beta^2)\|D(\chi^2b)\|_\infty=o(\beta^2)$. The $L^2(\mu)$ norm of the test is bounded by $C(\|b\|_2+\mu(E)^{1/2}\|b\|_\infty)=o(\beta)$, where $E$ denotes the exceptional columns. By~\eqref{D-eq:recover}, pairing this test function with the mean curvature contributes $o(\beta^2)$. Absorbing terms as in~\eqref{D-eq:meangrad}, we obtain $\int\chi^2|Db|^2=o(\beta^2)$. The $N_z$ estimate and \eqref{D-eq:tv} give $\int|d_z|^2=o(\beta^2)$ on smaller disks. Put
\[
 \zeta=|d_x|-k,\qquad w=\tfrac12(d_x^2-k^2)=k\zeta+\tfrac12\zeta^2,\qquad
 b_k=\sqrt{1+k^2}.
\]
We have $\int\zeta^2=O(\beta^2)$ and $\int w^2=o(\beta^2)$ by \eqref{D-eq:tv}, since $|\zeta|\le C\sqrt{T_k}+|Db|$ on good graphs and all gradients are bounded. The evenness of $B$ in \eqref{D-eq:B} and Taylor expansion give
\[
 \tfrac12\sum_\pm(B_{xx},B_{zz})(Du_\pm)
 =(b_k^{-1}-b_k^{-3}w,b_k+b_k^{-1}w)
       +O(|Db|^2+|d_z|^2+w^2).
\]
The horizontal test $(-\psi_x,\psi_z)$ cancels the mixed entries and leaves $b_k^{-3}w(\psi_{xx}+b_k^2\psi_{zz})$ from the linear terms. Thus on each smaller rectangle
\begin{equation}\label{D-eq:forcedscalar}
 L_k w=\Div\Div R+k\Div \mathbf F,\qquad
 L_k=\partial_{xx}+b_k^2\partial_{zz},\qquad
 \|R\|_{\tv}=o(\beta^2),\quad \|\mathbf F\|_2=o(\beta).
\end{equation}
On the base rectangle $R$ is diagonal. Symmetry of the stress cancels the mixed entries, and the total variation of the diagonal error is bounded by
\[
 C\|V-\Gamma\|_{\tv}
  +C\int\big(|Db|^2+|d_z|^2+w^2\big)\,dx\,dz=o(\beta^2).
\]
Let $E$ denote the exceptional columns and let $\pi$ be the horizontal projection. On the other columns choose a signed unit normal $N_*$ to the nearer plane of $C_k$ with $|N-N_*|\le C\sqrt{T_k}$ and $|\pi N_*|\le k$. By \eqref{D-eq:tv}, \eqref{D-eq:recover} and Cauchy--Schwarz,
\[
 \int_E|\HH|\,d\mu+
 \int_{E^c}|\HH|\,|\pi(N-N_*)|\,d\mu
 \le \|\HH\|_2\left(\mu(E)^{1/2}+C\|T_k^{1/2}\|_2\right)
 =o(\beta^2).
\]
The remaining force on the two graphs involves $(\HH\cdot N)\pi N_*$. Dividing by $k$ and projecting gives, up to the bounded factors and signs in the test, a density $\mathbf F$ with $\|\mathbf F\|_2\le C\|\HH\|_2=o(\beta)$, since the two graph area densities are bounded. For each component $\lambda_i$ of the error measure, take a primitive $R_{ii}'$ in the $i$th variable. On a rectangle of side lengths $\ell_i$ this is given by
\[
 \langle R_{ii}',\phi\rangle
 =\int\!\int_{s_i}^{b_i}\phi(s+(t-s_i)e_i)\,dt\,d\lambda_i(s),
 \qquad \|R_{ii}'\|_{\tv}\le\ell_i\|\lambda_i\|_{\tv},
\]
where $b_i$ is the upper endpoint in that variable. Thus $\partial_i R_{ii}'=\lambda_i$ in the interior. Absorbing these primitives into $R$ gives \eqref{D-eq:forcedscalar}.

\topic{Removing the first-order source.}
Set $v=\zeta/k$, $\delta=\beta/k\to0$, $\Phi(v)=v+v^2/2$. Then $v\ge-1$ and $v/\delta\rightharpoonup0$ in local $L^2$ by strong convergence off the axis and the $L^2$ bound. Divide \eqref{D-eq:forcedscalar} by $k^2$. On a fixed interior rectangle solve $L_k p=\Div(\mathbf F/k)$ with zero boundary values. Testing with $p$ gives
\[
 \|\nabla p\|_2^2
 \le \int (p_x^2+b_k^2p_z^2)
 = k^{-1}\int\mathbf F\cdot\nabla p
 \le o(\delta)\|\nabla p\|_2.
\]
Hence $\|p\|_{H^1}=o(\delta)$ by Poincar\'e's inequality. Put
\[
 \widetilde v=\max(-1,v-p).
\]
Since $v\ge-1$, we have $\|\widetilde v-v\|_2\le\|p\|_2=o(\delta)$. Writing $s_-=\max\{-s,0\}$, we obtain
\[
 \mathcal R=\Phi(\widetilde v)-\Phi(v)+p
 =-vp+\tfrac12\big(p^2-(1+v-p)_-^2\big).
\]
As $(1+v-p)_-\le |p|$, it follows that $\|\mathcal R\|_1\le\|v\|_2\|p\|_2+\tfrac12\|p\|_2^2=o(\delta^2)$. Hence $L_k\Phi(\widetilde v)=\Div\Div\widetilde R$ with $\widetilde R=R/k^2+\mathcal R\operatorname{diag}(1,b_k^2)$ and $\|\widetilde R\|_{\tv}=o(\delta^2)$.

Bi~\cite[Lemma~7.13]{Bi} proves the following scalar compactness result. Let $v_j\ge-1$, $\delta_j\downarrow0$ and $v_j/\delta_j\rightharpoonup0$ in $L^2_{\rm loc}$. If $(\partial_{xx}+c_j\partial_{zz})\Phi(v_j)$ is the double divergence of diagonal measures of local mass $o(\delta_j^2)$, where $c_j\to1$ and $c_j>0$, then the convergence is strong. Apply this result to $\widetilde v$ with $c_j=b_k^2$. Since $\|\widetilde v-v\|_2=o(\delta)$, we obtain $\int\zeta^2=o(\beta^2)$ locally. Together with the bounds for $Db,d_z$ and \eqref{D-eq:tv}, this gives $\int T_k=o(\beta^2)$ locally.

\begin{proof}[Conclusion of Proposition~\ref{D-prop:compare}]
Both regimes give a pair of planes with squared height error, integrated tilt and total variation error $o(\beta^2)$ on smaller cylinders, and \eqref{D-eq:mass} for nonincreasing radial cutoffs. In the case $k=O(\beta)$ rotate to the fitted bisector. The change of graph coordinates is bi-Lipschitz by the rotation formula above. Replacing the graphs by those of \eqref{D-eq:good} preserves the height estimate. In this argument one may use successive concentric disks of radii $1/2$, $1/4$, $1/8$ and $1/32$ for the initial estimates, the refit, the radial tests and the final interior estimates. All contain $D_{1/\Lambda}$.

Put $t=\Lambda^{-1}$ and take a nonincreasing smooth radial test with derivative supported in $(t/2,t)$ and with nonzero integral. The comparison pair has mass $2\pi s^2$ on $B_s$. Layer integration of \eqref{D-eq:mass} bounds a positive weighted average of $d(sR)$ for $t/2<s<t$ by $o(\beta^2)$, since the mixed terms there are $o(\beta^2)$ by \eqref{D-eq:budget}. For comparable fixed positive radii the two terms in \eqref{D-eq:mono} contribute $O_\Lambda(q(R)+\sqrt{q(R)}\,\|\HH\|_2)=o(\beta^2)$. Thus $d(tR)=o(\beta^2)$. Rescaling all errors by the fixed factor $\Lambda$ proves $F(tR)=o(\beta^2)$, contradicting \eqref{D-eq:fail}.
\end{proof}

\subsection{Iteration of the comparison estimate}\label{D-sec:finish}
We sum the comparison errors over all scales between a waist and the limiting sphere.

\subsubsection{Control by the outer deficit}\label{D-sub:sum}

For $r_i=\Lambda^i r_0$ write $F_i=F(r_i)$, $q_i=q(r_i)$, $d_i=d(r_i)$, $\eta_i=\eta(r_i)$ and $G_i=F_i+q_i$. On every interval $[m,n]$,
\begin{equation}\label{D-eq:sum}
 \sum_{i=m}^n\eta_i
 \le (1-\Lambda^{-1/2})^{-1}\int_{B_{r_n}}|\HH|^2\dd\mu
 \le \frac{16}{1-\Lambda^{-1/2}}d_n .
\end{equation}
At a fixed point the nonzero weights form a geometric progression with initial term at most one. Integrate their sum and use \eqref{D-eq:credit}.

Suppose \eqref{D-eq:compare} holds for every inward step in $[a,b]$. Sum \eqref{D-eq:q} from $m$ to $n-1$ for any subinterval. The $d$ differences telescope and the annular curvature integrals are disjoint and bounded in sum by $16d_n$. Thus
\[
 (1-\Lambda^{-4})\sum_{i=m}^n q_i\le q_m+2d_m+2d_n .
\]
Summing \eqref{D-eq:compare} over the steps of the same subinterval and using \eqref{D-eq:sum} gives
\begin{equation}\label{D-eq:trim}
 \sum_{i=m}^n G_i\le C(F_n+q_m+d_m)\le C(G_m+G_n).
\end{equation}
Here $d_n\le F_n$. Only $q_m+d_m$ is required at the inner endpoint.
Delete both endpoints repeatedly. Each deletion reduces the sum by a factor at most $\theta=1-1/C<1$, enlarging $C$ if needed. Thus, for $l_i=\min(i-a,b-i)$,
\begin{equation}\label{D-eq:roots}
 G_i\le C\theta^{l_i}(F_b+q_a+d_a),\qquad
 \sum_{i=a}^b\sqrt{G_i}\le C\sqrt{F_b+q_a+d_a}.
\end{equation}
There are at most two indices at each depth.

\subsubsection{Excluding a first change of angle or direction}\label{D-sub:exit}

For $\psi\in C_c^\infty(B_1)$ put $I_\psi(r)=r^{-2}\int\psi(f/r)\dd\mu$. Testing with $\psi(f/r)f$ in the first variation gives
\[
 |I_\psi(r_{i+1})-I_\psi(r_i)|
       \le C_{\psi,\Lambda}(\sqrt{q_{i+1}}+\sqrt{d_{i+1}}).
\]
Indeed the derivative in $\log r$ retains the normal component of $f/r$ paired with $D\psi$ and the mean curvature term. Apply quadratic area growth, Cauchy--Schwarz and \eqref{D-eq:credit}, then integrate over the fixed-ratio interval.

Suppose an intermediate dilation in Lemma~\ref{D-lem:transition} has a limit different from the original double plane. Choose outer radii decreasing so slowly that the dilates there still converge to the original double plane. Adjust the outer radii by a bounded factor to reach the given intermediate radii in geometric steps. Every subsequential limit at these scales is a pair of planes through the origin. A bounded change of scale therefore leaves the limit unchanged.

Fix a small neighborhood of the original double plane for varifold convergence on $B_4$, contained in the comparison neighborhood and excluding the limit in question. Let $a$ be the first scale at which the rescaled varifold leaves this neighborhood as the radius decreases. Proposition~\ref{D-prop:compare} applies at the initial scale of each step up to the first exit, so no estimate at scale $a$ is required from that proposition.
At the outer endpoint $F_b\to0$ by \eqref{D-eq:good}. At the exit we need only $q_a+d_a\to0$, since a central plane pair has zero radial tilt and no mass on $\partial B_1$, and $\|\HH\|_2=o(1)$. Thus \eqref{D-eq:sum}--\eqref{D-eq:roots} give total variation $o(1)$ for each moment $I_\psi$. The mass measure of the exit cone in $B_1$ equals that of the original double plane. This identifies the entire varifold cone, a contradiction.
Every intermediate limit is therefore the original double plane. Given any blow-down sequence of the transition limit, realize it by a diagonal choice of intermediate scales on $M_j$. This excludes a Scherk surface and a transverse affine pair, whose blow-downs have distinct directions. The remaining catenoid or pair of parallel planes has the asserted orientation.

\subsection{The fold curves and the collar count}\label{D-sec:collars}
At each catenoidal waist the projection changes orientation along a fold. Cutting along the folds and capping the boundary circles gives two covers of $P$.
Return to the round metric and let $Q=|\nabla_M u|^2/(1-u^2)$. Varifold convergence and support convergence confine $M_j$ to a shrinking neighborhood of $P$. If $Q(x_j)\ge\delta>0$, the parallel-plane alternative is impossible at $x_j$ by smooth multiplicity-one convergence on each plane. The marked point therefore lies at bounded distance from a catenoidal waist in the scale of that waist. On each compact subset of the limiting catenoid, $Q\to\operatorname{sech}^2 y$ in $C^1$, since the change to product coordinates tends to an isometry after rescaling.
In particular $1/2$ is a regular value of $Q$ for large $j$. Each component of $\{Q\ge1/2\}$ is an annulus. Indeed, a catenoidal window through any point of the component contains both level circles, and its boundary lies in $\{Q<1/2\}$. The level set is a compact one-dimensional manifold and hence has only finitely many components. For $z=(N\cdot e)/a$, one has $Q=1-z^2$ and the absolute Jacobian of $p$ is $|z|/a^2$. The set $z=0$ on each annulus is a single circle. On the limiting catenoid the kernel of the projection at $y=0$ is in the $y$ direction, transverse to the circle, and $\partial_y z$ is nonzero there. These properties persist under $C^2$ convergence. The projection consequently has a fold along the circle. Since critical points of $p$ satisfy $Q=1$, this accounts for its entire critical set.

Average each fold with respect to arclength in the coordinates $(p,\ell)$ and normalize the mean of $p$ to unit length. This defines $(p_i,\ell_i)$. At any point of the fold set $\tau_i=\sqrt2/|\mathrm{II}|$ in the round metric. The unit catenoid has $|\mathrm{II}|=\sqrt2$ at the waist, so these choices differ from the model center and radius by $o(\tau_i)$. Its scale at any marked fold is comparable to $\tau_i$. Compact convergence on each fixed enlargement shows that the ambient distance between distinct folds, divided by the larger waist radius, tends uniformly to infinity. Otherwise the larger window would contain two folds, whereas the regular zero set of the limiting vertical normal in that window has one component. The windows can thus grow slowly and remain disjoint. They contain every sequence on which $Q$ is bounded below, since rescaling at such a point produces a fold at bounded distance in its own waist units.

Each projected fold is a Jordan curve bounding a disk of area $(\pi+o(1))\tau_i^2$. Indeed its rescaled parametrization converges in $C^1$ to the unit circle. Each central annulus contributes at least $c\tau_i^2$ to $\int Q\,dA$. Varifold convergence gives $\int Q\,dA\to0$, and disjointness yields $\sum_i\tau_i^2\to0$.
Cut along the folds and cap both copies of each circle with separate copies of its projected disk. The fold sends each cut side locally to the exterior of that disk. Thus the extended projection is a local homeomorphism. Each compact component covers $P$ once because $P$ is simply connected. Its degree contributes $4\pi$ to the total projected area, which equals $\int_{M_j}|z|a^{-2}\,dA+O(\sum_i\tau_i^2)=8\pi+o(1)$. There are exactly two components. On each cut interior $z$ has constant sign, and it changes sign across each fold. Each component therefore contains one cap for every fold. If $m$ denotes the number of folds, removing the caps leaves two spheres with $m$ boundary circles each. Gluing the corresponding circles preserves the Euler characteristic of their disjoint union. Thus
\[
 2-2g_j=2(2-m),\qquad m=g_j+1 .
\]

Fix $K\ge3$. In each cover, take a cap together with the adjacent half of the catenoidal annulus out to a level $\cosh y>2K$. The outer Jordan curve encloses $B_{K\tau_i}(p_i)$, so the projection contains this disk. These sets in a given cover are disjoint, and the covering map is one-to-one. Thus the projected disks are disjoint as well. On their connected complement the two graph heights are ordered by embeddedness. The exterior slope estimate follows from the catenoidal limits and the exhaustion above. Before capping, the component containing the upper ends has outward conormal derivative $\partial_\eta u=-1+o(1)$ along its fold boundaries, uniformly in $i$. Their lengths are $(2\pi+o(1))\tau_i$. Integration of $\Delta_M u=-2u+2H(N\cdot e)$ on this component gives $\sum_i\tau_i\le C(\|u\|_2+\|H_{f_j}\|_2)\to0$. This proves Theorem~\ref{D-thm:main}.

\subsection{The distribution of the neck centers}\label{sec:height}
Let $f=f_j$ minimize $\mathcal W$ in genus $g=g_j\to\infty$, and write $M=f(\Sigma_g)$. In the initial coordinates assume~\eqref{eq:centerintro} and~\eqref{D-eq:setting}. The Lawson comparison~\eqref{eq:lowerD} gives
\begin{equation}\label{D-eq:competitive}
                         (g+1)(8\pi-\beta_g)\ge c_*>0 .
\end{equation}
Each neck contributes asymptotically the same curvature, irrespective of its waist radius. We use this to locate the barycenter of the necks.

\begin{corollary}\label{D-cor:recenter}
The projected centers of Theorem~\ref{D-thm:main} satisfy $(g+1)^{-1}\sum_i p_i\to0$ in $\R^4$. The same limit holds for the centers obtained after conformal transformations tending smoothly to the identity.
\end{corollary}
\begin{proof}
A disjoint catenoidal window $|y|\le K$ contributes
\[
 \int |\mathrm{II}^\circ|^2\dd A
   =2\pi\int_{-K}^K 2\operatorname{sech}^2 y\dd y+o_K(1)
   =8\pi\tanh K+o_K(1)
\]
uniformly in $i$. Gauss--Bonnet gives $Q_f(S^3)=g+1+O(1)$. For a continuous test function we may replace its values on the $i$th annulus by its value at $p_i$. By uniform continuity and~\eqref{D-eq:neck} the error in the normalized integral is $o_K(1)$. The remaining mass is $1-\tanh K+o_K(1)$. Letting first $j$ and then $K$ tend to infinity gives the same weak limits for $(g+1)^{-1}\sum_i\delta_{p_i}$ and $\omega_f$. Apply \eqref{eq:centerintro} and the conformal pushforward law for $\omega_f$.
\end{proof}

\subsubsection{Centering and the two graph equations}\label{D-sec:graphs}
We make the ambient height orthogonal to the constants and first spherical harmonics in the induced measure. In the graph equations on $P$ we keep the boundary flux at each neck.
Choose coordinates and a normal $e$ so that
\begin{equation}\label{D-eq:commonfit}
 u=f\cdot e,\qquad
 \int_M u\,(1,f-u e)\dd A=0 .
\end{equation}
Use $F_{-te}$ from~\eqref{eq:Fa} and three rotations whose infinitesimal heights on $P$ are the three coordinate functions of $p$. Varifold convergence gives $C^1$ convergence of the four moments on a small parameter ball, since the area Jacobian and its parameter derivatives are smooth functions of the tangent plane and base point. The limiting moments vanish at zero and their derivative is the Gram matrix of $(1,p)$ on $2|P|$. The inverse function theorem gives parameters tending to zero. Apply Theorem~\ref{D-thm:main} in these coordinates. The counting barycenter still tends to zero by Corollary~\ref{D-cor:recenter}. We use this limit to select two separated necks in Section~\ref{D-sec:all}. The exact centering~\eqref{eq:centerintro} was needed only for the corollary and may be lost under a conformal change of coordinates.

\begin{definition}
The homogeneous height over $P$ and its area integrand are defined by
\begin{gather*}
 f=(p+w e)/b_w,\quad w=\sinh\ell=u/a,\quad b_w^2=1+w^2,\quad B_w^2=b_w^2+|\nabla w|^2,\\
 \slope(w,\xi)=b_w^{-3}\sqrt{1+w^2+|\xi|^2}.
\end{gather*}
Write $w_+\ge w_-$ for the two heights. On each $B_{3\tau_i}(p_i)$ extend both heights by linear interpolation on radial segments from their boundary values to $\sinh\ell_i$ at $p_i$. This preserves the order. The rescaled collar convergence gives oscillation $O(\tau_i)$ on each disk and a uniform bound on the Lipschitz constants. Set
\[
 T=\sum_i\tau_i,\qquad S=\sum_i\tau_i^2 .
\]
\end{definition}

Then $T+\|H\|_2+\sum_\pm(\|w_\pm\|_\infty+\|\nabla w_\pm\|_2)\to0$. Indeed the disks of radii $K\tau_i$ have total area $O_K(S)$, where $S\le T^2$, and the exterior slopes tend to zero as first $j$ and then $K$ tend to infinity. We use $dA$ on the actual surface and $dA_P$ on the base, including on the disks of extension.
On a graph with upward normal we have
\[
 g_w=b_w^{-2}(g_P+b_w^{-2}dw\otimes dw),\qquad
 N=(e-wp-\nabla w)/B_w,\quad
 \dd A=\slope\dP .
\]
Vertical differentiation and horizontal variation with the height carried along give
\[
 \slope_w=\frac{w}{b_w^3 B_w}-\frac{3wB_w}{b_w^5},\qquad
 \slope_\xi=\frac{\nabla w}{b_w^3B_w},\qquad
 \mathcal P=\slope\,g_P-\slope_\xi\otimes dw .
\]
Here $\mathcal P$ is the stress for variations tangent to the base sphere.

\begin{definition}
Put $\Omega=P\setminus\bigcup_i\overline B_{3\tau_i}(p_i)$, $C_i=\partial B_{3\tau_i}(p_i)$ and let $\eta_P$ be the outward unit conormal of $\Omega$, pointing into the disks. Denote the portion of $M$ between the two curves over $C_i$ by $M_i$. On $\bigcup_i C_i$ define the measures
\[
 \dd\lambda_\pm=\mp\slope_\xi(w_\pm,\nabla w_\pm)\cdot\eta_P\dd s .
\]
\end{definition}
In waist units the limiting radial derivatives at radius $3$ are $\pm1/\sqrt8$. Thus the densities tend uniformly to $1/3$, the measures are positive and $\lambda_\pm(C_i)=(2\pi+o(1))\tau_i$. Write $H_\pm$ for the scalar mean curvatures with the upward normals. For $\phi\in C^\infty(P)$ one has
\begin{equation}\label{D-eq:verticalgraph}
 \int_\Omega(\slope_w\phi+\slope_\xi\cdot\nabla\phi)\dP
  =-2\int_\Omega H_\pm b_{w_\pm}^{-4}\phi\dP
   \mp\int\phi\dd\lambda_\pm .
\end{equation}
A vertical variation has normal speed $\phi/(b_w B_w)$. Integration by parts gives boundary density $\slope_\xi\cdot\eta_P$. For a tangent field $Z$ on $P$ the horizontal lift is $Z/b_w$, with normal speed $-Z\cdot\nabla w/(b_w B_w)$ and divergence density $\mathcal P:\nabla Z$. This lift extends to the cores as $a Z(p)$, so the horizontal variation can be tested on the closed surface.

For the ambient height on the closed surface we also need the uniform estimates
\begin{equation}\label{D-eq:supheight}
 \|u\|_\infty\le C(\|u\|_2+\|H\|_2),\qquad
 \|\nabla_M u\|_2\le C(\|u\|_2+\|H\|_2).
\end{equation}
The second estimate follows from the coordinate equation. For the first take $v=|u|+\|H\|_2+\epsilon$ with $\epsilon>0$. Then $-\Delta v\le bv$ weakly for $b=2+2|H|/(\|H\|_2+\epsilon)$ and $\|b\|_2\le C$. Test with $v^{p-1}$ and apply~\eqref{D-eq:sobolev} to $v^{p/2}$. Absorption gives $\|v\|_{2p}\le(Cp)^{2/p}\|v\|_p$ for $p\ge2$. Iterate and let $\epsilon\downarrow0$.

\subsection{Local growth of the total neck radius}\label{D-sec:rapidgrowth}
We estimate the sum of the waist radii and the weak $L^2$ norms of the height gradients on disks of radius $b$. An improved bound on $\|H\|_2$ will allow us to let $b$ tend to zero. We work in any coordinates satisfying~\eqref{D-eq:setting} and the conclusions of Theorem~\ref{D-thm:main}, using the radial extensions and graph equations of Section~\ref{D-sec:graphs}. All scale bounds refer to the current coordinates.

\begin{definition}
For the filled graph heights let
\[
 \mathcal T=T+\|H\|_2+\sum_\pm
     \left(\|w_\pm\|_\infty+\|\nabla_P w_\pm\|_2\right),\qquad
 L_{\mathcal T}=\log(2/\mathcal T).
\]
Recall that $\mathcal T\to0$ and fix $0<r_*<1/10$. For radius sums we use closed disks, including centers on the boundary. For such a disk $B$ write
\[
 s(B)=\sum_{p_i\in B}\tau_i,\qquad
 J(B)=s(B)+\sum_\pm\|\nabla_P w_\pm\|_{L^{2,\infty}(B)} .
\]
Here $\|\zeta\|_{L^{2,\infty}(B)}=\sup_{t>0}t\,\operatorname{Area}_P(\{x\in B:|\zeta(x)|>t\})^{1/2}$, with area on $P$. Equivalently, it is comparable to $\sup_{F\subset B}|F|^{-1/2}\int_F|\zeta|\dP$ over sets of positive area.
Given $0<\alpha<1$, $0<b\le r_*$ and $K>0$, set $J_0=Kb^{1-\alpha}$. A disk $B_\rho(p_i)$, $0<\rho\le b$, is \emph{admissible} if it contains at least two neck centers or if $\tau_i\le J_0\rho^\alpha$.
\end{definition}

\begin{lemma}\label{D-lem:rapidgrowth}
Fix $0<\alpha<1$. Suppose $0<b\le r_*$ and $K\to0$ satisfy
\[
 \mathcal T\le K,\qquad \|H\|_2\sqrt{\log(2/K)}\le CK,\qquad
 \sup_i J(B_b(p_i))\le CK b .
\]
Then, uniformly in $b$,
\begin{equation}\label{D-eq:rapidgrowth}
          J_\alpha:=\sup_{\rm admissible}\rho^{-\alpha}J(B_\rho(p_i))
          \le C_\alpha J_0 .
\end{equation}
We set $J_\alpha=0$ if there are no admissible disks. In particular $b=r_*$ and $K=r_*^{\alpha-1}\mathcal T\sqrt{L_{\mathcal T}}$ give $J_0=\mathcal T\sqrt{L_{\mathcal T}}$, with constants depending on $r_*$.
\end{lemma}
\begin{proof}
The supremum is finite for each surface, since the centers are distinct and the radii positive. Suppose $J_\alpha/J_0\to\infty$. Choose an admissible disk $B_r(p_*)$ with $J(B_r)\ge J_\alpha r^\alpha/2$. The bound at $b$ gives $(r/b)^\alpha\le 2CJ_0/J_\alpha\to0$. Put
\[
 A=J_\alpha r^{\alpha-1},\qquad
 A/K=(J_\alpha/J_0)(b/r)^{1-\alpha}\to\infty,\qquad J(B_r)\ge Ar/2 .
\]
If the selected disk contains only one neck center, then $\tau_*/(Ar)\le J_0/J_\alpha\to0$. Since $J(B_r)\le\tau_*+Cr$ by the bounded slopes, this gives $\tau_*=o(r)$. With two neck centers the same conclusion follows from disjointness of the arbitrarily enlarged waist disks.
We first verify $A\to0$. Every fixed enlarged waist meeting $B_{3r}$ has radius $o(r)$ and center in $B_{4r}$ for large indices, by the same disjointness applied to the central neck center. The extended scalar equations can be written
\begin{align}
 \Delta_P w_\pm&=\pm\lambda_\pm+\zeta_\pm+\Div V_\pm,\label{D-eq:rowgraph}\\
 \zeta_\pm&=\slope_w+2H_\pm b_w^{-4},\qquad
 V_\pm=(1-b_w^{-3}B_w^{-1})\nabla w\quad\text{on }\Omega,\quad w=w_\pm .\notag
\end{align}
On the disks set $\zeta_\pm=0$ and $V_\pm=\nabla w_\pm$. The sign in \eqref{D-eq:rowgraph} follows by moving the boundary measure in \eqref{D-eq:verticalgraph} to the opposite side and using $\langle\Delta_Pw,\phi\rangle=-\int\nabla w\cdot\nabla\phi\dP$. In particular $|\zeta_\pm|\le C(|H_\pm|+|w_\pm|)$ on $\Omega$. In formulas for either sign we write $\zeta=\zeta_\pm$ and $V=V_\pm$.

Test with a nonnegative cutoff equal to one on $B_{5r}$, supported in $B_{6r}$ and with gradient $O(1/r)$. Every cut with center in $B_{4r}$ lies in $B_{5r}$ by separation. The gradient terms are $O(r)$ and the volume term is $O(r\|H\|_2+\mathcal T r^2)$. Positivity gives $s(B_{4r})\le Cr$. For fixed $K_1$ the disks of radii $K_1\tau_i$ meeting $B_{3r}$ have total area at most $C_{K_1}s(B_{4r})\max_{B_{4r}}\tau_i=o(r^2)$. First passing to the limit along the sequence and then letting $K_1\to\infty$, we deduce from the exterior slope bound that $\|\nabla w_\pm\|_{L^2(B_{3r})}=o(r)$. We repeat the test with radii $2r$ and $3r$ to obtain $s(B_r)=o(r)$. Hence $A\to0$.

\topic{Blow-up at a disk of maximal normalized mass.}
By construction
\begin{equation}\label{D-eq:rowmulti}
 J(B_\rho(p_i))\le Ar(\rho/r)^\alpha
\end{equation}
for every admissible disk. In particular $B_{Rr}(p_*)$ is admissible eventually for each fixed $R\ge1$. This uses $r/b\to0$ and monotonicity of the condition at $p_*$.
Use the stereographic coordinate $z=2\tan(\dist(p,p_*)/2)e^{\mathrm i\theta}/r$, in which the metric is $r^2\gamma^2|\dd z|^2$, $\gamma=(1+r^2|z|^2/4)^{-1}$. For $p_i\ne -p_*$ let $z_i$ be the image of $p_i$. Set $t_i=\tau_i/(Ar)$ and $\mu_g=\sum_{p_i\ne -p_*}t_i\delta_{z_i}$ in this chart. By \eqref{D-eq:rowmulti} a subsequence converges vaguely to a Radon measure $\mu$ on $\R^2$, with $\mu(B_R(0))\le CR^\alpha$ for $R\ge1$. In any fixed compact set a Euclidean disk of radius $d\le1$ containing at least two centers lies in a geodesic disk of radius $2rd$ about one of them. Thus its mass is at most $Cd^\alpha$, uniformly even when $d$ tends to zero. In particular $\sum_{0<|z_j-z_i|\le d}t_j\le Cd^\alpha$. Each cut lies within $O(A t_i)$ of its center, a distance $o(|z_i-z_j|)$ uniformly for $j\ne i$ in compact sets.

Set $v_\pm=(w_\pm-c_\pm)/(Ar)$, choosing $c_\pm$ so that $v_\pm$ have mean zero on the unit disk. For each fixed $R\ge1$ the rescaled equations and bounds on $B_R(0)$ are
\begin{align}
 \|\nabla v_\pm\|_{2,\infty;B_R}&\le C R^\alpha,\qquad
 |\nabla v_\pm|\le C/A,\qquad
 \|\nabla v_\pm\|_{2;B_R}^2\le C_R\log(2/A),\label{D-eq:rowslope}\\
 \Delta v_\pm&=\pm\Lambda_\pm+g_\pm+\Div B_\pm,\qquad
 \Lambda_\pm\rightharpoonup 2\pi\mu .\label{D-eq:rowpde}
\end{align}
Here $\Lambda_\pm$ are the measures $\lambda_\pm$ pushed forward and divided by $Ar$, $g=r\gamma^2 \zeta/A$, and $B=(1-b_w^{-3}B_w^{-1})\nabla v$ outside the disks and $\nabla v$ inside. In particular $\|g\|_2\le C_R(\|H\|_2/A+r\mathcal T/A)=o(1)$. For the nonlinear field,
\begin{equation}\label{D-eq:rowB}
 \|B\|_\infty\le C_R/A,\qquad
 \|B\|_1\le C_R A,\qquad
 \int |B|^p\le C_{R,p} A^{2-p}\quad(1\le p\le2).
\end{equation}
Indeed the disks have area $O_R(A^2)$ and $|B|\le C_R(A^2|\nabla v|^3+\mathcal T^2|\nabla v|)$ elsewhere. Since $\mathcal T\le A$, integrate the distribution function in \eqref{D-eq:rowslope}.

\topic{Potentials of the cut flux measures.}
On a fixed disk choose a smooth cutoff $\chi$ equal to one on a slightly smaller disk, and set $\mathcal K(z)=\log|z|/(2\pi)$. On the smaller disk write
\[
 v_\pm=\pm \mathcal K*(\chi\Lambda_\pm)+\mathcal K*(\chi g_\pm)
            +\xi_\pm+k_\pm,\qquad
 \xi=\mathcal K*\Div(\chi B)
\]
with $k_\pm$ harmonic. On further interior disks $\xi$ is bounded uniformly by splitting the inverse-distance convolution at $A$ and using \eqref{D-eq:rowB}. Its gradient tends to zero in $L^p$, $1<p<2$, by the planar singular integral estimate. The volume potentials tend uniformly to zero, with gradients tending to zero in every fixed finite $L^p$ on compact subsets, by Young's convolution inequality, since on bounded disks the logarithm belongs to $L^2$ and its gradient belongs to $L^q$ for $q<2$. The harmonic remainders are smoothly compact in the interior by their local $L^1$ bounds, using the normalization of $v$ and \eqref{D-eq:rowslope}. The gradients of the cut potentials converge strongly in $L^p$ locally for $1<p<2$, by approximating the kernel there in $L^p$ by smooth kernels and using bounded masses. Consequently the limiting functions $V_\pm$ satisfy
\[
 \Delta V_\pm=\pm2\pi\mu,\qquad
 \|\nabla V_\pm\|_{L^1(B_R)}\le CR^{1+\alpha}\quad(R\ge1).
\]
The gradients of $v_\pm$ converge strongly to theirs locally in $L^p$, $1<p<2$.

For each surface the potentials are continuous, since the cut measures have bounded densities on a finite union of circles and the divergence field is bounded. Compare $(v_+-v_-)/2$ at two centers in a fixed disk compactly contained in $\{\chi=1\}$. The values agree because the filled heights agree at each center and the subtracted constants are independent of the center. The contribution at $z_i$ from its own cut is
$\widehat t_i\log(A t_i)+O_R(t_i)$, where
$\widehat t_i=(\lambda_+(C_i)+\lambda_-(C_i))/(4\pi Ar)=(1+o(1))t_i$ with $C_i$ the cut circle of the neck center.
The remaining cuts contribute $O_R(1)$ by separation and $\int_0^1 d^\alpha\,\dd d/d<\infty$. The other potentials are bounded as above. Since $t|\log t|$ is bounded on bounded intervals,
\begin{equation}\label{D-eq:rowweights}
 |\widehat t_i-\widehat t_j|\log(1/A)\le C_R.
\end{equation}
Suppose $\mu$ has an atom of mass $m>0$. Choose a small disk around it with $Cd^\alpha<m/2$. For large indices this disk contains exactly one center, by the lower bound on its mass and \eqref{D-eq:rowmulti}. Shrinking the disk shows that the center converges to the atom and its mass tends to $m$. By \eqref{D-eq:rowweights} every center in any fixed compact set has mass $m+o(1)$ uniformly. Their mutual distances are bounded below by $c(m)>0$, so $\mu$ is purely atomic. The selected disk cannot contain just one center, as then $t_*=o(1)$. It follows that $\mu$ has at least two distinct atoms. Conversely, if $\mu$ is diffuse then $\max_{z_i\in K}t_i\to0$ for every compact $K$.

\topic{The trace-free stress.}
In the plane put $S(v)=dv\otimes dv-\tfrac12|\nabla v|^2 I$. Let $Y$ be a smooth compactly supported planar vector field. If $\mu$ is atomic, require $Y$ to be constant near each atom. Regard $Y$ as a field on the base in the scaled chart, of physical size $O(r)$. In the atomic case replace it near each relevant center $p_i$ by the rotation
\[
 p\longmapsto(v_i\otimes p_i-p_i\otimes v_i)p,\qquad v_i=Y(p_i)\in T_{p_i}P.
\]
Use disjoint fixed disks in the scaled chart, each containing only the corresponding center, and interpolate on smaller fixed annuli where $Y$ is constant. Since $|v_i|=O(r)$, the rotations differ from the constant fields by $o(1)$ in the scaled $C^1$ norm. Denote the resulting fields by $Y_g$, with $Y_g=Y$ in the diffuse case. On the inner disks their spherical symmetric derivatives vanish. Their Euclidean symmetric derivatives there have zero trace-free part by conformality.

Lift the field horizontally as $b_w^{-1}Y_g$ to the immersed surface. We claim
\begin{equation}\label{D-eq:rowstationary}
 \lim_g\sum_\pm\int S(v_\pm):\nabla Y_g\dd x\dd y=0 .
\end{equation}
To see this, subtract the variation of two full copies of the base and divide the area first variation by $A^2r^2$. The graph stress paired with the base covariant derivative is
\[
 \mathcal P(w)=(1-w^2)g_P-S_P(w)
  +O(\mathcal T^4+|\nabla_P w|^4+\mathcal T^2|\nabla_P w|^2),
\]
where $S_P$ denotes the trace-free stress defined with $g_P$. Its integral rescales to exactly the planar pairing in \eqref{D-eq:rowstationary}, since the trace-free symmetric derivative of a field with one index raised is unchanged by the conformal metric factor. The curvature contribution on the graphs is bounded by
$C_R(\|H\|_2/A)\sqrt{\log(2/A)}=o(1)$ by \eqref{D-eq:rowslope} and the horizontal normal component estimate $C|\nabla_P w|$ for unit horizontal directions. Indeed $\log(2/A)\le\log(2/K)$ eventually, so the bound is $O_R(K/A)$. On the cores it contributes at most $C_R\|H\|_2/A$. The lift has uniformly bounded divergence. On each core where the base field is a rotation, the lift is the restriction of the same ambient rotation fixing $e$ and has zero tangential divergence. Thus the core divergence and missing base disks contribute at most $C_R\sum_i t_i^2=o(1)$ in the diffuse case and vanish in the atomic case. Here and below the sums are on a fixed enlargement of the test support. For the $w^2$ term, fill the disks at the same bound and subtract $c_\pm^2$ since the integral of the base divergence vanishes. The error is $O_R(r\mathcal T/A)$ by the local $L^1$ bound for $v_\pm$.

The remainders with $\mathcal T$ contribute $O_R(\mathcal T^4/A^2+\mathcal T^2\log(2/A))$. On any fixed compact region avoiding atoms, and on arbitrary compact regions in the diffuse case, we have
\begin{equation}\label{D-eq:rowsmall}
 A^2\int |\nabla v|^4=o(1),\qquad
 \int |B|^2=o(1),\qquad
 \int |B|^{4/3}=o(A^{2/3}).
\end{equation}
Indeed on each such region the disks of radii $K_1\tau_i$ have scaled area $O_{K_1}(A^2\sum t_i^2)=o_{K_1}(A^2)$ for fixed $K_1$. On their complement let $\nu=\sup A|\nabla v|$. The weak $L^2$ bound gives $A^2\int|\nabla v|^4\le C_R\nu^2$ there. Taking $K_1\to\infty$ after the sequence limit proves the first assertion. The others follow from \eqref{D-eq:rowB} and the pointwise bound preceding the potential representation. In the atomic case the integrands in the first variation and in \eqref{D-eq:rowstationary} vanish on the inner disks because the field there is a rotation. This proves \eqref{D-eq:rowstationary}.

In the atomic case the cut measures eventually vanish on each compact set disjoint from the atoms. On such sets the gradients converge strongly in $L^2$ by the potential representation with an interior cutoff and~\eqref{D-eq:rowsmall}. In the diffuse case the singular integral estimate implies $\|\nabla\xi\|_{4/3}=o(A^{1/2})$ and $\|\nabla\xi\|_2=o(1)$. Since $\|\nabla v\|_4=O_R(A^{-1/2})$, H\"older's inequality gives $\|S(v)-S(v-\xi)\|_1=o(1)$ locally. We next pass to the limit in the square of the cut gradient.
For the latter step identify the gradient with $\partial_x-\mathrm i\partial_y$ applied to the function. Its complex square determines the trace-free stress. For $\rho_g=\chi\Lambda_\pm/(2\pi)$ the complex cut gradient, up to sign, is $F_g(z)=\int(z-x)^{-1}\dd\rho_g(x)$. For a smooth compactly supported test $\psi$ put $P_\psi(x)=\int \psi(z)/(z-x)\dd^2 z$. Direct symmetrization gives
\begin{equation}\label{D-eq:rowCauchy}
 \int\psi F_g^2\dd^2 z
   =\iint\frac{P_\psi(x)-P_\psi(y)}{x-y}\dd\rho_g(x)\dd\rho_g(y).
\end{equation}
Indeed $(z-x)^{-1}-(z-y)^{-1}=(x-y)/((z-x)(z-y))$. The quotient is bounded on fixed compact sets by smoothness of the convolution, and continuous off the diagonal. The identity is justified by Fubini since the integral of $|z-x|^{-1}|z-y|^{-1}$ over a fixed compact disk is bounded by $C(1+\log^+(1/|x-y|))$ there, by splitting at twice $|x-y|$. At each finite index the measures have bounded densities on finitely many smooth circles. The diffuse limit has disk masses $O(d^\alpha)$ by \eqref{D-eq:rowmulti} and vanishing individual weights, so Fubini applies to it as well.

To pass to the limit in the double integral, exclude a closed $\delta$-neighborhood of the diagonal by a continuous cutoff. The difference quotient is bounded by the Lipschitz norm of $P_\psi$. The upper limit of the discarded contribution in absolute value is bounded by that norm times the limiting product measure of the closed $2\delta$-neighborhood. This tends to zero with $\delta$ because the limiting measure is diffuse. Equation~\eqref{D-eq:rowCauchy} therefore identifies the limit with the ordinary square of the limiting gradient. All cross terms with smooth harmonic gradients or the volume potentials pass by the strong local estimates above. This avoids requiring uniform integrability of the full squared gradients at the cuts.

\topic{Classification of the limiting radius measure.}
The function $(V_++V_-)/2$ is entire harmonic. Its gradient vanishes by the mean value estimate and the $O(R^{1+\alpha})$ bound on the gradient integral. Put $U=(V_+-V_-)/2$, $F=U_x-\mathrm iU_y$. Then $\Delta U=2\pi\mu$. The two stresses have the same limit, so \eqref{D-eq:rowstationary} gives $\int S(U):\nabla Y=0$ for every test field in the diffuse case and for fields constant near the atoms in the atomic case. In the latter integral the integrand is taken to be zero wherever the field is constant.

In the diffuse case $F^2$ is locally integrable by the preceding kernel estimate, and the two stress equations are the distributional Cauchy--Riemann equations for $F^2$. Hence $F^2$ is entire holomorphic. The subharmonic function $|F^2|^{1/2}$ has disk integrals $O(R^{1+\alpha})$. The mean value bound implies $F^2=0$ since $\alpha<1$, so the measure is zero.

In the atomic case $F$ is meromorphic, with local expansion $m/(z-z_i)+b_i+O(z-z_i)$ at an atom $z_i$ of the limit. The tests constant near that atom imply $b_i=0$. Indeed the flux of $S(U)$ across a small circle centered there with outward radial normal equals $2\pi m(\re b_i,-\im b_i)+o(1)$, by expanding the radial logarithm and the smooth part. The pure logarithm has zero vector flux. It follows that $G=F^2+m F'$ is entire. To see that $G$ vanishes, fix a small radius $a_0>0$ so the disks of radii $4a_0$ around the atoms are disjoint. Outside their radius $a_0$ disks, interior estimates for $F$ bound $|F'|$ by $C_{a_0}$ times the integral of $|F|$ on the disk of radius $a_0/2$ about the point. Integrating this estimate and using Fubini gives
\[
 \int_{B_R\setminus\cup_i B_{a_0}(z_i)}|F'|
 \le C_{a_0}\int_{B_{R+1}}|F|=O(R^{1+\alpha}).
\]
By Cauchy--Schwarz, the integral of $|G|^{1/2}$ over the same region is
$O(R^{1+\alpha}+R^{(3+\alpha)/2})=o(R^2)$. The integral over each omitted disk is bounded by that over the adjoining annulus of outer radius $2a_0$, by monotonicity of the circular means of the subharmonic function $|G|^{1/2}$. The annuli are disjoint. Applying the mean value inequality on expanding disks centered at any fixed point gives $G=0$. Thus $(1/F)'=1/m$ wherever $F$ is finite and nonzero. Meromorphic continuation from the neighborhood of a pole $z_0$ gives $F=m/(z-z_0)$. This contradicts the presence of at least two atoms.

It remains to exclude $\mu=0$. On each fixed compact disk the mass then tends to zero and the limiting gradients vanish. The cut gradients tend to zero in weak $L^2$, since $\sup_x\int_E|z-x|^{-1}\dd^2z\le C|E|^{1/2}$ for every measurable set $E$ of finite area. The volume gradients and $\nabla\xi$ tend to zero in $L^2$ by the potential estimates and \eqref{D-eq:rowsmall}. The harmonic gradients therefore converge smoothly to zero in the interior. On the image of $B_r(p_*)$, contained in $B_2(0)$ for large indices, the scaled mass and both weak $L^2$ norms tend to zero. This contradicts $J(B_r)\ge Ar/2$ and proves \eqref{D-eq:rapidgrowth}.
\end{proof}

\begin{corollary}\label{D-cor:rapidosc}
Fix $0<\epsilon<1$, $R\ge1$, $0<\kappa\le1$ and $r_0=\mathcal T^\kappa$. Then for every neck center with $\tau_i\le\mathcal T r_0$, on $B=B_{R r_0}(p_i)$ one has
\begin{equation}\label{D-eq:rapidosc}
 \sum_{p_j\in B}\tau_j+
 \sum_\pm\left(\|\nabla w_\pm\|_{L^2(B)}+\osc_B w_\pm\right)
 \le C_{\epsilon,R,\kappa}\mathcal T r_0^{1-\epsilon}.
\end{equation}
\end{corollary}
\begin{proof}
Apply the fixed-radius case of Lemma~\ref{D-lem:rapidgrowth} with $\alpha=1-\epsilon/2$ on the doubled disk, which is admissible by the central radius alone. Write $K=C_{\epsilon,R}\mathcal T r_0^{1-\epsilon/2}\sqrt{L_{\mathcal T}}$ for the bound on $J$. The slope bound and integration of the weak $L^2$ distribution function give $\|\nabla w_\pm\|_2\le C K(1+|\log K|)^{1/2}$ there. For a point of $B$, compare the mean of its height function over the disk of radius $R r_0$ about that point to the mean over the doubled disk, then halve the radius down to $K$. Each change contributes $O(K)$ by the $L^1$ Poincar\'e inequality and the equivalent weak norm. The final difference from the point value contributes $O(K)$ by the slope bound. Summing the $O_R(1+|\log K|)$ terms and absorbing the logarithms gives \eqref{D-eq:rapidosc}. In particular at $\kappa=1$ this is an $O_{\epsilon,R}(\mathcal T^{2-\epsilon})$ bound for all neck centers with $\tau_i\le\mathcal T^2$.
\end{proof}
\subsection{An improved deficit estimate at a small waist}\label{D-sec:bridge}
An intermediate dilation between the height scale and a fixed radius improves the error by a positive power of $\mathcal T$.
Put $Y=N+Hf$ and, for $c\in\R^4$, set $\mathcal R_c=H-c\cdot Y$. Let $c_i=(p_i+\sinh\ell_i\,e)/\cosh\ell_i\in S^3$ denote the common central value of the two filled graphs. Since $\int |Y|^2\dd A=\mathcal W(f)$, moving $c_i$ by $O(\tau_i)$ changes $\|\mathcal R_{c_i}\|_2$ by at most $C\tau_i$.

\begin{proposition}\label{D-prop:single}
Fix $0<\kappa\le1$. There is $\delta>0$ such that for every neck center satisfying $\tau_i\le\mathcal T^{1+\kappa}$ one has
\begin{equation}\label{D-eq:single}
              8\pi-\beta_g+\|\mathcal R_{c_i}\|_{L^2(M)}^2
              \le C_\kappa\mathcal T^{2+\delta}.
\end{equation}
The estimate holds in every frame satisfying~\eqref{D-eq:setting} and the collar and graph hypotheses of Section~\ref{D-sec:rapidgrowth}, independently of the moment conditions~\eqref{eq:centerintro} and~\eqref{D-eq:commonfit}.
\end{proposition}
\begin{proof}
Choose stereographic coordinates centered at $c=c_i$. Let $N_{\rm e}$ be the Euclidean unit normal to the projected immersion. Its position is
\[
 Z=\frac{2(f-(c\cdot f)c)}{1+c\cdot f},\quad
 |Z|^2=\frac{4(1-c\cdot f)}{1+c\cdot f}.
\]
In formulas from Section~\ref{sec:catenoids} we replace the Euclidean position $f$ by $Z$. The chart length factor is $2/(1+c\cdot f)$. After inversion $Z\mapsto Z/|Z|^2$ the total length factor is $1/[2(1-c\cdot f)]$. Under a length factor $\Omega$ the scalar mean curvature becomes $\Omega^{-1}(H-\partial_N\log\Omega)$. The logarithmic normal derivative for the full change is $c\cdot N/(1-c\cdot f)$, and for Euclidean inversion it is $-2Z\cdot N_{\rm e}/|Z|^2$. Let $\widetilde H$ and $\dd\widetilde A$ denote the mean curvature and area element after inversion. Computing $\widetilde H^2\dd\widetilde A$ in both coordinate systems gives
\begin{equation}\label{D-eq:invert}
 \frac{\mathcal R_c^2}{(1-c\cdot f)^2}\dd A
      =4\left|\frac{\HH}{4}+\frac{Z^\perp}{|Z|^2}\right|^2\dd\mu .
\end{equation}
Here $\HH$ is the Euclidean trace vector before inversion. On $|Z|\ge r$ apply \eqref{D-eq:credit} and $1-c\cdot f\le2$. Inside $B_r$ use $1-c\cdot f\le |Z|^2/2$. We obtain for $r\le1$
\begin{equation}\label{D-eq:invertbound}
            8\pi-\beta_g+\|\mathcal R_c\|_2^2\le C(d(r)+r^4 q(r)).
\end{equation}
Indeed inside the ball the integral of $\mathcal R_c^2$ is bounded by $C r^4\int_{B_r}|\HH|^2\dd\mu+C\int_{B_r}|Z^\perp|^2\dd\mu$. The first integral is controlled by \eqref{D-eq:credit} and the second is $r^4q(r)$.

\topic{The two endpoint estimates.}
Set $s=\mathcal T^\kappa$ and fix a constant $0<r_*<R_0$ with $R_0$ as in Proposition~\ref{D-prop:compare}, small enough for all fixed disk enlargements below to fit into the coordinate patch. Use $s$ as lower endpoint and choose $r\in[r_*/\Lambda,r_*]$ on the same geometric grid. In the chart take the horizontal plane perpendicular to the unit projection of $e$ to $c^\perp$. We claim
\begin{equation}\label{D-eq:endpoints}
 (F+q)(s)\le C_\epsilon\mathcal T^2 s^{-2\epsilon},\qquad
 (F+q)(r)\le C\mathcal T^2\quad(r_*/\Lambda\le r\le r_*).
\end{equation}
Here $\epsilon>0$ is arbitrarily small and fixed. We give details since the center need not be a surface point.

At the two endpoints $t=s,r$ put $m_s=\mathcal T s^{1-\epsilon}$, $m_r=\mathcal T$. On a sufficiently large fixed enlargement of the projected disk of radius $t$, both heights differ from the center height by $O(m_t)$, their gradient norms in $L^2$ are $O(m_t)$ and the sum of waist radii is $O(m_t)$. This follows from Corollary~\ref{D-cor:rapidosc} at $s$ and the global bounds at $r$. The central radius is $o(s)$. For each of the other cuts, divide its radius by the distance from its center to $p_i$. By separation, these ratios tend uniformly to zero. Thus cuts meeting the disk have centers in the enlargement. The total area of the corresponding cores and fillings is $O(m_t^2)$.
These bounds persist in the chart. The constant-height graph through $c$ has chart height $O(\mathcal T t)$ and slope $O(\mathcal T)$, since at zero height it is the horizontal plane. Horizontal projection in the chart has derivative $O(\mathcal T)$ in $w$ throughout the slab, by smoothness and vanishing of that derivative for $c\in P,w=0$. Hence the projected maps of the filled graphs are $O(\mathcal T)$ Lipschitz perturbations of the constant-height map, which is uniformly bi-Lipschitz on a small fixed patch. Their images contain the target disk by the initial enlargement. The chain rule gives the height and gradient bounds since $m_t\ge c_1\mathcal T t$. True cores have the same height bound by their $O(\tau_l)$ diameter at neck center $l$.

For the radial fillings the absolute radial slope tends uniformly to $\operatorname{arcosh}(3)/3<1$ and the tangential slopes are $o(1)$. The exterior slopes are at most $1/\sqrt8+o(1)$ by \eqref{D-eq:neck} and the exterior slope estimate. The chart differential is a similarity and takes the vertical to within $O(\mathcal T)$ of the chart vertical. Thus both chart slopes are less than one. Ordering by maximum and minimum preserves the sum of the two graph varifolds.

In the cylinder of radius and half-height $t$ all points project to the enlarged base disk. The only discrepancy in total variation comes from the cores and fillings. After rescaling, the squared heights, tilt integral and total variation error in \eqref{D-eq:F} with $k=0$ are each $O((m_t/t)^2)$. The same bound holds for $q(t)$ since $|Z\cdot N_{\rm e}|\le |Z_h|+t|\pi N_{\rm e}|$ in $B_t$. Each filled graph inside the scaled ball projects over a disk of squared radius $1-O((m_t/t)^2)$. Subtracting the filling areas thus gives $2\pi-t^{-2}\mu(B_t)\le C(m_t/t)^2$. Finally
\[
 \|\HH\|_{L^2(B_t)}\le C\big(\|H\|_2+\|c\cdot N\|_{L^2(M)}\big)
 \le C\mathcal T .
\]
Use the chart length factor and $1+c\cdot f$ bounded below locally. For the second bound use $|c\cdot e|\le C\mathcal T$, the graph normal formula and the core area. The mixed term in $d$ contributes at most $C\mathcal T\sqrt{q(t)}$. This proves \eqref{D-eq:endpoints}.

\topic{Comparison on the full interval.}
For any sequence of radii in $[s,r]$ the dilates converge to a multiplicity-two plane through the origin. At shrinking radii choose a point on the central fold, at distance $O(\tau_i)=o(s)$ from $c$. Its transition scale is comparable to $\tau_i$ by the fold construction, so Theorem~\ref{D-thm:main} applies and moving the center back to $c$ leaves the limit unchanged. At positive limiting radii, pass to a subsequence on which the chart centers converge. The limiting center and its antipode lie on $P$, which the limiting chart maps to the same plane. On fixed bounded chart sets the preceding curvature bound tends to zero and Lemma~\ref{D-lem:compact} applies to further shrinking dilations. Proposition~\ref{D-prop:compare} therefore holds uniformly on the grid, since failure would give a sequence of centers and radii with these properties.
Let $N_g$ be an integer with $r=s\Lambda^{N_g}\in[r_*/\Lambda,r_*]$. The middle grid point $r_m=s\Lambda^{\lfloor N_g/2\rfloor}$ has depth $\lfloor N_g/2\rfloor$. By \eqref{D-eq:roots} and \eqref{D-eq:endpoints},
\[
 (F+q)(r_m)\le C_\epsilon \mathcal T^2 s^{\gamma_0-2\epsilon},
 \qquad \gamma_0=-\frac{\log\theta}{2\log\Lambda}>0 .
\]
The contraction factor is fixed before the choice of $\epsilon$. Choose $0<2\epsilon<\gamma_0$ and use \eqref{D-eq:invertbound}. This proves \eqref{D-eq:single} with $\delta=\kappa(\gamma_0-2\epsilon)>0$.
\end{proof}

\subsection{Location of the necks and the normal covariance}\label{D-sec:all}
Two separated neck centers give $\mathcal T\asymp T$. A bound on the sum $S$ of the squared radii then allows us to apply Proposition~\ref{D-prop:single} at every neck.

\subsubsection{Two neck centers and the initial height scale}
Combining the exterior area bound with $\slope\ge(1+w^2)^{-1}$ and $S\le T^2$, we obtain
\[
             8\pi-\operatorname{Area}(M)\le C\mathcal T^2 .
\]
By \eqref{D-eq:competitive}, $g+1\ge c/\mathcal T^2$. At most $T/\mathcal T^2\le1/\mathcal T$ neck centers have $\tau_i>\mathcal T^2$. By the vanishing limit of the counting barycenters there are two remaining centers $c_1,c_2$ separated by a fixed distance. Put $a=(c_1+c_2)/2$ and $b=(c_1-c_2)/|c_1-c_2|$. Then $|a|\le1-c_0$ for some $c_0>0$, $a\perp b$ and $|a\cdot e|=O(\mathcal T)$. Proposition~\ref{D-prop:single} yields, for a fixed $\delta>0$,
\begin{equation}\label{D-eq:two}
 8\pi-\beta_g+\|H-a\cdot Y\|_2^2+\|b\cdot Y\|_2^2\le C\mathcal T^{2+\delta}.
\end{equation}

Suppose $T=o(\mathcal T)$. Pass to a subsequence with $a\to a_0\in e^\perp$, $(a\cdot e)/\mathcal T\to c_s$, and
\[
 w_\pm/\mathcal T\rightharpoonup U_\pm\quad\text{in }H^1(P),
 \qquad H_\pm/\mathcal T\rightharpoonup v_\pm\quad\text{in }L^2(P)
\]
using zero extensions for $H_\pm$. Put $s=a_0\cdot p$, $B=1-s>0$. The vertical equation \eqref{D-eq:verticalgraph} and the normal formula in \eqref{D-eq:two} give
\[
 (\Delta_P+2)U_\pm=2v_\pm,\qquad
 Bv_\pm=c_s-sU_\pm-\nabla s\cdot\nabla U_\pm .
\]
Indeed the cut measures divided by $\mathcal T$ contribute $O(T/\mathcal T)$ on smooth tests. The omitted disks have area $O(S)$, so their normalized gradient integrals vanish by Cauchy--Schwarz. On the graphs the bounded coefficients converge in measure to their values at zero and hence strongly in $L^2$ against fixed smooth tests. For the second equation use $(1-a\cdot f)H_\pm=a\cdot N_\pm+o_{L^2}(\mathcal T)$ and the upward normal formula. Reversing the orientation on one sheet changes both signs together.

Since $a_0\in e^\perp$, $F_{a_0}$ preserves $P$. Eliminating $v_\pm$ gives $B\Delta_P U_\pm+2\nabla s\cdot\nabla U_\pm+2U_\pm=2c_s$. Since $\Delta_P s=-2s$ and $|\nabla s|^2=|a_0|^2-s^2$, the functions $V_\pm=(U_\pm-c_s)/B$ satisfy
\[
 B^2\Delta_P V_\pm+2\rho_{a_0}^2 V_\pm=0 .
\]
Thus $V_\pm$ lie in the eigenspace of $-\Delta$ for eigenvalue two on $(P,F_{a_0}^*g_P)$. Their difference is nonnegative and has mean zero in this metric, so $V_+=V_-$. By~\eqref{eq:Fa}, $B F_{a_0}(p)$ is affine in $p$, hence so is the common height $U_+=U_-$. Strong $L^2$ convergence, the graph area formula and $S=o(\mathcal T^2)$ pass the moments~\eqref{D-eq:commonfit} to the limit. They force this height to vanish.
Consequently $\|u\|_{L^2(M)}=o(\mathcal T)$. Integrating its coordinate equation against $u$ gives $\|\nabla_M u\|_2=o(\mathcal T)$ since $\|H\|_2\le\mathcal T$. The gradients of the extended graphs also have $L^2$ norm $o(\mathcal T)$, since the extensions contribute only $O(\sqrt S)$. Also $c_s=0$, so the normal formula gives $\|a\cdot N\|_2=o(\mathcal T)$ including the cores. Equation \eqref{D-eq:two} and $1-a\cdot f\ge c_0$ imply $\|H\|_2=o(\mathcal T)$. Finally, $\|u\|_\infty=o(\mathcal T)$ by~\eqref{D-eq:supheight}. Extending to $w_\pm$ adds at most $O(T)$. This contradicts the definition of $\mathcal T$ and proves $\mathcal T\asymp T$.

\subsubsection{The sum of squared radii}
By~\eqref{eq:Fa}, $F_a(c_1)=b$ and $F_a(c_2)=-b$. The immersion $\widetilde f=F_a\circ f$ satisfies
\begin{equation}\label{D-eq:lorentz}
 \widetilde H=\frac{H-a\cdot Y}{\sqrt{1-|a|^2}},\qquad
 b\cdot\widetilde Y=b\cdot Y .
\end{equation}
Indeed the length factor is $\Omega=\sqrt{1-|a|^2}/(1-a\cdot f)$ with $\partial_N\log\Omega=(a\cdot N)/(1-a\cdot f)$, giving the first identity. From $b\cdot\widetilde f=\Omega b\cdot f$ we obtain $b\cdot\widetilde N=b\cdot N+(b\cdot f)\partial_N\log\Omega$. Adding $\widetilde H b\cdot\widetilde f$ cancels the last term. In particular
\[
 8\pi-\operatorname{Area}(\widetilde M)+\int_{\widetilde M}(b\cdot\widetilde N)^2\dd\widetilde A
 \le C T^{2+\delta}.
\]

\topic{Transport of the collars.}
Put $\Phi=F_a$ and $\Phi_0=F_{a-(a\cdot e)e}$. Since $|a|\le 1-c_0$ and $a\cdot e=O(T)$, we have $\|\Phi-\Phi_0\|_{C^2}=O(T)$. The maps $\Phi_0$ lie in a compact family of conformal diffeomorphisms preserving $P$. Hence $\widetilde M$ lies in a slab of width $O(T)$ about $P$ and satisfies~\eqref{D-eq:setting} by varifold pushforward and conformal invariance of $\mathcal W$. The transformed immersions remain minimizers and satisfy~\eqref{D-eq:competitive}.
Let $\Pi$ denote the projection onto $P$ in the product coordinates and set
\[
 \widetilde c_i=\Phi(c_i),\qquad \widetilde p_i=\Pi(\widetilde c_i),\qquad
 \widetilde\ell_i=\ell(\widetilde c_i),\qquad
 \widetilde\tau_i=\Omega(c_i)\tau_i .
\]
The length factors are uniformly bounded above and below. At each center the differential is a similarity taking the vertical to within $O(T)$ of the vertical. Taylor expansion in the product coordinates gives~\eqref{D-eq:neck} with the new centers and radii, uniformly on each fixed window after a choice of horizontal orthonormal coordinates. Indeed the nonlinear part of the coordinate change is $O(\tau_i)$ in $C^2$ in waist units, and the factors relating the round and product metrics tend uniformly to one throughout the slab.

Temporarily use the exterior graphs down to radius $5\tau_i/2$ and interpolate radially inside these circles as in Section~\ref{D-sec:graphs}. The collar limit gives the same uniform Lipschitz bound. For $x\in P$ set $\Psi(x,w)=\Pi(\Phi((x+we)/b_w))$. On $|w|\le CT$,
\[
 \partial_w\Psi=O(T),\qquad d_x\Psi=d_x(\Phi_0|_P)+O(T),
\]
since $\Phi_0$ preserves the normal direction along $P$. Thus the projected maps of both filled graphs differ from $\Phi_0|_P$ by $O(T)$ in Lipschitz norm as maps into $\R^4$. They are uniformly bi-Lipschitz and onto by invariance of domain and compactness. In particular the new projected distances between centers are comparable to the old ones.

On a disk of radius $5\tau_i/2$ both heights differ from the central height by $O(\tau_i)$. The derivative bounds and the local length factor therefore put its image under either projected map inside $B_{(5/2+o(1))\widetilde\tau_i}(\widetilde p_i)$. The same inclusion holds for the projection of the intervening core by~\eqref{D-eq:neck}. Thus outside the disks of radii $3\widetilde\tau_i$ we have two genuine graphs, ordered by embeddedness. The exterior slope estimate follows from the original one by comparability of distances and the $O(T)$ change in the vertical direction. The new cuts lie in the catenoidal windows, so the flux estimates and~\eqref{D-eq:verticalgraph} hold there. Restore the radial fillings at these cuts.

We have $\widetilde T\asymp T$ and $\widetilde S\asymp S$. By~\eqref{D-eq:supheight} and uniform comparability of the graph metrics, the new exterior gradients have $L^2$ norm $O(T)$. The fillings contribute $O(\sqrt S)$ to this norm. Consequently $\widetilde{\mathcal T}\asymp\widetilde T$, and both selected radii are $O(\widetilde T^2)$. Along any subsequence on which $\Phi_0$ converges, the new counting measures have the corresponding pushforward limits, since $\widetilde p_i=\Phi_0(p_i)+O(T)$ uniformly. The original limiting barycenter was zero, so none of these limits is a point mass. We suppress tildes.
Integrate the squared normal component along $b$ on a fixed central part of each waist. In waist units the covariance of the catenoid normals is positive definite on the three-dimensional tangent space at the center, uniformly by the collar limit. Also $|N\cdot c_i|\le C\tau_i$ there. Hence
\begin{equation}\label{D-eq:capS}
 \sum_i\tau_i^2\dist(c_i,\{b,-b\})^2
 \le C(T^{2+\delta}+\sum_i\tau_i^4)\le C T^{2+\delta}
\end{equation}
after reducing $\delta$ below one. Use $\dist(c_i,\{b,-b\})\asymp |b-(b\cdot c_i)c_i|$ and the triangle inequality in $L^2$ on each waist.

Choose $r_c=T^{\delta/4}$. Outside the two caps of radius $r_c$ the squared radii sum to $O(T^{2+\delta/2})$. Inside a cap use \eqref{D-eq:rapidgrowth} at the corresponding selected small center with $\alpha=1/2$. A fixed multiple of the projected radius $r_c$ covers the cap and is admissible, even if it contains only the central neck center. Its total radius is $O(T\sqrt{\log(2/T)}\,r_c^{1/2})$. Thus $S\le C(T^{2+\delta/2}+T^{2+\delta/4}\log(2/T))$. For $0<\delta_1<\delta/8$ this gives
\begin{equation}\label{D-eq:Spower}
                   S\le C T^{2+2\delta_1},\qquad
                   \max_i\tau_i\le C T^{1+\delta_1}
\end{equation}
after increasing the constant.

\subsubsection{All centers and the normal covariance}
We extend the estimate to each center and identify the two distinguished directions from the second moments of the normal.
Reapply Proposition~\ref{D-prop:single} in the bounded frame with $0<\kappa<\min(\delta_1,1)$. Every neck center qualifies by \eqref{D-eq:Spower}. Since $\|H\|_2$ already has a power improvement, we obtain, for some $\delta_2>0$,
\begin{equation}\label{D-eq:allR}
            \max_i\|c_i\cdot N\|_2\le CT^{1+\delta_2}.
\end{equation}
This follows from $c_i\cdot N=(1-c_i\cdot f)H-\mathcal R_{c_i}$ and \eqref{D-eq:single}. The constants are uniform since $\max_i\tau_i/\mathcal T^{1+\kappa}=O(T^{\delta_1-\kappa})\to0$.

Let $\mathcal N=\int_MN\otimes N\dd A$, with eigenvalues in decreasing order and orthonormal eigenvectors $e_1,\ldots,e_4$. The graph normal and core area bounds give $\int|\proj_{e^\perp}N|^2=O(T^2)$, so the top eigenvalue is comparable to one and $e_1=e+O(T)$ up to sign. Refit the base to $e_1^\perp$. In coordinates this amounts to a rotation $O(T)$ from the identity, so the preceding transport argument applies with $\Phi_0$ the identity and length factor one. The slab and graph estimates persist. We retain the radii and the ambient centers $c_i$, and project these centers onto the new base. The second eigenvalue is at least $cT^2$. Otherwise the integral of $|\proj_{e_1^\perp}N|^2$ would be $o(T^2)$ along a subsequence. The upward graph formula and $\lvert wp+\nabla w\rvert^2=w^2+|\nabla w|^2$ would give $\|w_\pm\|_{H^1}=o(T)$, including the fillings by \eqref{D-eq:Spower}. This contradicts \eqref{D-eq:verticalgraph} with test one, since $\|H\|_2=o(T)$, $|\slope_w|\le C|w|$ for bounded slopes, and each cut sum is asymptotic to $2\pi T$.
It follows from \eqref{D-eq:allR} that $\max_i|c_i\cdot e_2|\le CT^{\delta_2}$. Thus, with $q=e_2$ and $e=e_1$, all projected neck centers satisfy $|p_i\cdot q|\le CT^{\delta_2}$ (decreasing the exponent if necessary). Finally there are two centers whose angle modulo sign is at least $s_L=(\log(2/T))^{-4}$. Otherwise all centers are in the two caps about one center and its antipode of radius $C s_L$. In each nonempty cap center an enlarged projected disk at a neck center there. For two or more neck centers use \eqref{D-eq:rapidgrowth} with $\alpha=1/2$ to bound the sum of radii by $O(T\sqrt{\log(2/T)}\,s_L^{1/2})=o(T)$. For a singleton use \eqref{D-eq:Spower}. This contradicts the definition of $T$. On the span of the two chosen vectors the Rayleigh quotient of $\mathcal N$ is at most $C T^{2+2\delta_2}/s_L^2$ by \eqref{D-eq:allR}. By min--max this bounds its two smallest eigenvalues. Absorbing logarithms into a smaller positive exponent, we have proved
\begin{equation}\label{D-eq:covariancepower}
 \begin{gathered}
 8\pi-\operatorname{Area}(M)+S+\int_M|\proj_{\{e,q\}^\perp}N|^2\dd A\le C T^{2+2\zeta},\\
 \max_i|p_i\cdot q|\le CT^\zeta,\qquad
 \int_M(N\cdot e)(N\cdot q)\dd A=0
 \end{gathered}
\end{equation}
for a fixed $\zeta>0$. The use of a logarithmic separation here avoids presupposing uniformity of the weighted radius measure.
\subsection{The limiting height profile}\label{D-sec:newprofile}
We show that on the two hemispheres the leading terms of the heights are opposite multiples of the absolute latitude coordinate. Write $z=p\cdot q$ and $\mathcal H=\{e,q\}^\perp$ in the frame of \eqref{D-eq:covariancepower}.
\begin{definition}
The measured total flux is
\[
 T_0=\frac{\lambda_+(P)+\lambda_-(P)}{4\pi}.
\]
\end{definition}
The catenoidal limit gives $T_0/T\to1$. Normalizing by $T_0$ gives a power estimate without requiring a rate for this convergence.

\begin{lemma}\label{D-lem:newprofile}
Assume~\eqref{D-eq:setting} and the conclusions of Theorem~\ref{D-thm:main}, with the filled heights and cut measures of Section~\ref{D-sec:graphs}. Assume~\eqref{D-eq:covariancepower} and $\|w_\pm\|_\infty+\|\nabla_P w_\pm\|_2\le CT$. Then for some $\eta>0$,
\begin{equation}\label{D-eq:newprofile}
 \left\|\frac{w_\pm}{T_0}\mp\frac{|z|}2\right\|_{H^1(P)}\le CT^\eta .
\end{equation}
\end{lemma}
\begin{proof}
Reduce $\zeta$ if needed to have $\zeta<1/4$ and set $\epsilon=T^\zeta$. The upward graph normal is $(e-wp-\nabla_P w)/B_w$. For either height let $B_0=\proj_{\mathcal H}(wp+\nabla_P w)$. Then $\|B_0\|_2\le CT\epsilon$, the fillings contributing $O(S)$ in the square. With $P_p$ denoting projection onto $T_pP$,
\[
 \nabla_P(w/z)=\frac{P_p B_0}{z}
              -\frac{(p\cdot B_0)\nabla_P z}{z^2}.
\]
On each cap $|z|\ge d$, $0<d<1/4$, the Poincar\'e constants are uniform by radial parametrization from fixed hemispheres. Take $A_N,A_S$ to be the averages of $w/z$ on the respective subcaps $|z|\ge1/2$. For $U=A_N z$ on the north and $U=A_S z$ on the south we get
\[
 |A_N|+|A_S|\le CT,\qquad
 \|w-U\|_{H^1(\{|z|\ge d\})}\le CT\epsilon/d^2 .
\]
Set $d=\epsilon^{2/7}$. The projected cores lie inside $|z|<d/2$. The band $|z|\le2d$ has surface area $O(d+S)$, and $u=f\cdot e$ is $O(T)$ also on the cores by collar convergence. Test $\Delta_M u=-2u+2H(N\cdot e)$ by $u$ times the square of a cutoff in projected latitude equal to one on $|z|\le d$ and zero off the band, with gradient bounded by $C/d$. Cauchy--Schwarz and the cap estimate yield
\[
 \int_{|z|\le d}|\nabla_M u|^2\dd A
 \le CT^2(d+\epsilon)+Cd^{-2}\!\int_{d<|z|<2d}u^2\dd A
 \le CT^2(d+\epsilon+\epsilon^2/d^6).
\]
Here $|U|\le CTd$ in the transition region. On the graphs $du=b_w^{-3}dw$ and the induced and base metrics are uniformly comparable. The fillings contribute $O(S)$ again. Thus, with $\eta=\zeta/7$,
\begin{equation}\label{D-eq:newcaps}
                 \|w_\pm-U_\pm\|_{H^1(P)}\le CT^{1+\eta}.
\end{equation}

To determine the coefficients, we use the identities $du=b_w^{-3}dw$ and $\slope g_w^{-1}du=b_w^{-2}\nabla w/B_w=b_w\slope_\xi$. The outward conormal flux of $u$ on each exterior graph is $\mp b_w\dd\lambda_\pm$. The outward core flux has the opposite sign. Thus on $M_i$,
\[
 \int_{C_i} b_{w_+}\dd\lambda_+-\int_{C_i} b_{w_-}\dd\lambda_-
   =\int_{M_i}(-2u+2H N\cdot e)\dd A .
\]
Summing and using $b_w=1+O(T^2)$ gives
$|\lambda_+(P)-\lambda_-(P)|\le C(TS+\sqrt S\,\|H\|_2+T^2T_0)$. On the exterior graphs $-\int_\Omega\Delta_M u\dd A=\pm\int b_w\dd\lambda_\pm$. Since $\|H\|_2^2\le8\pi-\operatorname{Area}(M)$, \eqref{D-eq:covariancepower} gives $\|H\|_2=O(T^{1+\zeta})$. Hence
\[
 2\int_P w_\pm\dd A_P
 =\pm 2\pi T_0+O(T^{1+\eta}),\qquad
 A_N^\pm-A_S^\pm=\pm T_0+O(T^{1+\eta}).
\]
Indeed $u\dd A=w B_w b_w^{-4}\dd A_P$ differs from $w\dd A_P$ in integral by $O(T^3)$, and the omitted disks contribute $O(TS)$. The mixed normal moment has graph density
$-(zw+\nabla_P z\cdot\nabla_P w)/(B_w b_w^3)$. Dropping the denominator contributes $O(T^2)$ in integral by bounded slopes. Since $z^2+|\nabla_P z|^2=1$, \eqref{D-eq:newcaps} and the moment condition give
$\sum_\pm(A_N^\pm+A_S^\pm)=O(T^{1+\eta})$.
Finally $\|N\cdot q\|_2=O(T)$ by the same graph formula and the core area. Integrating the coordinate equation for $f\cdot q$ gives
$\int_M f\cdot q\dd A=\int_M H(N\cdot q)\dd A=O(T^{2+\zeta})$.
The graph density on the left is
\[
 zB_w b_w^{-4}
 = z\big(1+\tfrac12|\nabla_P w|^2-\tfrac32w^2\big)
   +O(T^4+|\nabla_P w|^4).
\]
The fourth powers integrate to $O(T^{2+2\eta}+T^4)$ by \eqref{D-eq:newcaps} and bounded slopes. Core and filling errors contribute $O(S)$, and replacing the quadratic terms by those of $U_\pm$ contributes $O(T^{2+\eta})$. The integral of the zeroth-order term $z$ vanishes by reflection across the equator and the northern coefficient is $2\pi\int_0^1 z(1/2-2z^2)\dd z=-\pi/2$. Hence
\[
              \sum_\pm\big((A_N^\pm)^2-(A_S^\pm)^2\big)=O(T^{2+\eta}).
\]
Factor each difference and use the jump relations with $T_0\sim T$. The two sums $A_N^\pm+A_S^\pm$ differ by $O(T^{1+\eta})$ and their sum has the same bound. Consequently $A_N^\pm=\pm T_0/2+O(T^{1+\eta})$, $A_S^\pm=\mp T_0/2+O(T^{1+\eta})$. Together with \eqref{D-eq:newcaps} this proves \eqref{D-eq:newprofile}.
\end{proof}

\section{Exclusion of a doubly covered sphere}\label{sec:pressure}
We show that convergence to a doubly covered sphere contradicts the Lawson comparison~\eqref{eq:lowerD}. Since each neck has weight $1/(g+1)$ in the counting measure, the estimates must be uniform in the waist radius, including the smallest radius in each cluster.
\subsection{Orthogonality to constants and first spherical harmonics}\label{P-sec:inputs}
For the sequence of Section~\ref{sec:height} we choose coordinates and extend the heights so that the mean height satisfies four moment conditions and the signed separation satisfies three.

\begin{definition}
Keep $T=\sum_i\tau_i$ and $S=\sum_i\tau_i^2$ and set $L=1+\log(1/T)$. Given a pole $q\in P$, choose an orthonormal basis $b_1,b_2$ of $T_qP$. Put $\Gamma=P\cap q^\perp$, $z=p\cdot q$ and $\psi=1-z^2$. Use the coordinates
\[
 p=\sqrt\psi\,(\cos\theta\, b_1+\sin\theta\, b_2)+zq,\qquad
 (\theta,z)\in(\R/2\pi\mathbb Z)\times(-1,1).
\]
We identify $\Gamma$ with $\R/2\pi\mathbb Z$ by arclength and write $(\theta_i,z_i)$ for the coordinates of $p_i$. The round metric is $\psi\,d\theta^2+\psi^{-1}dz^2$ with area element $\dd\theta\dd z$. For the ordered heights $w_\pm\in W^{1,\infty}(P)$ of Section~\ref{D-sec:graphs} put
\[
 \mu=\tfrac12(w_++w_-),\qquad d=\tfrac12(w_+-w_-)\ge0 .
\]
\end{definition}

\begin{proposition}[Simultaneous choice of the seven moments]\label{prop:seven}
After passage to a subsequence one can choose the normalization, the pole $q$ and the extensions of $w_\pm$ so that the collar and exterior estimates of Section~\ref{sec:catenoids} hold, $\|w_\pm\|_{L^\infty(P)}=O(T)$, and
\begin{equation}\label{P-eq:fit}
 \int_P\mu(1,p)\dP=0,\quad
 \left\|d/T-|z|/2\right\|_{H^1(P)}+\|\mu/T\|_{H^1(P)}\longrightarrow0,\quad
 8\pi-\operatorname{Area}(M)=o(T^2).
\end{equation}
Moreover,
\begin{equation}\label{P-eq:additional}
 \int_P d\,\operatorname{sign}(z)(1,p\cdot b_1,p\cdot b_2)\dP=0,\qquad
 \delta_H:=\|H\|_2/T=o(1/L).
\end{equation}
For some $\kappa>0$ we have $\|H\|_2=O(T^{1+\kappa})$ and $\max_i|z_i|\to0$. No weak limit of the probability measures $(g+1)^{-1}\sum_i\delta_{\theta_i}$ on $\Gamma$ is a Dirac mass.
\end{proposition}
\begin{proof}
Throughout the construction we divide the heights by the initial value of $T_0$. Use the frame of \eqref{D-eq:covariancepower} and denote its pole by $q_0$. No limit of the counting probabilities on $P$ is a point mass. Indeed the original barycenters tend to zero by Corollary~\ref{D-cor:recenter}, the coordinate changes converge along a subsequence to diffeomorphisms and projection moves the centers by $o(1)$ uniformly. By \eqref{D-eq:covariancepower} and \eqref{D-eq:newprofile}, for some $\zeta,\eta>0$,
\[
 \begin{gathered}
 8\pi-\operatorname{Area}(M)+S\le CT^{2+2\zeta},\qquad
 \max_i|p_i\cdot q_0|\le CT^\zeta,\qquad
 \|w_\pm\|_\infty+\|\nabla w_\pm\|_2\le CT,\\
 \left\|w_\pm/T_0\mp |p\cdot q_0|/2\right\|_{H^1(P)}
 \le CT^\eta,\qquad T_0/T\longrightarrow1 .
 \end{gathered}
\]
To allow for a change of coordinates, use the actual collar graphs down to radius $5\tau_i/2$, interpolating radially inside this circle to the common central height. By \eqref{D-eq:neck} the extensions remain ordered and uniformly Lipschitz. Their difference from the original extensions is supported in disks of total area $O(S)$. The normalized $H^1$ error is $O(\sqrt S/T_0)=O(T^\zeta)$, so the estimates persist after reducing $\eta$.

\topic{Dependence on the frame.}
Apply $F_{sq_0}$ from~\eqref{eq:Fa} and write $\Phi_s$ for its restriction to $P$. The length factor there is $\lambda_s(p)=\sqrt{1-s^2}/(1-s\,p\cdot q_0)$. Next apply $F_{T_0ce}$ and the rotation generated by $T_0(B\otimes e-e\otimes B)$, $B\in e^\perp$. In the coordinates $(p,w)$ write $(y,v')$ for the image. For $(s,c,B)$ in a fixed small ball and $|w|\le CT$, Taylor expansion gives
\[
 \begin{aligned}
 y&=\Phi_s(p)+O(T^2),\\
 v'&=\lambda_s(p)w-T_0(c+B\cdot \Phi_s(p))+O(T^2).
 \end{aligned}
\]
The errors have derivatives $O(T^2)$ in $p$ and $O(T)$ in $w$. Indeed $F_{sq_0}$ preserves $P$ and scales its normal by $\lambda_s$, while the two infinitesimal fields are normal along $P$. On either filled graph the projection differs from $\Phi_s$ by $O(T)$ in Lipschitz norm. It is uniformly bi-Lipschitz and onto $P$ by invariance of domain. The graphs remain ordered. Along the inverse image $(p(v'),w(v'))$ of a vertical segment between the image heights, $|dp/dv'|\le CT$ and $dw/dv'\ge c_0>0$. Hence $w(v')-w_\pm(p(v'))$ are strictly increasing and their zeros have the required order.

Write $w'_\pm$ for the transformed filled heights, with average $\mu'$
and half-difference $d'$. Since
$\lambda_s(p)(p\cdot q_0)=(\Phi_s(p)\cdot q_0+s)/\sqrt{1-s^2}$,
we have uniformly on the parameter ball, for some $\sigma>0$,
\[
 \left\|\frac{\mu'}{T_0}+c+B\cdot y\right\|_2+
 \left\|\frac{d'}{T_0}-
       \frac{|y\cdot q_0+s|}{2\sqrt{1-s^2}}\right\|_2
 \le CT^\sigma .
\]
The changes of variables preserve the $L^2$ error up to a bounded factor. The limiting profiles are uniformly Lipschitz, so replacing $\Phi_s(p)$ by $y$ costs $O(T^2)$. The height expansion contributes $O(T)$ after division by $T_0$.

\topic{The moment equations.}
Let $q$ vary near $q_0$ in geodesic coordinates
$\beta=(\beta_1,\beta_2)$ based on an orthonormal pair $b_1,b_2$ in
$T_{q_0}P$. Parallel transport these vectors along the radial geodesics
to obtain $b_i(q)$. The moment map from a neighborhood of $0$ in $\R\times e^\perp\times\R\times\R^2$ to $(\R\times e^\perp)\times\R^3$ has components
\[
 \int_P\frac{\mu'}{T_0}(1,y)\dP,\qquad
 \int_P\frac{d'}{T_0}\operatorname{sign}(y\cdot q)
       (1,y\cdot b_1(q),y\cdot b_2(q))\dP .
\]
These integrals depend continuously on $(c,B,s,\beta)$ because the projections and their inverses vary uniformly and every equator has zero area. Replacing the normalized heights by their limiting expressions changes the map by $O(T^\sigma)$.
The limiting map vanishes at zero. Its derivative is block diagonal,
with first block the negative Gram matrix of $(1,y)$ and second block
\[
             \diag(2\pi,-2\pi/3,-2\pi/3).
\]
Indeed the moving sign differs from the original one only in a strip
of width $O(|\beta|)$, where the limiting gap is $O(|\beta|+|s|)$.
The linearization of $|y\cdot q_0+s|$ also has an $L^1$ remainder
$O(s^2)$. Differentiating the axes gives
$\partial_{\beta_j}b_i(q_0)=-\delta_{ij}q_0$, so the two diagonal
entries come from $-\tfrac12\int_P(y\cdot q_0)^2\dP$.
The scalar entry is $\tfrac12\operatorname{Area}(P)=2\pi$.
The derivative at zero is invertible. On the sphere of radius $C_1T^\sigma$, for $C_1$ sufficiently large and $T$ small, the linear part dominates both the Taylor remainder and the $O(T^\sigma)$ perturbation. The straight-line homotopy to the derivative has no zero on this sphere. Brouwer degree therefore gives a zero of the moment map in the enclosed ball.

\topic{Estimates in the chosen frame.}
Transform the common central values and take their projections as new centers. Multiply each $\tau_i$ by the local length factor at the original center to obtain $\tau_i'$. Since the maps tend to the identity in $C^2$, the rescaled collars still converge on compact sets and $\tau_i'/\tau_i=1+o(1)$ uniformly. The two graph projections tend to the identity in Lipschitz norm. Thus separation in units of the radii persists, and the images of both disks of radius $5\tau_i/2$ lie inside the disk of radius $3\tau_i'$ about the new center. The new cut curves lie on the smooth collar by \eqref{D-eq:neck}. Retain the transported extensions inside those cuts. They realize the seven moments exactly and satisfy the same Lipschitz and oscillation bounds. The slope bound off the disks of radii $K\tau_i'$ follows from the original bound and the convergence of the transformations.
Put $T'=\sum_i\tau_i'$, so $T'/T\to1$. We have
\[
 \|\smash{w'_\pm}\|_\infty\le CT',\qquad
 \mu'/T'\longrightarrow0,\qquad
 d'/T'-|y\cdot q|/2\longrightarrow0\quad\text{in }H^1(P).
\]
In the original coordinates the Taylor remainders divided by $T_0$ are $O(T)$ in $H^1$ by the derivative bounds and $\|\nabla w_\pm\|_2=O(T)$. Composition with the inverse projections is uniformly bounded on $H^1$. By density of smooth functions these operators converge strongly to the identity. The original profiles $|p\cdot q_0|$ range over a compact subset of $H^1(P)$, and $|q-q_0|\to0$.

The graph normal formula and the core area bound give
$\|N\cdot q_0\|_{L^2(M)}\le CT$. The normal derivative of the
logarithm of the first length factor is
$s(N\cdot q_0)/(1-sf\cdot q_0)$. For the second transformation it
is bounded by $CT_0|c|$. The rotation is an isometry. The
conformal change formula for mean curvature gives
\[
 \|H'\|_2\le C\big(\|H\|_2+T|s|+T_0|c|\big)
          =O((T')^{1+\kappa})
\]
for some $\kappa>0$. Conformal invariance gives
\[
 8\pi-\operatorname{Area}(M')=8\pi-\beta_g+\|H'\|_2^2=o((T')^2),
 \qquad \frac{\|H'\|_2}{T'}=o\big((1+\log(1/T'))^{-1}\big).
\]
This proves \eqref{P-eq:fit} and \eqref{P-eq:additional}. The centers approach the new equator uniformly. Concentration of the counting probabilities at one longitude would imply concentration at one point of $P$, contrary to the preceding count estimate since the coordinate changes tend uniformly to the identity.
\end{proof}

\subsection{Signed separation of the sheets}\label{P-sec:pressure}
Choose the frames $(b_1,b_2,q,e)$ of Proposition~\ref{prop:seven} with the same orientation and identify them by rotations of $\R^4$. This fixes the sphere $P$ and the equator $\Gamma$ throughout the sequence. In these coordinates half the separation is asymptotic to $T|z|/2$. To compare it with a first spherical harmonic we change its sign at a minimum on each meridian. The minimizing latitude may vary with longitude.
\begin{definition}
Let $k$ be the coefficient of the $L^2(P)$ projection of $d$ onto $\R|z|$, namely
$k=\int_P d\,|z|\dP/\int_P z^2\dP$, so $k/T\to1/2$.
On each longitude take $c(\theta)$ to be the smallest minimizer of $d(\theta,z)$ over $|z|\le1/4$. Set
\begin{align}
 d_*&=d(\theta,c(\theta)),\quad \sigma=\operatorname{sign}(z-c(\theta)),\quad
 \varrho=\sigma d-kz,\quad Z=\sigma\nabla d-k\nabla z,\notag\\
 \mathcal E_*&=\mu^2+|\nabla\mu|^2+\varrho^2+|Z|^2,\qquad
 R=\int_P\mathcal E_*\dP,\qquad I=\int_\Gamma d_*\dd\theta,\notag\\
 \chi&=8\pi-\operatorname{Area}(M)+R+TI,\qquad a=\chi/T^2 .\label{P-eq:chi}
\end{align}
\end{definition}
The function $c\colon\Gamma\to[-1/4,1/4]$ is Borel measurable. Indeed, for $t\in[-1/4,1/4]$, $c(\theta)\le t$ if and only if the minimum on $[-1/4,t]$ equals that on the whole interval. Both minima depend continuously on $\theta$.
The field $Z$ agrees with the classical gradient of $\varrho$ where the sign is locally constant and $d$ is smooth. We do not assume $\varrho\in H^1(P)$ or differentiate $\sigma$. Along each meridian we use the two traces of $\varrho$ at $z=c(\theta)$.

\topic{Interior estimates.}
Write $h$ for the scalar mean curvature with respect to the upward normal. Let $B_{2s}\subset P$ be a geodesic disk disjoint from the closed filling disks, with $0<s\le s_0$ and $\sup_{B_{2s}}|\nabla w|\to0$ along the sequence. We claim
\begin{equation}\label{P-eq:interior}
 s\|h\|_{\infty;B_s}\le C\|H\|_2,\qquad
 \|v\|_{\infty;B_s}+\|\nabla v\|_{\infty;B_s}
 \le C\big(s^{-1}\|v\|_{H^1(B_{2s})}+\|H\|_2\big)
\end{equation}
for $v=w-w^0$, where $w^0$ is either zero or the height $\pm kz$ of a great sphere. Here and below interior estimates allow fixed changes of the disk radii with a fixed relative margin. We first bound $s\|\mathrm{II}\|_{L^\infty(B_{3s/2})}$. Suppose this quantity is unbounded. Choose $p_*$ maximizing $|\mathrm{II}(p)|\dist_P(p,\partial B_{7s/4})$ on $\overline B_{7s/4}$. With $\lambda=|\mathrm{II}(p_*)|$ and $r=\dist_P(p_*,\partial B_{7s/4})$, we have $\lambda r\to\infty$ along a subsequence and $|\mathrm{II}|\le2\lambda$ on $B_{r/2}(p_*)$.

In the product coordinates $(p,w)$ use the rescaled variables
\[
 x=\lambda\exp_{p_*}^{-1}p,\qquad t=\lambda\big(w-w(p_*)\big).
\]
Since $w(p_*)=O(T)$, the metric $\lambda^2g_{S^3}$ in these variables converges smoothly on compact sets to the Euclidean metric. The slice through the center is $t=0$. On each fixed disk the rescaled graph converges to this plane in $C^1$ by the slope bound and its value at the origin. The norm of the second fundamental form of the rescaled graph is bounded by two and equals one at the origin.
The curvature bound makes the induced metric uniformly elliptic and Lipschitz and bounds the potential in the scalar Willmore equation. Since $\|H\|_2^2\to0$, interior $W^{2,2}$ estimates imply that the rescaled mean curvature tends to zero in $C^{0,\alpha}$ for every $0<\alpha<1$. Schauder estimates for the graph equation then imply interior $C^2$ convergence to a plane, a contradiction. Applying the scalar estimate at scale $s$ proves the first inequality.

For the second inequality subtract the equations for $w$ and $w^0$ in nondivergence form. Rescale the disk to unit size, leaving the heights unchanged. The principal coefficients are uniformly elliptic and Lipschitz by the curvature bound. The first order coefficients are bounded and the zeroth order coefficient is $O(s)$ because the original Hessians are $O(s^{-1})$. The rescaled source is $O(s\|H\|_2)$ on an interior disk by the first estimate. Subtract the disk mean $\bar v$, which adds at most $Cs|\bar v|$ to the source. Interior $W^{2,p}$ estimates with $p>2$, Sobolev embedding and Poincar\'e's inequality give
\[
 \|v-\bar v\|_{\infty;B_s}+s\|\nabla v\|_{\infty;B_s}
 \le C\big(\|\nabla v\|_{2;B_{2s}}+s|\bar v|+s\|H\|_2\big).
\]
Use $|\bar v|\le Cs^{-1}\|v\|_{2;B_{2s}}$ to obtain \eqref{P-eq:interior}.

On compact subsets of each open hemisphere the cuts are absent and the slopes tend to zero. Apply \eqref{P-eq:interior} with $w^0=\pm kz$ in the order appropriate to each hemisphere. By \eqref{P-eq:fit} and \eqref{P-eq:additional}, $d/T\to|z|/2$ uniformly there. Comparing $\epsilon\le|z|\le1/4$ with $z=\epsilon/2$ gives $\|c\|_\infty\to0$. The two sign functions differ only in a band of vanishing width. By the strong $H^1$ convergence in \eqref{P-eq:fit} the integral there of $|\nabla d|^2+d^2$ is $o(T^2)$, so $R=o(T^2)$. The trace estimate gives $I\le\int_\Gamma d(\theta,0)\dd\theta=o(T)$, whence $a\to0$.
We also have $S=o(R)$. To see this, integrate $|\nabla d|^2$ on the disjoint projected annuli $3\tau_i<r<K\tau_i$. The integral divided by $\tau_i^2$ tends to $2\pi\int_3^K t/(t^2-1)\dd t$ uniformly for fixed $K$. Since $|Z|^2\ge|\nabla d|^2/2-k^2$, the reference slopes contribute $O_K(T^2 S)$ on these annuli. Let $K$ increase after taking the surface limit. In particular $\chi>0$ eventually.

\subsubsection{Identities on the graphs}\label{P-sec:graph}
We compute the first variations on $P$, including the contributions from the disks across which the graphs are extended. We use the notation $\Omega,C_i,M_i,\slope,\mathcal P$ of Section~\ref{D-sec:graphs} and extend $H_\pm$ by zero across the disks. For $\mathcal A(w)=\int_P\slope(w,\nabla w)\dP$ and $\phi\in C^\infty(P)$, \eqref{D-eq:verticalgraph} gives
\begin{equation}\label{P-eq:graph}
 \mathcal A'(w_\pm)[\phi]
 =-2\int_P H_\pm b_{w_\pm}^{-4}\phi\dP
 \mp\int \phi\dd\lambda_\pm
 +\int_{P\setminus\Omega}(\slope_w\phi+\slope_\xi\cdot\nabla\phi)\dP .
\end{equation}
Write $\lambda_{\pm,i}=\lambda_\pm\lfloor C_i$. The two fluxes satisfy
\begin{equation}\label{P-eq:imbalance}
 |\lambda_{+,i}(C_i)-\lambda_{-,i}(C_i)|\le C(\tau_i^2+\tau_i\|H\|_{L^2(M_i)}),
 \qquad \sum_i\|H\|_{L^2(M_i)}^2\le\|H\|_2^2 .
\end{equation}
Indeed the outward flux on the core is $b_{w_+}\dd\lambda_{+,i}$ on the upper cut and $-b_{w_-}\dd\lambda_{-,i}$ on the lower cut. By the oscillation and mass estimates, replacing both $b_{w_\pm}$ by their common central value $\cosh\ell_i$ changes the flux by $O(\tau_i^2)$. The integral of $\Delta_M u=-2u+2H(N\cdot e)$ on $M_i$ is bounded by $C(\tau_i^2+\tau_i\|H\|_{L^2(M_i)})$. The cores are disjoint.

For a fixed smooth tangent field $Y$ on $P$ the horizontal lift $(1-(f\cdot e)^2)^{1/2}Y(p)$ gives
\begin{equation}\label{P-eq:horizontal}
 \sum_\pm\left[\int_P\mathcal P(w_\pm):\nabla Y\dP
             -2\int_P H_\pm b_{w_\pm}^{-4}Y(w_\pm)\dP\right]=o(\chi).
\end{equation}
The first variation on the closed surface is exact. Replacing the cores by the filling disks introduces an error of at most $C\|Y\|_{C^1}(S+\sqrt S\,\|H\|_2)$. This is $o(\chi)$ since $S=o(R)$ and $\|H\|_2^2\le8\pi-\operatorname{Area}(M)\le\chi$. For varying fields we retain the dependence on their derivatives.
Let $X_\pm=(w_\pm,\nabla w_\pm)$ and $X_\pm^0=\pm\sigma(kz,k\nabla z)$. Then $\sum_\pm |X_\pm-X_\pm^0|^2=2\mathcal E_*$ almost everywhere. For a smooth graph density $F$ with uniformly bounded derivatives on the range considered, keep the constant and linear terms at $X_\pm^0$. In the quadratic term we may replace the Hessian by $D^2F(0)$ with an $L^1$ error of $o(\chi)$. Outside the disks $B_{K\tau_i}(p_i)$ continuity of the Hessian gives an arbitrarily small multiple of $R$ for large $K$ and then large $j$. Inside the disks the slopes are bounded, so the error is $O_K(S)=o_K(\chi)$. Splitting the integral in the same way, we obtain
\[
 \big\|DF(X_\pm)-DF(X_\pm^0)-D^2F(0)(X_\pm-X_\pm^0)\big\|_2
 =o(\sqrt\chi).
\]
For $F=\slope$ this controls the error in linearizing the left hand side of \eqref{P-eq:graph} in $(H^1(P))^*$.

\subsection{The angular defect measure and the pressure}\label{P-sec:moveglobal}

Two first variations determine the angular part of the Dirichlet energy concentrated on the equator. We identify its density and the associated longitude flux.

\subsubsection{Weak limits and transmission across the equator}
On each sheet the limits from the northern and southern hemispheres have the same trace.

\begin{definition}
For the sign $\sigma$ selected on each meridian put
\[
 u_\pm=\mu\pm \varrho,\qquad G_\pm=\nabla\mu\pm Z,\qquad
 \widehat H_\pm=\frac{H_++H_-}{2}\ \pm\ \sigma\frac{H_+-H_-}{2}.
\]
\end{definition}
At almost every point the triples $(\pm kz+u_\pm,\ \pm k\nabla z+G_\pm,\ \widehat H_\pm)$ are the two original triples in some order. The bounds $0\le 8\pi-\beta_g\le\chi$, $\|H\|_2^2\le\chi$, $\slope\ge 1-O(T^2)$ and $R\le\chi$ give a common subsequence on which
\[
 \frac{(8\pi-\beta_g,\|H\|_2^2)}{\chi}\to(d_0,e_0),
\]
and
\[
 \frac{(u_\pm,G_\pm,\widehat H_\pm)}{\sqrt\chi}
 \rightharpoonup (U_\pm,\mathcal G_\pm,v_\pm)\quad\text{in }L^2(P)\times L^2(TP)\times L^2(P).
\]
All three spaces carry the round metric. On compact subsets of $P\setminus\Gamma$ the sign is eventually fixed on each hemisphere. Local $H^1$ compactness identifies $\mathcal G_\pm=\nabla U_\pm$ there and gives strong local $L^2$ convergence. To extend this identification across $\Gamma$, apply the one-dimensional Sobolev inequality in $z$ on $(-3/4,c(\theta))$ and $(c(\theta),3/4)$. Both intervals have length at least $1/2$.
\begin{equation}\label{P-eq:globalvert}
 \int_\Gamma\sup_{|z|<3/4}|\varrho(\theta,z)|^2\dd\theta\le C R,\qquad
 k^2\int_\Gamma c^2\dd\theta\le C R .
\end{equation}
The two one-sided values are $d_*-kc$ and $-d_*-kc$. Equation~\eqref{P-eq:globalvert} bounds the normalized $L^2$ mass on $|z|<s$ by $Cs$, so the local strong convergence is global. Integration by parts in $z$ on the two intervals produces a jump of size $2d_*/\sqrt\chi$. Its integral is at most $2\sqrt\chi/T=o(1)$. The limiting vertical derivative is therefore in $L^2$ across the equator. The two traces agree, and gluing the hemisphere restrictions yields $U_\pm\in H^1(P)$. Ordinary $H^1$ compactness applies to the common height.

Write $U=(U_++U_-)/2$ and $V=(U_+-U_-)/2$. Both are $L^2(P)$-orthogonal to $1,p\cdot b_1,p\cdot b_2,z$. For $V$ this follows from the definition of $k$, \eqref{P-eq:additional} and
\[
 \int_P|\sigma-\operatorname{sign}z|\,d\dP
 \le C\left(k\int_\Gamma c^2\dd\theta+
          \|c\|_{L^2(\Gamma)}\sqrt R\right)
 =O(\chi/T)=o(\sqrt\chi).
\]
On any unit two-sphere $P$ let $\pi_1$ be the $L^2$ projection onto the first spherical harmonics. For $v\in H^1(P)$ of mean zero, the eigenvalues $2$ and $6$ of $-\Delta_P$ give
\begin{equation}\label{eq:sphere-gap}
 Q(v):=\int_P(|\nabla v|^2-2v^2)\dP
 \ge \tfrac47\|v-\pi_1 v\|_{H^1(P)}^2 .
\end{equation}
Indeed $(\lambda-2)/(1+\lambda)\ge4/7$ for every $\lambda\ge6$. Thus $Q$ controls the squared $H^1$ norm of each $U_\pm$.

The limiting equations are
\begin{equation}\label{P-eq:globaltrans}
 (\Delta_P+2)U_\pm=2v_\pm\quad\text{on }P,\qquad
 U_\pm\in H^2(P).
\end{equation}
On each open hemisphere, away from the cuts, subtract from~\eqref{P-eq:graph} the equation for the corresponding great sphere $\pm kz$, interchanging the signs where necessary. By the Taylor estimates in Section~\ref{P-sec:graph}, the right hand sides of the normalized equations are bounded in $L^2$ up to errors tending to zero in $H^{-1}$. Subtract the limiting equation and test with the difference of the heights times the square of a cutoff. Strong $L^2$ convergence of the heights then implies strong local $H^1$ convergence. For the equation of $U$, add the two equations in~\eqref{P-eq:graph} on the whole sphere. The reference heights cancel pointwise. Subtracting the value of the test function at each center and using~\eqref{P-eq:imbalance}, we bound the error from the cuts and disks by $O(S+\sqrt S\,\|H\|_2)$ for each smooth test function.

To determine the equation of $V$ across $\Gamma$, test \eqref{P-eq:horizontal} with $Y\in C^\infty(TP)$ and divide by a factor of order $k\sqrt\chi$. Put
\[
 \mathcal S(v)=dv\otimes dv-\tfrac12|\nabla v|^2g_P+v^2g_P.
\]
The quadratic part of $\mathcal P$ is $-\mathcal S$. Subtract the two reference stresses, whose integrals against $\nabla Y$ vanish since the reference graphs are great spheres. The Taylor remainder is $O_Y(\chi)=o(k\sqrt\chi)$, and the stress derivative at $kz$ divided by $k$ tends smoothly to $-\mathcal S'(z)$. The curvature terms involving $G_\pm$ contribute $O_Y(\chi)$ as well. Dividing by $2k\sqrt\chi$ gives
\[
 -\int_P\mathcal S'(z)[V]:\nabla Y\dP
 =\int_P(v_+-v_-)\,Y(z)\dP .
\]
By polarizing $\Div\mathcal S(v)=(\Delta_P+2)v\,dv$ against $z$ this says
$((\Delta_P+2)V-v_++v_-)\,dz=0$ distributionally. The polarization holds by smooth approximation since one factor is smooth. Since $dz$ does not vanish near $\Gamma$, we obtain $(\Delta_P+2)V=v_+-v_-$ there in the sense of distributions. Equation~\eqref{P-eq:globaltrans} follows by elliptic regularity.

\subsubsection{Two variations with negligible cut terms}
We choose two pairs of variations for which integration by parts requires only the one-sided values of the heights on each meridian.
For $Y\in C^\infty(TP)$ and $\eta\in C^\infty(P)$ define
\[
 \mathcal V(w)=\int_P\mathcal P(w):\nabla Y\dP+\mathcal A'(w)[\eta w].
\]
The pairs below satisfy $Y(z)-\eta z=\lambda z$ for a constant $\lambda$.
\begin{align*}
 &Y=z\nabla z,\qquad \eta=\psi-\tfrac12,\qquad \lambda=\tfrac12,\\
 &Y=\beta(z)\big(\phi(\theta)\partial_\theta-z\psi\phi'(\theta)\partial_z\big),
 \qquad \eta=-\beta(z)\psi\phi'(\theta),\qquad \lambda=0 .
\end{align*}
Here $\phi$ is arbitrary and smooth on the circle and $\beta$ is a smooth cutoff supported in $|z|<1/2$, equal to one near zero. Also use
$\mathcal J(w)=\mathcal A'(w)[w]-2(\mathcal A(w)-4\pi)$.
Both $\mathcal V$ and $\mathcal J$ vanish along with their first variations at $kz$. In fact for smooth graphs integration of $\Div(\slope\, Y)$ gives
$\mathcal V(w)=\mathcal A'(w)[\eta w-Y(w)]$, and $- \lambda kz$ and $kz$ belong to the kernel of the area Hessian there by differentiation along the family of great spheres.

For either functional let $C_k,B_k$ be the derivatives of its first-order density with respect to the height and gradient at $kz$. Then $C_k=\Div B_k$ by stationarity. Invariance under $(w,\nabla w)\mapsto(-w,-\nabla w)$ gives the summed linear term
\[
 2\int_P(C_k \varrho+B_k\cdot Z)\dP .
\]
We check that $B_k^\theta=0$ on a fixed strip about zero. This follows by symmetry for $\mathcal J$ and the first pair. For the second pair, at the vertical reference the coefficient of $\partial_\theta \varrho$ is
\[
 \frac{k}{b_{kz}^3 B_{kz}\psi}
 \left(-\partial_\theta Y^z-\psi^2\partial_z Y^\theta+z\partial_\theta \eta\right)=0 .
\]
Here the two connection terms cancel in the symmetric off-diagonal derivative, as follows also by taking the Lie derivative of the diagonal metric $\psi^{-1}dz^2+\psi\dd\theta^2$. The cancellation uses $\partial_zY^\theta=0$ and $Y^z=z(\eta+\lambda)$ on the strip.

For all three functionals we have $B_k^z=O(k|z|+k^3)$ near zero. Indeed $\mathcal J$ has no quadratic term. The quadratic part of $\mathcal V$, evaluated on a height $v$ and a tangent vector $G$, is the integral of
\begin{equation}\label{P-eq:quadraticV}
 \mathcal B(v,G)=
 \big[(\tfrac12|G|^2-v^2)g_P-G\otimes G\big]:\nabla Y
 +\eta(|G|^2-2v^2)+v\,G\cdot\nabla \eta .
\end{equation}
At zero latitude the coefficient of $G_z^2$ is $\eta+(\partial_\theta Y^\theta-\partial_zY^z)/2=0$ in both pairs. This proves the bound by smoothness and parity. In the strip we integrate the linear term by parts along each meridian, splitting the integral at $z=c(\theta)$. The boundary terms at the edges of the strip cancel those from integration by parts on the caps. The jump at $z=c(\theta)$ contributes
$-4\int_\Gamma B_k^z(\theta,c(\theta))d_*\dd\theta$, of size
$O((k\|c\|_\infty+k^3)I)=o(\chi)$, since $TI\le\chi$, $k\asymp T$ and $\|c\|_\infty\to0$.
The Taylor estimates therefore give
\begin{equation}\label{P-eq:movereduction}
 \sum_\pm\mathcal J(w_\pm)=o(\chi),\qquad
 \sum_\pm\mathcal V(w_\pm)=\sum_\pm\int_P\mathcal B(u_\pm,G_\pm)\dP+o(\chi).
\end{equation}
The total extended area is $\operatorname{Area}(M)+O(S)$. In the paired graph equations tested by $w_\pm$ or $\eta w_\pm$ all cut terms contribute $O(S+\sqrt S\,\|H\|_2)$ since the two values on each pair of circles differ from the same center value by $O(\tau_i)$. The disk integrals contribute $O(S)$. We conclude
\begin{align}
 \sum_\pm\int_P H_\pm b_{w_\pm}^{-4}w_\pm\dP&=8\pi-\operatorname{Area}(M)+o(\chi),\label{P-eq:moveheight}\\
 \sum_\pm\int_P\mathcal B(u_\pm,G_\pm)\dP
 &=2\lambda(8\pi-\operatorname{Area}(M))\notag\\
 &\quad
 +2\sum_\pm\int_P\widehat H_\pm
   \big(Y\cdot G_\pm-(\eta+\lambda)u_\pm\big)\dP+o(\chi).
 \label{P-eq:movevirial}
\end{align}
Indeed combine \eqref{P-eq:horizontal} with the vertical variation. After \eqref{P-eq:moveheight} removes the term involving $\lambda w_\pm$, the remaining expression vanishes on each reference graph since $Y(\pm kz)-(\eta+\lambda)(\pm kz)=0$. Its $L^2$ norm is $O(\sqrt\chi)$, so the factors $b_{w_\pm}^{-4}$ there can be replaced by one.

\subsubsection{The angular defect}
The defects of the quadratic terms are supported on the equator.

\begin{definition}
Let $e_\theta=\psi^{-1/2}\partial_\theta$ away from the poles and $G_{\pm,\theta}=G_\pm\cdot\partial_\theta$. After passage to a subsequence define the angular defect measure $\zeta$ and the mixed defect measure $m_\theta$ by
\begin{align*}
 \zeta&=\lim_{j\to\infty}
 \left[\frac1\chi\sum_\pm(G_\pm\cdot e_\theta)^2
             -\sum_\pm(e_\theta U_\pm)^2\right]\dP,\\
 m_\theta&=\lim_{j\to\infty}
 \left[\frac1\chi\sum_\pm\widehat H_\pm G_{\pm,\theta}
               -\sum_\pm v_\pm\partial_\theta U_\pm\right]\dP .
\end{align*}
Both limits are taken in $\mathcal M(P)=C(P)^*$.
\end{definition}

The densities on the right are bounded in $L^1(P)$ by Cauchy--Schwarz. The local strong $L^2$ convergence of the gradients away from $\Gamma$ implies that both defects are supported on $\Gamma$, including when testing near a pole. Weak lower semicontinuity against nonnegative continuous functions yields $\zeta\ge0$. We take weak-* limits of the remaining products on the same subsequence.

Subtract the regular terms in \eqref{P-eq:movevirial} after division by $\chi$. By \eqref{P-eq:globaltrans} and integration by parts,
\[
 \int_P\mathcal B(U_\pm,\nabla U_\pm)\dP
 =2\int_P v_\pm(Y(U_\pm)-\eta U_\pm)\dP,\qquad
 2\int_P v_\pm U_\pm\dP=-Q(U_\pm).
\]
At $\Gamma$ both tests have zero mixed coefficient in \eqref{P-eq:quadraticV}, as $\partial_\theta Y^z=\partial_zY^\theta=0$ there. The vertical coefficient also vanishes. The angular coefficients are $1$ and $-2\phi'$ respectively. The mixed defect on the right occurs only in the second identity, with coefficient $\phi$. For the angular equation we use $\langle\zeta^\prime,\phi\rangle=-\int\phi^\prime\,d\zeta$. The two equations are
\begin{equation}\label{P-eq:movemass}
 \zeta(\Gamma)=d_0+e_0+\tfrac12\sum_\pm Q(U_\pm),\qquad
 -\int_\Gamma\phi'\dd\zeta=\int_\Gamma\phi\dd m_\theta .
\end{equation}
For each real linear combination of the normalized angular derivatives and curvatures, the defect of its squared norm is a nonnegative measure by weak lower semicontinuity. Thus the corresponding $2\times2$ defect matrix is positive semidefinite. Along $\Gamma$, $\partial_\theta$ has unit length. The curvature defect has mass at most $e_0-\sum_\pm\|v_\pm\|_2^2$ since $\slope\ge1-o(1)$. Taking densities against the trace measure gives
$m_\theta=r\zeta$ with $\int r^2\dd\zeta\le e_0-\sum_\pm\|v_\pm\|_2^2$.
Convolve $\zeta$ with a smooth strictly positive approximate identity on $\Gamma$. For each smoothed density $\rho_\epsilon$, Cauchy--Schwarz and $\zeta'=r\zeta$ give
$\int_\Gamma|\rho_\epsilon'|^2/\rho_\epsilon\dd\theta\le\int_\Gamma r^2\dd\zeta$ for $\zeta\ne0$. Indeed the numerator is the square of the convolution of $r\zeta$, while the denominator is the convolution of $\zeta$ with the same positive kernel.
The square roots are bounded in $H^1(\Gamma)$ and hence relatively compact in $C^0(\Gamma)$. Weak lower semicontinuity gives, also in the case $\zeta=0$,
\begin{equation}\label{P-eq:movefisher}
 \zeta=\rho\dd\theta,\qquad \sqrt\rho\in H^1(\Gamma),\qquad
 4\int_\Gamma|(\sqrt\rho)'|^2\dd\theta
 \le e_0-\sum_\pm\|v_\pm\|_2^2\le\int_\Gamma\rho\dd\theta .
\end{equation}
If $\rho$ has two distinct zeros, each of the two arcs joining them has length strictly less than $2\pi$. The first Dirichlet eigenvalue on either arc is then strictly greater than $1/4$. Applying the Dirichlet inequality to $\sqrt\rho$ forces $\rho\equiv0$. In that event \eqref{P-eq:movemass} and coercivity give
\begin{equation}\label{P-eq:movezero}
 d_0=e_0=0,\qquad U_\pm=v_\pm=0,\qquad
 \sum_\pm\int_P(e_\theta w_\pm)^2\dP=o(\chi).
\end{equation}
Equation~\eqref{P-eq:movezero} concerns the angular derivative. The vertical derivative is estimated below.

\subsubsection{Uniform convergence of the angular flux}
We prove uniform convergence in the longitude variable to control the flux on shrinking intervals.
Let $K$ be the Killing field on $S^3$ generating rotations in the plane spanned by $b_1,b_2$, with $\partial_\theta$ as its restriction to $P$. The map $\theta\colon S^3\setminus\{K=0\}\to\Gamma$ is the longitude. The axis has zero area on $M_j$, since near it the surface is graphical. Define $e_\theta=K/|K|$ off the axis and $N_\theta=N\cdot e_\theta$.

\begin{definition}
The normalized pressure is the signed measure on $\Gamma$ given by
\[
 P_j\dd\theta=\frac{4\dd\theta-\theta_\#\big((1-N_\theta^2)\dd A\big)}{\chi}.
\]
\end{definition}
Let $\phi\in C^\infty(\Gamma)$. First variation with $(\phi\circ\theta)K$ gives, in $\mathcal D'(\Gamma)$,
\begin{equation}\label{P-eq:moveflux}
 P_j'=-\frac2\chi\,\theta_\#\big(H\,N\cdot K\dd A\big).
\end{equation}
Indeed $\Div_M((\phi\circ\theta)K)=\phi'(1-N_\theta^2)$, and the flux enters $P_j$ with a minus sign. Cut the field off at distance $r$ from the axis, restoring it outside the $2r$ neighborhood. On the transition region $|K|=O(r)$ and the cutoff gradient is $O(r^{-1})$. The resulting error tends to zero on each fixed surface. The pressure therefore has a $BV$ density. We use the representative given by the mean of its one-sided limits.

On each exterior graph the identities are
\[
 N_\theta^2\dd A=\frac{(e_\theta w)^2}{B_w b_w^3}\dP,\qquad
 H\,N\cdot K\dd A=-h\,b_w^{-4}\partial_\theta w\dP .
\]
The cores contribute $O(S)$ to the first integral and $O(\sqrt S\,\|H\|_2)$ to the second. The factors on the right can be replaced by one with errors $o(\chi)$ by separating the disks $B_{K\tau_i}(p_i)$ from their exterior as in Section~\ref{P-sec:graph}, since the angular derivatives contribute $O(\sqrt\chi)$ in $L^2$. The fillings also contribute $O(S)$ for the squared derivatives. To pass to the longitude pushforwards, first cut off near the poles. For $E_\epsilon=B_\epsilon(q)\cup B_\epsilon(-q)$, strong local gradient convergence off $\Gamma$ gives
\[
 \limsup_{j\to\infty}\frac1\chi\sum_\pm\int_{E_\epsilon}(e_\theta w_\pm)^2\dP
 \le \sum_\pm\int_{E_\epsilon}|\nabla U_\pm|^2\dP\longrightarrow0
 \qquad(\epsilon\downarrow0).
\]
Indeed the reference heights have zero angular derivative. The normalized mixed terms on the caps also tend to zero in this order of limits by Cauchy--Schwarz and $\|H\|_2^2\le\chi$. Away from the poles the longitude is continuous. It follows that
\begin{align*}
 \int_\Gamma P_j\dd\theta&\longrightarrow
 d_0+e_0+\int_\Gamma\rho\dd\theta+\sum_\pm\int_P(e_\theta U_\pm)^2\dP,\\
 P_j'&\rightharpoonup
 2\rho'+2\theta_\#\Big(\sum_\pm v_\pm\partial_\theta U_\pm\dP\Big).
\end{align*}
The derivative convergence is weak-* in $\mathcal M(\Gamma)$. The weak limit of $\theta_\#(N_\theta^2\dd A)/\chi$ is $\rho\dd\theta+\theta_\#(\sum_\pm(e_\theta U_\pm)^2\dP)$. Both terms are absolutely continuous with respect to arclength. For any arc $J$, \eqref{P-eq:moveflux} bounds the variation of $P_j$ on $J$ by
$2\|H\|_2/\sqrt\chi\big(\theta_\#(N_\theta^2\dd A)(J)/\chi\big)^{1/2}$.
Suppose arcs of vanishing length carried mass at least $\epsilon>0$. Pass to a subsequence whose midpoints converge to $p$. Every closed neighborhood of $p$ would then have limiting mass at least $\epsilon$, contradicting the absence of atoms. The oscillation of $P_j$ therefore tends to zero on every such sequence of arcs. Using the bound on the mean and approximating by local averages, we obtain a subsequence converging uniformly to a continuous function.

Define the regular contribution by
\[
 p_{\rm reg}(\theta)=\sum_\pm\int_{-1}^{1}
 \left((e_\theta U_\pm)^2-\tfrac12|\nabla U_\pm|^2+U_\pm^2\right)\dd z .
\]
Its derivative is $2\theta_\#(\sum_\pm v_\pm\partial_\theta U_\pm\dP)$ by \eqref{P-eq:globaltrans} and the divergence of $\mathcal S$, tested against $\phi\partial_\theta$. The same axis cutoff works by integrability of the stress. The projected source has an $L^1(\Gamma)$ density by Fubini, so $p_{\rm reg}\in W^{1,1}(\Gamma)$ has a continuous representative. Comparing the means using \eqref{P-eq:movemass} determines the additive constant, hence
\begin{equation}\label{P-eq:pressurelimit}
 \boxed{\displaystyle\|P_j-2\rho-p_{\rm reg}\|_{L^\infty(\Gamma)}\longrightarrow0 .}
\end{equation}
\subsection{A scale for the local Dirichlet integral}\label{P-sec:strip}
To evaluate the pressure at a neck, we study the local height profile at its longitude. On every compact $K\subset P\setminus\Gamma$,
\[
 u_\pm/\sqrt\chi\longrightarrow U_\pm\qquad\text{in }C^1(K).
\]
Indeed the proof of \eqref{P-eq:interior} gives uniform local $W^{2,p}$ bounds for the normalized errors for every finite $p>2$, since $\|H\|_2^2\le\chi$. Compact embedding and the previously identified $L^2$ limit give the assertion. This argument uses regular coordinates near the poles.

\subsubsection{Selection of the scale}
We choose the scale by maximizing the Dirichlet integral over arcs of a given radius.

\begin{definition}
For a Borel set $I\subset\Gamma$ let $P_I=\{p\in P\setminus\{q,-q\}:\theta(p)\in I\}$. Let $I_s(\theta)$ be the open arc of radius $s$ about $\theta$. Define the finite positive measure
\[
 \mathcal N(I)=\int_{P_I}\mathcal E_*\dP+T\int_I d_*\dd\theta.
\]
Let $b$ be the least radius in $[a,1]$ such that
\begin{equation}\label{P-eq:selection}
 \sup_\theta\mathcal N(I_b(\theta))\le T^2 b^2,\qquad {\mathfrak w}=T^2 b .
\end{equation}
\end{definition}
Since $\mathcal N$ is absolutely continuous with respect to arclength, the supremum is attained and continuous in the radius. As $\mathcal N(\Gamma)\le\chi=T^2a$, the choice $\sqrt a$ is admissible and $a\le b\le\sqrt a$, $\chi\le {\mathfrak w}$ and equality in the first inequality of \eqref{P-eq:selection} if $b>a$. By covering intervals, for any $I$ of length $s\ge b$ we have
\begin{equation}\label{P-eq:wbound}
 \mathcal N(I)\le C {\mathfrak w} s,\qquad
 \int_I\sup_{|z|\le1/2}(\varrho^2+\mu^2)\dd\theta\le C {\mathfrak w} s .
\end{equation}
The second estimate uses the one-dimensional argument of \eqref{P-eq:globalvert}. For disks centered in the equatorial band, of radii $b\le s\le s_0$, this implies
\begin{equation}\label{P-eq:localgrad}
 \int_{B_s}\sum_\pm|\nabla w_\pm|^2\dP\le C({\mathfrak w}s+T^2s^2).
\end{equation}
The annulus $4\tau_i<r<6\tau_i$ contributes at least $c_1\tau_i^2$ to $R$, by convergence to a catenoid on fixed rescaled annuli. Thus $\tau_i^2\le C {\mathfrak w}\max(\tau_i,b)$, whence $\tau_{\max}\le CT b$. Now use the disjoint annuli $3\tau_i<r<K\tau_i$ as in Section~\ref{P-sec:pressure}, all lying in a fixed enlargement of $I$ for each fixed $K$ and sufficiently large index. Letting $K$ increase last proves, uniformly,
\begin{equation}\label{P-eq:localS}
 \sum_{\theta_i\in I}\tau_i^2=o({\mathfrak w}s)\qquad(s=|I|\ge b).
\end{equation}
In particular $\tau_{\max}=o(Tb)$. For a sector of angular length $O(b)$ and a uniformly bounded weight, the split in Section~\ref{P-sec:graph} now bounds the integrated quadratic Taylor error by $o({\mathfrak w}b)$. The weight enters without differentiation.

In a geodesic disk $B_s\subset P$ centered in the equatorial band, test the difference of the two equations \eqref{P-eq:graph} with a nonnegative cutoff equal to one on $B_{2s}$, supported on $B_{3s}$, with gradient bounded by $C/s$. This gives
\[
 \sum_{p_i\in B_s}\tau_i\le CTs\qquad (b\le s\le s_0).
\]
Indeed $\tau_{\max}=o(b)$, so all cut circles for centers in $B_s$ lie in $B_{2s}$. Their measures have the same sign in the difference equation. The gradient term is $O(Ts)$ by \eqref{P-eq:localgrad}, the volume terms are $O(Ts^2+s\|H\|_2)$, and the filling errors satisfy the same bounds by \eqref{P-eq:localS}. This estimate concerns disks on $P$. A sector of angular width $s$ may contain centers at very different heights.

\begin{lemma}[Growth below the selected width]\label{P-lem:sub}
For every closed disk $B_s(p_i)$ containing at least two neck centers,
\begin{equation}\label{P-eq:sub}
 \sum_{p_j\in B_s(p_i)}\tau_j
 \le CT b(s/b)^{1/3}\qquad (0<s\le b).
\end{equation}
\end{lemma}
\begin{proof}
We verify the hypotheses of Lemma~\ref{D-lem:rapidgrowth} for the radial extensions of Section~\ref{D-sec:graphs} at the selected radius $b$. These and the transported extensions are uniformly Lipschitz and coincide off the filling disks. Since $\tau_{\max}=o(b)$, changing extensions in $B_b(p_i)$ changes each gradient by at most
\[
 C\Bigl(\sum_{p_l\in B_{2b}(p_i)}\tau_l^2\Bigr)^{1/2}=o(Tb)
\]
in $L^2$ by \eqref{P-eq:localS}, since the centers in $B_{2b}(p_i)$ lie in a longitude interval of length $O(b)$. The global error is $O(\sqrt S)$ and the oscillation on each disk is $O(\tau_l)$. Hence \eqref{P-eq:fit}, \eqref{P-eq:localgrad} and the preceding disk mass bound imply $\mathcal T\le C_0T$ and $\sup_i J(B_b(p_i))\le CTb$. Equation~\eqref{P-eq:additional} gives $\|H\|_2\sqrt{\log(2/(C_0T))}=o(T)$. With $K=C_0T$ and $\alpha=1/3$, Lemma~\ref{D-lem:rapidgrowth} gives $J(B_s(p_i))\le C T b^{2/3}s^{1/3}$ uniformly as $b\downarrow0$. The presence of a second center ensures admissibility for every such $s$, however small. The radius sum is unchanged by the extension.
\end{proof}
The two-center hypothesis is essential. For $0<\delta<1/2$ we obtain uniformly in $i$
\[
 \sum_{0<r_{il}<\delta}\frac{\tau_l}{Tb}|\log r_{il}|
 \le C\delta^{1/3}(1+|\log\delta|),\qquad
 r_{il}=\frac{\dist_P(p_i,p_l)}b .
\]
Indeed, set $m_i(s)=\sum_{0<r_{il}\le s}\tau_l/(Tb)$, omitting the center $p_i$. If $m_i(s)>0$, the disk of radius $bs$ about $p_i$ contains at least two centers, so \eqref{P-eq:sub} gives $m_i(s)\le Cs^{1/3}$ for $s\le1$. The sum on the left is bounded by $m_i(\delta)|\log\delta|+\int_0^\delta m_i(s)\dd s/s$. The enlarged disks are disjoint, so the distance to any point of a different cut is comparable to the distance to its center. The same estimate therefore holds for the other cut measures, with a fixed change of radius. The distinguished cut is estimated separately.
\subsection{Distance of the necks from the minimizing latitude}\label{P-sec:moveghost}
We first bound the distance of the farthest center from a smooth graph $c_0$ of bounded slope. The exterior graph equation then compares $c_0$ with every minimizing latitude.
For a longitude interval $I$ of length $r\ge b$, the selection gives
\begin{equation}\label{P-eq:ghostinput}
 \int_{P_I}\big(\varrho^2+|Z|^2+\mu^2+|\nabla\mu|^2\big)\dP
       +T\int_I d(\theta,c(\theta))\dd\theta \le C {\mathfrak w} r .
\end{equation}
For radii below $b$ we apply~\eqref{P-eq:sub} to disks containing at least two centers.

\subsubsection{A smooth approximation to the minimizing latitude}
The vertical slope of $d$ determines the oscillation of its minimizing latitude.
For almost every $\theta\in\Gamma$ let
\[
 Q(\theta)=\int_{-1/2}^{1/2}
   |\partial_z d-k\operatorname{sign}(z-c(\theta))|^2\dd z .
\]
Since $1-z^2$ is bounded below in this strip, \eqref{P-eq:ghostinput} yields
\[
 \int_I Q\dd\theta+\int_{I\times(-1/2,1/2)}
      |\partial_\theta d|^2\dd\theta\dd z\le C{\mathfrak w}|I|
 \qquad(|I|\ge b).
\]
Divide $\Gamma$ into intervals of equal length between $b$ and $2b$. In the middle half of each interval there is a longitude $\theta_*$ such that $Q(\theta_*)\le C{\mathfrak w}$ and $d_*(\theta_*)\le CT b$. This follows by applying the integral bound to $Q+Td_*$. The values $c(\theta_*)$ tend uniformly to zero by Section~\ref{P-sec:pressure}.

For almost every pair of longitudes $\theta_1,\theta_2$ write $l=\max(b,\dist_{S^1}(\theta_1,\theta_2))$, $m=|c(\theta_1)-c(\theta_2)|$. Integrating along the shorter arc, extending it to length $b$ when necessary, gives
\[
 \int_{-1/2}^{1/2}|d(\theta_1,z)-d(\theta_2,z)|^2\dd z
 \le C {\mathfrak w} l^2.
\]
On the interval between the two latitudes, the derivative of the difference is $\pm2k$ plus an error of squared integral at most $2(Q(\theta_1)+Q(\theta_2))$. After subtracting the mean there, the affine part has squared norm $k^2m^3/3$. The error has squared norm bounded by $C m^2(Q(\theta_1)+Q(\theta_2))$ by Poincar\'e. Consequently
\begin{equation}\label{P-eq:ghostmod}
 m\le C\left[b^{1/3}l^{2/3}
       +T^{-2}\big(Q(\theta_1)+Q(\theta_2)\big)\right].
\end{equation}
Choose the longitudes successively so that~\eqref{P-eq:ghostmod} holds for each chosen longitude paired with almost every longitude and with every longitude already chosen. At each step we exclude only a null set. Interpolate the corresponding values of $c$ linearly, then convolve with a nonnegative smooth periodic mollifier of radius $b$ to obtain $c_0\in C^\infty(\Gamma)$. Adjacent chosen values differ by $O(b)$. In particular
\begin{align}
 \|c_0\|_\infty=o(1),\qquad
 &\|c_0'\|_\infty+b\|c_0''\|_\infty\le C,\notag\\
 |c_0(\theta_1)-c_0(\theta_2)|&\le C b^{1/3}l^{2/3},\qquad
 |c(\theta)-c_0(\theta)|\le C(b+Q(\theta)/T^2).
 \label{P-eq:ghostcurve}
\end{align}
The last inequality holds at almost every longitude. In particular $\int_I|c-c_0|\le C b |I|$ for $|I|\ge b$. To change the sign in \eqref{P-eq:ghostinput} put $\sigma_0=\operatorname{sign}(z-c_0)$. First write
\[
 |Z|=|\nabla d-\sigma k\nabla z|,\qquad |\varrho|=|d-\sigma kz| .
\]
Let $v$ denote the change in either residual when we replace $\sigma$ by $\sigma_0$ on the right. Since $|v|\le 2k$ between the cuts and $v=0$ elsewhere, we have $\int_{\theta\in I} |v|^2\dP\le 4k^2\int_I |c-c_0|\dd\theta\le CT^2 b|I|$. This also avoids any estimate for $\nabla d$ in the narrow region between the cuts.

\begin{proposition}\label{P-prop:ghost}
There is a constant $C$ independent of $j$ and of the ratios $\tau_i/T$ such that
\[
                   |z_i-c_0(\theta_i)|\le C b .
\]
\end{proposition}
\begin{proof}
By \eqref{P-eq:localS} we have $\tau_{\max}=o(Tb)$. For any neck center $p_*$ and any fixed $R\ge1$, \eqref{P-eq:localgrad} gives
\begin{equation}\label{P-eq:ghostgrad}
 \int_{B_{Rb}(p_*)} \sum_\pm|\nabla w_\pm|^2\dP
        \le C T^2 b^2 (R^2+R).
\end{equation}
Throughout this proof limits with $R$ fixed are taken before $R\to\infty$.

\topic{A supporting line after rescaling.}
Suppose, reversing the $z$ coordinate if necessary, that
$D_j=\max_i(z_i-c_0(\theta_i))/b\to\infty$. Smooth $c_0$ once more at scale $\kappa b$, where $\kappa\to\infty$, $\kappa=o(D_j)$ and $\kappa b\to0$. The result $\widehat c$ differs by $O(\kappa b)$ in supremum norm and obeys $\|\widehat c'\|_\infty\le C$, $b\|\widehat c''\|_\infty=O(1/\kappa)$. Take $p_*$ maximizing $z_i-\widehat c(\theta_i)$. For every fixed $R$, the disk $B_{Rb}(p_*)$ eventually lies above the graph of $c_0$, since $D_j b$ dominates both $\kappa b$ and $Rb$. This second smoothing is only used to select the extreme center and its supporting direction.

Identify $T_{p_*}P$ with $\R^2$ by the orthonormal basis pointing in the directions of increasing $\theta$ and $z$. Use the inverse stereographic chart $\Phi\colon\R^2\to P\setminus\{-p_*\}$ with
\[
 \Phi(x)=\frac{(1-b^2|x|^2/4)p_*+b x}{1+b^2|x|^2/4},
 \qquad \Phi^*g_P=b^2\gamma^2|dx|^2,\quad
 \gamma=(1+b^2|x|^2/4)^{-1}.
\]
In this chart write $x_i=\Phi^{-1}(p_i)$ for the centers other than the omitted point, $x_*=0$ and $t_i=\tau_i/(Tb)$. Within this proof $i,j$ index necks and the sequence index is suppressed. The function $b^{-1}(z-\widehat c(\theta))\circ\Phi$ has gradient $N_*$ at zero with $|N_*|\le C$, $N_*\cdot e_2=1+o(1)$, where $e_2=(0,1)$. Its Hessian is $O_R(b+1/\kappa)$ on every fixed disk. Taylor expansion at the maximizing center gives
\begin{equation}\label{P-eq:ghostsupport}
 N_*\cdot(-x_j)\ \ge\ -o_R(1)|x_j|^2
 \qquad (|x_j|\le R).
\end{equation}
Locally in this proof let $U=(d\circ\Phi)/(Tb)$ and $U_\pm=(w_\pm\circ\Phi)/(Tb)$. Since $B_{Rb}(p_*)$ lies above the graph of $c_0$, \eqref{P-eq:ghostinput} with $\sigma_0$ gives, on every fixed Euclidean disk $B_R=B_R(0)$,
\begin{equation}\label{P-eq:ghostaff}
 \int_{B_R}|\nabla U-e_2/2|^2\dd x\le C R+o_R(1),\qquad R\ge1 .
\end{equation}
In fact $\nabla_x z/b\to e_2$ on these disks. The averages of $U$ over $B_1$ tend to positive infinity. Otherwise, applying Poincar\'e on dyadically increasing disks to $U-x_2/2$ and summing the changes of its averages gives
$\|U-x_2/2\|_{L^2(B_R)}\le C R^{3/2}+o_R(1)$ along a subsequence, for dyadic $R$. This is impossible for large fixed $R$ because $U\ge0$ on the portion with $x_2<-R/2$.

\topic{The rescaled graph equations and separation of the centers.}
Let $\Lambda_\pm=(Tb)^{-1}(\Phi^{-1})_\#\lambda_\pm$ in the chart. Pulling \eqref{P-eq:graph} back by $\Phi$ gives, in $\mathcal D'(B_R)$ for fixed $R$,
\begin{equation}\label{P-eq:ghostpde}
 \Delta U_\pm=\pm\Lambda_\pm+g_{\pm,0}+g_{\pm,1}+\Div B_\pm,\qquad
 \|g_{\pm,0}\|_\infty\le C_R b,\quad
 \|g_{\pm,1}\|_2\le C_R \delta_H .
\end{equation}
The derivatives and norms in this chart are Euclidean. On the preimage of $\Omega$ the two functions on the right are $(b/T)\gamma^2\slope_w$ and $(2b/T)\gamma^2 H_\pm b_{w_\pm}^{-4}$, evaluated at $\Phi(x)$ and extended by zero on the filling disks. The vector field $B_\pm$ equals $(1-b_{w_\pm}^{-3}B_{w_\pm}^{-1})\nabla U_\pm$ on the exterior and $\nabla U_\pm$ on the disks. On the exterior,
\[
 |B_\pm|\le C_R T^2(|\nabla U_\pm|+|\nabla U_\pm|^3),
 \qquad \|\nabla U_\pm\|_{L^\infty(B_R)}\le C_R/T.
\]
Using \eqref{P-eq:ghostgrad} to bound the $L^2(B_R)$ norm of $\nabla U_\pm$ gives
\begin{equation}\label{P-eq:ghostB}
 \|B_\pm\|_1\le C_R T,\qquad \|B_\pm\|_\infty\le C_R/T .
\end{equation}
The part on the filling disks satisfies the same estimate, as the area of these disks is $O_R(T^2)$ in the chart, since $\sum_{|x_j|<2R}t_j^2\le C_R$ by the disjoint catenoidal annuli and \eqref{P-eq:ghostgrad}. Test the equation for $U$ with a cutoff supported in $B_{2R}$ and equal to one on $B_{3R/2}$. For large $j$ the latter disk contains every cut centered in $B_R$. We obtain
\begin{equation}\label{P-eq:ghostmass}
  \sum_{|x_j|\le R}t_j\le C\sqrt R+o_R(1)\qquad (R\ge1).
\end{equation}
The gradient of the cutoff pairs to zero with $e_2/2$, so the estimate follows from \eqref{P-eq:ghostaff}, positivity and the uniform cut masses.

Fix $R$ large. Let $\xi$ be a smooth nonnegative cutoff equal to one on $B_{2R}$, supported in $B_{3R}$ and at most one. For the fundamental solution $K(x)=(2\pi)^{-1}\log |x|$ of the Euclidean Laplacian we have
\[
 U_\pm=\pm K*(\xi\Lambda_\pm)+K*(\xi g_{\pm,0})+
 K*(\xi g_{\pm,1})+K*\Div(\xi B_\pm)+\mathcal H_\pm^0
 \qquad\text{on }B_{2R}.
\]
All sources multiplied by $\xi$ are extended by zero to $\R^2$. The remainder $\mathcal H_\pm^0$ is harmonic on $B_{2R}$ by Weyl's lemma. The divergence potential is bounded uniformly by $C_R$ by splitting its inverse-distance kernel at radius $T$ and using \eqref{P-eq:ghostB}. The two volume potentials are bounded by $C_R(b+\delta_H)$, and the potentials of the cut measures are bounded in $L^1(B_{2R})$. Subtracting the $B_1$ means of $U_\pm$, the remaining harmonic terms have bounded $C^2(B_R)$ norm by Poincar\'e and interior estimates. The identities hold pointwise. At each finite index the cut measures have bounded densities on finitely many smooth curves. Continuity of the remaining potentials follows by translation continuity of the logarithm in $L^2_{\rm loc}$ and its gradient in $L^1_{\rm loc}$.

For a center $x_i\in B_R$ the sum of the logarithmic potentials of all the other cuts is $O_R(1)$ in absolute value. Indeed the mass in a radius $r\le1$ about it excluding that cut is bounded by $C_R r^{1/3}$ by \eqref{P-eq:sub} and separation of the enlarged disks. Integrate this bound against $\dd r/r$. Its own cut contributes
$(1+o(1))t_i\log(Tt_i)+O_R(t_i)$ to the half difference, uniformly. Since $U(x_i)=0$ and the mean of $U$ diverges, it follows that
\begin{equation}\label{P-eq:ghostlarge}
 t_i\ge 1/L\quad (|x_i|\le R),\qquad
 |x_i-x_j|\ge c_R L^{-3}\quad(i\ne j,\ |x_i|,|x_j|\le R)
\end{equation}
eventually. Indeed the representation at $x_i$ gives $t_i L\to\infty$ uniformly on each fixed disk, since $t_i|\log t_i|$ is bounded and the mean of $U$ tends to infinity. Applying \eqref{P-eq:sub} to any pair of distinct centers in that disk then gives the separation estimate.

Let $\mathcal H^0=(\mathcal H_+^0-\mathcal H_-^0)/2$. Then
\begin{equation}\label{P-eq:ghostbg}
 \nabla \mathcal H^0(0)=e_2/2+O(R^{-1/2})+o_R(1).
\end{equation}
Average its gradient against a smooth radial probability density supported on $B_R$ of supremum at most $C/R^2$, with derivative at most $C/R^3$. This gives its value at zero by harmonicity. Use \eqref{P-eq:ghostaff} for the full gradient and \eqref{P-eq:ghostmass} for the cut gradients, since the average of $|x-y|^{-1}$ is at most $C/R$ for every $y$. The volume gradients contribute $o_R(1)$. For the divergence potential, integrate by parts to transfer the derivative to the averaging density. The potential itself has local $L^1$ norm $O_R(T)$ by~\eqref{P-eq:ghostB} and local integrability of the kernel $|x|^{-1}$.

\topic{First variation near the extreme center.}
Take ${r_*}=L^{-12}$ and the annulus $\mathcal R=\{{r_*}<|x|<2{r_*}\}$. Put $\epsilon_+=1,\ \epsilon_-=-1$ and
\[
 m_{\pm,j}=\frac1{2\pi}\int_{\text{cut }j}\xi\dd\Lambda_\pm,\qquad
 v_\pm^0=\nabla \mathcal H_\pm^0(0)+\epsilon_\pm\sum_{j\ne *}m_{\pm,j}\frac{-x_j}{|x_j|^2}.
\]
Thus $m_{\pm,*}=(1+o(1))t_*$, $\sum_j m_{\pm,j}\le C\sqrt R+o_R(1)$ and $|v_\pm^0|\le C_R L^3$. On $\mathcal R$ we have
\begin{equation}\label{P-eq:ghostann}
 \nabla U_\pm=\epsilon_\pm m_{\pm,*}\frac{x}{|x|^2}
                      +v_\pm^0+e_\pm,\qquad
 \|e_\pm\|_{L^2(\mathcal R)}
 \le C_R\big({r_*}^2 L^6+{r_*} b+T{r_*}^{-4}+{r_*}\sqrt{\log(2/{r_*})}\,\delta_H\big).
\end{equation}
Concentrating the mass of the central cut at its center introduces a pointwise error of at most $C_RT/{r_*}^2$. For the other cuts,~\eqref{P-eq:ghostlarge} and the derivative estimate for the kernel bound the error by $C_R({r_*}+T)L^6$. The harmonic gradient has variation $O_R({r_*})$. The bounded density $g_{\pm,0}$ gives a gradient $O_R(b)$ and the other volume gradient has $L^2(\mathcal R)$ norm $O_R({r_*}\sqrt{\log(2/{r_*})}\,\delta_H)$. To see the last estimate, apply Young's inequality within distance $4{r_*}$, where the inverse-distance kernel has $L^1$ norm $O({r_*})$. Farther out its $L^2$ norm is $O_R(\sqrt{\log(2/{r_*})})$ and Cauchy--Schwarz gives a pointwise bound before integration on $\mathcal R$. The part of the divergence potential from outside $\{{r_*}/2<|x|<3{r_*}\}$ contributes $O_R(T/{r_*}^2)$ pointwise. On that enlarged annulus
\[
 \sup |\nabla_P w_\pm|\le C_R T/{r_*} .
\]
Indeed \eqref{P-eq:ghostlarge} separates every other center from the origin by at least $c_R L^{-3}$ in the fixed disk, and the scaled cut radii are $O_R(T)=o(r_*)$. Thus a fixed relative enlargement of the annulus avoids the cuts. Apply \eqref{P-eq:interior} with $w^0=0$ on disks of radius comparable to $b{r_*}$, using \eqref{P-eq:ghostgrad}. Hence the restriction of $B_\pm$ to this annulus has $L^2$ norm $O_R(T^2/{r_*}^2)$, and the $L^2$ estimate for the gradient of $\Delta^{-1}\Div$ gives \eqref{P-eq:ghostann}.

Multiply an infinitesimal rotation of $P$ by a smooth radial function $\eta(x)$ which is one on $B_{r_*}$, zero outside $B_{2{r_*}}$ and satisfies $|\nabla\eta|\le C/{r_*}$. Choose the rotation with coordinate components $a+O(b^2|x|^2)$ at the center for any unit vector $a$ in the chart. Explicitly on $P$ it is $b((p_*\cdot p)a-(a\cdot p)p_*)$, with $a$ identified with its tangent vector at $p_*$. Its ambient lift is a Killing field of size at most $C b$. The uncut field has zero divergence on every tangent plane, including the core. Subtract the area variation of two entire copies of the base, for which the integral is zero. On the annulus the stress paired with the cutoff derivative is the only divergence term. Dividing by $T^2b^2$ gives
\begin{equation}\label{P-eq:ghostrot}
 \sum_\pm\int_{\mathcal R}
  \left(\nabla U_\pm\otimes\nabla U_\pm-\tfrac12|\nabla U_\pm|^2 I\right)
                  :(a\otimes\nabla\eta)\dd x=o_R(t_*).
\end{equation}
Indeed the mean curvature pairing on the graphs is bounded by $O_R(\|H\|_2/T)$ by the $O(b|\nabla_P w|)$ normal component and \eqref{P-eq:ghostgrad}. The core at the chosen waist $\tau_*$ has area $O(\tau_*^2)$. Since the test field there is $O_R(b)$, its normalized mean curvature pairing is bounded by
\[
 C_R\frac{b\tau_*\|H\|_2}{T^2 b^2}=C_R t_*\delta_H .
\] The constant term of the graph stress cancels against the base. The height square term contributes $O_R({r_*})$ since $|w|\le CT$. The quartic term contributes $O_R(T^2/{r_*}^3)$ by the annular slope estimate. The trace-free quadratic gradient term is conformally invariant in these coordinates after the factor $T^2 b^2$ is removed. Replacing the coordinate rotation by $a$ contributes $O_R(b^2{r_*})$ by \eqref{P-eq:ghostgrad}. By Proposition~\ref{prop:seven} and \eqref{P-eq:ghostlarge}, $\delta_H/t_*\le L\delta_H=O(LT^\nu)\to0$ for some fixed $\nu>0$. Since $r_*=L^{-12}$, each error is $o_R(t_*)$.

For fixed $R$, division of \eqref{P-eq:ghostann} by $r_*$ gives
\[
 \frac{\|e_\pm\|_{L^2(\mathcal R)}}{r_*}
 \le C_R\big(L^{-6}+b+TL^{60}+\sqrt{\log L}\,\delta_H\big)=o_R(1).
\]
Put $A_\pm=\epsilon_\pm m_{\pm,*}x/|x|^2+v_\pm^0$. We have $r_*L^3=o(L^{-1})$ and $t_*\ge L^{-1}$. By Cauchy--Schwarz, replacing $\nabla U_\pm$ by $A_\pm$ in \eqref{P-eq:ghostrot} changes the corresponding integral by at most
\[
 C_R\frac{\|e_\pm\|_2}{r_*}\big(t_*+r_*L^3+\|e_\pm\|_2\big)=o_R(t_*).
\]
The radial and constant parts of $A_\pm$ separately have zero integrated stress flux. Their cross term has flux $2\pi\epsilon_\pm m_{\pm,*}v_\pm^0$ through a circle. Integrating $\eta'$ gives
\[
             m_{+,*}v_+^0-m_{-,*}v_-^0=o_R(t_*).
\]
Put $s_*=m_{+,*}+m_{-,*}=(2+o(1))t_*$. By \eqref{P-eq:imbalance} and $|v_\pm^0|\le C_R L^3$,
\[
 \frac{|m_{+,*}-m_{-,*}|}{2s_*}\,|v_+^0+v_-^0|
 \le C_R L^3(\tau_*+\|H\|_2)=o_R(1).
\]
Dividing the preceding flux identity by $s_*$ therefore gives
\[
 o_R(1)=\frac{v_+^0-v_-^0}{2}
 =\nabla\mathcal H^0(0)+\sum_{j\ne *}
   \frac{m_{+,j}+m_{-,j}}2\,\frac{-x_j}{|x_j|^2}.
\]
Take the scalar product with $N_*$. Every cut meeting the support of the test has center in $B_{4R}$ for all sufficiently large indices. By \eqref{P-eq:ghostsupport} on this larger disk, positivity and \eqref{P-eq:ghostmass}, the sum is bounded below by $-o_R(1)$. The first term is $1/2+O(R^{-1/2})+o_R(1)$ by \eqref{P-eq:ghostbg}. Take $R$ large and fixed, then take the sequence limit. This is a contradiction.
\end{proof}

For $t=|z-c_0(\theta)|\ge Kb$ with $K$ large and fixed, disks of radius $c_1t$ about the point in the strip are free of cuts by Proposition~\ref{P-prop:ghost} and the Lipschitz bound for $c_0$. On each disk we compare the two heights with the heights $\pm\operatorname{sign}(z-c_0)kz$ of the corresponding great spheres. The $H^1$ norm of each difference is bounded by $C\sqrt{{\mathfrak w}t}$ by \eqref{P-eq:ghostinput} and \eqref{P-eq:ghostcurve}. Applying \eqref{P-eq:interior} to the differences gives
\[
 |\partial_z d-\operatorname{sign}(z-c_0)k|
 \le C\big(\sqrt{{\mathfrak w}/t}+\|H\|_2\big).
\]
The estimate holds up to $|z|=1/4$ by taking the disks in $|z|\le1/2$. For $t\ge Kb$ the right side is at most $CT/\sqrt K+o(T)$, whereas $k/T\to1/2$. For fixed $K$ sufficiently large, $d$ increases above $c_0+Kb$ and decreases below $c_0-Kb$. Thus every minimizing latitude satisfies
\begin{equation}\label{P-eq:latitude}
 |c(\theta)-c_0(\theta)|\le Kb .
\end{equation}
\subsection{Meridional estimates at a moving latitude}\label{P-sec:movetail}
The horizontal first variation gives a first-order elliptic system for the gradient error of the signed separation. The mean height satisfies a scalar equation. We reserve $c$ for the minimizing latitude.

\begin{definition}[Comparison latitude]
For $c_{\mathrm{ref}}\in W^{1,\infty}(\Gamma)$ set
\[
 \sigma=\operatorname{sign}(z-c_{\mathrm{ref}}(\theta)),\qquad
 \varrho=\sigma d-kz,\qquad Z=\sigma\nabla d-k\nabla z,\qquad
 \mathcal E_{\mathrm{ref}}=\varrho^2+|Z|^2+\mu^2+|\nabla\mu|^2 .
\]
\end{definition}

\begin{lemma}\label{P-lem:movetail}
Let $w_\pm$ be the filled heights of Proposition~\ref{prop:seven} and assume that the original immersion satisfies the Willmore equation. Suppose $k\asymp T$, $b\to0$ and $\mathfrak w=T^2b\ge\chi\ge\|H\|_2^2$. Assume
\[
 \|c_{\mathrm{ref}}'\|_\infty\le C,\qquad
 \|c_{\mathrm{ref}}\|_\infty=o(1),\qquad
 \max_i|z_i-c_{\mathrm{ref}}(\theta_i)|\le Cb .
\]
On each longitude interval $I_r$ of radius $r\ge b$ assume
$\int_{P_{I_r}}\mathcal E_{\mathrm{ref}}\dP\le C {\mathfrak w} r$. Then there are fixed $r_{\rm out}>0$, $\Lambda_0>1$ such that for $0<\eta_0\le r_{\rm out}$, $\Lambda\ge \Lambda_0$,
\begin{equation}\label{P-eq:movetail}
 \boxed{\displaystyle
 \sup_\theta\int_{\Lambda b\le |z-c_{\mathrm{ref}}(\theta)|\le\eta_0} \mathcal E_{\mathrm{ref}}(\theta,z)\dd z
 \le C {\mathfrak w}/\Lambda+C {\mathfrak w}\eta_0\log^2(2/\eta_0).}
\end{equation}
\end{lemma}

\begin{proof}
On a fixed projected annulus about each waist outside the cut, the integral of $|\nabla d|^2$ is at least $c_{\mathrm{ann}}\tau_i^2$ for a fixed $c_{\mathrm{ann}}>0$, by convergence to the catenoid. This persists for $|Z|^2$ since $k\to0$. Apply the strip bound first at width comparable with $\max(b,\tau_i)$ and then on an enlargement of each $I_r$, using disjointness, to obtain
\[
 \tau_{\max}\le C T b,\qquad
 \sum_{\theta_i\in I_r}\tau_i^2\le C {\mathfrak w} r\quad(r\ge b).
\]
On $|z|<1/2$, for each longitude, the one-dimensional Sobolev inequality on either side of $c_{\mathrm{ref}}$ controls the supremum of $\varrho^2+\mu^2$ by $C\int_{-3/4}^{3/4}\mathcal E_{\mathrm{ref}}\dd z$. In particular every disk of radius $r\ge b$ in the band satisfies
\begin{equation}\label{P-eq:moveL2}
 \int_{B_r}(\varrho^2+\mu^2)\dP\le C {\mathfrak w} r^2 .
\end{equation}

Fix a point of evaluation at vertical separation $t=|z-c_{\mathrm{ref}}(\theta)|$ between $\Lambda_0b$ and $r_{\rm out}$. A ball of radius $4\gamma t$ about it, for small fixed $\gamma$, misses the sign change and all cuts. Its distance to any core is bounded below by a positive multiple of $t$ because the curve is uniformly Lipschitz and the centers lie within $Cb$ of it. For a function $v$ write $[v]_B=(|B|^{-1}\int_B |v|^2)^{1/2}$. The interior graph estimates on this ball give the preliminary bounds
\begin{equation}\label{P-eq:moveinitial}
 \sup_{B_{2\gamma t}}\sqrt{\mathcal E_{\mathrm{ref}}}\le C\sqrt{{\mathfrak w}/t},
 \qquad \sup_{B_{2\gamma t}} |H_\pm|\le C\sqrt\chi/t .
\end{equation}
Here we apply \eqref{P-eq:interior} at scale $t$. Since $\tau_{\max}=O(Tb)=o(b)$, the disks eventually avoid every fixed enlargement of the neck disks. The exterior slope bound therefore tends to zero there. For $g=w_\pm\mp\sigma kz=\mu\pm\sigma \varrho$ the sign is fixed on these disks. On concentric balls $B'\subset B$ of radii comparable to $t$ with a fixed relative margin the same estimate reads
\begin{equation}\label{P-eq:moveupgrade}
 \sup_{B'}(|g|+|\nabla g|)\le C\big([g]_B+[\nabla g]_B+\sqrt\chi\big).
\end{equation}
The strip bound and \eqref{P-eq:moveL2} now give \eqref{P-eq:moveinitial}.

\topic{Horizontal equation.}
Write $\mathcal P(w)=\slope g_P-\slope_\xi\otimes dw$. All tensors here use the base metric. By evenness, Taylor expansion at the two reference pairs $\pm\sigma(kz,k\nabla z)$ gives throughout the band
\[
 \tfrac12\big(\mathcal P(w_+)+\mathcal P(w_-)\big)-\mathcal P(kz)
   =k\big(P_1 Z+P_0 \varrho\big)+\mathcal R,\qquad |\mathcal R|\le C \mathcal E_{\mathrm{ref}} .
\]
Here $P_0$ and $P_1$ are the derivatives in height and slope divided by $k$. They are uniformly smooth. The formula holds almost everywhere with no differentiation of $\sigma$. In the orthonormal basis of increasing longitude and north, put $Z=(Z_1,Z_2)$, $b_s=\sqrt{1+k^2 z^2}$ and $K=\sqrt{1+k^2}$. Direct differentiation gives
\[
 P_1 Z=\alpha(z)\begin{pmatrix}Z_2&-Z_1\\-Z_1&-\rho_s Z_2\end{pmatrix},
 \quad \alpha(z)=\frac{\sqrt{1-z^2}}{K b_s^3},
 \qquad \rho_s=b_s^2/K^2 .
\]
In fact $\slope=b_w^{-3}(1+w^2+|\nabla w|^2)^{1/2}$. The difference between the two diagonal coefficients comes from the derivative of the reciprocal square root in $\slope_\xi$.
The tensor $\mathcal P(kz)$ has zero divergence. For the closed surface apply area variation with the horizontal lift $(Y,0)/\sqrt{1+w^2}$ of a base tangent field $Y$ supported in the band. On the exterior the paired divergence is $\mathcal P(w):\nabla Y$, and the mean curvature term is $2H_\pm Y\cdot\nabla w_\pm/(1+w_\pm^2)^2$ in base area. On the cores the lift and its covariant derivative are bounded by $C|Y|$ and $C(|Y|+|\nabla Y|)$ respectively, by smoothness in ambient coordinates. Including the filling disks, the core errors are therefore measures paired with $Y,\nabla Y$, of masses at most $C\tau_i^2$ per center, plus a measure paired only with $Y$ of mass at most $C\tau_i\|H\|_{L^2(M_i)}$. They are supported within $C\tau_i$ of the center. These statements follow by projection of the separate integrands to the base.

\topic{A system with constant coefficients.}
Use $x=\theta$ in a local angular coordinate and $y=\operatorname{arctanh}z$, so $g_P=(1-z^2)(dx^2+dy^2)$. Put $Q=(1-z^2)\alpha Z_2$ and $P'=(1-z^2)\alpha Z_1$. Up to a smooth uniformly invertible factor and terms bounded by $C|Z|$, the components of $\Div(P_1 Z)$ are
\[
 Q_x-P^\prime_y,\qquad -P^\prime_x-(\rho_s Q)_y .
\]
Use $Y_0'(y)=1/\sqrt{\rho_s}$ as the new vertical coordinate and set $U=Q$, $V=P^\prime/\sqrt{\rho_s}$. Dividing the second equation by $\sqrt{\rho_s}$ yields the operator
\[
 \mathfrak D(U,V)=
   \big(U_x-V_{Y_0},-V_x-U_{Y_0}\big)
\]
up to smooth zeroth order terms. All changes and their inverses have bounded derivatives on the band. This reduction is distributional and uses the actual $P_1$, including $\rho_s$.

Multiply the unknowns by a smooth cutoff supported in the coordinate patch and equal to one near the point of evaluation. The margin can be chosen uniformly since the band is compact. The cutoff derivatives produce lower order terms. Since $\mathfrak D^2=\Delta I$, the kernel for inversion is bounded by $C/|x'|$ at planar displacement $x'$, and its derivative away from zero by $C/|x'|^2$. The operator $\mathfrak D^{-1}\partial_j$ is bounded on $L^2$ by its Fourier multiplier. Apply the representation, with the localized unknowns extended by zero to $\R^2$, on $B=B_{\gamma t}$. All multipliers arising from the changes of coordinates are uniformly bounded in $C^1$. After division by $k$ we estimate the source as follows.
\begin{enumerate}
\item The terms of order zero in $Z$ have mass $O(\sqrt{{\mathfrak w}r}\,r)$ on each dyadic shell of radius $r$ from $t$ to a constant. The shell contribution is $O(\sqrt{{\mathfrak w}r})$. The differentiated $P_0 \varrho$ terms have mass before differentiation at most $C\sqrt {\mathfrak w} r^2$ by \eqref{P-eq:moveL2}, hence contribute $C\sqrt {\mathfrak w}$ per shell. Terms without differentiation obey the same bounds. On $2B$ use the integrable kernel with $L^1$ norm $O(t)$ for $Z$, and the $L^2$ multiplier estimate for $\varrho$. Their contributions in $[\cdot]_B$ are bounded by $C\sqrt {\mathfrak w}$.
\item The quadratic error and the core measures of size $O(\tau_i^2)$ have mass at most $C{\mathfrak w}r/T$ per shell before taking up to one derivative. The contribution outside $2B$ is at most $C{\mathfrak w}/(Tt)$ by a geometric sum. On $2B$ there are no cores, and $|\mathcal R|/k\le C{\mathfrak w}/(Tt)$ by \eqref{P-eq:moveinitial}. The same bound in $[\cdot]_B$ follows by the multiplier estimate.
\item For the dyadic shell of radii $r,2r$ let $e_r$ denote the $L^2$ norm of $H$ over the enlarged shell of radii $r/2,4r$, including the cores meeting the original shell. Choose $\Lambda_0$ so that $\gamma\Lambda_0\ge2$. Since the projected core diameters are $O(Tb)=o(t)$, the enlarged shells have bounded overlap and $\sum_r e_r^2\le C\chi$. The remaining undifferentiated source has mass at most
$C e_r(r+\sqrt{{\mathfrak w}r}/T)$, by Cauchy--Schwarz on $|H_\pm||\nabla w_\pm|/k$ and the core bounds. Thus the shells contribute at most $C\sqrt\chi(\sqrt{\log(2/t)}+\sqrt{b/t})$. On $2B$ we have $|\nabla w_\pm|\le C T$ and $|H_\pm|\le C\sqrt\chi/t$ by \eqref{P-eq:moveinitial}. The kernel of order minus one contributes at most $C\sqrt\chi$.
\end{enumerate}
The shells outside $2B$ start at radius $\gamma t\ge b$, so the sector bound applies throughout. Combining these estimates gives
\begin{equation}\label{P-eq:moveZ}
 [Z]_B\le C\left(\frac{{\mathfrak w}}{Tt}+\sqrt {\mathfrak w}\log(2/t)\right).
\end{equation}

\topic{The mean height.}
Use the scalar equations on the entire sphere with a common test on the two sheets. The reference terms cancel pointwise. By evenness the Hessian of the area density is the same at $\pm kz$, so the linearized term is the area Hessian at $s=kz$ applied to $\mu$ after division of the sum by two. Under the identification of this great sphere with $P$ by the graph map, the Hessian on functions $\mu,\psi$ is
\[
 K^{-2}\int\big(\nabla_*(\mu/b_s)\cdot\nabla_*(\psi/b_s)
             -2(\mu/b_s)(\psi/b_s)\big)\dd A_* .
\]
Here $\nabla_*$ and $\dd A_*$ refer to the round metric $g_*=f_s^*g_{S^3}$ on $P$. The formula follows from the normal speeds $\mu/(Kb_s)$ and $\psi/(Kb_s)$. Thus $\mu/b_s$ satisfies a round Poisson equation after moving the zeroth order term to the right. Its sources are the $L^2$ terms of norm $O(\sqrt {\mathfrak w})$, the Taylor and filling errors of density at most $C \mathcal E_{\mathrm{ref}}$ off the disks and $O(1)$ on the disks acting on the test and its first derivatives, and the paired cut measures acting on the test times a fixed smooth factor.

Use the Green function for $\Delta_*$ with zero mean on $P$ and take its gradient in the variable of evaluation. For the $L^2$ terms the shell bounds sum to $C\sqrt{{\mathfrak w}\log(2/t)}$ by Cauchy--Schwarz, and the kernel on $2B$ has $L^1$ norm $O(t)$. The local $L^2$ norm of the source there is $O(\sqrt{\mathfrak w})$, so after averaging on $B$ this part is $O(\sqrt{\mathfrak w})$. For the Taylor and filling errors the shell masses are $O({\mathfrak w}r)$, and on $2B$ the density is $O({\mathfrak w}/t)$. The same estimates bound their contribution to the average gradient by $O({\mathfrak w}/t)$. Here we use the $L^2$ bound for $\nabla_*\Delta_*^{-1}\Div_*$, which follows by integration by parts.
On cut $i$ subtract the value at its center from the test kernel including its smooth factor. By the mixed derivative bound the difference contributes $C\tau_i^2/r^2$. The signed mass left after subtraction is bounded by $C(\tau_i^2+\tau_i\|H\|_{L^2(M_i)})$ before applying the kernel by the paired cut flux identity. The sum is bounded by
\[
 C\sum_r\left(\frac{{\mathfrak w}r}{r^2}+\frac{{\mathfrak w}r+\sqrt{{\mathfrak w}r\chi}}r\right)
 \le C {\mathfrak w}/t .
\]
Thus $[\nabla\mu]_B$ satisfies the right side of \eqref{P-eq:moveZ} as well, using \eqref{P-eq:moveL2} for the derivative of the smooth conversion factor.

Finally apply \eqref{P-eq:moveupgrade} on a smaller concentric ball with \eqref{P-eq:moveL2} and \eqref{P-eq:moveZ}. At the point of evaluation,
\[
 \mathcal E_{\mathrm{ref}}\le C\left(\frac{{\mathfrak w}^2}{T^2t^2}+{\mathfrak w}\log^2(2/t)\right).
\]
Integrating separately on the two sides of $c_{\mathrm{ref}}(\theta)$ gives \eqref{P-eq:movetail}, as ${\mathfrak w}^2/(T^2 \Lambda b)={\mathfrak w}/\Lambda$.
\end{proof}
\subsection{The profile at a varying longitude}\label{P-sec:window}
We recover the minimum of the planar profile from the pressure along an arbitrary sequence of longitudes.
We apply Lemma~\ref{P-lem:movetail} with $c_{\mathrm{ref}}=c_0$, the smooth latitude constructed in Section~\ref{P-sec:moveghost}. The hypotheses follow from \eqref{P-eq:wbound}, \eqref{P-eq:ghostcurve} and Proposition~\ref{P-prop:ghost}. Outside a fixed multiple of $b$ from this curve, the sign coincides with the original minimizing sign by \eqref{P-eq:latitude}. We return to the measurable minimizing latitude $c(\theta)$. We keep the subsequence of Section~\ref{P-sec:moveglobal} and write
\[
             \lambda_0=\lim\chi/{\mathfrak w}=\lim a/b\ \in[0,1]
\]
after further extraction.

\subsubsection{The planar limit}
The waist radii define a locally finite measure in the rescaled plane.
Let $\theta_j\to\theta_0$ in $\Gamma$ be arbitrary. The center of rescaling may depend on the entire configuration of necks. On $\Omega_j=(-\pi/b,\pi/b)\times\R$ let $\Psi_j\colon\Omega_j\to P$ be the inverse of the coordinate map
\[
 x=(\theta-\theta_j)/b,\qquad
 y=(\operatorname{arctanh}z-\operatorname{arctanh}c_0(\theta_j))/b .
\]
The pullback metric $\Psi_j^*g_P$ is $b^2\psi(dx^2+dy^2)$ and $\psi\to1$ smoothly on bounded sets. Denote the rescaled centers by $\mathbf x_i=(x_i,y_i)$. Write
\[
 t_i=\frac{\tau_i}{Tb},\quad
 \lambda_j^*=\sum_i t_i\delta_{\mathbf x_i},\quad
 F_j=\frac{d}{Tb},\qquad
 C_j=\frac{\mu-\mu_j^0}{Tb},\quad V_{\pm,j}=C_j\pm F_j ,
\]
where functions on the right are composed with $\Psi_j$ and $\mu_j^0$ is the flat mean of $\mu$ on the unit disk. All sums and limits in these coordinates are local, using the branch of longitude about $\theta_j$. For each fixed $R_1\ge1$, estimates \eqref{P-eq:wbound} and \eqref{P-eq:localgrad} give
\begin{align}
 \int_{B_{R_1}}|\nabla C_j|^2&\le C R_1,\notag\\
 \int_{B_{R_1}}\left|\nabla F_j-(k/T)\sigma\psi e_y\right|^2&\le C R_1 .
 \label{P-eq:windowenergy}
\end{align}
Here $e_y$ is the upward unit vector in the plane. On each fixed $x$ interval the minimizing latitudes in $y$ units are bounded by \eqref{P-eq:ghostcurve} and \eqref{P-eq:latitude}. Their minimum values $d_* /(Tb)$ have bounded integral there by \eqref{P-eq:wbound}. Vertical integration thus bounds the local $L^1$ norm of $F_j$. By the Poincar\'e inequality both functions have locally bounded $H^1$ norms. Passing to a diagonal subsequence, for every $R>0$ we have
\[
 (F_j,C_j)\rightharpoonup (F,C)\ \text{in }H^1(B_R,\R^2),
 \qquad (F_j,C_j)\longrightarrow(F,C)\ \text{in }L^2(B_R,\R^2).
\]

The disk estimate of Section~\ref{P-sec:strip} bounds the masses of $\lambda_j^*$ on compact subsets. After extraction, $\lambda_j^*\rightharpoonup\lambda^*$ against $C_c(\R^2)$. A disk of radius $r\le1/5$ containing two centers is contained in a disk of radius $3r$ about one of them, so \eqref{P-eq:sub} bounds its mass by $Cr^{1/3}$. A disk containing at most one center has mass at most $\max_i t_i=o(1)$. Taking the limit gives $\lambda^*(B_r)\le Cr^{1/3}$ locally, in particular $\lambda^*$ has no atoms. The rescaled cut measures converge to $2\pi\lambda^*$ by the uniform asymptotics of their masses and their vanishing diameters. In the conformal chart $\Psi_j$, the equations \eqref{P-eq:ghostpde} hold for $V_{\pm,j}$ with the same local bounds on the volume terms. The subtracted constant has zero Laplacian. The divergence terms satisfy
\begin{equation}\label{P-eq:strongB}
 \|B_\pm\|_1=o(T),\qquad \|B_\pm\|_2=o(1),\qquad
 \|B_\pm\|_\infty\le C/T .
\end{equation}
Indeed the union of the disks of radius $K\tau_i$ has area $o_K(T^2)$ in the chart by \eqref{P-eq:localS}. Elsewhere the field is bounded by $C T^2(|\nabla V_{\pm,j}|+|\nabla V_{\pm,j}|^3)$. On the complement, $\lim_{K\to\infty}\limsup_{j\to\infty}T\|\nabla V_{\pm,j}\|_\infty=0$ by the exterior slope estimate. The uniform local $L^2$ bound for the gradients therefore gives the first estimate. The second follows by interpolation. Consequently
\[
              \Delta F=2\pi\lambda^*,\qquad \Delta C=0\qquad\text{in }\mathcal D'(\R^2).
\]
The first inequality in \eqref{P-eq:windowenergy} gives $|\nabla C(\mathbf x)|^2\le C_1/R_1$ for each fixed $\mathbf x$ and $R_1>2|\mathbf x|$ by the mean value inequality. Thus $C$ is constant, and its mean over $B_1$ is zero.

For $v\in H^1_{\rm loc}(\R^2)$ let $S(v)=dv\otimes dv-\tfrac12|\nabla v|^2{\rm Id}$. We claim
\begin{equation}\label{P-eq:windowstress}
 S(V_{\pm,j})\ \longrightarrow\ S(\pm F)\ \text{in }\mathcal D'(\R^2),
 \qquad \Div S(F)=0 .
\end{equation}
Localize the potential representation of \eqref{P-eq:ghostpde} by a smooth cutoff. The gradients of the divergence potentials tend to zero in $L^2$ by \eqref{P-eq:strongB}, as do the volume gradients locally. The cut potentials converge in $L^1_{\rm loc}$ by approximation of the logarithm in $L^1_{\rm loc}$ and the uniform local mass bound. Interior estimates thus give smooth local convergence of the harmonic remainders.
To pass to the limit in the complex squares of the cut gradients, apply~\eqref{D-eq:rowCauchy}. The symmetrized kernel is bounded and continuous off the diagonal. After localization, the product measures converge weakly to the product of the limiting cut measure with itself. Since $\lambda^*$ has no atoms, this product assigns zero mass to the diagonal. We can therefore omit a closed neighborhood of the diagonal and then let it shrink. The cut gradients are locally bounded in $L^2$ by subtraction, so their cross terms with the other gradients also pass to the limit. The real and imaginary parts give the asserted convergence of the trace-free stresses.

For the second claim lift $Y\in C_c^\infty(\R^2,\R^2)$ horizontally via $d\Psi_j(Y)$ and extend the field by zero outside the chart. Its physical size is $O(b)$ and its covariant derivative is bounded. Subtract the variation of two copies of $P$ and divide by $T^2b^2$. The core and disk divergences contribute $o(1)$ by \eqref{P-eq:localS}, and the curvature pairings contribute $O(\|H\|_2/T)$ by \eqref{P-eq:localgrad} and the core area. The quadratic trace-free gradient pairing rescales exactly in the conformal chart. The fourth-order slope error tends to zero by the split used in \eqref{P-eq:strongB}. The mixed and pure fourth-order height errors contribute $O(T^2)$. Since the divergence integrates to zero, we may replace $w_\pm^2$ by $w_\pm^2-(\mu_j^0)^2$ in the quadratic height term. The remainder after division is $O(b)$ by the local $L^1$ bounds and $\|w_\pm\|_\infty=O(T)$. This gives the second equation in \eqref{P-eq:windowstress} by the first.

The two equations $\Div S(F)=0$ are the distributional Cauchy--Riemann equations for $(F_x-\mathrm i F_y)^2\in L^1_{\rm loc}(\R^2)$. By Weyl's lemma this function is holomorphic on $\R^2$. Its absolute integral over $B_{R_1}$ is $O(R_1^2)$ by \eqref{P-eq:windowenergy}, so it is constant by the mean value bound and Liouville's theorem. The sign in that estimate can differ from $\operatorname{sign}y$ only in
$|y|\le C(1+R_1^{2/3})$ on $B_{R_1}$ for large $j$, by \eqref{P-eq:ghostcurve} and \eqref{P-eq:latitude}. Thus
\[
 \int_{B_{R_1}}\big|\nabla F-\tfrac12\operatorname{sign}(y)e_y\big|^2
 \le C(R_1+R_1^{5/3})=o(R_1^2)\quad(R_1\to\infty).
\]
By Cauchy--Schwarz, the average over $B_{R_1}$ of the absolute difference between $(F_x-\mathrm i F_y)^2$ and $-1/4$ tends to zero. Thus the constant is $-1/4$, so $\nabla F=\pm e_y/2$ almost everywhere. The last estimate excludes either constant choice of sign. Since $F_x=0$ and $\Delta F=2\pi\lambda^*\ge0$, the function $F$ has a representative convex in $y$ alone. The derivative of this representative is nondecreasing. Hence for some $h\in\R$ we have
\begin{equation}\label{P-eq:windowV}
 \boxed{\displaystyle F=A_0+\tfrac12|y-h|,\qquad
 \lambda^*=\frac1{2\pi}\dd x\big|_{y=h},\qquad A_0\ge0 .}
\end{equation}

\subsubsection{Convergence of the minima and the Dirichlet measures}
The limiting heights determine the minimizing latitude. Testing each graph equation with the corresponding height determines the Dirichlet energy concentrated at that latitude.
On fixed rectangles the elementary inequality
\[
 \int\sup_y |v(x,y)|^2\dd x
 \le C\|v\|_2\big(\|v\|_2+\|\partial_yv\|_2\big)
\]
applied to $F_j-F$ gives $F_j\to F$ strongly in $L^2(I;C^0(\overline J))$ on each bounded rectangle $I\times J$. Include all the minimizing latitudes for the chosen bounded $x$ interval and $h$ in the rectangle. The limit in \eqref{P-eq:windowV} has a unique minimum with slope magnitude $1/2$ on either side. Thus locally in $L^2_x$,
\begin{equation}\label{P-eq:windowmin}
 \frac{d_*}{Tb}\longrightarrow A_0,\qquad
 \frac{\operatorname{arctanh}c(\theta_j+bx)-\operatorname{arctanh}c_0(\theta_j)}b
 \longrightarrow h .
\end{equation}
In particular $\sigma\to\operatorname{sign}(y-h)$ strongly in $L^p_{\rm loc}(\R^2)$ for every $1\le p<\infty$.

The traces of the gradient tensors may concentrate along the line $y=h$. Testing against functions in $C_c(\R^2)$, we obtain the weak convergence of Radon measures
\begin{equation}\label{P-eq:windowtrace}
 \sum_\pm |\nabla V_{\pm,j}|^2\dd x\dd y
 \ \rightharpoonup\
 2|\nabla F|^2\dd x\dd y+2A_0\dd x\big|_{y=h}.
\end{equation}
For $\phi\in C_c^\infty(\R^2)$, test the rescaled scalar equations with $\phi V_{\pm,j}$ and add. For each fixed $j$ these functions are locally Lipschitz, so smooth approximations converge both in $H^1$ and uniformly on compact sets. By the local estimates the volume and divergence terms are $o(1)$. On a larger disk the local $L^1$ estimate and the Lipschitz bound $C/T$ imply $|V_{\pm,j}|\le C_\phi/T$ on $\supp\phi$. The uniform slope bound in physical coordinates then implies that the values of $\phi V_{\pm,j}$ on either cut differ from their common value at the center by $O_\phi(t_i)$. Thus~\eqref{P-eq:imbalance} bounds the sum of the cut terms by
\[
 C_\phi\sum_i t_i^2+
 \frac{C_\phi}{T^2 b}\sum_i(\tau_i^2+\tau_i\|H\|_{L^2(M_i)})
 =o(1)
\]
since on a fixed enlargement $S_{\rm loc}=\sum_i\tau_i^2=o(T^2b^2)$ by \eqref{P-eq:localS}. The mixed sum is bounded by $\sqrt{S_{\rm loc}}\|H\|_2=o(T^2b)$ by Cauchy-Schwarz. The limit is
\[
 -2\int_{\R^2}F\nabla F\cdot\nabla\phi
 =2\int_{\R^2}\phi|\nabla F|^2+2 A_0\int_\R\phi(x,h)\dd x,
\]
by integration on the two half-planes and \eqref{P-eq:windowV}. This proves \eqref{P-eq:windowtrace}. In particular, if $A_0=0$ the gradients converge strongly in $L^2_{\rm loc}$, and on any bounded rectangle $B$ in the scaled chart
\begin{equation}\label{P-eq:windownone}
 \int_{\Psi_j(B)}\mathcal E_*\dP=o({\mathfrak w}b).
\end{equation}
The gradient estimate follows from strong convergence and \eqref{P-eq:windowmin}. For the squared heights, integrate the bound in \eqref{P-eq:wbound} across the vertical thickness $O(b)$ of the rectangle to obtain $O({\mathfrak w}b^2)$.

\subsubsection{Identification of the constant term}
The pressure gives the value of $F$ on the limiting line of necks.
For a test $\eta_j(\theta)=\eta((\theta-\theta_j)/b)$, $\eta\in C_c^\infty(\R)$, the pressure has the expansion
\begin{align}
 \chi\int \eta_j P_j\dd\theta
 &=4k\int\eta_j
       \frac{1-c^2}{(1+k^2c^2)^{3/2}\sqrt{1+k^2}}d_*\dd\theta \notag\\
 &\quad+\sum_\pm\int_P\eta_j
 \left((G_\pm\cdot e_\theta)^2-\tfrac12|G_\pm|^2+u_\pm^2\right)\dP
 +o({\mathfrak w}b).
 \label{P-eq:windowflux}
\end{align}
Here $u_\pm,G_\pm$ are the height and slope errors of Section~\ref{P-sec:moveglobal}. For each reference the integral of the area density in $z$ is exactly $2$, as is seen by integrating $\sqrt{1+k^2}(1+k^2 z^2)^{-3/2}$. The reference angular derivative is zero. In the linear area variation the reference momentum has only a vertical component $k\psi/(b_{kz}^3\sqrt{1+k^2})$. On each meridian integration by parts gives minus that component times $2d_*$ for each sheet. Taking $4$ minus the area contribution reverses the sign. The quadratic expansion follows from the graph identity for $N_\theta^2$ in Section~\ref{P-sec:moveglobal}. Estimate \eqref{P-eq:localS} allows the replacement of the cores and the Taylor remainders on these sectors with total error $o({\mathfrak w}b)$. No derivative of $\eta_j$ is taken.

Divide \eqref{P-eq:windowflux} by ${\mathfrak w}b=T^2 b^2$. Its left side converges by \eqref{P-eq:pressurelimit} to
$\lambda_0(2\rho(\theta_0)+p_{\rm reg}(\theta_0))\int\eta$. The first term on the right converges to $2A_0\int\eta$ by \eqref{P-eq:windowmin}. We verify that the second term gives exactly $\lambda_0 p_{\rm reg}(\theta_0)\int\eta$.
\begin{enumerate}
\item On compact sets of the scaled plane the height terms vanish by \eqref{P-eq:wbound}. The gradient terms are the angular components of trace-free stresses after subtracting the reference gradients. For the original quadratic expressions in the gradients use \eqref{P-eq:windowstress}. For the cross terms use weak convergence of the gradients and strong convergence of the signs by \eqref{P-eq:windowmin}. In the limit the two gradients $\pm\nabla F$ agree with their signed references $\pm\operatorname{sign}(y-h)e_y/2$. The difference stresses therefore give zero. This argument applies with a smooth cutoff in $y$, one on $|y|\le \Lambda$ and zero on $|y|>2\Lambda$.
\item In the remaining band $|z|<\eta_0$ on the support of $\eta_j$, the distance $|z-c_0(\theta)|$ is at least $\Lambda b/2$ when $\Lambda$ is large in terms of that support. For the upper endpoint use $2\eta_0$ in Lemma~\ref{P-lem:movetail}. Thus the absolute contribution is bounded by $C_\eta/\Lambda+C_\eta\eta_0\log^2(2/\eta_0)$.
\item On the fixed caps $|z|\ge\eta_0$ use the strong $C^1$ convergence in Section~\ref{P-sec:strip}. The remaining regular integrals converge uniformly in longitude to the full regular contribution as $\eta_0\downarrow0$. Indeed each $\nabla U_\pm$ is $H^1$ in a strip about the equator by \eqref{P-eq:globaltrans}. The map from longitude to its $L^2_z$ slice is continuous there with compact image, which gives uniform absolute continuity of the squared slice integrals.
\end{enumerate}
Pass first to the surface limit, then let $\Lambda\to\infty$ and $\eta_0\downarrow0$. The regular terms cancel and yield
\begin{equation}\label{P-eq:read}
                       \boxed{A_0=\lambda_0\rho(\theta_0).}
\end{equation}

\subsubsection{Excluding a larger width and a vanishing pressure}
We apply \eqref{P-eq:read} at a longitude maximizing the local energy.
If $b/a\to\infty$, then $\lambda_0=0$ and $A_0=0$ for every sequence of longitudes after extraction. Take a maximizing longitude in \eqref{P-eq:selection}. The term $T\int_{I_b}d_*$ is $o({\mathfrak w}b)$ by \eqref{P-eq:windowmin}. Use \eqref{P-eq:windownone} on a fixed inner rectangle, Lemma~\ref{P-lem:movetail} on the remainder of a thin band, and the cap convergence with $\chi/{\mathfrak w}\to0$ elsewhere. The same order of limits as above gives $\mathcal N(I_b)=o({\mathfrak w}b)$. This contradicts equality in \eqref{P-eq:selection}. Hence
\[
                         a\le b\le C a.
\]
If $\rho\equiv0$ the same argument applies, since the regular limits vanish by \eqref{P-eq:movezero}. Thus $\sup_\theta\mathcal N(I_b(\theta))=o({\mathfrak w}b)$. Covering by $O(1/b)$ intervals gives $R+TI=o({\mathfrak w})=o(\chi)$, contradicting \eqref{P-eq:chi} and $8\pi-\operatorname{Area}(M)=o(\chi)$ from \eqref{P-eq:movezero}. This proves that $\rho$ is nonzero. Its zero set has at most one point.

\subsection{The logarithmic contribution of one neck}\label{P-sec:finish}
At each neck center the two extensions agree, so their separation vanishes. The $L^2$ convergence in~\eqref{P-eq:windowmin} alone does not determine the minimum at a prescribed longitude. We therefore compare the separation at the center with its average over a small disk.

Choose any neck $i=i(j)$ on each $M_j$ and use the chart $\Psi_j$ of Section~\ref{P-sec:window} with $\theta_j=\theta_i$. By Proposition~\ref{P-prop:ghost} the rescaled centers $X_j=(0,y_i)$ stay bounded. Pass to a subsequence on which $\theta_i\to\theta_0$, $X_j\to X_0=(0,y_0)$, $a/b\to\lambda_0$ and $F_j\to F$ in $L^2_{\rm loc}(\R^2)$ as in Section~\ref{P-sec:window}. We claim that
\begin{equation}\label{P-eq:pin}
 \boxed{\displaystyle
 L\,\frac{\tau_i}{T b}\ \longrightarrow\
 \lambda_0\rho(\theta_0)+\tfrac12|y_0-h| .}
\end{equation}

Taking half the difference of the rescaled graph equations as in~\eqref{P-eq:ghostpde} gives
\[
 \Delta F_j=\Lambda_j+q_j+\Div B_j,\qquad
 \Lambda_j=\frac{1}{2Tb}(\Psi_j^{-1})_\#(\lambda_++\lambda_-).
\]
Both cut measures enter with a plus sign. For the remaining terms, \eqref{P-eq:ghostpde} and~\eqref{P-eq:strongB} give on each fixed disk
\[
 \|q_j\|_2=O(b+\delta_H),\qquad
 \|B_j\|_1=o(T),\qquad \|B_j\|_\infty=O(1/T).
\]
Fix a small $\delta>0$. For $r=|X-X_j|<\delta$ put
\[
 K_\delta(r)=\log(\delta/r)-\tfrac12+\frac{r^2}{2\delta^2}
\]
and set $K_\delta=0$ for $r\ge\delta$. Both $K_\delta$ and its radial derivative vanish at $\delta$, so $\Delta K_\delta=2\delta^{-2}\mathbf 1_{B_\delta(X_j)}-2\pi\delta_{X_j}$. Since $F_j(X_j)=0$, we obtain
\[
 \frac1{\pi\delta^2}\int_{B_\delta(X_j)}F_j\dd X
 =\frac1{2\pi}\left(\int K_\delta\dd\Lambda_j+
 \int K_\delta q_j\dd X-\int\nabla K_\delta\cdot B_j\dd X\right).
\]
To justify this test, fix $j$ and replace $K_\delta$ by $K_\delta(\varepsilon)$ on $r<\varepsilon$. First approximate this truncated kernel by smooth tests and pass to the limit with $\varepsilon$ fixed. The jump in the radial derivative contributes $-2\pi(1-\varepsilon^2/\delta^2)$ times the mean of $F_j$ on the inner circle. This tends to $-2\pi F_j(X_j)$ as $\varepsilon\downarrow0$. The cuts avoid $X_j$, and the kernels and their gradients converge in $L^2$ and $L^1$, respectively. Since $\|K_\delta\|_2\le C\delta$ and $|\nabla K_\delta|\le1/r$, the last two integrals are bounded in absolute value by
\[
 C\delta\|q_j\|_2+C\|B_j\|_1^{1/2}\|B_j\|_\infty^{1/2}=o(1),
\]
where we split the integral of $|B_j|/r$ at radius $(\|B_j\|_1/\|B_j\|_\infty)^{1/2}$ if $B_j\ne0$.

Let $\Lambda_j'$ be $\Lambda_j$ with the cut of neck $i$ removed. On bounded sets $\dist_P(\Psi_j(X),\Psi_j(Y))=(1+o(1))b|X-Y|$ uniformly, since the rescaled metric converges smoothly on a fixed enlargement containing the minimizing geodesics. Since the enlarged neck disks are disjoint, any other cut meeting $B_s(X_j)$ has its center within distance $Cbs$ of $p_i$ on $P$. If such a cut exists, the closed disk of that radius about $p_i$ contains at least two centers. Thus for $0<s\le\delta$ with $C\delta\le1$, Lemma~\ref{P-lem:sub} gives $\Lambda_j'(B_s(X_j))\le Cs^{1/3}$. If the disk meets no other cut, its $\Lambda_j'$-mass is zero. As $0\le K_\delta(r)\le\log(\delta/r)$ for $r<\delta$,
\[
 0\le\int K_\delta\dd\Lambda_j'
 \le\int_0^\delta\Lambda_j'(B_s(X_j))\frac{\dd s}{s}\le C\delta^{1/3}.
\]

On the chosen cut $r=(3+o(1))Tt_i$, where $t_i=\tau_i/(Tb)$. Its mass under $\Lambda_j$ is $2\pi\widehat t_i$, with
\[
 \widehat t_i=\frac{\lambda_{+,i}(C_i)+\lambda_{-,i}(C_i)}{4\pi Tb}
             =(1+o(1))t_i .
\]
Since $\max_i t_i=o(1)$ by~\eqref{P-eq:localS}, its contribution to the disk average is
\[
 \widehat t_i\log(1/T)+O\big(t_i(1+|\log\delta|+|\log t_i|)\big)
 =\widehat t_i\log(1/T)+o(1)
\]
for each fixed $\delta$. The disk averages converge to the average of $F$ on $B_\delta(X_0)$ by local $L^2$ convergence and $X_j\to X_0$. Since $F$ is $\tfrac12$-Lipschitz by~\eqref{P-eq:windowV},
\[
 \limsup_{j\to\infty}\left|\widehat t_i\log(1/T)-F(X_0)\right|
 \le C\delta^{1/3}+\delta/2 .
\]
Letting $\delta\downarrow0$ gives $\widehat t_i\log(1/T)\to F(X_0)$. Now that this product is bounded, $\widehat t_i/t_i\to1$ and $t_i\to0$ give $Lt_i\to F(X_0)$. This proves~\eqref{P-eq:pin} by~\eqref{P-eq:windowV} and~\eqref{P-eq:read}.

Fix the subsequence defining the angular defect density $\rho$. Since $a\le b\le Ca$, every sequence of necks admits a further subsequence as above with $\lambda_0>0$. By~\eqref{P-eq:pin} and continuity of $\rho$,
\[
 \frac{L\tau_i}{Ta}-\rho(\theta_i)\longrightarrow
 \frac{|y_0-h|}{2\lambda_0}\ge0 .
\]
Choosing indices that maximize the first term or minimize the difference gives, respectively,
\begin{equation}\label{P-eq:uniformpin}
 \max_i \frac{L\tau_i}{T a}=O(1),\qquad
 \min_i\left(\frac{L\tau_i}{T a}-\rho(\theta_i)\right)\ge-o(1).
\end{equation}

\begin{theorem}[Exclusion of a doubly covered sphere]\label{thm:excluded}
Let $g_j\to\infty$ and let $f_j\colon\Sigma_{g_j}\to S^3$ be smooth conformal immersions satisfying $\mathcal W(f_j)=\beta_{g_j}$ and \eqref{eq:centerintro}. Then $|f_j|$ cannot converge weakly on $G_2(S^3)$ to $2|P|$ for a great sphere $P\subset S^3$.
\end{theorem}
\begin{proof}
Suppose $|f_j|\rightharpoonup2|P|$ and put $n=g_j+1$. By~\eqref{eq:Lawson} and~\eqref{eq:lowerD}, $\beta_{g_j}<8\pi$ and $n(8\pi-\beta_{g_j})\ge c_*>0$ for large $j$. Thus the $f_j$ are embedded Willmore immersions satisfying~\eqref{D-eq:setting} and~\eqref{D-eq:competitive}.

Theorem~\ref{D-thm:main} gives exactly $n$ necks. In the coordinates of Proposition~\ref{prop:seven}, pass to a subsequence on which $n^{-1}\sum_{i=1}^n\delta_{\theta_i}$ converges weakly to $\nu$. By the same proposition, $\nu$ is not a Dirac mass. Since $\rho$ is continuous, nonnegative and has at most one zero, there is an open arc $J\subset\Gamma$ with $\nu(J)>0$ and $\min_{\overline J}\rho>0$.

By weak convergence, at least $cn$ necks have longitude in $J$ for some $c>0$ and all large $j$. Choose a neck $i$ with the smallest waist radius among them. Its radius is at most the average over these necks, hence $\tau_i\le T/(cn)$. By~\eqref{P-eq:uniformpin} and $a=\chi/T^2\ge(8\pi-\beta_{g_j})/T^2$,
\[
 0<\min_{\overline J}\rho
 \le\rho(\theta_i)\le\frac{L\tau_i}{Ta}+o(1)
 \le\frac{L}{cna}+o(1)
 \le\frac{T^2 L}{cc_*}+o(1)\longrightarrow0 ,
\]
a contradiction.
\end{proof}

\section{The geometry near the intersection circle}\label{sec:transverse}
By Theorems~\ref{thm:normalization} and~\ref{thm:excluded}, the limiting varifold is the sum of two distinct great spheres. We determine their angle of intersection and the Scherk period, and estimate the distance of the necks from the intersection circle.

\subsection{The angle of intersection and the Scherk period}\label{sec:period}\label{C-sec:scope}
On the scale of the central strip the local limit may be a Scherk surface or a pair of planes. Assigning period zero to the latter gives a continuous period function determined by the longitude flux.
Throughout the comparison with Lawson set $\varepsilon=(g+1)^{-1}$.
Let $g\to\infty$ along a sequence and let $f_g\colon\Sigma_g\to S^3$ be smooth conformal embeddings minimizing $\mathcal W$ in genus $g$. Set $M_g=f_g(\Sigma_g)$ and assume
\begin{equation}\label{C-eq:hyp}
 \mathcal W(f_g)\le \mathcal W(\xi_{1,g}),\qquad \int_{S^3} x\dd\omega_{f_g}(x)=0,\qquad
 |M_g|\rightharpoonup |S_1|+|S_2|
\end{equation}
where $S_1,S_2$ are distinct great spheres. The convergence is weak on $G_2(S^3)$, with multiplicity one on each sphere. In particular $\operatorname{Area}(M_g)\to8\pi$ and $\|H_{f_g}\|_2\to0$.

Write $K=S_1\cap S_2$ and let $2\varphi\in(0,\pi/2]$ be the smaller angle between the two spheres. Fix the splitting $\R^4=\R^2_\parallel\oplus\R^2_\perp$ with $K=S^3\cap\R^2_\parallel$. Identify $S^1=\R/(2\pi\mathbb Z)$ with $K$ by $\Gamma(\theta)=(\cos\theta,\sin\theta,0,0)$. Away from $S^3\cap\R^2_\perp$ we use the diffeomorphism
\[
 S^1\times B_1(0)\longrightarrow S^3\setminus\R^2_\perp,\qquad
 (\theta,x)\longmapsto \sqrt{1-|x|^2}\,\Gamma(\theta)+x ,
\]
where $B_1(0)\subset\R^2_\perp$. We also write $\theta$ for the resulting longitude map to $S^1$.
Choose an orthonormal basis $(m_i,n_i)$ of $\R^2_\perp$ for each $i=1,2$ with $S_i=n_i^\perp\cap S^3$ and $n_1\cdot n_2=\cos(2\varphi)$. Let $\Phi_i(p,Y)=\cos Y\,p+\sin Y\,n_i$ for $p\in S_i$, $|Y|<\pi/2$. The signed distance $Y_i$ to $S_i$ and the latitude $y_i$ of the nearest point satisfy
\[
 Y_i=\arcsin(n_i\cdot x),\qquad \cos Y_i\sin y_i=m_i\cdot x.
\]
We write $g_0=dy_i^2+\cos^2y_i\dd\theta^2$, $D$ and $dA_0$ for the round metric on $S_i$, its covariant derivative and its area form. At the poles we use smooth charts on $S_i$. A normal graph is parametrized by $p\mapsto\Phi_i(p,u_i(p))$.

\begin{definition}[Admissible width]
Fix a sufficiently small $\delta_0>0$ depending on $\varphi$, and a fixed small radius $r_*>0$. A width $h>0$ is \emph{admissible} for $M_g$ if there exists a Lipschitz map $w\colon S^1\to B_{r_*}(0)\subset\R^2_\perp$ with $\Lip(w)\le C_\varphi\delta_0$ for which the following conditions hold. Put $b_i=y_i\circ w$ and $d_i=Y_i\circ w$.
\begin{enumerate}
\item For $i=1,2$ and each choice of sign there is a normal graph in $M_g$ over $\{\pm(y_i-b_i(\theta))\ge h\}\subset S_i$, including the corresponding pole. The four graphs are disjoint. Their heights $u_i^\pm$ are restrictions of smooth graph functions defined across the boundaries and satisfy $|u_i^\pm|+|Du_i^\pm|\le\delta_0$.
\item Along $y_i=b_i(\theta)\pm h$ we have $|u_i^\pm-d_i|\le\delta_0 h$.
\item The entire complement of the four graphs lies in $|x-w(\theta)|\le 2h$.
\end{enumerate}
\end{definition}

\begin{definition}[Exterior graphs and moments]
The map $w$ gives the \emph{transverse displacement} of the center curve from $K$ in the coordinates $(\theta,x)$. We call the four graphs the \emph{exterior graphs} and the closure of their complement the \emph{central region}. When the sign is immaterial we write $u_i$ for the graph height. On $|y_i-b_i(\theta)|<h$, interpolate linearly in $y_i$ between the two boundary traces. Denote the resulting Lipschitz function on $S_i$ by $\widehat u_i$. Its graph has \emph{vanishing moments} if
\[
 \int_{S_i}\widehat u_i(p)\,(1,p)\dd A_0(p)=0.
\]
\end{definition}

The width $h$ controls the distance to the center curve, whose displacement from $K$ may be much larger than $h$. At longitude $\theta_g$ and scale $r_g\downarrow0$ we center the rescaling at $(\theta_g,w(\theta_g))$ and use the coordinates
\[
 (\theta,x)\longmapsto \left(\frac{\theta-\theta_g}{r_g},\frac{x-w(\theta_g)}{r_g}\right)
 \in \R\times\R^2_\perp ,
\]
where $|\theta-\theta_g|<\pi$. If $\|w\|_\infty\to0$, the metrics $r_g^{-2}g_{S^3}$ converge in these coordinates to the Euclidean metric in $C^\infty_{\rm loc}$.

\begin{proposition}\label{C-thm:row}
Assume~\eqref{C-eq:hyp}. Then $S_1\perp S_2$ and there are admissible widths $h=h_g\asymp\varepsilon$. After conformal transformations converging smoothly to the identity and adjustment of the reference spheres, the following hold.
\begin{enumerate}
\item The central region lies in $|x-w(\theta)|\le C\varepsilon$. The boundary offsets are $\pm h+o(h)$ and the transported extensions $\widehat u_i$ have vanishing moments and uniformly small Lipschitz constants. Moreover $\|w\|_\infty+\sum_i\|\widehat u_i\|_\infty=O(\sqrt\varepsilon)$.
\item For every sequence $\theta_g\in S^1$, a subsequence of the rescalings about $(\theta_g,w(\theta_g))$ at scale $\varepsilon$ converges smoothly with multiplicity one on compact sets to a right-angle Scherk surface of primitive period $2\pi$. Its axis is parallel to the first coordinate direction and at bounded distance from the origin. Its ends are parallel to the limiting tangent planes. On the graphs $|Du_i|\to0$ and $d|\mathrm{II}|=O(1)$ whenever $d=|y_i-b_i(\theta)|$ satisfies $d/\varepsilon\to\infty$. Convergence away from $K$ is smooth on compact sets.
\item For the transformed immersions $f$ with image $M$,
\[
 \int_M H^2\dd A=o(\varepsilon),\qquad
 \omega_f\rightharpoonup\Gamma_\#\left(\frac{\dd\theta}{2\pi}\right)
 \quad\text{as measures on }S^3 .
\]
\end{enumerate}
\end{proposition}

\subsubsection{Compactness under rescaling}\label{C-sec:compact}
The area ratios of all blow-ups are bounded by the maximal density of the limit in \eqref{C-eq:hyp}.

\begin{lemma}\label{C-lem:compact}
For every ball in $\R^4$ one has $\operatorname{Area}(M_g\cap B_r(a))\le Cr^2$. If $a_g\to a$ in $S^3$ and $\rho_g\downarrow0$, put $D_g(y)=(y-a_g)/\rho_g$ and $\widetilde f_g=D_g\circ f_g\colon\Sigma_g\to D_g(S^3)$. The varifolds $(D_g)_\#|M_g|$ are locally precompact on $G_2(\R^4)$. Every nonzero limit $V$ is stationary, integral and cyclic in $T_aS^3=a^\perp$, with
\[
 \lim_{L\to\infty}\frac{\|V\|(B_L(0))}{\pi L^2}\le2.
\]
Along each convergent subsequence the supports converge locally in Hausdorff distance. Convergence is smooth and graphical on compact subsets of the multiplicity-one regular set. Both conclusions also hold in \eqref{C-eq:hyp}.
\end{lemma}
\begin{proof}
Apply \eqref{eq:normsimon} to $M_g\subset\R^4$ with Euclidean trace mean curvature $\HH=2HN-2f$. Its squared $L^2$ norm is $4\mathcal W(f_g)$. With $\mu=\mathcal H^2\lfloor M_g$ the middle term in \eqref{eq:normsimon} has absolute value at most $\|\HH\|_2\sqrt{\mu(B_r(a))}/(2r)$. Comparing with the value at infinity gives the quadratic area bound. Thus $\|\HH\|_{L^2(B_R(a),\mu)}\le C(\|H\|_2+R)$, and for $R\le1$,
\begin{equation}\label{C-eq:ratio}
 \frac{\mu(B_r(a))}{r^2}
 \le\frac{\mu(B_R(a))}{R^2}+C(\|H\|_2+R),\qquad 0<r<R .
\end{equation}
For each $L>0$ let $\mu_g$ be the area measure of $\widetilde f_g$. Then
\[
 \mu_g(B_L)\le CL^2,\qquad
 \|\HH_{\widetilde f_g}\|_{L^2(B_L,\mu_g)}
 =\|\HH_{f_g}\|_{L^2(B_{L\rho_g}(a_g),\mu)}
 \le C(\|H_{f_g}\|_2+\rho_g L)\to0 .
\]
After rotations tending to the identity, the ambient spheres $D_g(S^3)$ converge in graph coordinates to $a^\perp$ in $C^\infty_{\rm loc}$. The first variations therefore tend to zero in total variation on compact sets. The limit is integral by Allard compactness and cyclic by White~\cite[Theorem~3.3]{White}, since the approximating surfaces are closed. Apply~\eqref{C-eq:ratio} at $a_g$ with $r=L\rho_g$. Pass to the limit at continuity radii $L$ for $\|V\|$ and $R$ for the original varifold limit. Comparison with concentric balls about $a$ shows that the mass in the outer ball tends to the mass of $|S_1|+|S_2|$ in $B_R(a)$. Letting $R\downarrow0$, we obtain $\|V\|(B_L(0))/L^2\le2\pi$. The assertion at infinity follows by monotonicity.

Before rescaling, the convergence of supports and the smooth convergence on the multiplicity-one regular set follow from Lemma~\ref{lem:normregular}. After rescaling, we use its proof in normal coordinates on $D_g(S^3)$, where the ambient metrics converge smoothly to the Euclidean metric on fixed balls. The inverse radius $\rho_g$ replaces $b$ in the estimate for the radial component of the Euclidean mean curvature. Thus the error in~\eqref{C-eq:ratio} on a fixed ball of radius $R$ is $O(\|H_{f_g}\|_2+\rho_g R)$, and the interior estimates for the graphical disks are uniform in $g$.
\end{proof}

\begin{lemma}\label{C-lem:cone}
Every nonzero limit in Lemma~\ref{C-lem:compact} is a multiplicity-one plane, the sum of two affine planes (possibly coincident), a catenoid, or a singly periodic Scherk surface.
\end{lemma}
\begin{proof}
By White's theorem, cyclicity also passes to tangent cones and to limits of dilations at infinity. Lemma~\ref{lem:normcone} applies to both. If a point has density two, equality in stationary monotonicity makes the entire varifold a cone about that point. Otherwise the support is smooth of multiplicity one everywhere. Each component is properly embedded and complete since the support is closed and locally a single sheet. For a nonflat component a cone at infinity has density two, since density one would force a plane by monotonicity. There can be no other component, and Bi~\cite[Theorem~1.1]{Bi} gives a catenoid or a singly periodic Scherk surface. If every component is flat there are at most two.
\end{proof}
\subsection{Choice of width and graph moments}\label{C-sec:scale}
We choose $h$ in the coordinates of~\eqref{C-eq:hyp} before imposing the moment conditions.
For every sufficiently small fixed $h>0$, Lemma~\ref{C-lem:compact} gives admissibility with $w=0$ for large $g$. On a fixed smooth embedded surface the infimum of admissible widths is positive. Otherwise, at one longitude, boundary points on the two different spheres would approach the same point with normals in disjoint neighborhoods of the prescribed unoriented normals. Choose an admissible $h$ with ratio to this infimum tending to one. Then $h\to0$ and $\|w\|_\infty\to0$. Indeed a sequence of centers bounded away from $K$ would give the same contradiction by smooth one-sheet convergence off $K$.

\subsubsection{Elimination of the constant and first spherical harmonics}

On the interpolation strip the derivative in $\theta$ of $(y_i-b_i(\theta)+h)/(2h)$ multiplies a height difference of at most $2\delta_0 h$. Thus the interpolated graph has slope $O_\varphi(\delta_0)$ and the part over the strip has area $O(h)$. To make the moments vanish, apply $B_vR$ to both graphs, where $R$ varies through rotations in a local slice transverse to the one-dimensional stabilizer of the ordered pair. Here $B_v=F_{-v}$ in~\eqref{eq:Fa} for $v\in\R^2_\perp$. Vary the second reference normal in $\R^2_\perp$. At an orthogonal pair we allow $\varphi$ to vary on both sides of $\pi/4$. At the round pair the derivative of the signed graph height is
\[
 v\cdot n_i+(\dot n_i-\Omega n_i)\cdot f,\qquad \Omega=\dot R .
\]
The constants have rank two. If both linear harmonics vanish, the inner product of the two normals is unchanged to first order. Its derivative in $\varphi$ is $-2\sin(2\varphi)\ne0$. Thus $\dot\varphi=0$ and $\Omega$ lies in the Lie algebra of the stabilizer. Our choice of complement forces $\Omega=0$, so the derivative has rank eight.

For Lipschitz graphs, write $G_i(p)=\Phi_i(p,\widehat u_i(p))$ and let $\pi_i$ be nearest-point projection onto the new reference sphere. Identify each new sphere with its limit by a rotation tending to the identity. The map $\pi_i B_v R G_i$ is a small Lipschitz perturbation of the identity, locally bi-Lipschitz and globally one-to-one by degree one. Pull the moments back to the original sphere. Parameter differentiation now acts only on smooth coefficients and the area Jacobian, with the original height and its weak derivatives fixed. The derivative of the moment map differs from the invertible matrix at the round pair by $O_\varphi(\delta_0)+o(1)$ in a shrinking parameter ball. The moments at zero tend to zero by uniform convergence of the graph heights. The contraction mapping theorem gives parameters of size $\eta=o(1)$ for which all eight moments vanish.
Transport the centers and boundary curves by this same map. Near $K$ the change of coordinates differs from the identity by $O(\eta)$ in $C^1$. At equal old longitude a boundary point and its center are $O(h)$ apart, so their new longitudes differ by $O(\eta h)$. The longitude maps are bi-Lipschitz since the old slopes are bounded. Restoring equal longitudes changes the transverse center by $O_\varphi(\delta_0\eta h)$. The signed offsets on each base are therefore $\pm h+O(\eta h)$ even if $\eta/h\to\infty$. In the new coordinates we use offsets of absolute value between $h/2$ and $2h$, uniformly bounded boundary slopes and containment within $Ch$ of the center.

Write $f=B_vR\circ f_g$ and $M=f(\Sigma_g)$. Henceforth $w,b_i,S_i,u_i$ denote the transported data. The functions $\widehat u_i$ are the heights of the transported extensions and have vanishing moments. We invoke near-minimality of $h$ only in the original coordinates.

\begin{lemma}\label{C-lem:lowerwidth}
There are constants $c_0,C>0$ independent of $g$ such that $\varepsilon\le Ch$ and
\begin{equation}\label{C-eq:pre}
 8\pi-\mathcal W(f)+\int_M H^2\dd A+c_0\sum_i\|\widehat u_i\|_{H^1(S_i)}^2\le Ch .
\end{equation}
\end{lemma}
\begin{proof}
The sum of the areas of the two interpolated graphs is bounded above by $\operatorname{Area}(M)+Ch$. Expanding their area densities at zero shows that their excess over $8\pi$ is
\[
 \tfrac12\sum_i\int_{S_i}(|D\widehat u_i|^2-2\widehat u_i^2)\dd A_0
   +O_\varphi(\delta_0^2)\sum_i\|\widehat u_i\|_{H^1}^2.
\]
The vanishing moments and~\eqref{eq:sphere-gap} bound the quadratic term below by $\tfrac27\sum_i\|\widehat u_i\|_{H^1}^2$. Taking $\delta_0$ sufficiently small gives \eqref{C-eq:pre}. By \eqref{eq:Lawson}, $8\pi-\mathcal W(f)\ge c\varepsilon$ for large $g$, proving $\varepsilon\le Ch$.
\end{proof}
Since $B_vR$ tends uniformly to the identity and $Q_f=(B_vR)_\#Q_{f_g}$, the first moment of $\omega_f$ is $o(1)$.

\subsection{Energy on a meridian}\label{C-sec:meridian}
The bound~\eqref{C-eq:pre} allows concentration on short arcs. To estimate the energy on each meridian we control the gradients of the interpolated heights in $L^{4/3}$ on disks centered on the strip.

\subsubsection{The weak equation across the interpolation strip}

The uniformly bi-Lipschitz coordinates $(\theta,z)$, $z=y_i-b_i(\theta)$, serve only to identify neighborhoods of the strips on the two spheres and to define convolution. All differential operators on either sphere are taken with respect to its smooth metric $g_0$. Fix small $R_0>0$. For $h\le R\le R_0$ let $B_R(\theta_0,b_i(\theta_0))$ denote a disk in smooth conformal coordinates with uniformly controlled metric and inverse metric. The coordinates may be taken to be rotated stereographic charts centered at the indicated points. Put $p_0=4/3$ and
\[
 G(R)=\sup_{\theta_0}\sum_i\|D\widehat u_i\|_{L^{p_0}(B_R(\theta_0,b_i(\theta_0)))} .
\]
We write $C_0R$ for a fixed enlargement of the radius, chosen independently of $h,R,\delta_0$. For estimates at radius $C_0R$ use the same definition of $G$ on the enlarged range. Constants may depend on the limiting angle.

\begin{lemma}\label{C-lem:weak}
For either $i$, every such disk $B_R\subset S_i$ and every $\phi\in C^\infty_c(B_R)$,
\begin{equation}\label{C-eq:weak}
 \left|\int D\widehat u_i\cdot D\phi\dd A_0\right|
 \le C\left(\delta_0 G(C_0R)+\sqrt h R^{3/2}+(hR)^{3/4}\right)
       \|D\phi\|_{L^4}.
\end{equation}
\end{lemma}
\begin{proof}
By homogeneity take $\|D\phi\|_4=1$. The scaled Sobolev inequality gives $\|\phi\|_\infty\le CR^{1/2}$. On an exterior graph write $u=u_i^\pm$ and let $\eta_0$ be the outward unit conormal to the base domain. Set
\[
 B_u=(1+|Du|^2/\cos^2u)^{1/2},\quad
 \beta=(Du/B_u)\cdot\eta_0,\quad
 S_u=\cos^2u\,B_u g_0-Du\otimes Du/B_u .
\]
Orient the graph towards increasing $Y_i$. The area density $\mathcal L=\cos^2u\,B_u$ has derivative $Du/B_u$ in the gradient variable. A unit height variation has normal component $1/B_u$. The first variation and the product rule for $S_u=\mathcal L g_0-Du\otimes\partial_{Du}\mathcal L$ therefore give
\begin{align}
 \operatorname{div}(Du/B_u)
 &=2H\cos^2u-\frac{\sin u(2\cos^2u+|Du|^2)}{\cos u\,B_u},\label{C-eq:graph}\\
 \operatorname{div} S_u&=-2H\cos^2u\,Du .\label{C-eq:stress}
\end{align}
When we test~\eqref{C-eq:graph} with $\phi$, the interior terms on the right contribute $O(\sqrt h\,R^{3/2})$ by \eqref{C-eq:pre} and Cauchy--Schwarz. Replacing $Du/B_u$ by $Du$ contributes $O(\delta_0^2 G(C_0R))$. On the interpolation strip, H\"older's inequality and the slope bound give $O((hR)^{3/4})$. It remains to estimate the sum of the two conormal integrals of $\phi\beta$.

Extend $\phi$ by zero and pull it back to the $(\theta,z)$ coordinates. Let $\mathcal B$ be its convolution with a smooth product kernel of mass one and support in $(-h,h)^2$. Write $b(\theta)=\mathcal B(\theta,0)$. Then
\begin{equation}\label{C-eq:average}
 \|b\|_\infty\le C R^{1/2},\qquad
 \|b'\|_4\le Ch^{-1/4},\qquad
 \sum_{I} h\sup_I |b'| \le C(R/h)^{3/4}h^{1/2}.
\end{equation}
Here we partition a fixed enlargement of the longitude projection of the disk into $O(R/h)$ intervals $I$ of length comparable to $h$. For rectangles $Q_I$ of diameter $O(h)$ with bounded overlap, differentiation of the convolution gives $\sup_I|b'|\le Ch^{-1/2}\|D\phi\|_{L^4(Q_I)}$. This proves \eqref{C-eq:average} by summation. The oscillation of $\phi$ on each rectangle is bounded by $Ch^{1/2}\|D\phi\|_{L^4(Q_I)}$ by Morrey's inequality. Since $|\beta|\le C$ and each boundary curve has length $O(h)$ over $I$, replacing $\phi$ by $b$ on both boundaries contributes $O((hR)^{3/4})$.

Write $\mathcal N$ for the central region. In a neighborhood of $\mathcal N$ define $V\in\operatorname{span}\{\nabla Y_1,\nabla Y_2\}$ by $V(Y_i)=b$ and $V(Y_{3-i})=0$, with ambient gradients in $S^3$. The Gram matrix has uniformly bounded inverse by transversality. The field has no longitude component. Over $I$, $\mathcal N$ lies in a ball of radius $Ch$ by the Lipschitz bound on $w$. Thus $\operatorname{Area}(\mathcal N\cap\theta^{-1}(I))\le Ch^2$ by Lemma~\ref{C-lem:compact}. In particular
\[
 \int_{\mathcal N}|\nabla V|\dd A
 \le C\sum_I h^2\sup_I(|b|+|b'|)\le C(hR)^{3/4}.
\]
The mean curvature term is bounded by $C\sqrt h\,(hR)^{1/2}R^{1/2}$. The first variation on $\mathcal N$ now bounds the sum of the four conormal integrals against $V$ by $C(hR)^{3/4}$. The area bound over $I$ suffices even when $I$ contains critical values of $\theta$.

For a graph over $S_k$, write $b_k^{\rm test}=b$ if $k=i$ and $b_k^{\rm test}=0$ otherwise. On the boundary of its domain decompose
\[
 V=b_k^{\rm test}\,\partial_Y\Phi_k+
             (d_p\Phi_k)_{Y\ {\rm fixed}}\,\xi .
\]
For $G=\cos^2u\,g_0+du\otimes du$ the conormal flux on the graph per base length is
\[
 \mathcal L\,G^{ab}\big(\cos^2u\,\xi_a+b_k^{\rm test}u_a\big)(\eta_0)_b
 =S_u(\xi,\eta_0)+b_k^{\rm test}\beta.
\]
All four signs reverse when we pass from the graph conormals to those of $\mathcal N$. Since the base derivative of $\Phi_k$ is taken at fixed height, $\xi$ is a smooth bounded coefficient of $(p,u)$ times $b$ and is independent of $Du$. It remains to estimate the integrals of $S_u(\xi,\eta_0)$.
Extend $\xi$ into each exterior domain. In $(\theta,z)$ coordinates, if its boundary is $z=z_\pm(\theta)$, replace $b$ by $\mathcal B(\theta,z-z_\pm(\theta))$, retaining the coefficient evaluated on the graph. The changes of coordinates are uniformly bi-Lipschitz. The extension is supported in $B_{C_0R}$, satisfies $\|\xi\|_\infty\le CR^{1/2}$ and has $\|D\xi\|_4\le C$ by the $W^{1,4}$ bound for the convolution. On the intervening strip use $b(\theta)$ times the coefficient evaluated at $\widehat u_k$. The traces then agree on both boundary curves.
Apply the divergence theorem to $S_u-g_0$ on each exterior domain, using \eqref{C-eq:stress}. Since $|S_u-g_0|\le C(u^2+|Du|^2)$, the integral containing $D\xi$ is bounded by
\[
 C\delta_0 G(C_0R)+C hR.
\]
Indeed $|Du|^2\le C\delta_0|Du|$ and $\|u^2\|_{4/3}\le C R\|u\|_8^2\le ChR$ on the disk by \eqref{C-eq:pre}. The term containing $H Du\cdot\xi$ is bounded by $C\delta_0\sqrt h R^{3/2}$. On each sphere the two remaining $g_0$ boundary integrals sum to the negative of the integral of $\operatorname{div}\xi$ over the strip. There $\|D\xi\|_4\le C$ by \eqref{C-eq:average}, the bound on $D\widehat u_k$ and the strip width. The last integral is therefore $O((hR)^{3/4})$. All uses of the divergence theorem here are on Lipschitz domains with matching traces. This proves \eqref{C-eq:weak}.
\end{proof}

\subsubsection{Gradient estimates on the exterior graphs}
We estimate the gradient in terms of the distance from the central region.
Fix $0<\sigma<1/2$, for example $\sigma=1/4$. We claim that
\begin{equation}\label{C-eq:morrey}
 R^{-3/2} G(R)\le
 C\left(\sqrt h\,R^{-\sigma}+(h/R)^{3/4}\right),\qquad h\le R\le R_0 .
\end{equation}
In conformal coordinates solve the Dirichlet problem on $B_R$ with zero boundary values and distributional Laplacian $\Delta\widehat u_i$. The estimate for the inverse of $-\Delta\colon W^{1,4/3}_0\to W^{-1,4/3}$ in gradient norms bounds the $L^{4/3}$ norm of the gradient of the solution by the coefficient on the right of~\eqref{C-eq:weak}. The difference between $\widehat u_i$ and this solution is harmonic. For $0<\kappa<1/2$, its gradient has $L^{4/3}$ norm on $B_{\kappa R}$ at most $C\kappa^{3/2}$ times the corresponding norm on $B_R$. Consequently
\[
 G(\kappa R)\le C(\kappa^{3/2}+\delta_0) G(C_0R)
     +C\left(\sqrt h R^{3/2}+(hR)^{3/4}\right).
\]
Choose $\kappa$ small, then $\delta_0$ small, so that the coefficient is at most $\frac12(\kappa/C_0)^{3/2-\sigma}$. The two powers of $R$ in the desired bound for $G$ are $3/2-\sigma$ and $3/4$. Iteration from fixed scale using \eqref{C-eq:pre} proves \eqref{C-eq:morrey}. On disks comparable to $h$ it also follows from the bounded slope.

At distance $d=|y_i-b_i(\theta)|\ge C h$ on an exterior graph, we deduce
\begin{equation}\label{C-eq:point}
 |Du_i|\le C\left(\sqrt h\,d^{-\sigma}+(h/d)^{3/4}\right).
\end{equation}
Take a disk of radius $cd$ in the exterior domain and rescale to the unit disk. The second fundamental form is bounded in these units on a smaller disk. Otherwise choose a point maximizing the product of $|\mathrm{II}|$ and the distance to the boundary. Rescale there so that $|\mathrm{II}|(0)=1$. The resulting graphs have bounded slope on expanding disks and bounded curvature on compact subsets. By the local elliptic estimates in the proof of Lemma~\ref{lem:normregular}, a subsequence converges smoothly on compact subsets of the base. By \eqref{C-eq:pre} the entire limit graph is minimal, contradicting Bernstein's theorem. Returning to the first rescaling, the equation
$\Delta_M H+|\mathrm{II}^\circ|^2 H=0$ gives $d\sup |H|\le C\sqrt h$ on an interior subdisk by the interior $L^2$ to $L^\infty$ estimate for a uniformly elliptic equation with bounded potential.

In coordinates rescaled by $d$ set $v=(u-\bar u)/d$, with $\bar u$ the disk average. On a smaller disk the leading coefficients in \eqref{C-eq:graph} are uniformly elliptic and Lipschitz by the curvature bound. Its right hand side is bounded by $C(d|H|+d|\bar u|+d^2|v|)$. We have $d|\bar u|\le C\|u\|_2=O(\sqrt h)$ and $\|v\|_4\le C\|Dv\|_{4/3}$ by the zero-mean Sobolev inequality. Interior $W^{2,4}$ estimates imply
\[
 |Du_i|\le C\bigl(\sqrt h+d^{-3/2}G(C_0d)\bigr)
\]
for $C_0d\le R_0$. Together with~\eqref{C-eq:morrey} this proves~\eqref{C-eq:point}. On fixed compact subsets of $S_i\setminus K$ the same argument with \eqref{C-eq:pre} gives $\|u_i\|_{C^1}\le C\sqrt h$, also in regular coordinates at the poles. We integrate~\eqref{C-eq:point} along a meridian towards the strip, using the slope bound on the final interval of length $O(h)$. It follows that $|u_i|\le C\sqrt h$ everywhere on the exterior graphs. The slopes tend to zero whenever $d/h\to\infty$.
At the two boundary curves on each sphere $|u_i-Y_i(w)|\le Ch$. Since $n_i\cdot w=\sin Y_i(w)$ and the matrix with rows $n_i$ has uniformly bounded inverse,
\begin{equation}\label{C-eq:center}
 \|w\|_\infty+\sum_i\|\widehat u_i\|_\infty\le C_\varphi\sqrt h .
\end{equation}
Here we used the bounded slope on the interpolation strips.
In particular for $L$ large and $d$ small we obtain the uniform estimate
\begin{equation}\label{C-eq:tail}
 \sup_\theta\frac1h\int_{Lh\le |y_i-b_i(\theta)|\le d}
       (|Du_i|^2+u_i^2)\dd y_i
 \le C\left(d^{1-2\sigma}+L^{-1/2}\right),
 \qquad L\gg1,\quad d\ll1.
\end{equation}
Indeed the squared terms in \eqref{C-eq:point} contribute at most $C\int_0^d s^{-2\sigma}\dd s$ and $Ch^{1/2}\int_{Lh}^\infty s^{-3/2}\dd s$. The latter bound uses the exponent $3/4>1/2$.

\subsection{Longitude flux and local period}\label{C-sec:period}
The flux determines the period at each longitude, independently of the position of the cut.

\subsubsection{Limits at the least admissible width}
We distinguish the possible local limits by the normals of the exterior graphs.
Fix $\theta_g\to\theta_*\in S^1$ and rescale about $w(\theta_g)$ by $h^{-1}$, writing $(\zeta,\xi)$ for the new coordinates. In the corresponding dilated ambient space the coordinate map converges in $C^\infty_{\rm loc}$ to the isometry $(\zeta,\xi)\mapsto\zeta\Gamma'(\theta_*)+\xi$. The conformal transformations tend smoothly to the identity, so the area, compactness and density estimates still apply. The boundary curves meet a bounded rescaled ball. By the lower density bound in Lemma~\ref{lem:normregular} and Lemmas~\ref{C-lem:compact} and~\ref{C-lem:cone}, a subsequence converges to a nonzero varifold on $G_2(\R^3)$.

On each of the four graphs, choose the point at longitude $\theta_g$ and signed distance $\pm Rh$ in the base latitude from $b_i(\theta_g)$, for large fixed $R$. In the rescaled coordinates there is a graph disk of radius $cR$ about that point, since $\Lip(w)$ is bounded. Its dilated curvature is bounded by $C/R$, and its slope relative to the reference plane has upper limit at most $CR^{-3/4}$ by \eqref{C-eq:point}. Single graph compactness gives a limiting smooth disk in the support even if the whole limit has several sheets. At these points $m_i\cdot\xi=\pm R$ and $|\xi|\le C(1+R)$, by differentiation of the coordinates at the origin and the slope and trace bounds. Sending $R$ to infinity gives the two distinct limiting unoriented normals $n_1,n_2$. This excludes a single plane, coincident or parallel planes and a catenoid, whose normals at infinity have only one unoriented limit.
If the limit is a pair of planes, their normals must therefore be $n_1,n_2$. In the Scherk case the points just chosen escape every tube of bounded radius about its axis as $R\to\infty$. Otherwise translating the disks by integer periods yields points in a fixed compact set where the curvature tends to zero. The same disks have radii tending to infinity and curvature uniformly tending to zero, so a subsequence gives a flat open subset of the connected nonflat minimal surface. Hence the two limiting normals are the normals of the asymptotic planes of the Scherk surface. For either model their common direction is the $\zeta$-direction. The signs of the projections $m_i\cdot\xi$ identify each of the four ends.

\begin{definition}[Period at scale $h$]
For a Scherk limit define $a>0$ by requiring that its primitive period in the $\zeta$-direction is $2\pi a$. For a transverse pair of planes let $a=0$ and take the intersection line as its axis.
\end{definition}

Both $a$ and the distance of the axis to the origin are bounded uniformly over these limits. Indeed, take two of the graph disks above, one for each $i$, with the same sufficiently large fixed $R$. Their centers are a bounded distance apart and their unoriented normals are separated by an angle bounded below. If $a\to\infty$, scaling to period $2\pi$ makes their separation tend to zero. In the compact part of the quotient the corresponding normals must then approach one another by smooth embeddedness. At infinity different ends have distinct outward ray directions, so the two points must lie on the same asymptotically flat end, again a contradiction.

If the axis escapes to infinity with $a$ bounded, both centers are far out on the ends, whose offsets from the asymptotic rays through the axis are $O(a)$. Points a bounded distance apart there can only approach the same ray. For a plane pair the two point positions bound the axis directly by transversality. As $a\downarrow0$, the Scherk ends thus converge smoothly off the limiting axis to the corresponding plane pair.

\topic{Existence of a Scherk limit.}
Suppose every limit at scale $h$ were a pair of planes. Work in the original coordinates of admissibility. In rescaled coordinates about corresponding centers the coordinate changes tend to the identity in $C^1$ on compact sets, regardless of the ratio $\eta/h$. At fixed longitude the original graphs at offsets between $3h$ and $5h$ have normal heights within $C\delta_0 h$ of the center by the trace and slope bounds. Each such point lies on a graph disk of radius $ch$ with slope at most $C\delta_0$. After rescaling, a limiting disk cannot contain a point of the other plane off the intersection line. An open piece of that plane would violate the slope bound by transversality for $\delta_0$ small. The whole disk therefore lies in the plane with the corresponding normal.
Therefore the distance of the intersection line from the rescaled center is at most $C_\varphi\delta_0$. Choose $\delta_0$ so that this is less than $1/8$. The old graph boundaries are a definite rescaled distance from the line. The graph gradients there tend uniformly to zero. Indeed, if this failed, we could first choose longitudes where the gradients stay bounded away from zero and then pass to a limit. Smooth convergence with multiplicity one at these longitudes gives a contradiction.

Define $w_*$ by the two equations
\[
 n_i\cdot w_*=\sin\left(\frac{u_i^+(\theta,b_i+h)+u_i^-(\theta,b_i-h)}{2}\right).
\]
It satisfies $\|w_*-w\|_\infty\le C_\varphi\delta_0 h$ by transversality. The chain rule for Lipschitz maps gives $\Lip(w_*)=o(1)$ from the uniform smallness of the gradients on the old boundaries. In any rescaled window, both boundary heights for a given $i$ converge, after subtracting the old center height and dividing by $h$, to the same offset of the limiting plane. Thus the intersection line passes through the origin in every limit taken about $w_*$. By smooth convergence off that line the graphs extend inwards to distances $h/2$ from the new center with heights differing from $Y_i(w_*)$ by $o(h)$ at the new boundaries. More explicitly, on
\[
 |\theta-\theta_0|\le h,\qquad
 0.4h\le\pm(y_i-y_i(w_*))\le2h
\]
the limiting rectangles have positive distance from the crossing, so the local graphs are unique and agree on overlaps. The new boundaries are separated from the crossing by $h/2+o(h)$ in the projected directions. If the extended graphs missed a point outside $|x-w_*|\le h$, it would have bounded rescaled position by the old containment condition. Rescaling at its longitude gives a point on one of the planes at transverse radius at least one, in the region of smooth one-sheet convergence. This contradicts the omission. The old height and slope bounds persist on the unchanged parts, and the added pieces have heights and slopes $o(1)$. Thus $h/2$ is admissible, a contradiction. This argument applies on every subsequence of genera.

\subsubsection{The longitude flux and its exterior contribution}
We compute the variation of the flux across meridians and separate the contribution of the exterior graphs.

\begin{definition}[Longitude flux]
Let $q=|\operatorname{proj}_{\R^2_\parallel} f|$, $T=\Gamma'(\theta)$ and $Z=N\cdot T$ on $M\cap\{q>0\}$. Define the \emph{longitude flux measure} on $S^1$ to be $\theta_\#((1-Z^2)\dd A)$. We denote its density by $\Flux_M$. Here and below pushforwards under $\theta$ are taken on $\{q>0\}$, whose complement in $M$ has area zero.
\end{definition}

The density belongs to $BV(S^1)$ and satisfies in distributions
\begin{equation}\label{C-eq:flux}
 \Flux_M\dd \theta=\theta_\#((1-Z^2)\dd A),\qquad \Flux_M'=2\theta_\#(HqZ\dd A).
\end{equation}
Indeed $\nabla_M\theta\cdot(qT)^\top=1-Z^2$. Apply first variation to the vector field $\psi(\theta)qT$ for $\psi\in C^\infty(S^1)$, using that $qT$ is Killing. A cutoff in $\{\delta<q<2\delta\}$ produces a bounded error in the integrand supported on a set of area tending to zero. This proves that the distributional derivative of the flux measure equals the finite signed measure on the right of \eqref{C-eq:flux}. Integrating this derivative on arcs shows that the flux measure has a density of bounded variation. On the exterior graphs, with the normal pointing towards increasing height, we obtain
\begin{equation}\label{C-eq:Z}
 q=\cos u\cos y,\quad Z=-\frac{u_\theta}{qB_u},\quad
 HqZ\dd A=-Hu_\theta\cos^2u\dd A_0 .
\end{equation}
The central region has area $O(h)$ by covering it with $O(h^{-1})$ balls of radius $Ch$. Thus \eqref{C-eq:pre} and \eqref{C-eq:Z} give $\int_M Z^2\dd A=O(h)$. Since $\operatorname{Area}(M)=8\pi+O(h)$, the integral of $\Flux_M-4$ is $O(h)$. The total variation of its derivative is $O(h)$ by Cauchy--Schwarz in \eqref{C-eq:flux}. Hence $(\Flux_M-4)/h$ is bounded in $BV(S^1)$.

Choose the representative given by the average of the one-sided limits. After extraction we have
\[
 \frac{\Flux_M-4}{h}\longrightarrow F\qquad\text{uniformly on }S^1,\quad F\in C^0(S^1).
\]
To prove this, use \eqref{C-eq:flux} and \eqref{C-eq:pre} on a closed arc $I$ to obtain
\begin{equation}\label{C-eq:osc}
 \frac{\operatorname{osc}_I \Flux_M}{h}
 \le C\left(\frac1h\int_{\theta^{-1}I} q^2 Z^2\dd A\right)^{1/2}.
\end{equation}
For fixed large $L$ and small $d>0$ the expression under the square root is at most $C_{L,d}(|I|+h)$. Within distance $Lh$ of the center curve we cover the surface over $I$ by $O_L(1+|I|/h)$ balls of radius $O_L(h)$. On the intervening bands apply \eqref{C-eq:tail} and $q^2Z^2\dd A\le u_\theta^2\dd A_0$ from \eqref{C-eq:Z}, and on the fixed exterior use $|Du_i|\le C_d\sqrt h$. The estimate includes jumps at the endpoints of $I$. Choose a subsequence converging on a countable dense set and apply~\eqref{C-eq:osc} to finite partitions with endpoints in that set. This subsequence is uniformly Cauchy and has a continuous limit.

Identify the two varying reference spheres with their respective limits by rotations tending to the identity. Pull $H$ back on each exterior domain by its normal graph, with the sign chosen as in \eqref{C-eq:graph}, and set it equal to zero on the missing strip. Denote the resulting function on $S_i$ by $H_i$. After extraction, \eqref{C-eq:pre} yields
\[
 h^{-1/2}\widehat u_i\rightharpoonup\bar u_i\quad\text{in }H^1(S_i),\qquad
 h^{-1/2} H_i\rightharpoonup\bar H_i\quad\text{in }L^2(S_i,dA_0).
\]
The weak limits satisfy
\begin{equation}\label{C-eq:trans}
 (\Delta+2)\bar u_i=2\bar H_i,\qquad \bar u_i\in H^2(S_i).
\end{equation}
To see this, fix a smooth test function on $S_i$ and repeat the proof of Lemma~\ref{C-lem:weak} before taking the dual norm. On each boundary rectangle the oscillation of the test is $O_\phi(h)$ and the corresponding extended fields have derivatives $O_\phi(1)$. The contributions of the central region, the interpolation strip and the integrals of $g_0$ are all $O_\phi(h)$. So are those of $S_u-g_0$ and $H Du$ by \eqref{C-eq:pre}. The errors in linearizing \eqref{C-eq:graph} are bounded by the integrals of $C_\phi(|Du|^3+|u|^3+|u||Du|^2+|H|u^2)$, again $O_\phi(h)$. Passing to the limit after division by $\sqrt h$ gives the equation on all of $S_i$ in distributions. Elliptic regularity gives $\bar u_i\in H^2(S_i)$. On compact subsets of $S_i\setminus K$ the normalized heights are bounded in $H^2$ by the interior graph estimates and converge strongly in $H^\gamma$ for every $\gamma<2$.

With $y$ latitude on each sphere, set
\begin{equation}\label{C-eq:C}
 C(\theta)=\sum_i\int_{-\pi/2}^{\pi/2}
  \left(\tfrac12 \bar u_{i,y}^2-\frac{\bar u_{i,\theta}^2}{2\cos^2 y}-\bar u_i^2\right)\cos y\dd y .
\end{equation}
The density of $(1-Z^2)\dd A$ on a graph relative to $d\theta\,dy$ equals $(\cos^2u+u_y^2)\cos y/B_u$. Subtracting $\cos y$, its quadratic term is
\[
 \left(\tfrac12u_y^2-\frac{u_\theta^2}{2\cos^2y}-u^2\right)\cos y ,
\]
and the remainder is bounded by $C(u^2+|Du|^2)^2\cos y$. On fixed exterior subsets, after division by $h$ the remainder tends uniformly to zero. For $3/2<\gamma<2$ restriction of gradients to a meridian is continuous from $H^\gamma$ to $L^2$, with uniform constants by rotation, including the endpoints in smooth charts at the poles. This proves uniform convergence in longitude of the integrated quadratic terms on each fixed exterior band. The same trace estimate applied to $\bar u_i$ shows $C\in C^0(S^1)$. The rotated traces of their gradients form a compact subset of $L^2$ on the meridian, so the integrals of their squares over shrinking central intervals tend uniformly to zero. For the original graphs, \eqref{C-eq:tail} bounds the contribution from $Lh$ to a small fixed $d$. Consequently the exterior contribution after subtraction and division by $h$ tends uniformly to $C$ in the successive limits $h\to0$, $L\to\infty$, $d\downarrow0$.

\subsubsection{Flux of a Scherk surface}
The coefficient $W_1$ in the CMC energy expansion of Charlton-Heller-Heller-Traizet~\cite[Theorem~2]{CHHT} is given by
\begin{equation}\label{C-eq:entropy}
 W_1(\varphi)=-m\log m-k\log k,\qquad
 m=\cos^2\varphi,\quad k=\sin^2\varphi .
\end{equation}
We compute the flux directly in coordinates $(x_1,x_2,z)$ on $\R^3$ with axial unit vector $e_z$. Write $Z=N\cdot e_z$. Truncate each end where projection onto its outward transverse ray $\pm m_i$ equals $L$.

\begin{lemma}\label{C-lem:model}
Let $S$ be a Scherk surface with axis parallel to $e_z$, opening angle $2\varphi$ and primitive period $2\pi a$. Write $S_L$ for its truncation and $\mathcal F_L$ for the density of $z_\#((1-Z^2)\dd A\lfloor S_L)$. Use the average of the two one-sided limits for the density. Then
\[
 \mathcal F_L-4L\longrightarrow-4aW_1(\varphi)
 \quad\text{uniformly in }z,\qquad
 \frac{1}{2\pi a}\int_{S\cap\{0\le z<2\pi a\}}Z^2\dd A
 =2aW_1(\varphi).
\]
For a transverse plane pair parallel to $e_z$ we have $\mathcal F_L=4L$ and $Z=0$.
\end{lemma}
\begin{proof}
First put $a=1$. Up to a Euclidean isometry the Scherk surface of opening $2\varphi$ and period $2\pi$ is given by
\begin{equation}\label{eq:scherk}
 m\cosh u-k\cosh v=\cos z,\qquad u=x_1/\sqrt m,\quad v=x_2/\sqrt k .
\end{equation}
On each end the transverse position is $\pm l m_i+d n_i+O(e^{-\kappa l})$, with $l$ the outward projected distance and $d$ a constant. The same exponential bound holds for derivatives of the remainder by implicit differentiation of \eqref{eq:scherk}. First variation with the field $\psi(z)e_z$ for a smooth periodic $\psi$ bounds the total variation of $\mathcal F_L$ on the quotient by the integral of the absolute axial component of the conormal on the four cuts. This is $O(e^{-\kappa L})$ since the cuts have tangent $e_z+O(e^{-\kappa L})$. It therefore suffices to compute $\mathcal F_L$ on one regular slice.

Take $z=0$ where $Z=0$. The projected flux equals the curve length there by coarea. In the first quadrant $\cosh u=1+(k/m)(1+\cosh v)$. On this arc the length from $x_2=0$ is
\[
 \int_0^v\sqrt{m u'(\tau)^2+k}\dd \tau
 =2\operatorname{arsinh}\big(\sqrt k\,\sinh(v/2)\big)
 =v+\log k+o(1).
\]
Indeed the integrand is $\sqrt k\,\cosh(\tau/2)/(1+k\sinh^2(\tau/2))^{1/2}$. The outward projection is
\[
 \sqrt m\,x_1+\sqrt k\,x_2=mu+kv=v+m\log(k/m)+o(1).
\]
Subtracting this from the length gives $m\log m+k\log k=-W_1(\varphi)$ per quadrant. All four arcs together give $-4W_1(\varphi)$. A transverse translation of the model changes opposite cut lengths by cancelling constants.

The tangential divergence of the transverse position field $(x_1,x_2,0)$ is $1+Z^2$. The fluxes on the two axial faces cancel over one period, while the sum over the four lateral cuts, divided by the period, is $4L+o(1)$ by the exponential estimates. Over one period the integrals of $1+Z^2$ and $1-Z^2$, divided by the period, are therefore $4L+o(1)$ and $4L-4W_1(\varphi)+o(1)$, respectively. Subtracting and letting $L\to\infty$ proves the second identity. Dilation by $a$ multiplies both the flux excess and the tilt per unit length by $a$. For a plane pair the projected width of each plane is exactly $2L$.
\end{proof}

\subsubsection{Passage to the limit at an arbitrary longitude}
Averaging the longitude flux over a shrinking arc identifies the period of any local limit at its center.
Choose any sequence $\theta_g\to\theta_*$ and any subsequential limit of the local rescalings with $r_g=h$. In the coordinates $\zeta=(\theta-\theta_g)/h$, $\xi=(x-w(\theta_g))/h$, restrict to $|\zeta|\le K_0$ for fixed $K_0\ge1$. On each exterior graph make a cut at the fixed base latitude $b_i(\theta_g)\pm Lh$, where $L\gg1+K_0$. These cuts lie in the graph domains by the Lipschitz bound on $w$. The width to subtract on each reference sphere is exactly
\[
 \int_{b_i(\theta_g)-Lh}^{b_i(\theta_g)+Lh}\cos y\dd y
 =2\cos b_i(\theta_g)\sin(Lh)=2Lh+o_L(h).
\]
Only $b_i(\theta_g)\to0$ is needed here. Since $D_xy_i(0)=m_i$, the cuts in rescaled coordinates converge to $m_i\cdot\xi=\pm L$ on the respective ends, even when $|b_i(\theta_g)|/h\to\infty$.

For $\psi\in C^\infty_c((-K_0,K_0))$ choose a compactly supported transverse cutoff equal to one on $|\xi|\le C(L+K_0+1)$. By containment and the slope bound this disk contains the truncated surface over $\supp\psi$. Integrate the product of the cutoffs over the whole rescaled surface and subtract the four exterior integrals. The weights $Z^2$ and $1-Z^2$ are continuous in the unoriented tangent plane, and the axial directions converge uniformly on compact sets. Thus varifold convergence suffices for the first integral. The exterior integrals converge by smooth graphical convergence and transversality at the cuts. This also covers a limiting pair of planes with only weak convergence at the axis.

Fix $\chi\in C^\infty_c((-1,1))$ nonnegative with integral one. Average $(\Flux_M-4)/h$ against $h^{-1}\chi((\theta-\theta_g)/h)$, taking $K_0=1$. The limit equals $F(\theta_*)$ by \eqref{C-eq:osc}. In this average the two factors $h^{-1}$ convert physical area to rescaled area. On the exterior the contribution after subtracting the base tends to $C(\theta_*)$ as $h\to0$, then $L\to\infty$, by \eqref{C-eq:tail} and the trace argument. The difference between the cut at $\theta_g$ and a cut following $b_i(\theta)$ is confined to transverse distances at least $Lh/2$ and is covered by the same estimate. By Lemma~\ref{C-lem:model} the truncated contribution after subtracting both base strips tends to $-4aW_1(\varphi)$, including $a=0$ for a plane pair. Hence
\begin{equation}\label{C-eq:density}
 a=p(\theta_*),\qquad p(\theta)=\frac{C(\theta)-F(\theta)}{4W_1(\varphi)}.
\end{equation}
Thus $p\colon S^1\to[0,\infty)$ is continuous. Along the subsequence defining $C$ and $F$, every limit at $\theta_g\to\theta_*$ has scale $p(\theta_*)$. The existence of a Scherk limit gives $p\not\equiv0$. At a zero of $p$ there could still be curvature concentration on smaller scales.

\subsection{Energy comparison and positivity of the period}\label{C-sec:count}
Averaging the squared axial component of the normal over a Scherk period gives the first area correction and a lower bound for the bending energy. To exclude zeros of the period it suffices to measure curvature on arcs of positive period.

\subsubsection{The axial component of the normal}
We compute the axial contribution to the area on a strip of width $2Lh$.

\begin{definition}[Central region at width $Lh$]
For $L$ large and fixed, let $\mathcal N_{h,L}$ be the complement of the four open graph regions $\pm(y_i-b_i(\theta))>Lh$ in $M$. Define the finite positive measure $\mu_{h,L}$ on $S^1$ by
\[
 \mu_{h,L}=h^{-1}\theta_\#(Z^2\dd A|_{\mathcal N_{h,L}}).
\]
\end{definition}

For every $\phi\in C(S^1)$ we prove
\begin{equation}\label{C-eq:tilt}
 \lim_{L\to\infty}\limsup_{h\to0}
 \left|\int\phi\dd\mu_{h,L}-2W_1(\varphi)\int\phi p\dd \theta\right|=0 .
\end{equation}
The same holds with $q^2Z^2$ since $q\to1$ uniformly on $\mathcal N_{h,L}$ for fixed $L$ and $\int_M Z^2\dd A\le Ch$.

Consider the local average
\[
 A_{h,L,K_0}(\theta_g)=\frac{1}{K_0h}\int_{S^1}
 \chi\left(\frac{\theta-\theta_g}{K_0h}\right)\dd\mu_{h,L}(\theta)
\]
for fixed $K_0$ and $L\gg1+K_0$. Replace the moving cuts by the fixed cuts at the center longitude $\theta_g$. Between these cuts $Lh/2\le |y_i-b_i(\theta)|\le 2Lh$. By \eqref{C-eq:tail} and \eqref{C-eq:Z}, the change in the average is at most $CL^{-1/2}+o_{L,K_0}(1)$ as $h\to0$. For any sequence of centers converging to $\theta_*$ we may extract a local limit and use the fixed-cut argument above. On the complete Scherk model the periodic axial measure with weight $Z^2$ has mass $4\pi a^2W_1(\varphi)$ per period. Subtracting its mean, we obtain a signed measure with a periodic primitive bounded in absolute value by twice that mass. Integration by parts against $K_0^{-1}\chi(\zeta/K_0)$ gives an absolute error $O(1/K_0)$ from $2aW_1(\varphi)$, uniformly as $a\downarrow0$. The omitted ends give $o(1)$ as $L\to\infty$, uniformly in bounded periods and transverse offsets by scaling the exponential estimates. For a plane pair the integral is zero.
Continuity of $p$ and \eqref{C-eq:density} now give
\[
 \limsup_{L\to\infty}\limsup_{h\to0}
 \sup_{\theta\in S^1}|A_{h,L,K_0}(\theta)-2p(\theta)W_1(\varphi)|
 \le C/K_0.
\]
The supremum is justified by choosing a sequence of centers approaching it for fixed $L,K_0$, then extracting the local limit. Integrate against $\phi$. For fixed $K_0$, convolution of $\phi$ with the reflected kernel of scale $K_0h$ changes its integral against $\mu_{h,L}$ by $o(1)$ by uniform continuity and the mass bound. Let $h\to0$, then $L\to\infty$, then $K_0\to\infty$ to obtain \eqref{C-eq:tilt}.

\subsubsection{Area and bending on the central and exterior regions}
We recover the area from the exact identity
\begin{equation}\label{C-eq:areaidentity}
 \operatorname{Area}(M)=\int_{S^1} \Flux_M\dd \theta+\int_M Z^2\dd A .
\end{equation}
On an exterior graph $Z^2\dd A=u_\theta^2/(\cos^2y\,B_u)\dd A_0$. Strong $H^1$ convergence of the normalized heights on fixed exterior sets and \eqref{C-eq:tail} give $\sum_i\int_{S_i}\bar u_{i,\theta}^2/\cos^2y\dd A_0$ for the exterior contribution to $h^{-1}\int Z^2\dd A$ in the successive limits. Substituting \eqref{C-eq:C}, \eqref{C-eq:density} and \eqref{C-eq:tilt} into \eqref{C-eq:areaidentity} gives
\begin{equation}\label{C-eq:areaFinal}
 \lim \frac{\operatorname{Area}(M)-8\pi}{h}
 =\frac12\sum_i\int_{S_i}(|D\bar u_i|^2-2\bar u_i^2)\dd A_0
 -2W_1(\varphi)\int_{S^1}p\dd \theta .
\end{equation}
Differentiating \eqref{C-eq:C} in distributions and using \eqref{C-eq:trans}, we obtain
\begin{equation}\label{C-eq:cancel}
 C'=-\sum_i\int(\Delta+2)\bar u_i\,\bar u_{i,\theta}\cos y\dd y
   =-2\sum_i\int \bar H_i \bar u_{i,\theta}\cos y\dd y .
\end{equation}
For smooth functions this follows by integration by parts in latitude. The boundary term vanishes because of the factor $\cos y$. Approximation in $H^2(S_i)$ gives the identity in $\mathcal D'(S^1)$. On a fixed exterior set, $H_i/\sqrt h$ converges weakly in $L^2$ and $Du_i/\sqrt h$ converges strongly in $L^2$. Thus the contribution of this set to $\Flux_M'/h$ converges to the corresponding term of $C'$ by~\eqref{C-eq:Z}. The integral of the product on the intervening bands tends to zero by Cauchy--Schwarz, \eqref{C-eq:pre} and \eqref{C-eq:tail}. Thus \eqref{C-eq:flux} and $F'=C'-4W_1(\varphi)p'$ give
\begin{equation}\label{C-eq:mix}
 h^{-1}\theta_\#(HqZ\dd A|_{\mathcal N_{h,L}})\ \longrightarrow\ -2W_1(\varphi)p'
\end{equation}
in $\mathcal D'(S^1)$ in the successive limits of \eqref{C-eq:tilt}.

For $\phi\in C^\infty(S^1;\R)$ integrate $(H-\phi qZ)^2\ge0$ on $\mathcal N_{h,L}$. Retain the bending energy on each fixed exterior set by weak lower semicontinuity and discard the nonnegative contribution between the two regions. Apply \eqref{C-eq:tilt} and \eqref{C-eq:mix}, then exhaust the two spheres minus $K$. This yields
\begin{equation}\label{C-eq:bend}
 \liminf\frac{1}{h}\int_M H^2\dd A
 \ge\sum_i\int \bar H_i^2\dd A_0-4W_1(\varphi)\langle p',\phi\rangle
                         -2W_1(\varphi)\int\phi^2 p\dd \theta .
\end{equation}
Optimizing over scalar multiples of $\phi$ in \eqref{C-eq:bend}, using \eqref{C-eq:pre}, gives $|\langle p',\phi\rangle|\le C\|\phi\|_{L^2(p\,d\theta)}$. By density and the Riesz representation theorem there is $v\in L^2(S^1,p\dd\theta)$ with $p'=vp$ in distributions. Thus $p\in W^{1,1}(S^1)$ and the supremum of the last two terms is $2W_1(\varphi)\int v^2 p\dd\theta$. The chain rule applied to $\sqrt{p+\delta}$ gives derivative $vp/(2\sqrt{p+\delta})$, dominated in absolute value by $|v|\sqrt p/2$. Consequently $\sqrt p\in H^1(S^1)$ and
\[
 \int v^2p\dd \theta=4\int|(\sqrt p)'|^2\dd \theta .
\]
Adding \eqref{C-eq:areaFinal} and the optimized lower bound \eqref{C-eq:bend}, we obtain by \eqref{C-eq:trans}, with $v_0=\sqrt p$,
\begin{equation}\label{C-eq:lower}
 \liminf\frac{\mathcal W(f)-8\pi}{h}
 \ge 2W_1(\varphi)\int_{S^1}(4|v_0'|^2-v_0^2)\dd \theta+
 \frac14\sum_i\int_{S_i}\big((\Delta \bar u_i)^2-2|D\bar u_i|^2\big)\dd A_0.
\end{equation}
The coefficient of a spherical harmonic of eigenvalue $\mu$ for $-\Delta_{S_i}$ is $\mu(\mu-2)/4$ in the second term. Hence that term is nonnegative. It vanishes only on constants and first harmonics. Both are absent by the moment conditions, which pass to the weak limits under the chosen identifications of the reference spheres.

\subsubsection{The curvature measure on the set of positive periods}\label{C-sub:localcount}

Fix closed arcs $J\subset\operatorname{int}J'\subset J'\subset\{p>0\}$. We estimate the curvature measure on $J$ independently of its total mass.
For any sequence of centers in $J'$ every limit at scale $h$ is a smooth Scherk surface, by \eqref{C-eq:density} and $\min_{J'}p>0$. Lemma~\ref{C-lem:compact} gives smooth multiplicity-one convergence on compact sets. Hence $h|\mathrm{II}|$ is uniformly bounded in each fixed rescaled ball about these centers. Otherwise choose a sequence violating this bound and pass to a limit on a larger ball. Fix $L$ sufficiently large. We can cover $\mathcal N_{h,L}\cap\theta^{-1}(J')$ by $O_L(h^{-1})$ such balls, each of area $O_L(h^2)$ in the original metric. For any arc $I$ and $d\ge Lh$, the part of an exterior graph over $I$ with $d\le |y_i-b_i(\theta)|\le 2d$ has area $O(|I|d)$ and curvature $O(1/d)$. Summing over dyadic distances $d\ge Lh$ and using smooth convergence on the fixed exterior yields
\begin{equation}\label{C-eq:Qtail}
 h Q_f\big(\theta^{-1}(I)\setminus \mathcal N_{h,L}\big)
 \le C|I|/L+Ch|I|.
\end{equation}
Thus $Q_f(\theta^{-1}(J'))=O(1/h)$.

Let $S$ be the Scherk surface of period $2\pi$. In the coordinates of \eqref{eq:scherk} set
\[
 F=m\cosh u-k\cosh v-\cos z .
\]
The ends in the quotient are exponentially asymptotic to flat half-cylinders, as follows by solving for $u$ in terms of $v,z$ for large $|v|$. In particular the cut around each puncture lifts through a primitive period up to sign. On the surface,
\begin{equation}\label{eq:scherkcurvature}
 |\nabla F|^2=mk(\cosh u+\cosh v)^2,\qquad
 -K_S=|\nabla F|^{-2}.
\end{equation}
The curvature identity follows from $\nabla F\cdot\operatorname{cof}(D^2F)\nabla F=-|\nabla F|^2$. For $N=\nabla F/|\nabla F|$ the components along $(\sqrt k,\sqrt m,0)$ and $(-\sqrt k,\sqrt m,0)$ are $\tanh((u-v)/2)$ and $-\tanh((u+v)/2)$. These determine $u,v$, and then $N_3$ and $F=0$ determine $z$ modulo $2\pi$. Thus $N$ is injective on the quotient. It avoids the four end normals, since one of the indicated components would have absolute value one. It is a proper local diffeomorphism to their complement by the end asymptotics and \eqref{eq:scherkcurvature}. The image is open and closed in that connected complement. Hence the Gauss map identifies the quotient with the four-punctured sphere, with all four punctures on an equator and pullback metric $|\mathrm{II}_S|^2g_S/2$. Since $|\mathrm{II}^\circ|^2=-2K_S$, the $Q$-mass of a primitive period is the area of the Gauss image divided by $4\pi$, hence one. This is unchanged by scaling.

It follows that, weakly as Radon measures on $\{p>0\}$,
\begin{equation}\label{C-eq:count}
 h\,\theta_\# Q_f \rightharpoonup \frac{\dd \theta}{2\pi p(\theta)} .
\end{equation}
Indeed, convolve $h\,\theta_\# Q_f$ with the kernel of scale $K_0h$ used for \eqref{C-eq:tilt}, taking centers in $J$. For fixed $K_0$ all integration takes place over $J'$ for large $g$. By \eqref{C-eq:Qtail} the portion beyond $Lh$ contributes at most $C/L+O(h)$ to the convolution. For fixed $L\gg K_0$ smooth convergence on the rescaled compact subsets allows passage to the integral of the curvature density on the limiting Scherk surface. Here we may first use fixed cuts, since the intervening portions are also bounded by \eqref{C-eq:Qtail} with $L/2$.

On the quotient, the projected curvature measure has mass one in a period of length $2\pi p(\theta_*)$. Subtracting its mean density gives a signed measure with a primitive bounded by two. Thus convolution in rescaled coordinates differs from $1/(2\pi p(\theta_*))$ by $O(1/K_0)$ after letting $L\to\infty$. The bounds are uniform over $J$ by extraction at arbitrary centers. Integrating against continuous functions supported in $J$ gives \eqref{C-eq:count} since $h Q_f(\theta^{-1}(J'))$ is bounded. An exhaustion proves the asserted local convergence.

\subsubsection{Positivity of the period}\label{C-sub:zero}
A zero of the period would force equality in the Dirichlet inequality on the circle cut at that point.
Suppose $p(\theta_0)=0$. Then $v_0=\sqrt p$ lies in $H^1_0((\theta_0,\theta_0+2\pi))$. The first Dirichlet eigenvalue is $1/4$, so both terms on the right of~\eqref{C-eq:lower} are nonnegative. By~\eqref{eq:Lawson},
\[
 0\le\liminf\frac{\mathcal W(f)-8\pi}{h}
 \le -c\limsup\frac{\varepsilon}{h}\le0 .
\]
Thus $\varepsilon/h\to0$ and equality holds in the Dirichlet inequality. Since $p$ is positive somewhere,
\begin{equation}\label{C-eq:zero}
 p(\theta)=A_0\sin^2((\theta-\theta_0)/2),\qquad A_0>0.
\end{equation}
In particular $\theta_0$ is the only zero. By Gauss--Bonnet, $Q_f(S^3)=g-1+\mathcal W(f)/(4\pi)\sim\varepsilon^{-1}$. On each compact arc avoiding $\theta_0$ the bound preceding \eqref{C-eq:count} gives $\theta_\#\omega_f=O(\varepsilon/h)=o(1)$ in mass. Smooth convergence away from $K$ bounds $Q_f$ on every compact subset of $S^3\setminus K$. Every weak limit of $\omega_f$ is therefore supported on $K$. By continuity of longitude on $K$, the only possible limit is $\delta_{\Gamma(\theta_0)}$, whose first moment is nonzero. This contradicts centering. Hence $\min p>0$.
The count \eqref{C-eq:count} now holds globally. By Gauss--Bonnet and \eqref{C-eq:pre},
\[
 hQ_f(S^3)=h/\varepsilon+O(h^2)\longrightarrow
 \lambda:=\frac1{2\pi}\int_{S^1}p^{-1}\dd \theta\in(0,\infty).
\]
Set $\rho=\lambda p$. In units of $\varepsilon$ the limiting primitive period at longitude $\theta$ is $2\pi\rho(\theta)$. Since $\omega_f$ has negligible mass off every fixed neighborhood of $K$, the angular convergence and the total mass identity imply
\[
 \omega_f\rightharpoonup\Gamma_\#\left(\frac{\dd\theta}{2\pi\rho(\theta)}\right)
 \quad\text{as measures on }S^3 .
\]

\subsubsection{Sharp comparison with Lawson}\label{C-sub:circle}
The curvature moment fixes the equality case in the following circle inequality.
\begin{lemma}\label{C-lem:quantitative}
Every positive $v\in H^1(S^1)$ satisfying
\begin{equation}\label{C-eq:normalv}
 \int_{S^1}v^{-2}\dd \theta=2\pi,\qquad \int_{S^1} e^{i\theta}v^{-2}\dd \theta=0
\end{equation}
obeys
\begin{equation}\label{C-eq:quantitative}
 \mathcal D(v):=2\pi+\int_{S^1}(4|v'|^2-v^2)\dd \theta\ge0 ,
\end{equation}
with equality only for $v=1$.
\end{lemma}
\begin{proof}
Extend $v$ periodically and put $\psi(\theta)=\int_0^\theta v^{-2}\dd s$. By~\eqref{C-eq:normalv}, $F=v e^{i\psi/2}$ is antiperiodic. Its frequencies lie in $\mathbb Z+1/2$, so
\[
 \mathcal D(v)=\int_0^{2\pi}(4|F'|^2-|F|^2)\dd\theta\ge0.
\]
Equality gives $F=Ae^{i\theta/2}+Be^{-i\theta/2}$ for $A,B\in\mathbb C$. Thus $v^2=a+b\cos\theta+c\sin\theta$. Integrating against $v^{-2}$ yields $a=1$ by \eqref{C-eq:normalv}. Both $v^2$ and $v^{-2}$ have mean one. Equality in Cauchy--Schwarz gives $v=1$.
\end{proof}

\begin{proof}[Conclusion of Proposition~\ref{C-thm:row}]
The limiting probability measure and its first moment give \eqref{C-eq:normalv} for $v=\sqrt{\rho}$. Write $\mathcal C$ for the last term of \eqref{C-eq:lower}. Since $h/\varepsilon\to\lambda$ and $(\mathcal W(f)-8\pi)/h$ is bounded, \eqref{eq:Lawson} yields
\begin{equation}\label{C-eq:excess}
\begin{split}
 \liminf\frac{\mathcal W(f_g)-\mathcal W(\xi_{1,g})}{\varepsilon}
 &\ge 4\pi\big(\log 2-W_1(\varphi)\big)\\
 &\quad+2W_1(\varphi)\mathcal D(\sqrt\rho)+\lambda\mathcal C\ge0 .
\end{split}
\end{equation}
The function $m\mapsto -m\log m-(1-m)\log(1-m)$ is strictly concave and has maximum $\log 2$ at $m=1/2$. The left hand side of \eqref{C-eq:excess} is nonpositive by minimality. All three terms vanish. We obtain $\varphi=\pi/4$, $\rho\equiv1$ by Lemma~\ref{C-lem:quantitative}, and $\bar u_1=\bar u_2=0$ by the moment conditions.
Substituting these identities into \eqref{C-eq:areaFinal} gives
\[
 \frac{\operatorname{Area}(M)-8\pi}{\varepsilon}\longrightarrow
 -2W_1(\pi/4)\int_{S^1}\rho\dd \theta=-4\pi\log 2 .
\]
By \eqref{eq:Lawson},
\[
 0\le \|H\|_2^2\le\mathcal W(\xi_{1,g})-\operatorname{Area}(M)=o(\varepsilon).
\]
Every subsequence has a further subsequence on which $h/\varepsilon\to\lambda\in(0,\infty)$ and $\lambda p\equiv1$. Thus $h\asymp\varepsilon$ on the original sequence. Given any sequence of longitudes, extract a limit $\theta_*$ and repeat the argument. By \eqref{C-eq:density} and Lemma~\ref{C-lem:compact} the local limit at scale $h$ is smooth with multiplicity one. In units of $\varepsilon$ its primitive period equals $2\pi\lambda p(\theta_*)=2\pi$. The height and slope bounds follow from \eqref{C-eq:center} and \eqref{C-eq:point}. The bending and curvature measure limits are independent of extraction, hence hold along the original sequence.
\end{proof}

\subsection{Displacement from the intersection circle}\label{sec:circle}
We improve the $O(\sqrt\varepsilon)$ bound of Proposition~\ref{C-thm:row} for the displacement of the centers to $O(\varepsilon)$, the order of the Scherk period.
We retain the coordinates of Proposition~\ref{C-thm:row}, with $K=S_1\cap S_2$ and $h\asymp\varepsilon=(g+1)^{-1}$. The normals of the reference spheres need only be orthogonal in the limit. We use the continuous representatives of the displacement $w\in W^{1,\infty}(K,\R^2_\perp)$ and the extended graph heights $\widehat u_i\in W^{1,\infty}(S_i)$.

\begin{proposition}\label{prop:displacement}
Under the hypotheses of Proposition~\ref{C-thm:row}, in the coordinates chosen there,
\begin{equation}\label{C-eq:target}
 \|w\|_\infty+\sum_{i=1}^2\|\widehat u_i\|_\infty\le C\varepsilon .
\end{equation}
\end{proposition}

We compare neighboring Scherk models using Jacobi fields on the full surface. This gives a correction to the Green function test in~\eqref{eq:WillmoreEquation} uniform in the position of its pole.
\subsubsection{Sublinear Jacobi fields on the full Scherk surface}\label{A-sec:scherk}
We deduce periodicity of the Jacobi field from its growth on the ends.

\begin{lemma}\label{A-lem:liouville}
Let $f\colon S\hookrightarrow\R^3$ be the inclusion of a complete singly periodic Scherk surface of opening in $(0,\pi)$, with unit normal $N$. If $U\in C^2(S,\R)$ satisfies
\[
 J_S U=0,\quad J_S=\Delta_S+|\mathrm{II}_S|^2,\quad
 |U(p)|\le C(1+|f(p)|)^\beta,\quad p\in S,\quad 0<\beta<1,
\]
then $U=v\cdot N$ for some $v\in\R^3$.
\end{lemma}
\begin{proof}
Normalize the primitive translation to $\tau(p)=p+2\pi e_z$ and put $\bar S=S/\langle\tau\rangle$. By \eqref{eq:scherkcurvature} the Gauss map identifies $\bar S$ with $S^2\setminus\{q_1,\ldots,q_4\}$ and $N^*g_{S^2}=\tfrac12|\mathrm{II}_S|^2g_{\bar S}$. The $q_i$ lie on the equator. A circuit about any puncture lifts to a path joining a point to its translate by $\tau$ or $\tau^{-1}$. The Jacobi equation becomes $(\Delta_{S^2}+2)U=0$ locally.

\topic{Nontrivial translation characters.}
Let $0<\gamma<1$. A complex solution $u$ with $u\circ\tau=e^{2\pi i\gamma}u$ defines a section of a flat complex line bundle over $\bar S$. Suppose $e^{-i\gamma z}u\in H^2(\bar S;\mathbb C)$, where the Sobolev norm uses the metric induced from $\R^3$. The Dirichlet integral in the round metric is finite by conformal invariance. The spherical $L^2$ norm is finite since $|\mathrm{II}_S|$ is bounded. Trivialize the bundle on each open hemisphere. The transition functions are constants of modulus one on the four open arcs of the equator. At least two of these constants differ, since the holonomy about a puncture is nontrivial.

On each hemisphere let $t$ denote the positive polar height. Test the equation with $t$ extended by zero to the other hemisphere. This is an $H^1$ test, as one also sees by cutting off near the punctures, where $t$ vanishes linearly. Green's formula, $\Delta t=-2t$ and $\partial_\eta t=-1$ on the equator give $\int_{\partial S^2_+}u\,ds=0$ in either trivialization. The trace is well defined since each restriction belongs to $H^1$ of the hemisphere.
Split each restriction into its azimuthal average and the orthogonal complement. Reflect the average oddly, using its zero trace, and the complement evenly. Both extensions have mean zero, so~\eqref{eq:sphere-gap} applies. Testing against $\bar u$ on the quotient and exhausting the ends gives
\[
 \int_{S^2\setminus\{q_i\}}|\nabla u|^2=2\int_{S^2\setminus\{q_i\}}|u|^2 .
\]
There are no boundary terms in the limit since the section has finite $H^2$ norm in the induced metric. Both restrictions are therefore linear spherical harmonics. Matching their traces on two arcs with distinct transition constants forces both equatorial coefficients to vanish. Matching derivatives in a common transverse direction on those arcs forces both polar coefficients to vanish as well.

\topic{Passage to the full cover.}
For a compact interval $I\Subset(0,1)$ consider the family
\[
 J_\gamma=e^{-i\gamma z}J_S e^{i\gamma z}
 \colon H^2(\bar S;\mathbb C)\longrightarrow L^2(\bar S;\mathbb C),\qquad \gamma\in I,
\]
using the induced metric throughout. The coefficients are periodic. We claim that $J_\gamma$ is invertible with inverse norm bounded uniformly on $I$. On a flat full cylinder, Fourier transformation in the unbounded variable and Fourier series in $z$ give the $H^2$ estimate from the multiplier $-\xi^2-(k+\gamma)^2$, uniformly separated from zero. Cut off far along the four ends, absorb the exponentially small coefficient perturbations and use the interior elliptic estimate on the rest. This gives
\[
 \|w\|_{H^2}\le C_I(\|J_\gamma w\|_2+\|w\|_{L^2(K_0)})
\]
for a compact $K_0\subset\bar S$. To remove the last term, suppose there are $\gamma_j\in I$ and $\|w_j\|_{H^2}=1$ with $J_{\gamma_j}w_j\to0$ in $L^2$. After passing to a subsequence, $\gamma_j\to\gamma\in I$ and $w_j$ converges weakly in $H^2$ and strongly in $L^2(K_0)$ to an element of $\ker J_\gamma$. The estimate above forces this limit to be nonzero, contradicting the preceding argument. Thus the range is closed. Formal self-adjointness and uniform local elliptic estimates imply that any $L^2$ section orthogonal to the range is an $H^2$ solution, hence zero.

Choose a smooth $r_S$ on $\bar S$ equal on the ends to the distance along the corresponding asymptotic ray. Write $H^k_\alpha=\{v:e^{\alpha r_S}v\in H^k(\bar S)\}$. Conjugation by $e^{\alpha r_S}$ changes $J_\gamma$ by $O(\alpha)$ in operator norm from $H^2$ to $L^2$. For sufficiently small $\alpha>0$ the inverse is thus bounded from $H^0_\alpha$ to $H^2_\alpha$, uniformly on $I$, and depends smoothly on $\gamma$ in operator norm.

Take $\psi\in C^\infty_c(S)$ supported in a patch disjoint from its nonidentity translates and $\rho\in C^\infty_c(\operatorname{int} I)$. Let $\psi_\gamma$ be the periodic extension of $\rho(\gamma)e^{-i\gamma z}\psi$ from this patch. Solve $J_\gamma w_\gamma=\psi_\gamma$ and put
\[
 \Phi(p)=\int_I e^{i\gamma z(p)}w_\gamma([p])\dd\gamma .
\]
On $\{2\pi j\le z\le 2\pi(j+1)\}$, integration by parts in $\gamma$ gives weighted $H^2$ norms decreasing faster than every power of $1+|j|$, by factoring out $e^{2\pi i j\gamma}$. Integration by parts against the polynomially growing $U$ is justified by cutoffs and these estimates. We obtain
\[
 0=\int_S U J_S\Phi\dd A
 =\sum_{j\in\mathbb Z}\left(\int_I \rho(\gamma)e^{2\pi i j\gamma}\dd\gamma\right)
           \int_S \psi(p)U(\tau^j p)\dd A .
\]
Since $I$ was arbitrary, the Fourier distribution with coefficients $\int \psi\,U\circ\tau^j$ is supported at zero on the character circle. It is therefore a finite sum of derivatives of a point mass, so these coefficients are polynomials in $j$. The argument so far works for growth of any polynomial order $d\ge0$. The degree is at most $\lfloor d\rfloor$, hence varying $\psi$ gives
\begin{equation}\label{C-eq:deckpoly}
 (\tau^*-1)^{\lfloor d\rfloor+1}U=0 .
\end{equation}
In the sublinear case $U$ is periodic.

Near each puncture the end coordinate grows at most as the absolute logarithm of the spherical distance, by \eqref{eq:scherk}. Thus $U$ has sublogarithmic growth. In a conformal disk the zeroth order term of its equation lies in every finite $L^p$. Subtract a bounded local Newton potential of the right side. The remaining harmonic function has sublogarithmic growth and extends across the puncture. Elliptic regularity then extends $U$ smoothly. The eigenvalue-two functions on the sphere are its three linear coordinates, which proves the lemma.
\end{proof}

\subsection{Local estimates with summable errors}\label{C-sec:fit}
We fit a Scherk surface on each interval of longitude and measure the approximation error on a fixed cylinder after rescaling. To estimate the sum of the approximation errors, we subtract the contributions of the Scherk ends from the two graph heights and estimate the second derivatives of the resulting functions.
Both the opening and the period may vary in these comparisons. On $M$ we use the induced round metric, on the models the flat metric $\dd\theta^2+|\dd x|^2$, lifting $\theta$ locally to $\R$. We rescale by translating the center of the chart to the origin and dividing both coordinates by $\varepsilon$.
Fix a large $B$ and restrict the four graphs to $\pm(y_i-b_i(\theta))\ge B\varepsilon$. The omitted region lies within transverse distance $O_B(\varepsilon)$ of $w$. The extensions $\widehat u_i$ retain their vanishing moments. We use \eqref{C-eq:point} with $\sigma=1/4$, \eqref{C-eq:tail} and the uniform Lipschitz bound in the strips.

\subsubsection{Jacobi fields with growth bounds on the ends}

On a Scherk surface $S$ normalized as in Lemma~\ref{A-lem:liouville}, let $r$ be distance from the axis, and write $\delta_\tau U=U\circ\tau-U$. Besides the three translations there are three rotations, a dilation and the variation of the opening. The corresponding Jacobi fields are the normal components of these velocities, with the phase and the period fixed when the opening varies.
\begin{lemma}\label{C-lem:liouville}
Let $U\in C^2(S,\R)$ satisfy $J_SU=0$, $|U|\le C(1+|z|+r)^{21/8}$ and for some $b>0$ and $0<\beta<1$
\begin{equation}\label{C-eq:cone}
 |U|\le C(1+r)^{1+\beta}\qquad (|z|\le b r,\ r\ge 1).
\end{equation}
Then $U$ lies in the span of the eight Jacobi fields described above.
\end{lemma}
\begin{proof}
By~\eqref{C-eq:deckpoly} with $d=21/8$ we have $\delta_\tau^3 U=0$. To exclude a quadratic term in the axial coordinate $z$, we use~\eqref{eq:scherk} with $m\ge k$, interchanging the transverse directions and adjusting the phase if necessary.
For $z$ in one period, interpolate the quadratic polynomial $U\circ\tau^j$ in $j$ at $0,\pm\lfloor b r/(4\pi)\rfloor$. By \eqref{C-eq:cone},
\[
 |\delta_\tau^2 U|\le C r^{\beta-1},\qquad |\delta_\tau U|\le C r^\beta
 \quad\text{on that period for large }r.
\]
Since $\delta_\tau^2U$ is periodic, Lemma~\ref{A-lem:liouville} makes it a translation. Decay on the four ends leaves only $\delta_\tau^2U=aZ_0$, where $Z_0=N\cdot e_z$. For the dilation $\mathcal Z=f\cdot N$ one has $\delta_\tau \mathcal Z=2\pi Z_0$ and $\mathcal Z$ is bounded on one period. Applying the lemma again to the periodic field $\delta_\tau U-a\mathcal Z/(2\pi)$ gives
\begin{equation}\label{C-eq:delta}
 \delta_\tau U=\frac{a}{2\pi}\mathcal Z+V_0\cdot N .
\end{equation}
Choose $N=\nabla F/|\nabla F|$ with $F=m\cosh u-k\cosh v-\cos z$ as in \eqref{eq:scherkcurvature}. The integral of the Wronskian of $U$ and $Z_0$ on the reflection cuts $z=\pi,3\pi$ is the same by Green's formula and exponential decay of $Z_0$. Hence that of $\delta_\tau U$ and $Z_0$ is zero. On $z=\pi$ the increasing conormal is $e_z$ and
\[
 Z_0=0,\qquad \partial_\eta Z_0=-|\nabla F|^{-1},\qquad
 \mathcal Z=\frac{m u\sinh u-k v\sinh v}{|\nabla F|}<0 .
\]
Indeed $k\cosh v=1+m\cosh u$ and $m\ge k$ give $|v|>|u|$ and $k^2\sinh^2 v-m^2\sinh^2 u=2m(1+\cosh u)>0$. Thus the integral of $\mathcal Z\,\partial_\eta Z_0$ is strictly positive. The transverse translations have zero pairing by the half-turn in $(x_1,x_2)$. The axial translation has zero Wronskian with itself. This proves $a=0$.

Two rotations mixing $z$ with $x_1,x_2$ and dilation realize the three translation differences in \eqref{C-eq:delta}. Subtracting these motions leaves a periodic field of growth $O((1+r)^{1+\beta})$. In a local conformal disk centered at a puncture of the Gauss sphere the Newton potential of the zeroth order term is bounded, as in Lemma~\ref{A-lem:liouville}. A harmonic function of at most polynomial growth in the logarithm of distance has only a logarithmic singularity and a bounded remainder.
In particular the distribution $(\Delta_{S^2}+2)U_{\rm per}$ of this periodic remainder $U_{\rm per}$ is a sum of four point masses. Pairing these with the two transverse coordinate harmonics gives two independent relations, since the four puncture normals span the transverse plane. The space of admissible coefficient vectors thus has dimension at most two.
To compute the two coefficient vectors, consider the end on which $u,v$ have signs $\sigma,\eta$, respectively. Its unit direction and limiting normal are
\[
 d=(\sigma\sqrt m,\eta\sqrt k,0),\qquad q=(\sigma\sqrt k,-\eta\sqrt m,0).
\]
By~\eqref{eq:scherkcurvature}, $q\cdot N=\tanh((|u|+|v|)/2)$. Thus for $\rho=\dist_{S^2}(N,q)$ we have $\tan(\rho/2)=e^{-(|u|+|v|)/2}$. Since $|u|-|v|=O(1)$ and $r^2=mu^2+kv^2$, this gives $\log\rho=-r+O(1)$. Differentiating the end parametrization at fixed $r,z$ gives the coefficients of $r$ for rotation about the axis and variation of $\varphi$, respectively,
\[
 q\cdot(e_z\times d)=-\sigma\eta,\qquad q\cdot\partial_\varphi d=-1 .
\]
The two vectors of logarithmic coefficients are therefore independent, also at $\varphi=\pi/4$. After subtracting a linear combination of these fields the remainder is bounded, hence a translation. Unique continuation gives independence of all eight motions on every nonempty open subset of $S$.
\end{proof}

\subsubsection{Estimates for the comparison with a Scherk surface}
We now specify how to choose the Scherk surfaces and compare them where the neighborhoods overlap.

\begin{definition}[Local energies and weights]
Let $\theta_j=2\pi j\varepsilon$, $I_j=[\theta_j-\pi\varepsilon,\theta_j+\pi\varepsilon)$ modulo $2\pi$, and write $|k-j|_*$ for cyclic distance on $\mathbb Z/((g+1)\mathbb Z)$. Put $\mathcal E_k=\int_{M\cap\theta^{-1}(I_k)} H^2\dd A$. For nonnegative numbers $A_k$ and $R\ge1$ put
\begin{equation}\label{C-eq:m}
 e_j(R;A)=R^{1/8}\left[\varepsilon+
 \left(\sum_k A_k\left(\frac R{R+|k-j|_*}\right)^{5/4}\right)^{1/2}\right]
 +\sqrt\varepsilon\,(\varepsilon R)^{3/4}.
\end{equation}
\end{definition}
Write $e_j[A]=e_j(1;A)$. Summing the kernel in $j$ gives
\begin{equation}\label{C-eq:sum}
 \sum_j e_j[A]^2\le C\left(\varepsilon+\sum_k A_k\right).
\end{equation}
By the triangle inequality and the definition, for any fixed $C_0$,
\begin{equation}\label{C-eq:weights}
 \begin{aligned}
 e_j(R;A)&\le R^{3/4}e_j[A],&
 e_l[A]&\le (1+|l-j|_*)^{5/8}e_j[A],\\
 \left(\sum_{|k-j|_*\le C_0 R} A_k\right)^{1/2}
 &\le C_{C_0}R^{-1/8}e_j(R;A).
 \end{aligned}
\end{equation}
In particular $\sup_{j,\,1\le R\le1/\varepsilon}e_j(R;A)=O(\varepsilon^{3/8})$ if $\sum A_k=O(\varepsilon)$.

\topic{Choice of the comparison surfaces.}
Label the two spheres and the two components of each $S_i\setminus K$. Orient the model axis towards increasing longitude. Choose the first transverse coordinate in \eqref{eq:scherk} along the bisector of the two labelled positive rays, and the second along their normalized difference. This fixes the meaning of the phase $z=0$ even when the opening passes through $\pi/2$. Choose the sign of the model normal by agreement with $N$ on one specified end. These choices agree in the limit on overlaps.

\begin{definition}[Local Scherk comparison]
A comparison surface $\Sigma_j$ is a Euclidean Scherk surface in the coordinates $(\theta,x)$ chosen by the following orthogonality condition. Use the chart
\[
 (\theta,x)\longmapsto
 \left(\frac{\theta-\theta_j}{\varepsilon},
    \frac{x-w(\theta_j)}{\varepsilon}\right).
\]
On a fixed bounded open set containing the origin, the rescaled $M$ is a normal graph with height $v_j$ over the rescaled $\Sigma_j$. Require
\[
 \int v_j Z\,\chi\,\dd A_{\Sigma_j}=0
\]
for each of the eight model Jacobi fields $Z$ in these coordinates. Area is computed after rescaling. Choose the open set large enough that a fixed smaller ball meets every limiting model in an open patch. Take one nonnegative smooth cutoff $\chi$ supported in the open set and equal to one on this ball.
\end{definition}

Proposition~\ref{C-thm:row} gives smooth one-sheet convergence on every fixed compact set after extraction along any sequence of indices. The limiting phases modulo a period and the transverse translations range over a compact set. At zero height the derivative in the eight parameters is, up to sign, the Gram matrix of the eight Jacobi fields with weight $\chi$. This matrix is uniformly invertible by Lemma~\ref{C-lem:liouville} and compactness. The implicit function theorem supplies $\Sigma_j$, locally uniquely modulo the discrete symmetries. On overlaps the limits agree by unique continuation. Use the closest phase lifts for adjacent indices.
The spherical and projected coordinates of the $i$th graph are related by
\begin{equation}\label{eq:projected}
 y=m_i\cdot x=\cos u_i\sin y_i,\qquad U_i=n_i\cdot x=\sin u_i .
\end{equation}
Fix $i$ and use $U^\pm$ and $U_j^\pm$ for the actual and model heights in the projected variables $(\theta,y)$. Let $c_j$ be the transverse point of the model axis at longitude $\theta_j$. On the two corresponding ends we have
\begin{equation}\label{C-eq:aff}
 U_j^\pm=L_j(\theta,y)\ \pm \varepsilon\mu_j+T_j^\pm(\theta,y).
\end{equation}
Here $L_j$ is affine in $(\theta,y)$ and common to opposite ends. Factoring out the dominant exponential in \eqref{eq:scherk} gives a linear asymptote with offset proportional to $\log(m/k)$. Thus $\mu_j$ is smooth and vanishes at the right angle. In rescaled coordinates the tails and any fixed number of derivatives are $O(e^{-cR})$ at distance comparable to $R$ from the axis. Parameter derivatives introduce polynomial factors in $R$ and the axial distance from the marked point. These estimates are uniform near the limiting models, with $\varphi$ allowed on either side of $\pi/4$ for the labelled rays.

Fix a large $B_1$ and put $B_2=8B_1$. Write $t_j=\|v_j\|_{C^2}$ on a closed cylinder in the rescaled chart, using the flat model metric. Choose this cylinder to include the fitting patch, the adjacent overlaps and, over $|\theta-\theta_j|\le 6\pi\varepsilon$, the entire part within transverse distance $20B_2$ of the model axis, with a margin. Choose the fitting cutoff and the patches for comparing parameters independently of $B_1$. Proposition~\ref{C-thm:row} gives $\max_j t_j=o(1)$ and smooth convergence on every larger fixed cylinder.

\begin{proposition}[Comparison estimate]\label{C-prop:fit}
There are numbers $A_k\ge\mathcal E_k$ with $\sum A_k\le C\varepsilon$ such that, writing $e_j(R)=e_j(R;A)$ and $e_j=e_j(1)$, we have $t_j\le e_j$ and the adjacent parameters differ by at most $Ce_j$ in a common rescaled chart. For $r=|y-m_i\cdot c_j|$, $R=r/\varepsilon$, on either end and for $|\theta-\theta_j|\le r$, $B_2\varepsilon\le r\le r_0$,
\begin{equation}\label{C-eq:fit}
 \sum_{a=0}^2 r^a |D^a(U^\pm-U_j^\pm)|\le Cr\,e_j(R).
\end{equation}
The axis inclination and the differences of the end directions from the reference directions are $O(\varepsilon^{3/8})$.
\end{proposition}
We will include in $A_k$ both $t_k^2$ and an integral of second derivatives. Neither of their sums is yet known to be small.

\subsection{A correction for affine variations}\label{C-sec:correct}
\subsubsection{Interpolation on the four ends}\label{C-sub:interpolate}
Let $\lambda_j=e_j[(t_k^2)_k]$ and $M_0^2=\varepsilon+\sum_k t_k^2$. Thus $\sum\lambda_j^2\le CM_0^2$, $\lambda_j\ge\varepsilon$ and $\max\lambda_j=o(1)$ by summability of the kernel. On an open patch of each overlap the two models approximate the same graph. In the chart based at the overlap the parameter difference tends uniformly to zero. Independence of the eight normal velocities on the patch gives a uniform inverse bound there by compactness. For example, integrate the normal displacement against the eight fields on that patch and use the invertible Gram matrix. The difference is therefore $O(t_j+t_{j+1})$. This compares phase lifts at the same longitude.

\begin{definition}[Interpolated axis]
Write $c_j(\theta)$ for the affine axis of $\Sigma_j$, with $c_j(\theta_j)=c_j$. Choose a smooth partition of unity $\chi_j$ on the circle supported on $|\theta-\theta_j|\le 4\pi\varepsilon$, with bounded overlap and $|D^a\chi_j|\le C_a\varepsilon^{-a}$. Put
\[
 c_*=\sum_j\chi_j c_j(\theta),\qquad b_i^*=m_i\cdot c_*,\qquad d=|y-b_i^*(\theta)|.
\]
\end{definition}
On $I_j$, subtract $c_j(\theta)$ before differentiating, to obtain
\begin{equation}\label{C-eq:smcenter}
 |c_*-c_j(\theta)|+\varepsilon|c_*'-c_j'|+\varepsilon^2|c_*''|
 \le C\varepsilon\lambda_j,\qquad
 \|c_*''\|_2\le CM_0/\sqrt\varepsilon.
\end{equation}
In particular $c_*'=o(1)$ uniformly by qualitative convergence of the axes. Also $c_*-w=O(\varepsilon)$ by the bounded axis offsets and the Lipschitz bound on $w$. In a fixed narrow collar $|y|<\rho$ the change of base in \eqref{eq:projected} is uniformly bi-Lipschitz and the two projected boundaries are $b_i^*+O(\varepsilon)$. Thus for large $B_1$ both graphs are defined for $d\ge B_1\varepsilon$ on their respective sides, with $|y_i-b_i|\asymp d$.

\topic{Constants and tails.}
For bounded constants on an end with $|a_{k+1}-a_k|\le C(t_k+t_{k+1})$, put $a=\sum\chi_k a_k$ so that $\|a'\|_2\le CM_0/\sqrt\varepsilon$. With a fixed nonnegative $\eta\in C_c^\infty(-1,1)$ of integral one, set $I=\varepsilon\int\eta(v)a(\theta-dv)\dd v$ for $d\ge B_1\varepsilon$. Then
\begin{equation}\label{C-eq:intercept}
 |I|\le C\varepsilon,\qquad |DI|\le C\varepsilon/d,\qquad
 \|D^2I\|_2\le C M_0 .
\end{equation}
In $(\theta,d)$ differentiate the averaging kernel for the first bound on derivatives. For second derivatives differentiate $a$ once and integrate by parts in $v$ once. At fixed $d$ their $L^2(\dd\theta)$ norm is bounded by $C\varepsilon\|a'\|_2/d$. Passing to $(\theta,y)$ adds at most $C\varepsilon |c_*''|/d$. The squared integral is bounded by $C\varepsilon^2(\|a'\|_2^2+\|c_*''\|_2^2)\int_{B_1\varepsilon}^\infty d^{-2}\dd d\le CM_0^2$.

For $\theta\in I_j$ write $s=d/\varepsilon$. Subtract $\varepsilon a_j$ before differentiating the kernel. The average samples only $O(1+s)$ consecutive cells, and $\varepsilon|c_*''|$ is bounded. Telescoping using \eqref{C-eq:weights} gives, for some fixed $N$,
\begin{equation}\label{C-eq:poly}
 \sum_{l=0}^2\varepsilon^l|D^l(I-\varepsilon a_j)|\le C\varepsilon\lambda_j(1+s)^N.
\end{equation}
For the remainders in \eqref{C-eq:aff}, put $\mathcal T=\sum\chi_k T_k$ on each end. The parameter derivative bounds and comparison on overlaps give
\begin{equation}\label{C-eq:tailinterp}
 \sum_{l=0}^2\varepsilon^l |D^l(\mathcal T-T_j)|
 \le C\varepsilon\lambda_j e^{-cs}.
\end{equation}
Here and below polynomial factors multiplying exponentials are absorbed by decreasing $c>0$. The same construction applies to any smooth family of model remainders with these decay and parameter bounds.

\subsubsection{Second derivatives of the corrected heights}\label{C-sub:curvature}
Use $a_j=\pm\mu_j$ from \eqref{C-eq:aff}. These offsets depend smoothly on the frame, period and opening. The location of the axis enters only through $L_j$. On each projected sphere put
\[
 U_*=\sum_k\chi_k L_k\quad(d\le B_1\varepsilon),\qquad
 U_*=U-I-\mathcal T\quad(d\ge2B_1\varepsilon)
\]
and join with a smooth cutoff in $d/\varepsilon$. In the inner band the first formula uses the same plane on opposite ends. Indeed, writing $s_j=\partial_y L_j$,
\[
 L_j(\theta,y)=n_i\cdot c_j(\theta)+s_j(y-m_i\cdot c_j(\theta)).
\]
Thus on $I_j$ for $d\le2B_1\varepsilon$, overlapping planes differ by $O_{B_1}(\varepsilon\lambda_j)$ through two derivatives in $\varepsilon$ units. The factor multiplying $s_j$ is $O_{B_1}(\varepsilon)$ even if the center has size $\sqrt\varepsilon$. In the joining band the true and model heights differ by $O_{B_1}(\varepsilon t_j)$ in these norms, by the definition of $t_j$ and uniform transversality of the projection on the ends. By \eqref{C-eq:smcenter} the scaled cutoff has bounded derivatives through order two. Hence \eqref{C-eq:poly} and \eqref{C-eq:tailinterp} yield
\[
 |D^2U_*|\le C_{B_1}\lambda_j/\varepsilon\quad(d\le2B_1\varepsilon,\ \theta\in I_j).
\]
This part has area $O_{B_1}(\varepsilon^2)$ per cell. On the full collar $\|U_*\|_{H^1}\le C_{B_1}\sqrt\varepsilon$ by \eqref{C-eq:pre}, bounded slopes on this band, \eqref{C-eq:intercept} and exponential decay.

We first estimate the second derivatives of $U_*$ in terms of $M_0$ without assuming that $\sum_j t_j^2$ is small.
Let $g_M,g_j$ denote the graph metrics in the round and flat ambients respectively. On $d\ge2B_1\varepsilon$ we have
\begin{equation}\label{C-eq:traceU}
 |g_M^{ab} U_{ab}|\le C(|H|+|U|+|x||DU|),\qquad g_j^{ab}(T_j)_{ab}=0 .
\end{equation}
For the first inequality restrict the ambient Hessian of $n_i\cdot x-U(\theta,m_i\cdot x)$ to the graph. The connection terms are $-(U-yU_y)g-U_\theta\nabla^2\theta$, since $\nabla^2 x_\alpha=-x_\alpha g$ and $|\nabla^2\theta|\le C|x|$. The second equality follows by flat minimality. The inverse metrics differ by at most $C(|x|^2+|DU-DU_j|)$, and $|x|^2\le C(\varepsilon+d^2)$. Write
\[
 DU-DU_j=DU_*-DL_j+DI+D(\mathcal T-T_j).
\]
By \eqref{C-eq:poly}, \eqref{C-eq:tailinterp}, $\lambda_j\ge\varepsilon$ and $|D^2 T_j|\le C\varepsilon^{-1}e^{-cs}$, for a fixed $\alpha>0$ we obtain
\[
 |g_M^{ab}(U_*)_{ab}|\le C\left(|H|+|U|+|x||DU|+|D^2I|
 +\frac{\lambda_j}{\varepsilon}e^{-2\alpha s}
 +\frac{e^{-2\alpha s}}{\varepsilon}|DU_*-DL_j|\right).
\]
The last summand comes from $(g_M^{ab}-g_j^{ab})(T_j)_{ab}$, with $g_M^{ab},g_j^{ab}$ Lipschitz in the slopes on the bounded slope range. The first five terms have combined $L^2$ norm at most $C_{B_1} M_0$ by \eqref{C-eq:pre}, \eqref{C-eq:intercept} and $\sum\lambda_j^2\le CM_0^2$. The coefficient of the last term depends only on the uniform bounds for the graph metrics and the model tails, independently of $B_1$.

At $y=b_i^*(\theta)$ the slope error is $O(\lambda_j)$ by the centered plane formula. Thus along either meridian
\[
 |DU_*-DL_j|(\theta,b_i^*\pm d)
 \le C\lambda_j+\int_0^d |D^2U_*|(\theta,b_i^*\pm t)\dd t .
\]
For $d\ge2B_1\varepsilon$ set
\[
 (\mathcal K f)(d)=\varepsilon^{-1}e^{-\alpha d/\varepsilon}\int_0^d f(t)\dd t .
\]
By Cauchy--Schwarz,
\[
 \|\mathcal K\|_{L^2\to L^2}^2\le \varepsilon^{-2}\int_{2B_1\varepsilon}^\infty d\,e^{-2\alpha d/\varepsilon}\dd d
 =\frac{1+4\alpha B_1}{4\alpha^2}e^{-4\alpha B_1}.
\]
Use a cutoff $\xi(y)$ equal to one on $|y|\le\rho/2$, supported in $|y|<\rho$ and nonincreasing in $|y|$. Since $b_i^*$ lies on its plateau, $\xi(b_i^*\pm d)\le\xi(b_i^*\pm t)$ for $0\le t\le d$. Thus the same bound applies after insertion of the cutoff. Set $v=\xi U_*$. The commutators cost $O_{\rho,B_1}(\sqrt\varepsilon)$ by the $H^1$ bound. On the flat cylinder, integration by parts now gives
\[
 \begin{aligned}
 \|D^2v\|_2&=\|\Delta_{\rm flat}v\|_2
 \le C_{\rho,B_1}M_0\\
 &\quad+\left(\sup_{\substack{d\ge2B_1\varepsilon\\ |y|<\rho}}
 |g_M^{-1}-\mathrm{Id}|+C_\alpha(1+B_1)^{1/2}e^{-2\alpha B_1}\right)\|D^2v\|_2 .
 \end{aligned}
\]
The matrix norm is Frobenius. The supremum is bounded by $C\sup(|x|^2+|DU|^2)$. Choose $\rho$ small, $B_1$ large and then $\varepsilon$ small. By \eqref{C-eq:point} the coefficient is less than $1/2$. Hence, for both spheres,
\begin{equation}\label{C-eq:collarbound}
 \|D^2 U_*\|_{L^2(|y|\le\rho/2)}\le C_{\rho,B_1} M_0 .
\end{equation}
From now on the constants may depend on these fixed choices.

\begin{proof}[Proof of Proposition~\ref{C-prop:fit}]
Use the numbers
\[
 A_k=\mathcal E_k+t_k^2+
 \sum_{i=1}^2\int_{I_k\times[-\rho/2,\rho/2]}|D^2U_{*,i}|^2\dd\theta\dd y .
\]
Thus $t_j\le\lambda_j\le e_j$ and $\sum A_k\le CM_0^2$ by \eqref{C-eq:collarbound}. We first prove \eqref{C-eq:fit} without assuming any further bound on $M_0$.

\topic{Growth on the ends.}
Choose $r_0<\rho/32$. On a disk of radius $r/8$ around any point in the stated cone, $d\asymp r$ and $d\ge2B_1\varepsilon$. Indeed $|c_*(\theta_j)-c_j|=o(\varepsilon)$ and $\|c_*'\|_\infty=o(1)$. For every $k$ with $|k-j|_*\le C_0 R$, the axis of $\Sigma_k$ at these longitudes differs from $c_j$ by $o(r)$ uniformly, by \eqref{C-eq:smcenter} and the vanishing inclinations. The same holds while interpolating adjacent parameters based at their overlap.

Put $\Lambda^2=\sum_{|k-j|_*\le C_0 R} A_k$ with $C_0$ fixed sufficiently large to contain all cells below. On concentric squares $Q_h$ of radius $h$ about $(\theta_j,m_i\cdot c_j)$, $\varepsilon\le h\le4r$, let $P_h$ be affine with the averages of $U_*$ and $DU_*$ on $Q_h$. By two Poincar\'e inequalities and $H^2\hookrightarrow C^0$ on the unit square, scaling gives
\begin{equation}\label{C-eq:affinebound}
 \|U_*-P_h\|_{\infty,Q_h}\le Ch\|D^2U_*\|_{2,Q_h}\le Ch\Lambda .
\end{equation}
At $h=\varepsilon$ the centered plane formula bounds $|P_h-L_j|+h|D(P_h-L_j)|$ by $C\varepsilon\Lambda$ on $Q_h$, using the actual adjacent differences $\sum_{|k-j|_*\le C}t_k\le C\Lambda$. For successive dyadic squares the value of $P_{2h}-P_h$ at the center is $O(h\Lambda)$ and its slope is $O(\Lambda)$ by \eqref{C-eq:affinebound} on the smaller square. Summing to the first radius at least $2r$ gives, on the disk,
\[
 |U_*-L_j|\le Cr(1+\log R)\Lambda\le Cr e_j(R)
\]
by \eqref{C-eq:weights}. This comparison uses averages of slopes, without a pointwise estimate for a general $H^2$ gradient.

The intercept average samples only indices within $C_0R$. Telescoping at most $C_0R$ differences costs $C\sqrt R\,\Lambda$ by Cauchy--Schwarz, so $|I-\varepsilon a_j|\le C\varepsilon\sqrt R\,\Lambda$. For the remainder compare each neighbor at the same projected point on the disk. All distances from the interpolated axes are comparable to $R$ in scaled units. The parameter derivatives of the tail at axial distances $O(R)$ cost at most $C\varepsilon(1+R)^N e^{-cR}$ by \eqref{C-eq:aff}. Consequently
\[
 |\mathcal T-T_j|\le C\varepsilon (1+R)^N e^{-cR}\sqrt R\,\Lambda .
\]
These estimates give $|U-U_j|\le Cr e_j(R)$ throughout the disk.

\topic{The two derivatives.}
Work in units of $r$ on the disk, taking smaller concentric disks for interior estimates. Scaled curvature is bounded by Proposition~\ref{C-thm:row} and smooth convergence at bounded $R$. The equation $\Delta_M H+|\mathrm{II}^\circ|^2 H=0$ thus gives $\|rH\|_{C^{0,\gamma}}\le C\Lambda$ in scaled norms for fixed $0<\gamma<1$, by the interior estimate from $L^2$. The same bound holds with $\sqrt\varepsilon$ in place of $\Lambda$. The graph coefficients are uniformly Lipschitz in these units by the curvature and slope bounds. Interior estimates for the graph relative to $U=0$, using $\|U\|_\infty\le C\sqrt\varepsilon$, give
\[
 \|DU\|_{C^{0,\gamma}}+\|rD^2U\|_{C^{0,\gamma}}
 \le C\min(1,\sqrt\varepsilon/r).
\]
For the first bound use bounded scaled curvature followed by the graph equation. For the second use the height divided by $r$ and the bound for $rH$.

Changing to the flat ambient metric changes the scaled mean curvature in the same H\"older norm by at most
\[
 C\big[(\sqrt\varepsilon+r)^2\min(1,\sqrt\varepsilon/r)
 +r\big(\sqrt\varepsilon+(\sqrt\varepsilon+r)\min(1,\sqrt\varepsilon/r)\big)\big]
 \le C(\varepsilon+\sqrt\varepsilon\,r)\le Ce_j(R).
\]
Indeed the metric coefficients change by $O(|x|^2)$ and the connection terms are those of \eqref{C-eq:traceU}. In the scaled norms $\|U\|_{C^{0,\gamma}}\le C(\sqrt\varepsilon+r\min(1,\sqrt\varepsilon/r))\le C\sqrt\varepsilon$ and $\|x\|_{C^{0,\gamma}}\le C(\sqrt\varepsilon+r)$. Split the estimate at $r=\sqrt\varepsilon$. Subtract the flat minimal graph equation for $U_j$, averaging the linearizations along the segment between the graphs. The rescaled model has uniformly bounded derivatives of positive order since $R^l e^{-cR}$ is bounded for each fixed $l$. Interior Schauder estimates for the uniformly elliptic difference equation give \eqref{C-eq:fit}.

\topic{Summing the errors.}
Suppose along a subsequence $S=\sum t_k^2$ satisfies $S/\varepsilon\to\infty$. By \eqref{C-eq:sum} and \eqref{C-eq:collarbound} we have $\sum e_j^2\le CS$ whereas $\sum e_j[\mathcal E]^2=O(\varepsilon)=o(S)$. Thus there are indices $j$ with $t_j>0$ for which
\begin{equation}\label{C-eq:choice}
 e_j\le C t_j,\qquad e_j[\mathcal E]=o(t_j).
\end{equation}
Indeed, choose $j$ with probability $t_j^2/S$. The expectations of $(e_j/t_j)^2$ and $(e_j[\mathcal E]/t_j)^2$ are at most $C$ and $C\varepsilon/S$, respectively. By Markov's inequality the first ratio exceeds a sufficiently large constant with probability at most $1/2$, while the probability that $e_j[\mathcal E]/t_j>(\varepsilon/S)^{1/4}$ is at most $C(\varepsilon/S)^{1/2}=o(1)$. We can therefore choose $j$ satisfying both estimates in~\eqref{C-eq:choice}. Since $e_j[\mathcal E]\ge\varepsilon$, we also have $\varepsilon=o(t_j)$.

We center the chosen cell at the origin and rescale by $1/\varepsilon$. On each fixed compact set, $M$ is then a normal graph over $\Sigma_j$. We estimate its height divided by $t_j$ on successively larger compact sets. In the cone of \eqref{C-eq:fit} the bound is $C R^{7/4}$ by \eqref{C-eq:weights} and \eqref{C-eq:choice}. On each such compact set the normal height equals the signed distance to $\Sigma_j$ in a tubular neighborhood. Its absolute value is bounded by the vertical difference at the same projected point. In the limit this gives \eqref{C-eq:cone} with $\beta=3/4$ on a narrower cone, once the bound on compact sets is established.

For the global estimate take a point $X$ of the rescaled surface over $I_{j+k}$ at distance $u$ from the axis of $\Sigma_j$. Fix $1+|k|+u\le T$ and let the genus tend to infinity first. All intermediate models converge to the same surface there. The distance to $\Sigma_{j+k}$ is bounded by $C e_{j+k}(1+u)^{7/4}$, by its cylinder bound and \eqref{C-eq:fit} on its own ends. Indeed the nearest marked longitude is within $\pi$ in these units. Beyond the cylinder the projected transverse distance is comparable to $u$ and exceeds $B_2$.

To compare all models at $X$, use the defining function of a model of period $2\pi l$ in rescaled units,
\[
 D_\Sigma(X)=\frac{l(m\cosh u_1-k_0\cosh u_2-\cos z)}
 {\sqrt{mk_0}(\cosh u_1+\cosh u_2)},\qquad
 u_1=x_1/(l\sqrt m),\quad u_2=x_2/(l\sqrt{k_0}),
\]
where $k_0=1-m$, the frame is based at a reflection center and $z$ is axial distance from this center divided by $l$. By \eqref{eq:scherkcurvature} the gradient has length one on the model. The first two spatial derivatives are uniformly bounded by direct differentiation. In parameters based at an overlap, the frame coordinates and their derivatives are $O(1+T)$, choosing the reflection center within one period of the overlap. The partial derivatives of the quotient in the independent variables $u_1,u_2,z,m$ are bounded. Thus the change between neighbors at $X$ is at most $C(1+T)e_{j+h}$ at the $h$th step, with a constant independent of $T$. Choose compatible signs throughout. Taylor's formula bounds the absolute normal height over $\Sigma_j$ by $2|D_{\Sigma_j}(X)|$ for large genus on this fixed window. The gradient bound controls $|D_{\Sigma_{j+k}}(X)|$ by a constant times the distance to $\Sigma_{j+k}$. Since $e_{j+h}\le (1+|h|)^{5/8} e_j$, telescoping gives the normalized bound
\[
 C\big[(1+u)^{7/4}(1+|k|)^{5/8}+(1+T)(1+|k|)^{13/8}\big]\le C' T^{21/8}.
\]

By \eqref{C-eq:choice} the $L^2$ norm of $H$ on each enlarged fixed window in the original metric is $o_T(t_j)$. Thus $\varepsilon H$ in scaled coordinates is $o_T(t_j)$ in $C^{0,\gamma}$ by the scalar equation and smooth convergence. The round metric differs from the flat metric there by $O_T(\varepsilon)$ in every fixed scaled $C^a$ norm since $|w|=O(\sqrt\varepsilon)$. Subtract the flat model equation in normal coordinates and divide by $t_j$. Interior estimates on slightly larger windows and diagonal extraction give local $C^2$ convergence to a Jacobi field. Points attaining the normalized $C^2$ norm on the closed cylinder stay in the interior of a larger fixed window. Thus the limiting field is nonzero. Taking $T$ comparable to one plus the axial and transverse distances gives the global growth required by Lemma~\ref{C-lem:liouville}. The eight orthogonality conditions persist and force the field to vanish by that lemma, a contradiction.

Thus $\sum_j t_j^2=O(\varepsilon)$, so $M_0^2=O(\varepsilon)$ and $\sum_k A_k=O(\varepsilon)$. On a rectangle of fixed size in each cone the true height is $O(\sqrt\varepsilon)$ and the model remainders are exponentially small. By \eqref{C-eq:fit} and the uniform bound after \eqref{C-eq:weights}, both slopes of $L_j$ are $O(\varepsilon^{3/8})$. The two rows $n_i-(\partial_y L_{i,j})m_i$ are uniformly transverse, and their products with $c_j'$ are $\partial_\theta L_{i,j}$. This proves the assertion for the axes and end directions.
\end{proof}

\topic{Comparison of the second fundamental forms.}
We now have $\sum e_j^2=O(\varepsilon)$ and $M_0=O(\sqrt\varepsilon)$. Thus \eqref{C-eq:smcenter} gives $\|c_*'\|_\infty=O(\varepsilon^{3/8})$ and $\|c_*''\|_2\le C$. Also $\|a'\|_2\le C$ and \eqref{C-eq:intercept}, \eqref{C-eq:collarbound} bound both Hessians by $C\sqrt\varepsilon$ in $L^2$. We may multiply the corrections by a fixed cutoff equal to one near the crossing. At fixed positive distance the extra terms have the same integrated bounds.

Regard the round second fundamental form $\mathrm{II}$ as a tensor in the three ambient coordinates by making it zero on the normal. Compare with the corresponding flat tensor $\mathrm{II}_j$ on the model at the same $(\theta,y)$ with compatible normals. We claim
\begin{equation}\label{C-eq:Adiff}
 \sum_{i,\pm,j}\int_{\substack{\theta\in I_j\\ B_1\varepsilon\le d\le r_0/2}}
 |\mathrm{II}-\mathrm{II}_j|^2\dd\theta\dd y\le C\varepsilon.
\end{equation}
For $d\le 2B_2\varepsilon$ the fixed cylinder bound gives error $Ce_j/\varepsilon$ since the scaled metric error is $O(\varepsilon)$. Farther out on $I_j$ the point lies in the cone of \eqref{C-eq:fit}, with $r\asymp d$. Hence $|DU-DU_j|+|x|^2\le Ce_j(1+s)^N$ by \eqref{C-eq:weights} and $|x|^2\le C(\varepsilon+d^2)$. The same bound holds down to $d=B_1\varepsilon$ by the cylinder estimate. In particular, off the joining band, by \eqref{C-eq:traceU} and \eqref{C-eq:tailinterp},
\[
 |g_M^{ab}\mathcal T_{ab}|\le C(e_j/\varepsilon)e^{-cs}.
\]
The same error bounds the change of the coefficients on $D^2T_j$ in the second fundamental form, which is linear in the Hessian with coefficients smooth in the slope and metric. Its squared integral is at most $C\sum e_j^2$. The remaining terms are bounded by $C(|D^2U_*|+|D^2 I|+|U|+|x||DU|)$ by the ambient Hessian calculation in \eqref{C-eq:traceU}. This proves \eqref{C-eq:Adiff}. Off the fixed collar the actual second fundamental forms are $O(\sqrt\varepsilon)$ by interior estimates on the caps.

In applying these bounds on $I_j$ below we write $R=d/\varepsilon$ and may replace $\lambda_j$ by $e_j$ throughout.

\subsubsection{Correcting an arbitrary first derivative}\label{C-sub:affine}
We construct a correction whose image under the Jacobi operator cancels the leading term due to an affine variation.
Let $J=\Delta_M+|\mathrm{II}^\circ|^2$. Fix the immersion $f\colon M\to S^3\subset\R^4$ and the coordinate map $\Upsilon\colon(\theta,x)\mapsto q\Gamma(\theta)+x$, where $q=\sqrt{1-|x|^2}$.
\begin{definition}[Contraction with an ambient derivative]
For a constant $B\in\operatorname{End}(\R^3)$ define on the coordinate collar
\[
 \mathcal B(B)=\sum_{\ell=1}^2
 \left\langle df(\mathrm{II}^\circ e_\ell),\,d\Upsilon\big(B\,d(\theta,x)(e_\ell)\big)\right\rangle .
\]
Here $e_\ell$ is a local orthonormal tangent frame on $M$ and $d(\theta,x)$ denotes the differential of $\Upsilon^{-1}\circ f$. Equivalently this contracts the trace-free shape operator with $B$ in the coordinate frame, using the round metric. \end{definition}

Fix a smooth cutoff $\zeta$ equal to one near $K$ supported in the smaller collar.

\begin{lemma}[Affine variation]\label{C-lem:affine}
For each constant matrix $B$ of norm at most one there is a function $P_B\in C^\infty(M,\R)$ supported in the collar, linear in $B$, satisfying
\begin{equation}\label{C-eq:PB}
 \|JP_B-2\zeta\mathcal B(B)\|_2\le C\sqrt \varepsilon,\qquad
 |P_B|\le C\varepsilon,\qquad
 |\nabla P_B|\le C\frac{\varepsilon}{\varepsilon+d}.
\end{equation}
On the inner strip use $d=0$ in this bound.
\end{lemma}

\begin{proof}
First work on a model $\Sigma_j$ in Euclidean space with position $f$ measured from its marked point on the axis. Apply $\mathrm{Id}+\lambda B$ to its period vector and the directions of its asymptotic planes. There is a smooth family of Scherk surfaces with exactly these directions and period vector, and center at the marked point. Indeed normalize the transformed period vector, project the transformed rays to its perpendicular plane and normalize them. Their bisector and angle, together with the length of the period vector, specify the rotated and dilated Scherk surface by the explicit model. Keep a fixed phase relative to the marked point. Let $\mathcal J_{j,B}$ be the normal velocity. It is Jacobi on that model. With Euclidean normal $N_j$ and position in the original units set
\begin{equation}\label{C-eq:correct}
 P_{j,B}=\mathcal J_{j,B}-N_j\cdot Bf .
\end{equation}
On a minimal surface $J_jN_j=0$ and $\Delta_jf=0$, so
\begin{equation}\label{C-eq:flatcorr}
 J_jP_{j,B}=2\mathrm{II}_j:B,\qquad J_j=\Delta_j+|\mathrm{II}_j|^2 .
\end{equation}
Here $\mathrm{II}_j:B$ denotes Euclidean contraction. Indeed $dN_j=-\mathrm{II}_j$ gives $J_j(N_j\cdot Bf)=-2\mathrm{II}_j:B$ by the product rule.

\topic{Phase and end behavior.}
Choose the phase consistently using the labelling of the ends to distinguish the reflection planes $z=0,\pi$. For the marked point on the axis $O$ let $R$ be the axis point in the first plane, specified modulo a full period $\tau_j$. In absolute coordinates write the varied surface as
\[
 R+\lambda B(R-O)+\widehat\Sigma_\lambda ,
\]
where $\widehat\Sigma_\lambda$ has the transformed period and directions and the corresponding reflection center at the origin. Replacing $R$ by $R+\tau_j$ adds the transformed period. Replacing $O$ by $O+l$ along the axis translates the family by $-\lambda Bl$, changing both terms in \eqref{C-eq:correct} by $-N_j\cdot Bl$. This proves independence of the marked point. The correction is periodic since both terms change by $N_j\cdot B\tau_j$ under a period translation.
On an asymptotic plane $f=f_0+u \tau_j+v m$ with second tangent direction $m$, both variations have the same linear part $N_\infty\cdot B(u \tau_j+v m)$. The difference is an end constant $\varepsilon a_j$ plus a tail of size $\varepsilon$ times an exponentially decaying profile. Differentiating \eqref{C-eq:aff} gives the same decay through two derivatives and parameter derivatives, decreasing the exponent if necessary. The phase convention gives smooth dependence modulo periods. By the parameter comparison on overlaps, $|a_{j+1}-a_j|\le C(t_j+t_{j+1})$ and the full corrections on overlapping compact sets by $O(\varepsilon e_j)$ with two derivatives in $\varepsilon$ units after pullback.

Near the axis pull the corrections back by normal projection and sum with weights $\chi_j$. On each enlarged rescaled cylinder, Proposition~\ref{C-prop:fit} and interior estimates give a $C^2$ graph error $O_{B_1}(e_j)$. Since $|x|^2=O(\varepsilon)$, the scaled operator coefficients differ by $O_{B_1}(e_j)$ as well. Thus~\eqref{C-eq:flatcorr} gives residual $O_{B_1}(e_j/\varepsilon)$. Derivatives of $\chi_j$ multiply differences of neighboring corrections, of size $O(\varepsilon e_j)$ in scaled norms, giving the same bound.
On the exterior graphs interpolate the constants and tails of~\eqref{C-eq:correct} as in Section~\ref{C-sub:interpolate}. Join the two constructions on $B_1\varepsilon\le d\le2B_1\varepsilon$ and multiply by $\zeta$. Normal and graph projection agree on the model. On the rescaled transition strip their pullbacks differ by $O_{B_1}(e_j)$ in $C^2$ by the chain rule. The model correction has scaled $C^3$ norm $O_{B_1}(\varepsilon)$, so changing projection costs $O_{B_1}(\varepsilon e_j)$ through two rescaled derivatives. This gives the pointwise bounds for $P_B$.

We check the operator error on the exterior graphs. Denote the interpolated function before cutoff by $P$. On these graphs
\[
 \Delta_M P=g_M^{ab}P_{ab}+(\Delta_M \theta)P_\theta+(\Delta_M y)P_y .
\]
Since $\theta$ and $y$ have bounded first and second ambient derivatives on the collar, the two coordinate Laplacians are $O(1+|H|)$ on the collar, and $|DP|\le C\varepsilon/d$. The resulting terms have $L^2$ norm $O(\sqrt \varepsilon)$. The difference of the second-order terms from those of the flat model is bounded by $C|D^2 I|+C(e_j/\varepsilon)e^{-cR}$ by the coefficient comparison in the proof of \eqref{C-eq:Adiff}. In the potential term we use
\[
 \varepsilon\,\big||\mathrm{II}^\circ|^2-|\mathrm{II}_j|^2\big|
 \le C\big(|\mathrm{II}-\mathrm{II}_j|+|H|+|x|^2|\mathrm{II}_j|\big)
\]
since $\varepsilon(|\mathrm{II}|+|\mathrm{II}_j|)$ is bounded. The term $|\mathrm{II}_j|^2|P-P_{j,B}|$ is bounded by $C(e_j/\varepsilon)e^{-cR}$ by \eqref{C-eq:poly} and \eqref{C-eq:tailinterp}. Finally the difference of the right sides in \eqref{C-eq:flatcorr} and \eqref{C-eq:PB} before cutoff is bounded by the right side of the last displayed inequality. All these errors are $O(\sqrt \varepsilon)$ in $L^2$ by \eqref{C-eq:Adiff}, \eqref{C-eq:sum} and $\|H\|_2=O(\sqrt \varepsilon)$. The fixed cutoff errors satisfy the same estimate.
\end{proof}

\subsection{A uniform height estimate}\label{C-sec:green}
The linearized height and mean curvature equations give the operator $\Delta_{S_i}(\Delta_{S_i}+2)$. We estimate the height using its regularized Green function, allowing the pole to approach the graph boundary.

\subsubsection{The Green function and the choice of projection}\label{C-sub:green}
Fix a reference sphere $S_i$ and a tubular neighborhood $\mathcal U_i$ of small fixed radius. Write $\lambda$ for the latitude of the nearest point and $u$ for the geodesic height. Define $\pi_i\colon\mathcal U_i\to S_i$ by preserving longitude and prescribing the sine of the new latitude to be
\[
  \sin\lambda\,\bigl(1+\chi(\lambda)(\cos u-1)\bigr),
\]
where $\chi=1$ near zero and vanishes outside the collar. Thus in the collar coordinates the projection is $(\theta,x)\mapsto(\theta,m_i\cdot x)$ near $K$, and outside it is the round normal projection. Use $U=n_i\cdot f=\sin u$ as height. On a graph the base point changes by $O(u^2)$ and the differential by $O(u^2+|u||Du|)$. Even on the Lipschitz extensions the induced map is uniformly bi-Lipschitz, since the meridian derivative is $1+o(1)$ almost everywhere and the map is the identity near the poles. Write $\Omega_i^\pm$ for the images of the two graphs cut at $d=B_1\varepsilon$ as in Section~\ref{C-sec:correct}. Each graph projects diffeomorphically to its image up to the boundary.

\begin{definition}[Regularized Green function]
For $p\in S_i$ and $\varepsilon>0$ define $G_{p,\varepsilon},\psi_{p,\varepsilon}\colon S_i\to\R$ by
\begin{equation}\label{C-eq:Green}
 G_{p,\varepsilon}(P)=(z+\varepsilon^2)\log(z+\varepsilon^2),\qquad
 z=1-p\cdot P,\qquad \psi_{p,\varepsilon}=\Delta_{S_i}G_{p,\varepsilon}.
\end{equation}
We write $G=G_{p,\varepsilon}$ and $\psi=\psi_{p,\varepsilon}$, differentiating in $P$ with the pole $p$ fixed.
\end{definition}
Since $\Delta F(z)=(2z-z^2)F''+(2-2z)F'$, direct differentiation with $a_0=\varepsilon^2$ gives
\begin{align}
 (\Delta_{S_i}+2)\psi&=K_\varepsilon-2-6p\cdot P,\notag\\
 K_\varepsilon&=\frac{2a_0^2(a_0+2)^2}{(a_0+z)^3}-2a_0 .\label{C-eq:regkernel}
\end{align}
Since the radial area measure is $2\pi\dd z$ and $|P-p|=\sqrt{2z}$, integration over $0\le z\le2$ gives $\int K_\varepsilon\dd A_0=8\pi$ and
\begin{equation}\label{C-eq:kerneltail}
 \int_{S_i}|K_\varepsilon|(\varepsilon+|P-p|)\dd A_0\le C\varepsilon,\qquad
 \|\Delta\psi\|_{L^1(S_i)}\le C .
\end{equation}
With $\rho=\varepsilon+|P-p|$, differentiation gives
\begin{equation}\label{C-eq:dergreen}
 |G|+|DG|\le C,\quad |D^2G|+|\psi|\le C(1+|\log\rho|),\quad
 |D^3G|+|D\psi|\le C/\rho .
\end{equation}
Here $|\nabla z|\le C\sqrt z$. In particular $\|\psi\|_{L^q(S_i)}\le C_q$ for every fixed finite $q$.

In this subsection the central region is the complement of the four graphs truncated at $d=B_1\varepsilon$, enlarged by a fixed factor when necessary to include the interpolation region. To control the logarithm uniformly in $p$, put
\[
 L_p(\theta)=C\left(1+\left|\log(\varepsilon+\dist(\theta,\theta_p))\right|\right)
\]
where $\theta_p$ is the longitude of $p$ within twice the collar width of $K$ and arbitrary otherwise. Since $\pi_i$ preserves longitude in the collar, $1+|\log\rho|\le L_p$ and $\rho^{-1}\le C/(\varepsilon+\dist(\theta,\theta_p))$ there. For distant poles these bounds follow by separation. The majorants have $L^2(d\theta)$ norms at most $C$ and $C/\sqrt\varepsilon$, respectively. Both are comparable to their infima on intervals of length $O(\varepsilon)$. Hence
\begin{equation}\label{C-eq:logmerid}
 \int_{\mathrm{core}}L_p^2\dd A\le C\varepsilon,\qquad
 \int_{\mathrm{collar\ exterior graphs}}L_p^2 (|U|^2+|DU|^2)\dd \theta\dd y\le C\varepsilon .
\end{equation}
The first inequality uses the $O(\varepsilon^2)$ area of a fixed enlarged cell. The second uses \eqref{C-eq:tail} and bounded slopes on a fixed multiple of $\varepsilon$. Changing from $u$ to $U$ and from latitude to $y$ has bounded distortion. In fixed exterior charts use $|U|+|DU|+|D^2U|\le C\sqrt \varepsilon$ and the ordinary integral of the logarithm on the sphere.

\subsubsection{A uniform estimate for the mean curvature}\label{C-sub:willtest}
Fix $p\in S_i$, possibly depending on $\varepsilon$. Choose $a\in\R^2_\perp$ with $a\cdot n_i=1$ and $a\cdot n_{3-i}=0$. For $X\in\mathcal U_i$ set
\[
 V(X)=V_{p,\varepsilon}(X)=a\,\chi_i(X)G_{p,\varepsilon}(\pi_i(X)).
\]
Here $\chi_i\in C_c^\infty(\mathcal U_i)$ equals one near $S_i$. Extend $V$ by zero to $S^3$ and take all ambient derivatives in $X$. By transversality we may choose the cutoff uniformly so that its support meets the other reference sphere only in the fixed collar. Let $\sigma_i^\pm$ be the signs for which $N$ is close to $\sigma_i^\pm n_i$ on the respective exterior graphs.

\begin{proposition}\label{C-prop:Hpsi}
Uniformly in $p$ on either reference sphere,
\begin{equation}\label{C-eq:Hpsi}
 \left|\sum_\pm\int_{\Omega_i^\pm}\sigma_i^\pm H\psi\dd A_0\right|\le C\varepsilon ,
\end{equation}
where $H$ denotes the pullback of the scalar mean curvature under the inverse of the corresponding graph projection.
\end{proposition}
\begin{proof}
Put $Y=N+Hf$. By Codazzi, $\Delta_M N=-|\mathrm{II}|^2N-2df(\nabla H)+2Hf$. Using $\Delta_M f=2HN-2f$ and~\eqref{eq:WillmoreEquation} in the product rule gives
\begin{equation}\label{A-eq:willmore}
 JH=0,\qquad JY=0,\qquad dY=-df\circ\mathrm{II}^\circ+f\,dH .
\end{equation}
For any smooth $V\colon S^3\to\R^4$ we write $V$ also for $V\circ f$ on $M$. By self-adjointness of $J$ on the closed surface,
\begin{equation}\label{C-eq:stressH}
 0=\int_M H J(Y\cdot V)\dd A
 =\int_M\big[HN\cdot\Delta_M V-2H \mathrm{II}^\circ:dV-H^2 df:dV\big]\dd A .
\end{equation}
Here $\mathrm{II}^\circ:dV$ contracts $df\circ \mathrm{II}^\circ$ with $dV$. For the last term integrate $d(H^2)\cdot(f\cdot dV)$ by parts. The terms with $H^2f\cdot\Delta_M V$ cancel. No bound on $\nabla H$ in the central region is required.
At $X=\Upsilon(\theta,x)$ let $\Pi_X$ denote orthogonal projection onto $T_X S^3$. Define
\[
 B(X)=(d\Upsilon)^{-1}\circ\Pi_X\circ dV_X\circ d\Upsilon
 \in\operatorname{End}(\R^3).
\] Thus $\mathcal B(B(X))=\mathrm{II}^\circ:dV$ pointwise in the collar. Near the support of $\zeta$ the estimates \eqref{C-eq:dergreen} give
\[
 |B|\le C,\qquad |\nabla_M B|\le CL_p,\qquad
 |\Delta_M B|\le C\left[(\varepsilon+\dist(\theta,\theta_p))^{-1}+(1+|H|)L_p\right].
\]
The last estimate follows by taking the surface trace of the ambient Hessian of each matrix entry and adding the mean curvature term.

Write $B=\sum b_\ell B_\ell$ in a fixed basis. Form $\mathcal P=\sum b_\ell P_{B_\ell}$ using Lemma~\ref{C-lem:affine}. The product rule gives
\begin{equation}\label{C-eq:resid}
 \|J\mathcal P-2\zeta \mathrm{II}^\circ:dV\|_{L^2(M)}\le C\sqrt \varepsilon .
\end{equation}
Indeed, the terms $b_\ell JP_{B_\ell}$ have the required accuracy by \eqref{C-eq:PB} and boundedness of the coefficients $b_\ell$. Terms containing $\nabla b_\ell$ and $\nabla P_{B_\ell}$ use \eqref{C-eq:logmerid} on the core and the integral of $(\varepsilon/(\varepsilon+d))^2$ in $d$, which is $O(\varepsilon)$ on each exterior graph. For $P_{B_\ell}\Delta_M b_\ell$ use $\varepsilon\|(\varepsilon+\dist(\theta,\theta_p))^{-1}\|_{L^2(d\theta)}\le C\sqrt\varepsilon$ on the exterior graphs. In the core, each longitude interval of length $\varepsilon$ accounts for area at most $C\varepsilon^2$. Summing outwards from $\theta_p$ on both sides gives
\[
 \int_{\mathrm{core}}\frac{\varepsilon^2}{(\varepsilon+\dist(\theta,\theta_p))^2}\dd A
 \le C\varepsilon^2\sum_{k\ge0}(1+k)^{-2}\le C\varepsilon^2 .
\] The remaining terms contribute at most $C\varepsilon(1+|\log \varepsilon|)(1+\|H\|_2)$. Outside a fixed smaller collar use $|\mathrm{II}|=O(\sqrt \varepsilon)$. Consequently, by $\int HJ\mathcal P=0$,
\[
 \left|\int H \mathrm{II}^\circ:dV\right|\le C\sqrt \varepsilon\|H\|_2 .
\]
Also $|dV|\le C$. Thus \eqref{C-eq:stressH} gives
$\left|\int_M HN\cdot\Delta_M V\right|\le C(\sqrt \varepsilon\|H\|_2+\|H\|_2^2)\le C\varepsilon$.

In the central region, $\Delta_M V=O(L_p+|H|)$, with $L^2$ norm $O(\sqrt \varepsilon)$ there. On the graphs over $S_{3-i}$ use $|N\cdot a|\le C(|U|+|DU|)$ and \eqref{C-eq:logmerid} since $\Delta_M V$ is parallel to $a$. On the graphs over $S_i$ the normal component $N\cdot\Delta_M V$ times the graph area density differs from $\sigma_i^\pm\psi$ by a term bounded by
\[
 C\left[(|U|+|DU|)(1+|\log\rho|)+|H|\right].
\]
The ambient Hessian of $G\circ\pi_i$ has trace $\psi$ on the totally geodesic sphere. At a graph point $\pi_i(f)$ is the same base point and the coefficients of $DG,D^2G$ depend smoothly on height and slope. This gives the stated bound after including the mean curvature term, $N\cdot a$ and the area density. By~\eqref{C-eq:logmerid} and the cap estimates the error is $O(\sqrt\varepsilon)$ in $L^2$. Pairing with $H$ proves~\eqref{C-eq:Hpsi}.
\end{proof}

\subsubsection{Recovering the height without a logarithmic loss}\label{C-sub:height}
We combine the mean curvature estimate with the graph equation to obtain a uniform bound for the height.
Extend $U_*$ of Section~\ref{C-sub:curvature} to the whole sphere $S_i$ using the projection just defined and the original graph $U$ outside the correction collar. Use cutoffs for $I,\mathcal T$ inside the region where the collar coordinates are exact. We have
\begin{equation}\label{C-eq:full}
 \|U_*\|_{H^2(S_i)}\le C\sqrt \varepsilon,\qquad
 \|DU_*\|_\infty\le C,\qquad
 \|U_*-\widehat u_i\|_\infty\le C\varepsilon .
\end{equation}
The Hessian estimate follows from \eqref{C-eq:collarbound} with $M_0=O(\sqrt\varepsilon)$ and the fixed exterior bounds. The slope bound follows from bounded initial slopes and the interpolation estimates. For the last estimate the two corrections have height $O(\varepsilon)$. In the inner band the interpolated planes differ from the original extensions by $O(\varepsilon)$. Indeed, the boundary values differ by $O(\varepsilon)$, the slopes are bounded and the band has width $O(\varepsilon)$. In the common coordinates on the sphere the change of base point contributes $O(\|\widehat u_i\|_\infty^2)=O(\varepsilon)$ by the original height and slope bounds. Also $\sin u-u=O(\varepsilon^{3/2})$. Thus the four moments of $U_*$ against constants and first harmonics are $O(\varepsilon)$.

We claim that uniformly in $p\in S_i$,
\begin{equation}\label{C-eq:recover}
 \left|\int_{S_i}(\Delta_{S_i}+2)U_*\,\psi\dd A_0
    -2\sum_\pm\int_{\Omega_i^\pm}\sigma_i^\pm H\psi\dd A_0\right|\le C\varepsilon .
\end{equation}
First remove the central strip and the interpolation region by moving the boundary to $d=2B_1\varepsilon$. On the base the error is $O(\varepsilon)$ by \eqref{C-eq:full} and the $O(\sqrt \varepsilon)$ bound for the $L^2$ norm of $\psi$ in a strip of this width. On the surface the error is $O(\sqrt \varepsilon\|H\|_2)$ by \eqref{C-eq:logmerid}. On fixed charts outside the collar the graph mean curvature equation linearizes to $(\Delta_{S_i}+2)U=2\sigma_i^\pm H$, with pointwise error $O(\varepsilon)$ by the fixed $C^2$ bound. The choice of projection has the same linearization. Cutoffs of the intercept are treated below, including their fixed transition bands.

For the explicit calculation in the collar let $g_0$ be the round metric in $(\theta,y)$, with inverse matrix $\operatorname{diag}((1-y^2)^{-1},1-y^2)$ and area density one. Acting on $U=n_i\cdot f$ with $\Delta_M$, using $\Delta_M y=-2y+2HN\cdot m_i$, gives exactly
\begin{equation}\label{C-eq:graphU}
 g_M^{ab}U_{ab}+U_\theta\Delta_M \theta-2yU_y+2U
   =2H(N\cdot n_i-U_y\,N\cdot m_i).
\end{equation}
Write $S=|U|+|DU|$, $T=\Gamma^\prime$ and $Z=N\cdot T$. The differences $|g_M^{-1}-g_0^{-1}|$ and $|N\cdot n_i-U_yN\cdot m_i-\sigma_i^\pm|$ are bounded by $CS^2$, by the graph metric and unit normal. Also
\[
 \Delta_M \theta=2Z(R+qH)/q^2,\quad R=N\cdot\Gamma,\qquad
 |Z|\le C|U_\theta|,\qquad |R|\le C(|U|+|y||DU|).
\]
These identities follow by differentiating $q\Gamma(\theta)$ and using $f\cdot N=0$. In particular $\|S\psi\|_2+\|S^2\psi\|_2\le C\sqrt \varepsilon$ by \eqref{C-eq:logmerid} and the bounded slopes.

Substitute $U=U_*+I+\mathcal T$ into \eqref{C-eq:graphU}, on each exterior graph outside the new cut. Replacing $g_M^{ab}$ by $g_0^{ab}$ on the second derivatives of $U_*+I$ introduces an error of order $O(\varepsilon)$ when paired with $\psi$, by \eqref{C-eq:intercept}, \eqref{C-eq:full} and Cauchy--Schwarz. The terms $U_\theta\Delta_M\theta$ and the error of the normal factor on the right contribute $O(\varepsilon)$ by the same bounds and $\|H\|_2\le C\sqrt \varepsilon$. On $\mathcal T$ keep the actual metric. The cancellation in \eqref{C-eq:traceU} and the coefficient comparison in the proof of \eqref{C-eq:Adiff} give
\[
 \big|g_M^{ab}\mathcal T_{ab}\big|
    \le C(e_j/\varepsilon)e^{-cd/\varepsilon}\qquad(\theta\in I_j).
\]
The contribution on $I_j$ to the integral against $|\psi|$ is at most $C\varepsilon e_j\sup_{I_j}L_p$. Cauchy--Schwarz gives
\[
 \varepsilon\sum_j e_j\sup_{I_j}L_p
 \le C\varepsilon\left(\sum_j e_j^2\right)^{1/2}
      \left(\varepsilon^{-1}\int_{S^1}L_p^2\dd\theta\right)^{1/2}
 \le C\varepsilon ,
\]
using \eqref{C-eq:sum} and comparability of $L_p$ on each cell, including the cell containing $\theta_p$. The lower-order terms $-2y\mathcal T_y+2\mathcal T$ contribute $O(\varepsilon)$ by exponential decay. It remains to estimate the pairing with $(\Delta_{S_i}+2)I$.

\topic{Boundary terms.}
Let $\Omega$ be either cap of $S_i$ cut at $d=2B_1\varepsilon$, with outward conormal $\nu$. Extend $I$ by zero beyond the support of the collar cutoff. On each cap choose $c=\varepsilon a(\theta_p)$ using the function $a$ for that end. Applying Green's formula to $I-c$ in the Laplacian term gives
\[
 \begin{aligned}
 \int_\Omega (\Delta_{S_i}+2)I\,\psi\dd A_0
 &=\int_\Omega\big[(I-c)\Delta_{S_i}\psi+2I\psi\big]\dd A_0\\
 &\quad+\int_{\partial\Omega}
      \big[\psi\,\partial_\nu I-(I-c)\partial_\nu\psi\big]\dd s .
 \end{aligned}
\]
The integral over $\Omega$ on the right is $O(\varepsilon)$ by~\eqref{C-eq:kerneltail}, $\|\psi\|_1\le C$ and $\|I\|_\infty+|c|\le C\varepsilon$. In the coordinates $(\theta,d)$ near the cut,
\[
 (\partial_\theta I,\partial_d I)=\varepsilon\int (1,-v)\eta(v)\,a'(\theta-dv)\dd v .
\]
Since $\|a'\|_2\le C$ and the boundary slope is bounded, $\|\partial_\nu I\|_{L^2(\partial\Omega)}\le C\varepsilon$. The bound $|\psi|\le C L_p$ gives $\|\psi\|_{L^2(\partial\Omega)}\le C$. Thus the first boundary integral is $O(\varepsilon)$.

For the remaining term, Cauchy--Schwarz applied to $a(\theta-dv)-a(\theta_p)$ in the formula for $I$ gives
\[
 |I-c|\le C\varepsilon\big(\dist(\theta,\theta_p)+\varepsilon\big)^{1/2}
 \qquad\text{on }\partial\Omega .
\]
Thus~\eqref{C-eq:dergreen} yields
\[
 \int_{\partial\Omega}|I-c|\,|\partial_\nu\psi|\dd s
 \le C\varepsilon\int_{S^1}\frac{\dd\theta}{\sqrt{\dist(\theta,\theta_p)+\varepsilon}}
 \le C\varepsilon .
\]
This proves~\eqref{C-eq:recover} uniformly in $p$, even when $p$ lies on the cut.

\begin{proof}[Proof of Proposition~\ref{prop:displacement}]
By \eqref{C-eq:Hpsi}, \eqref{C-eq:recover} and integration by parts on the full sphere,
\begin{equation}\label{C-eq:finish}
 \left|\int_{S_i} U_*(K_\varepsilon-2-6p\cdot P)\dd A_0\right|\le C\varepsilon .
\end{equation}
The constant and first harmonic terms integrate to $O(\varepsilon)$ by \eqref{C-eq:full} and the vanishing moments of $\widehat u_i$. By the Lipschitz bound in \eqref{C-eq:full} and \eqref{C-eq:kerneltail},
\[
 \left|\int_{S_i} U_* K_\varepsilon\dd A_0-8\pi U_*(p)\right|\le C\varepsilon .
\]
Thus $\|U_*\|_\infty\le C\varepsilon$ on both spheres. By \eqref{C-eq:full} the original extensions satisfy the same estimate. At the two boundary curves over $S_i$, the height differs from $Y_i(w(\theta))$ by $O(\varepsilon)$, by the original boundary estimates and the Lipschitz bound. Hence $|n_i\cdot w|=|\sin Y_i(w)|\le C\varepsilon$ for $i=1,2$. Uniform transversality gives \eqref{C-eq:target}.
Increasing $B_0$ gives four graphs down to $|y|=B_0\varepsilon$ with complement in $|x|\le C_0\varepsilon$. Proposition~\ref{C-thm:row} gives the slope and scaled curvature bounds for $|y|/\varepsilon\to\infty$ and smooth convergence on bounded windows. Recentering at $K$ translates each rescaled window by $w(\theta_g)/\varepsilon$, bounded by~\eqref{C-eq:target}. A subsequence of these translations converges, preserving multiplicity one, the right angle and period $2\pi$.
\end{proof}

\section{Energy comparison with the Lawson surface}\label{sec:comparison}
We show that the minimizers are conformally minimal and compare their areas with that of $\xi_{1,g}$.

\subsection{Conformal minimality}\label{sec:minimality}
The Scherk ends determine the transverse translation coefficients. The axial translation field decays on every end, so we recover its coefficient from an equation on the intersection circle.

\subsubsection{The equation for the mean curvature}\label{A-sec:statement}
Let $f=f_\varepsilon\colon\Sigma_{g_\varepsilon}\to S^3$, $\varepsilon\downarrow0$, be smooth conformal embeddings. Write $M=M_\varepsilon=f_\varepsilon(\Sigma_{g_\varepsilon})$ and let $N\colon M\to S^3\subset\R^4$ be a smooth unit normal in $S^3$. Unless otherwise specified we use the induced metric on $M$.
Use the splitting $\R^4=\R^2_\parallel\oplus\R^2_\perp$ and the circle $K=S^3\cap\R^2_\parallel$ of Section~\ref{C-sec:scope}. For $\theta\in S^1$ write
\begin{equation}\label{A-eq:coordinates}
 f=q\Gamma(\theta)+x,\qquad T=\Gamma',\qquad r=|x|,\qquad q=\sqrt{1-r^2}.
\end{equation}
For $i=1,2$ let $S_i=S^3\cap n_i^\perp$, where $n_i=n_{i,\varepsilon}\in\R^2_\perp$ are unit vectors converging to linearly independent vectors $n_i^\infty$. Choose $m_i\in\R^2_\perp$ so that $(m_i,n_i)$ is a positively oriented orthonormal basis. Denote the limiting spheres by $S_i^\infty$.

\begin{definition}[Geometric hypotheses near $K$]\label{def:fourgraphs}
We assume the following uniform bounds and convergence.
\begin{enumerate}
\item Outside $\{r\le C_0\varepsilon\}$ the surface is covered by four disjoint graphs, one over each component of $S_i\setminus K$ away from a collar of $K$. In the collar the graphs have the form
\begin{equation}\label{A-eq:graph}
 x=y m_i+U(\theta,y)n_i,\qquad
 |U|\le C\varepsilon,\qquad |DU|+|y|\,|\mathrm{II}|\le C ,
\end{equation}
where $U=U_{i,\pm}\colon S^1\times\{y:B_0\varepsilon\le\pm y\le r_0\}\to\R$ is smooth. On the fixed caps they are normal graphs of height $O(\varepsilon)$ over $S_i$. Convergence to the limiting hemispheres is in $C^\infty_{\rm loc}$ off $K$, including at their poles.
\item For every subsequence and every choice $\theta_\varepsilon\in S^1$, the surfaces in the coordinates
\[
 (\theta,x)\longmapsto
 \left(\frac{\theta-\theta_\varepsilon}{\varepsilon},\frac{x}{\varepsilon}\right)
 \in\R\times\R^2_\perp
\]
have a subsequence converging in $C^\infty_{\rm loc}$ with multiplicity one to a complete singly periodic Scherk surface. We use $|\theta-\theta_\varepsilon|<\pi$ and require convergence by single normal graphs without additional sheets on compact sets. The axis is parallel to the first factor at uniformly bounded distance from it. The ends are parallel to the limiting tangent half-planes and the primitive periods lie in a fixed compact subinterval of $(0,\infty)$.
\end{enumerate}
\end{definition}

\begin{theorem}\label{A-thm:weak}
Let $f_\varepsilon$ be Willmore embeddings satisfying Definition~\ref{def:fourgraphs} and $\int_{M_\varepsilon}H^2\dd A=o(\varepsilon)$. For all sufficiently small $\varepsilon$ there exists $a=a_\varepsilon\in\R^4$ such that
\begin{equation}\label{A-eq:target}
 H=a\cdot(N+Hf),\qquad |a|=o(1),\qquad |a_\perp|\le C\varepsilon .
\end{equation}
The conformal transformation with factor $\sqrt{1-|a|^2}/(1-a\cdot f)$ maps $M_\varepsilon$ to a minimal surface.
\end{theorem}

\begin{definition}
Set $J=\Delta_M+|\mathrm{II}^\circ|^2$ on $C^\infty(M)$ and $Y=N+Hf\colon M\to\R^4$. On vector-valued functions $J$ acts componentwise.
\end{definition}
For a Willmore immersion, $JH=0$ and $JY=0$ by~\eqref{A-eq:willmore}. We show that $H$ lies in the span of the four components of $Y$.

\topic{Pointwise estimates.}
Put $\Lambda=\max(1,\|H\|_{L^\infty(M)})$, $d_\varepsilon=\varepsilon+r$, $R=N\cdot\Gamma$ and $Z=N\cdot T$. In a fixed smaller collar,
\begin{align}
 \varepsilon \Lambda&\to0,\qquad |H|+d_\varepsilon|\nabla H|\le C\Lambda,\label{A-eq:peak}\\
 |\mathrm{II}|+|H|+d_\varepsilon|\nabla H|&\le C\varepsilon/d_\varepsilon^2,\qquad
 |N_\parallel|\le C\varepsilon/d_\varepsilon,\qquad |R|\le C\varepsilon .\label{A-eq:height}
\end{align}
On compact subsets off $K$ the bounds for $\mathrm{II},H,\nabla H,N_\parallel$ are $O(\varepsilon)$.
At a maximum of $|H|$ with $r=O(\varepsilon)$, the rescaled mean curvature tends to zero by smooth convergence to a minimal surface. If $r/\varepsilon\to\infty$, then $\varepsilon|\mathrm{II}|\to0$ by \eqref{A-eq:graph} and smooth convergence off $K$. This proves $\varepsilon\Lambda\to0$. On coordinate disks of radius comparable to $d_\varepsilon$ the rescaled metrics are uniformly elliptic and Lipschitz, with bounded rescaled potential. These bounds follow from the Scherk convergence for bounded $r/\varepsilon$ and from \eqref{A-eq:graph} elsewhere. Interior $W^{2,p}$ estimates for $JH=0$, $p>2$, give \eqref{A-eq:peak}.

For \eqref{A-eq:height}, enlarge $B_0$ by a fixed factor and work on a disk centered at $(\theta_0,y_0)$ of radius $d\asymp|y_0|$. Use $d$ as unit of length and put $w=U/d$, $\widehat H=dH$. Initially $w$ is uniformly bounded in $C^{1,1}$ and $\widehat H$ in $L^\infty$. The scalar equation gives an interior $C^{1,\alpha}$ bound for $\widehat H$ for every $\alpha<1$. The mean curvature equation then bounds $w$ in $C^{2,\alpha}$. Iteration gives all interior estimates.
The zero graph is totally geodesic. Integrating the linearization of the mean curvature operator along $tw$, $0\le t\le1$, therefore gives $\widehat H=Lw$ with uniformly definite principal part and uniformly bounded coefficients in each fixed $C^k$ norm on smaller disks. For the dilated metric $\widehat g=d^{-2}g_M$,
\[
 (\Delta_{\widehat g}+d^2|\mathrm{II}^\circ|^2)Lw=0,\qquad
 \|w\|_{C^3(B_{1/2})}\le C\|w\|_{L^\infty(B_1)}\le C\varepsilon/d
\]
by the interior estimate for fourth order elliptic equations. The same argument applies to the graphs on the fixed caps. It follows that $|DU|+d|D^2U|\le C\varepsilon/d$ and $N=\sigma n_i+O(\varepsilon/d)$ with a constant orientation sign $\sigma=\sigma_{i,\pm}\in\{-1,1\}$ on each graph. Since $qR=-x\cdot N$, we have $R=O(\varepsilon)$. In $r\le L\varepsilon$ the second hypothesis gives the remaining bounds directly. This proves \eqref{A-eq:height}.

For a longitude interval $I$ and fixed $L$,
\[
 \operatorname{Area}\{r\le L\varepsilon,\ \theta\in I\}
 \le C_L\varepsilon(|I|+\varepsilon)
\]
by covering $I$ with intervals of length $\varepsilon$ and applying the second hypothesis. Integrating \eqref{A-eq:height} on the graphs gives $\|N_\parallel\|_{L^1(M)}\le C\varepsilon(1+|\log\varepsilon|)$. We will also use the exact identity
\begin{equation}\label{A-eq:signed}
 qZ\,\dd A=-\sigma U_\theta\,\dd\theta\,\dd y .
\end{equation}
In coordinates \eqref{A-eq:coordinates} the ambient metric $q^2d\theta^2+|dx|^2+(x\cdot dx)^2/q^2$ has volume density one. The norm of the conormal covector $d(x\cdot n_i)-U_\theta d\theta-U_y dy$ is thus the graph area density. Its evaluation on $\partial_\theta=qT$ at fixed $x$ gives \eqref{A-eq:signed}.

\subsubsection{The limiting equations on the spheres and on the circle}\label{A-sec:tests}
We take either $\ell\equiv1$ or $\ell=\ell_\varepsilon\to0$. In both cases assume
\[
 \varepsilon/\ell\to0,\qquad \ell \Lambda\le C,\qquad \ell\to\ell_*\in\{0,1\} .
\]
When $\ell=1$, set $\xi=\theta$ and $D=S^1$. When $\ell\to0$, choose $\theta_0=\theta_{0,\varepsilon}$, lift $\theta$ about $\theta_0$ and set $\xi=(\theta-\theta_0)/\ell$, $D=\R$. In the second case all convergence and estimates are local on bounded sets in $(\xi,x/\ell)$.

\begin{definition}
For a fixed $0<r_*<r_0/2$, let $\mu_\varepsilon$ be the pushforward under $\xi$ of the measure $(\varepsilon\ell)^{-1}Z^2\,dA$ on $M\cap\{r<r_*\}$. On the line we use one interval $|\theta-\theta_0|<\pi$ and extend the measure by zero outside its image.
\end{definition}

After passing to a subsequence, we have $\mu_\varepsilon\rightharpoonup h\,d\xi$ as Radon measures on $D$. Thus for every $w\in C_c(D)$,
\begin{equation}\label{A-eq:measure}
 \frac1{\varepsilon\ell}\int_{r<r_*}w(\xi)Z^2\dd A
 \longrightarrow \int_D wh\dd\xi,\qquad
 0<c\le h\le C\quad\text{a.e. on }D .
\end{equation}
Indeed, for some fixed large $C_1$, every interval $I$ of length $\varepsilon$ satisfies
\[
 \int_{\{\theta\in I,\ r\le C_1\varepsilon\}} Z^2\dd A\ge c\varepsilon^2 .
\]
Otherwise a subsequence rescaled at the midpoints would give a Scherk limit with $Z=0$ on an open set, contrary to~\eqref{eq:scherk}. The uniform bounds on the period, axis displacement and opening allow one choice of $C_1$ for which every limiting region meets the surface in its interior. The area estimate gives the reverse inequality. On the exterior graphs with $|y|\ge L\varepsilon$,~\eqref{A-eq:height} bounds the integral over any $I$ in the collar by $C\varepsilon|I|/L$. Partitioning into intervals of length $\varepsilon$ proves~\eqref{A-eq:measure}.

Let $Jv_\varepsilon=0$ on $M_\varepsilon$, with $v_\varepsilon$ uniformly bounded for $\ell=1$ and locally uniformly bounded in $(\xi,x/\ell)$ for $\ell\to0$. Use the metric $\ell^{-2}g_M$ and, near the common boundary, the coordinates $(\xi,t)=(\xi,y/\ell)$. On compact subsets away from the boundary the scaled potential tends to zero by \eqref{A-eq:height}. The graph estimates and interior regularity give subsequential convergence in $C^\infty_{\rm loc}$ to harmonic functions on the four open hemispheres for $\ell=1$, or the four open half-planes for $\ell\to0$.
\begin{definition}[Signed limits]
After fixing the orientation signs along the subsequence, we call the limits of $\sigma_{i,\pm}v_\varepsilon$ the \emph{signed limits}.
\end{definition}

Fix $\chi=\chi_0(r/\ell)$ with $\chi_0\in C^\infty_c([0,r_*))$ equal to one near zero.

\begin{lemma}\label{A-lem:tests}
Let $0<\beta<1$. For each $i$, suppose the two signed limits have a common $C^\beta_{\rm loc}$ trace and differ from it by $O(|t|^\beta)$ locally uniformly in $\xi$. Then they extend to a single harmonic function on the sphere or plane.

Suppose now that all four limits vanish and $v_\varepsilon=b(\xi)Z+o_L(1)$ for some $b\in C(D)$, uniformly on $r\le L\varepsilon$ for fixed $L$ and $\xi$ in compact sets. Assume that on $B_0\varepsilon\le|y|\le c_0\ell$ each graph admits functions $c_\varepsilon$ of $\xi$ with
\begin{align}
 v_\varepsilon&=c_\varepsilon(\xi)+O\big((|y|/\ell)^\beta+\varepsilon/|y|\big),\label{A-eq:expansion}\\
 |c_\varepsilon(\xi)-c_\varepsilon(\xi')|&\le C(|\xi-\xi'|+\varepsilon/\ell)^\beta,\qquad |c_\varepsilon|\le C .\label{A-eq:modulus}
\end{align}
Here the estimates hold on compact intervals when $D=\R$, and $c_\varepsilon$ may depend on the graph. Then $p=hb\in L^\infty_{\rm loc}(D)$ satisfies
\begin{equation}\label{A-eq:circle}
 \begin{split}
 p''+\ell_*^2p&=\text{constant}\quad\text{in }\mathcal D'(D),\\
 \frac1{\varepsilon\ell}\int_M\chi w_\varepsilon(\xi)v_\varepsilon qZ\dd A
 &\longrightarrow\int_D wp\dd\xi
 \end{split}
\end{equation}
for any uniformly $C^1$ bounded $w_\varepsilon$ with common compact support in $D$ and uniform limit $w$.
\end{lemma}

\begin{proof}
Let $\phi\in C_c^\infty(D)$ and put $\psi(\theta)=\phi(\xi)$. Primes on functions of $\theta$ denote derivatives in $\theta$.

\topic{Extension across the common boundary.}
For a constant $a\in\R^2_\perp$ with $|a|\le1$ put $x_a=f\cdot a$, $V=\psi a-\psi'x_a T$ and $P_a=Y\cdot V$. We claim that
\[
 JP_a=Y\cdot\Delta V+2dY:dV,\qquad |\ell^2J(\chi P_a)|\le C .
\]
The product rule gives the first identity by \eqref{A-eq:willmore}. In $dY:dV$ the two terms containing $\psi'\mathrm{II}^\circ(\nabla x_a,\nabla\theta)$ combine to give
$(q-1)\psi'\mathrm{II}^\circ(\nabla x_a,\nabla\theta)$. The other terms involving $\mathrm{II}^\circ$ are $O(r|\mathrm{II}|/\ell^2)$. The term containing $dH$ is bounded by $C/\ell^2$ since $f\cdot dV=(1+q)\psi'x_a d\theta$, \eqref{A-eq:peak} holds and $\ell \Lambda\le C$. Taking the divergence of $f\cdot dV$ and subtracting $df:dV$ gives $|f\cdot\Delta V|\le C/\ell$ since $|\Delta\theta|\le C(1+\Lambda)$. Also $|\Delta V|\le C/\ell^2$. On the support of $d\chi$ we have $r\asymp\ell$, so \eqref{A-eq:height} yields $|P_a|+\ell|\nabla P_a|\le C$.

By self-adjointness, $\int_M v_\varepsilon J(\chi P_a)\dd A=0$. The part with $r\le\delta\ell$ has area $O(\delta\ell^2+\varepsilon\ell)$ in the support, hence contributes $O(\delta+\varepsilon/\ell)$. On each remaining component, $\ell^2J(\chi P_a)$ converges locally uniformly to the limiting Laplacian of $\sigma(a\cdot n_i^\infty)\chi_0(|t|)\phi(\xi)$, and $\ell^{-2}\dd A$ converges to the limiting area form. Let $\varepsilon\to0$ and then $\delta\to0$. By linearity choose $a$ with $a\cdot n_j^\infty=\delta_{ij}$ for fixed $i$. The integral then pairs the two signed limits indexed by $i$ with the Laplacian of the same extension of $\phi$.
A general test differs from this extension by a smooth function $w$ vanishing on $t=0$. Cut $w$ off on $|t|<\delta$ with an even cutoff equal to one for $|t|\ge2\delta$. In the transition region the Laplacian commutator is $O(1)$ on the even part of $w$, which is $O(t^2)$, and $O(\delta^{-1})$ on the odd part. The latter pairs only with the odd part of the joined limit, which is $O(\delta^\beta)$ by the common trace. The two errors integrate to $O(\delta+\delta^\beta)$. Thus the joined limit is distributionally harmonic.

\topic{Convergence of the signed integral.}
On $d\le|y|\le2d$ between $L\varepsilon$ and $\delta\ell$, both $-\sigma U_\theta$ and $y^2H_\theta$ are derivatives $F_\theta$ at fixed $y$ with $|F|\le C\varepsilon$ and $|F_\theta|\le C\varepsilon/d$. Let $p_d$ be the convolution in $\theta$ of $w_\varepsilon c_\varepsilon$ with a smooth mollifier of radius $d$. Equation~\eqref{A-eq:modulus} implies
\[
 \|p_d-w_\varepsilon c_\varepsilon\|_\infty+
 d\|\partial_\theta p_d\|_\infty\le C(d/\ell)^\beta .
\]
Use \eqref{A-eq:expansion} to replace $w_\varepsilon v_\varepsilon$ by $p_d$ and integrate the resulting derivative by parts in $\theta$. Since the support has length $O(\ell)$, we obtain
\begin{equation}\label{A-eq:strip}
 \frac1{\varepsilon\ell}\left|\int_{d\le|y|\le2d}w_\varepsilon v_\varepsilon F_\theta\dd\theta\,\dd y\right|
 \le C\big((d/\ell)^\beta+\varepsilon/d\big).
\end{equation}
Take $\delta>0$ small enough that $\chi=1$ on these strips. The sum of the bounds in~\eqref{A-eq:strip} over dyadic scales $d$ is at most $C(\delta^\beta+L^{-1})$. For $F=-\sigma U$, this controls the signed integral by \eqref{A-eq:signed}. Beyond $|y|=\delta\ell$ the normalized integral tends to zero by \eqref{A-eq:height} and local convergence to zero. The remaining region lies in $r\le C(L+1)\varepsilon$, where $v_\varepsilon=bZ+o_L(1)$ and $q\to1$ uniformly. Its area on the support is $O_L(\varepsilon\ell)$. After normalization the error in replacing $qZv_\varepsilon$ by $bZ^2$ on this region is $o_L(1)$. The omitted tail of $Z^2$ contributes $O(1/L)$ by the estimate in the proof of~\eqref{A-eq:measure}. Applying \eqref{A-eq:measure} and letting $\delta\downarrow0$, $L\to\infty$ proves the integral limit in \eqref{A-eq:circle}.

\topic{The equation for the axial component.}
Now assume $\int_D\phi\dd\xi=0$ and choose a primitive $\Psi'=\psi$ with $|\Psi|\le C\ell$, periodic on the circle and compactly supported in the line case. Set $u_0=1-q$, $\eta=R+qH$, $\mathcal V=|\nabla\theta|^2$ and
\begin{align*}
 \vartheta&=-(\psi+\psi''),\qquad V=\psi T-\psi'\Gamma,\qquad V'=\vartheta\Gamma,\\
 P&=Y\cdot V+H(\psi'+\Psi)+\vartheta u_0 Z
   =\psi Z-\psi'R+(u_0\psi'+\Psi)H+\vartheta u_0 Z .
\end{align*}
The primitive replaces $\eta$ by $\eta-H$ in the first product rule. The correction $\vartheta u_0 Z$ cancels the leading term containing the second fundamental form. We obtain
\begin{align}
 JP={}&2\vartheta qZ+\vartheta\big[-2q^{-1}r^2H^2Z-2q^{-2}HRZ-2r^2\nabla H\cdot\nabla \theta\big]\notag\\
 &+\vartheta'\big[(\eta-H-2u_0\eta)\mathcal V+u_0 Z\Delta \theta
      -2Z\nabla q\cdot\nabla \theta-2u_0 q \mathrm{II}^\circ(\nabla \theta,\nabla \theta)\big]\notag\\
 &+\vartheta''u_0 Z\mathcal V .\label{A-eq:identity}
\end{align}
To verify this, use $Z=Y\cdot T$ and $f_\parallel=q\Gamma$ to get
\begin{align*}
 \nabla Z&=-q\mathrm{II}^\circ\nabla \theta-\eta\nabla \theta,\\
 JZ&=-\eta\Delta \theta-Z\mathcal V+2\mathrm{II}^\circ(\nabla q,\nabla \theta)-2q\nabla H\cdot\nabla \theta,\\
 \Delta q&=q\mathcal V-2q+2HR,\qquad q\Delta \theta+2\nabla q\cdot\nabla \theta=2HZ .
\end{align*}
In $J(P-\vartheta u_0Z)$ the coefficient of $\vartheta$ is
\[
 (\eta-H)\Delta \theta+Z\mathcal V-2\mathrm{II}^\circ(\nabla q,\nabla \theta)-2u_0\nabla H\cdot\nabla \theta .
\]
Adding $u_0JZ-Z\Delta q-2\nabla q\cdot\nabla Z$ gives
$2q(1+H^2)Z-H\Delta \theta-2r^2\nabla H\cdot\nabla \theta$.
Tangential projection gives $\nabla q\cdot\nabla \theta=-RZ/q$, proving \eqref{A-eq:identity}.

We estimate the separate terms in $(\varepsilon\ell)^{-1}\int_M v_\varepsilon\ell^2J(\chi P)\dd A$. The cutoff terms and those containing $\vartheta',\vartheta''$ are pointwise $O(\varepsilon/\ell)$. Indeed \eqref{A-eq:height} gives
\[
 |\eta-H|+u_0(|\eta|+|\mathrm{II}|)\le C\varepsilon,\qquad
 u_0|Z|\le C\varepsilon r .
\]
Moreover $\nabla R=-\mathrm{II}\nabla q+Z\nabla\theta$ and $|\nabla R|\le C(r|\mathrm{II}|+|Z|)$, so $|P|+\ell|\nabla P|\le C\varepsilon/\ell$ where $r\asymp\ell$. On every fixed bounded set in the scaled coordinates,
$\ell^{-2}\int |v_\varepsilon|\dd A\to0$ by convergence off the axis and the area estimate near it. Hence the terms just estimated vanish after pairing with $v_\varepsilon$ and dividing by $\varepsilon\ell$.
Consider the three terms inside the first bracket multiplying $\vartheta$. In $r\le L\varepsilon$ their sum is $O_L(\varepsilon \Lambda+(\varepsilon \Lambda)^2)$ by \eqref{A-eq:peak}. On the strips of \eqref{A-eq:strip}, the first two are $O((\varepsilon/d)^3)$ and the third is controlled by
\[
 r^2\nabla H\cdot\nabla\theta\,\dd A
 =\big(y^2 H_\theta+O(\varepsilon d+(\varepsilon/d)^3)\big)\dd\theta\,\dd y .
\]
Indeed $r^2-y^2=O(\varepsilon^2)$, $|\partial H|\le C\varepsilon/d^3$ and the graph metric differs from the identity by $O(d^2+(\varepsilon/d)^2)$. After normalization the errors on a single strip are $O(d^2+(\varepsilon/d)^2)$, with sum $O(\delta^2+L^{-2})$. Apply \eqref{A-eq:strip} to $y^2 H_\theta$ with weight $\ell^2 \vartheta$. Beyond $\delta\ell$ the bracket is $O_\delta(\varepsilon/\ell)$, so convergence off the axis suffices. Taking the same limits as above yields
\[
 0=\lim_{\varepsilon\to0}\frac{\ell}{\varepsilon}\int_M v_\varepsilon J(\chi P)\dd A
   =-2\int_D p(\phi''+\ell_*^2\phi)\dd\xi .
\]
Here $\phi''$ denotes differentiation in $\xi$. The distribution $p''+\ell_*^2p$ annihilates all tests of integral zero and is therefore constant.
\end{proof}

\subsubsection{Uniform estimates and the proof of conformal minimality}\label{A-sec:camp}
By Lemma~\ref{A-lem:liouville} every Jacobi field of sublinear growth on a limiting Scherk surface is a linear combination of the normal components of the three translations. We approximate solutions of $Ju=0$ on $M$ by linear combinations of three exact solutions converging to these fields.

\begin{definition}[Local projection]
Let $e_3,e_4$ be the coordinate basis of $\R^2_\perp$. At $\theta_0\in S^1$ set
\[
 \mathcal B_{\theta_0}=(Y\cdot e_3,Y\cdot e_4,Y\cdot T(\theta_0))\colon M\to\R^3 .
\]
Fix a smooth function $0\le\zeta\le1$ of compact support on $\R\times\R^2_\perp$ equal to one on a box large enough to contain an open subset of every possible Scherk limit. Write $\zeta_{\theta_0}$ for its pullback by the rescaled coordinates of the second geometric hypothesis, extended by zero. For $u\in C^\infty(M)$ define
\[
 a_u(\theta_0)=\underset{a\in\R^3}{\operatorname{argmin}}\,
 \int_M\zeta_{\theta_0}|u-a\cdot\mathcal B_{\theta_0}|^2\dd A .
\]
For small $d>0$ put
$Q_d(\theta_0)=\{\dist_{S^1}(\theta,\theta_0)\le C_2d,\ r\le C_2d\}$.
Choose $C_2$ so that for $d\ge\varepsilon$ this box contains the supports of $\zeta_{\theta'}$ whenever $\dist_{S^1}(\theta',\theta_0)\le d$.
\end{definition}

On each fixed rescaled box the scalar products of $f$ with $e_3,e_4,T(\theta_0)$ are $O(\varepsilon)$. Since $\varepsilon\Lambda\to0$, $\mathcal B_{\theta_0}$ converges to the normal components of the three translations on each Scherk limit. These are independent on every open set by the Gauss map. Thus, uniformly in $\theta_0$,
\[
 \int_M\zeta_{\theta_0}\mathcal B_{\theta_0}\otimes\mathcal B_{\theta_0}\dd A
 \ge c\varepsilon^2 I,\qquad
 |a_u(\theta_0)|\le C\sup_{\operatorname{supp}\zeta_{\theta_0}}|u| .
\]
In particular the projection is unique.

\begin{proposition}\label{A-prop:holder}
Let $u\in C^\infty(M)$ with $Ju=0$ and $\|u\|_\infty\le1$. For each $0<\beta<1$ there are $d_0>0$ and $C_\beta$ independent of $\varepsilon$ and $u$ such that
\begin{align}
 \sup_{M\cap Q_d(\theta_0)}|u-a_u(\theta_0)\cdot\mathcal B_{\theta_0}|
 &\le C_\beta(\Lambda d)^\beta\qquad(\varepsilon\le d\le d_0/\Lambda),\label{A-eq:weakcamp}\\
 |a_u(\theta)-a_u(\theta')|&\le C_\beta\big(\Lambda(\dist_{S^1}(\theta,\theta')+\varepsilon)\big)^\beta .\label{A-eq:weakcoeff}
\end{align}
\end{proposition}

\begin{proof}
Fix $d_0$ so that the boxes lie in the collar. Let $L=L_\varepsilon$ be the supremum of the quotient in \eqref{A-eq:weakcamp}, with denominator $(\Lambda d)^\beta$, over all admissible $u,\theta_0,d$. It is finite since $|\mathcal B_{\theta_0}|\le C(1+\Lambda d)$ on $Q_d(\theta_0)$. If $L\to\infty$ along a subsequence, choose $u$ and $Q_\ell(\theta_0)$ attaining at least half the supremum. Then
\[
 \mathcal R=L(\Lambda\ell)^\beta\le C,\qquad \Lambda\ell\to0,\qquad \Lambda\ell/\mathcal R\to0 .
\]
For every fixed $R_0\ge1$ and sufficiently small $\varepsilon$,
\[
 v=\frac{u-a_u(\theta_0)\cdot\mathcal B_{\theta_0}}{\mathcal R},\quad Jv=0,\quad
 \sup_{M\cap Q_\ell}|v|\ge\tfrac12,\qquad
 \sup_{M\cap Q_{R_0\ell}}|v|\le R_0^\beta .
\]

\topic{The case of bounded $\ell/\varepsilon$.}
Rescale by $\varepsilon^{-1}$ about $\theta_0$. After extraction, the operators $\varepsilon^2J$ in the rescaled graph coordinates converge in $C^\infty_{\rm loc}$ to the Jacobi operator of the Scherk limit. By interior estimates $v$ converges in $C^\infty_{\rm loc}$ to a Jacobi field of growth $O((1+|p|)^\beta)$ at $p$ on the limiting surface. Lemma~\ref{A-lem:liouville} identifies it as a translation field. The equations
$\int_M\zeta_{\theta_0}v\mathcal B_{\theta_0}\dd A=0$, divided by $\varepsilon^2$, make the limiting field orthogonal to all three translations for the limiting weight. Thus it vanishes, contradicting the lower bound on $Q_\ell$.

\topic{The case $\varepsilon/\ell\to0$.}
Let $d=\dist_{S^1}(\theta,\theta')+\varepsilon\le d_0/\Lambda$. On $\operatorname{supp}\zeta_{\theta'}\subset Q_d(\theta)$ the error at $\theta$ is bounded by $L(\Lambda d)^\beta$. Replacing $T(\theta)$ by $T(\theta')$ increases the bound by at most $C\Lambda\dist_{S^1}(\theta,\theta')$. Project the resulting error at $\theta'$ and use the Gram estimate to obtain
\[
 |a_u(\theta)-a_u(\theta')|\le CL(\Lambda d)^\beta+C\Lambda\dist_{S^1}(\theta,\theta') .
\]
Set $\xi=(\theta-\theta_0)/\ell$ and
\[
 A_\varepsilon(\xi)=\frac{a_u(\theta)-a_u(\theta_0)}{\mathcal R} .
\]
On compact intervals this gives $|A_\varepsilon(\xi)-A_\varepsilon(\xi')|\le C_{R_0}(|\xi-\xi'|+\varepsilon/\ell)^\beta$. Choose a subsequence converging on a countable dense set. The estimate then implies locally uniform convergence to $(A_\perp,b)\colon\R\to\R^2_\perp\times\R$. Comparing with the projection at $\theta_0$ and using $\Lambda\ell/\mathcal R\to0$ gives $|(A_\perp,b)(\xi)|\le C|\xi|^\beta$ on $\R$.

At a point of longitude $\theta$ use $Q_{\varepsilon+r}(\theta)$ in the definition of $L$. Separating the change of $T$ in the third component gives on every fixed scaled box
\begin{equation}\label{A-eq:rotate}
 \begin{split}
 v={}&A_\varepsilon(\xi)\cdot\mathcal B_\theta+g_\varepsilon(\xi)q\,H/\Lambda\\
 &+O_{R_0}\left(((\varepsilon+r)/\ell)^\beta+
 \frac{\ell}{\mathcal R}\frac{\varepsilon}{\varepsilon+r}\right),\\
 g_\varepsilon(\xi)={}&-a_u^3(\theta_0)\Lambda\sin(\ell\xi)/\mathcal R .
 \end{split}
\end{equation}
Indeed, $\Gamma(\theta)\cdot T(\theta_0)=\sin(\theta-\theta_0)$ and the change in $N\cdot T$ is bounded by $C_{R_0}\ell\varepsilon/(\varepsilon+r)$ by \eqref{A-eq:height}. In particular $g_\varepsilon\to0$ in $C^1_{\rm loc}(\R)$. At the point itself the third entry of $\mathcal B_\theta$ is $Z$. On each graph,
$\mathcal B_\theta=(\sigma n_i,0)+O(\varepsilon/|y|)$ since $|Hx|\le C\varepsilon/|y|$. Thus on each pair of half-planes, writing $t=y/\ell$, the signed limits have common trace $n_i^\infty\cdot A_\perp$ with error $O_{R_0}(|t|^\beta)$. By Lemma~\ref{A-lem:tests} the limits extend to entire harmonic functions of sublinear growth. They vanish at the origin and hence everywhere. Since the normals are independent, $A_\perp=0$.

\topic{Control of the axial component.}
Estimates~\eqref{A-eq:expansion} and~\eqref{A-eq:modulus} allow us to sum~\eqref{A-eq:strip} over the intermediate scales. The function $H/\Lambda$ is among the solutions in the definition of $L$. Its coefficients $\widetilde a=a_{H/\Lambda}$ therefore satisfy
\[
 H/\Lambda=\sigma n_i\cdot\widetilde a_\perp(\theta)
       +O\big(\mathcal R(|y|/\ell)^\beta+\varepsilon/|y|\big)
\]
on the graphs with $B_0\varepsilon\le|y|\le c_0\ell$. Inserting this in \eqref{A-eq:rotate} and using $q-1=O(y^2)$ gives \eqref{A-eq:expansion} with
\[
 c_\varepsilon=\sigma n_i\cdot
 (A_{\varepsilon,\perp}+g_\varepsilon\widetilde a_\perp(\theta)).
\]
For $s=|\xi-\xi'|+\varepsilon/\ell$ the projection estimate on a compact interval gives
\begin{align*}
 |A_\varepsilon(\xi)-A_\varepsilon(\xi')|&\le C(s^\beta+\Lambda\ell s/\mathcal R),\\
 |\widetilde a(\theta)-\widetilde a(\theta')|&\le C(\mathcal R s^\beta+\Lambda\ell s).
\end{align*}
Since $\|g_\varepsilon\|_{C^1}\le C \Lambda\ell/\mathcal R$ and both $\mathcal R$ and $\widetilde a$ are bounded, this proves \eqref{A-eq:modulus}. On $r\le L_0\varepsilon$ for fixed $L_0$, \eqref{A-eq:rotate} gives $v=bZ+o_{L_0}(1)$ locally uniformly in $\xi$.
By \eqref{A-eq:circle} with $\ell_*=0$, $hb$ agrees almost everywhere with a polynomial $P$ of degree at most two. The polynomial thus satisfies $|P(\xi)|\le C|\xi|^\beta$ almost everywhere and hence everywhere by continuity. Since $0<\beta<1$, the growth bound forces $P$ to be constant and $P(0)=0$. The positivity of $h$ and continuity of $b$ imply $b=0$. Choose points in $Q_\ell$ with $|v|\ge1/2$. For $r/\ell$ bounded away from zero this contradicts convergence on compact subsets of the open half-planes. For $r/\ell\to0$ it contradicts \eqref{A-eq:rotate}. This proves \eqref{A-eq:weakcamp}. The projection comparison gives \eqref{A-eq:weakcoeff} for nearby pairs, and the bound on $a_u$ gives it for all others.
\end{proof}

\begin{proof}[Proof of Theorem~\ref{A-thm:weak}]
Put $u=H/\Lambda$. Integrating the local Gram estimate in $\theta$ and using orthogonal projection gives
\[
 c\varepsilon^2\int_{S^1}|a_u|^2\dd\theta
 \le \int_M u^2\left(\int_{S^1}\zeta_\theta\dd\theta\right)\dd A
 \le C\varepsilon\|u\|_2^2=o(\varepsilon^2/\Lambda^2).
\]
Indeed each point belongs to the supports of $\zeta_\theta$ for a set of longitudes of length $O(\varepsilon)$. If $\|H\|_\infty\ge\delta_0>0$ along a subsequence, a maximum of $|H|$ approaches $K$. There~\eqref{A-eq:height} gives $d_\varepsilon\le C_{\delta_0}\sqrt{\varepsilon/\Lambda}$, so $\Lambda d_\varepsilon\to0$. At its longitude $\theta$, $|\mathcal B_\theta|\le C(1+\Lambda d_\varepsilon)$ and $|u|\ge\min(1,\delta_0)$. Hence~\eqref{A-eq:weakcamp} gives $|a_u(\theta)|\ge c_{\delta_0}$. By~\eqref{A-eq:weakcoeff} this lower bound, halved, persists on an interval of length $c'_{\delta_0}/\Lambda$, contradicting $\int|a_u|^2=o(\Lambda^{-2})$. Thus $\|H\|_\infty\to0$ and we may take $\ell=1$.

\topic{Four moment conditions.}
For all $z\in\R^4$ we claim
\begin{equation}\label{A-eq:gram}
 \|z\cdot N\|_{L^2(M)}^2\ge c(|z_\perp|^2+\varepsilon|z_\parallel|^2).
\end{equation}
The transverse quadratic form has a positive definite limit by the independence of the two limiting normals. For the parallel part use $N_\parallel=ZT+R\Gamma$ in the collar, with $R=O(\varepsilon)$. By \eqref{A-eq:measure}, after passing to a subsequence the parallel quadratic form divided by $\varepsilon$ converges to $\int_{S^1} h(z_\parallel\cdot T)^2\dd\theta$. The lower bound on $h$ is independent of the subsequence. The mixed term is bounded by $C\varepsilon(1+|\log\varepsilon|)|z_\parallel||z_\perp|$ by the $L^1$ estimate on $N_\parallel$, and can be absorbed in the two diagonal terms. This proves \eqref{A-eq:gram}.

Choose $a\in\R^4$ by
\[
 \int_M (H-a\cdot Y)N\dd A=0 .
\]
The coefficient matrix is invertible. Indeed, by \eqref{A-eq:gram} and $\|H\|_2=o(\sqrt\varepsilon)$,
\[
 \int_M(z\cdot Y)(z\cdot N)\dd A
 \ge\|z\cdot N\|_2^2-|z|\|H\|_2\|z\cdot N\|_2
 \ge(1-o(1))\|z\cdot N\|_2^2 .
\]
Testing the defining equation with $a$ gives $\|a\cdot N\|_2=o(\sqrt\varepsilon)$ and therefore $|a|=o(1)$.

\topic{The remaining moment.}
Let $B$ be the skew endomorphism of $\R^4$ with $B\Gamma=T$ and $B|_{\R^2_\perp}=0$. Put $\kappa_a=1-a\cdot f$ and $V=B(f-a)$. For the tangential projection $V^\top$ onto $TM$,
\begin{equation}\label{A-eq:div}
 \Div_M(\kappa_a^{-2}V^\top)=2\kappa_a^{-3}(H-a\cdot Y)V\cdot N .
\end{equation}
Indeed, skew symmetry gives $\Div_M V^\top=-2V\cdot f+2HV\cdot N$, and $V\cdot(f-a)=0$ yields
$\nabla\kappa_a\cdot V^\top=-\kappa_a V\cdot f+(a\cdot N)V\cdot N$.

Suppose $H-a\cdot Y$ is nonzero along a subsequence and set $u=(H-a\cdot Y)/\|H-a\cdot Y\|_\infty$. Then $Ju=0$ and
\[
 \int_M uN\dd A=0,\qquad
 \int_M u\kappa_a^{-3}(qZ-N\cdot Ba)\dd A=0
\]
by integration of \eqref{A-eq:div}. Here $qZ=N\cdot Bf$ extends smoothly over the poles.
By \eqref{A-eq:weakcoeff}, after extraction $a_u\to(A_\perp,b)$ uniformly with $(A_\perp,b)\in C^\beta(S^1,\R^2_\perp\times\R)$. At each longitude \eqref{A-eq:weakcamp} gives signed traces $n_i^\infty\cdot A_\perp$ with error $O(r^\beta)$. Lemma~\ref{A-lem:tests} extends the limits harmonically to the two spheres. Write $k_i$ for their constant values. Taking transverse components in $\int_M uN\dd A=0$ gives $4\pi\sum_i k_i n_i^\infty=0$ by smooth convergence off $K$ and the area bound in shrinking collars. Thus $k_1=k_2=0$, $A_\perp=0$ and $\|u\|_{L^1(M)}\to0$.

The same local projections give \eqref{A-eq:expansion}--\eqref{A-eq:modulus} with $c_\varepsilon=\sigma n_i\cdot a_{u,\perp}(\theta)$, and $u=bZ+o_L(1)$ uniformly for $r\le L\varepsilon$. Therefore \eqref{A-eq:circle} with $\ell_*=1$ gives $p=hb\in\operatorname{span}\{1,\cos\theta,\sin\theta\}$ almost everywhere. In the collar,
\[
 N_\parallel=qZT+O(\varepsilon),\qquad
 \kappa_a^{-3}(qZ-N\cdot Ba)=w_\varepsilon(\theta)qZ+O(\varepsilon),\qquad
 w_\varepsilon=(1-a\cdot\Gamma)^{-2}.
\]
Indeed $T\cdot Ba=\Gamma\cdot a$, $r|Z|\le C\varepsilon$ and $w_\varepsilon\to1$ in $C^1(S^1)$. Outside the collar the coefficients in both remaining moment conditions are $O(\varepsilon)$ by \eqref{A-eq:height} on compact sets off $K$. Thus replacing the two coefficients by $\chi qZT$ and $\chi w_\varepsilon qZ$ contributes $O(\varepsilon\|u\|_1)=o(\varepsilon)$ after integration. Dividing by $\varepsilon$ and applying \eqref{A-eq:circle} gives
\[
 \int_{S^1}pT\dd\theta=0,\qquad \int_{S^1}p\dd\theta=0 .
\]
These three scalar conditions give $p=0$ almost everywhere. Since $h\ge c>0$ and $b$ is continuous, $b=0$ everywhere. At a point of longitude $\theta$ with $d=\varepsilon+r\le d_0$, \eqref{A-eq:weakcamp} with $\Lambda=1$ gives
\[
 |u|\le C\sup_{\theta'}|a_u(\theta')|+C(\varepsilon+r)^\beta .
\]
The first term tends to zero by uniform convergence of the coefficients. Since $\|u\|_\infty=1$, choose $p_\varepsilon$ with $|u(p_\varepsilon)|=1$. The preceding estimate rules out $\dist(p_\varepsilon,K)\to0$. Local uniform convergence off $K$ excludes any subsequence staying a positive distance from $K$.
Hence $H=a\cdot Y$. On a fixed compact subset of each open hemisphere, $H=O(\varepsilon)$ and $N=\sigma n_i+O(\varepsilon)$. Independence of the two limiting normals gives $|a_\perp|=O(\varepsilon)$. By~\eqref{eq:Fa} and~\eqref{D-eq:lorentz} the mean curvature of $F_a\circ f$ is $(H-a\cdot Y)/\rho_a=0$.
\end{proof}

\begin{lemma}\label{lem:cap-projection}
Suppose $M_\varepsilon$ satisfies Definition~\ref{def:fourgraphs}. Let $G=G_\varepsilon\colon S^3\to S^3$ be conformal diffeomorphisms with $\|G-F_{a_\parallel}\|_{C^k}=O_k(\varepsilon)$ for every $k$, where $a_\parallel\in\R^2_\parallel$ tends to zero.
If $n_i'\in\R^2_\perp$ are unit vectors with $|n_i'-n_i|=O(\varepsilon)$, then $G(M_\varepsilon)$ satisfies Definition~\ref{def:fourgraphs} for $S_i'=S^3\cap(n_i')^\perp$, with the same limiting angles and periods.
\end{lemma}
\begin{proof}
Write primes for the new coordinates. For $f=q\Gamma+x$ as in \eqref{A-eq:coordinates},
\[
 x'=(G(f))_\perp=\omega(f)x+O(\varepsilon),\qquad
 \omega(f)=\frac{\sqrt{1-|a_\parallel|^2}}{1-a_\parallel\cdot f},
 \qquad 0<c\le\omega\le C .
\]
Join the identity to $F_{a_\parallel}$ by $F_{\lambda a_\parallel}$ for $0\le\lambda\le1$, then join $F_{a_\parallel}$ to $G$ pointwise by short geodesics. On the first part replace $a_\parallel$ by $\lambda a_\parallel$ in $\omega$. The bounds hold uniformly throughout this homotopy as the normals move along short arcs. In particular on each graph of sign $\pm$ we have
\begin{equation}\label{eq:cap-sign}
 |x'\cdot n_i'|\le C\varepsilon,\qquad
 \pm y'=\pm x'\cdot m_i'\ge -C\varepsilon .
\end{equation}
The region $r\le C_0\varepsilon$ stays within $O(\varepsilon)$ of $K$.
Use nearest point projection to $S_i$ to parametrize the original graph by $p\in S_i$. In the collar its latitude coordinate is $t=p\cdot m_i=y/\sqrt{1-U^2}$ with $\partial_y t=1+O(\varepsilon)$ by \eqref{A-eq:graph}. On the fixed caps this is the normal graph parametrization. We may thus restrict to the convex caps $\pm t\ge B\varepsilon$ for fixed large $B$, leaving only points with $r=O(\varepsilon)$. On each cap the immersion has bounded first derivative. Project its transform to $S_i'$ and identify $S_i'$ with $S_i$ by the small rotation fixing $K$. The resulting map differs from the identity in $C^1$ by $O(|a_\parallel|+\varepsilon)$. Integrating the derivative of the difference along a shortest arc, of length at most $\pi/2$ times the chord, proves injectivity and gives a uniform bound on the inverse differential.
The projected boundary stays in $|t'|\le C_B\varepsilon$ throughout the homotopy. The projection therefore has degree one at each point with $\pm t'\ge B'\varepsilon$ for $B'>\max\{B,C_B\}$. Its inverse gives a normal graph of height $u'=O(\varepsilon)$ with bounded slope. In the collar,
\[
 y'=t'\cos u',\qquad
 \partial_{t'}y'=\cos u'-t'\sin u'\,\partial_{t'}u'=1+O(\varepsilon).
\]
Increasing the collar cutoff gives the four graphs in $y'$. By \eqref{eq:cap-sign} points of a signed cap outside its smaller projected cap have $|y'|\le C\varepsilon$ and hence $r'\le C'\varepsilon$. There are no additional sheets outside this region. Uniform bounds for $G$ in $C^2$ and for $G^{-1}$ in $C^1$ give
\[
 |y'|\,|\mathrm{II}'|\le C(|y|+\varepsilon)(1+|\mathrm{II}|)\le C
\]
since $|y|\ge c\varepsilon$ on the original caps. Smooth convergence off $K$ follows from $G\to\mathrm{id}$ in $C^\infty$.

For each new center $p'\in K$ use $p=F_{a_\parallel}^{-1}(p')$ as the old center. Then $|G(p)-p'|\le C\varepsilon$ and the differentials tend uniformly to the identity. In the rescaled coordinates the maps thus converge smoothly on compact sets to a translation after passage to a subsequence. The inverse Lipschitz bound places the preimage of each fixed rescaled compact set in a fixed larger window. This preserves multiplicity one and the limiting periods.
\end{proof}

\subsection{The area inequality and its equality case}\label{B-sec:statement}
We compare a minimal surface satisfying Definition~\ref{def:fourgraphs} with $\xi_{1,g}$. The flux estimates must remain uniform as the differences in angle, saddle spacing and graph height tend to zero.

\begin{proposition}\label{B-prop:area}
Let $f_g\colon\Sigma_g\to S^3$ be smooth conformal minimal embeddings, $g\to\infty$. Suppose $M_g=f_g(\Sigma_g)$ satisfies Definition~\ref{def:fourgraphs} with $\varepsilon=(g+1)^{-1}$, orthogonal limiting spheres and primitive period $2\pi$ in every rescaled limit. If
\[
 \operatorname{Area}(M_g)=8\pi-4\pi(\log 2)\varepsilon+o(\varepsilon),
\]
then, for all sufficiently large indices,
\[
 \operatorname{Area}(M_g)\ge\operatorname{Area}(\xi_{1,g}),
\]
with equality if and only if $M_g$ is congruent to $\xi_{1,g}$ by an isometry of $S^3$.
\end{proposition}

Argue by contradiction. Along a subsequence, $\operatorname{Area}(M_g)\le\operatorname{Area}(\xi_{1,g})$ and $M=M_g$ is not congruent to $\xi_{1,g}$. We keep this sequence fixed.

\subsection{The fitted spheres and the two flux identities}\label{B-sec:flux}
We remove the first spherical harmonics of the graph heights by varying both reference spheres. Let $t_i\in\R^3$ be local coordinates for the unit normals $n_i(t_i)$ near $n_i(0)=n_i$. For $t=(t_1,t_2)$ put
\[
 S_i(t)=S^3\cap n_i(t_i)^\perp,\qquad K(t)=S_1(t)\cap S_2(t).
\]
Write $m_i(t)$ for the unit vector obtained by projecting $n_{3-i}(t_{3-i})$ onto $n_i(t_i)^\perp$ and normalizing, with the sign chosen so that $m_i(0)=m_i$. The spheres are uniformly transverse, so $m_i(t)$ depends smoothly on both normals. On $S_i(t)$ the function $p\mapsto p\cdot m_i(t)$ is the sine of the signed latitude from $K(t)$.

Choose an even, nonnegative $\omega_0\in C_c^\infty((-1,1)\setminus\{0\})$ with support in the latitude range of the fixed caps and positive on a band in each hemisphere. On a neighborhood of the support of this weight let $u_i(t,p)$ denote the signed geodesic height of $M$ over $S_i(t)$. We require
\begin{equation}\label{B-eq:gauge}
 \int_{S_i(t)}\omega_0(p\cdot m_i(t))\,u_i(t,p)Y(p)\dd A_0(p)=0
 \qquad (i=1,2)
\end{equation}
for every first spherical harmonic $Y$ on $S_i(t)$. The integrands are extended by zero off the caps.

Choose the coordinates so that the three normal velocities of $S_i(t)$ at zero form an $L^2$-orthonormal basis $Y_{i1},Y_{i2},Y_{i3}$ of the first harmonics. Transport each basis by a smooth family of rotations taking $S_i$ to $S_i(t)$. Denote the six integrals in \eqref{B-eq:gauge} by $\mathcal M(t)$. Pulling back to the initial spheres gives
\[
 \begin{aligned}
 |\mathcal M(0)|&\le C\varepsilon,\qquad
 D\mathcal M(0)=-\diag(G_1,G_2)+o(1),\\
 (G_i)_{ab}&=\int_{S_i}\omega_0(p\cdot m_i)Y_{ia}(p)Y_{ib}(p)\dd A_0(p).
 \end{aligned}
\]
Indeed, the pulled-back height has derivative $-Y_{ia}+o(1)$ in $t_{ia}$ by smooth convergence on the caps, and is independent of $t_{3-i}$. Derivatives of the weights multiply heights of size $O(\varepsilon)$. The matrices $G_i$ are uniformly positive definite since a first harmonic vanishing on a band vanishes identically. Smooth convergence on larger caps bounds $D^2\mathcal M$ uniformly. The implicit function theorem gives a simultaneous solution with $|t|\le C\varepsilon$.
Return $K(t)$ to $K$ by a rotation of size $O(\varepsilon)$ and choose the bisectors continuously from the initial frame. This preserves \eqref{B-eq:gauge}. The rotated normals differ from the initial ones by $O(\varepsilon)$, so Lemma~\ref{lem:cap-projection} applies with $a_\parallel=0$. We retain the notation $S_i,m_i,n_i$ for the resulting data.

In terms of the latitude $\rho=y_i$ and signed distance $u_i$ of Section~\ref{C-sec:scope}, the projected coordinates in \eqref{A-eq:graph} are
\[
 y=f\cdot m_i=\cos u_i\sin\rho,\qquad U_i=f\cdot n_i=\sin u_i .
\]
Set $Y_0=|y|$. The minimal equation and \eqref{A-eq:graph} give, on a slightly smaller collar and after increasing $B_0$,
\begin{equation}\label{B-eq:est}
 Y_0^k |D^kU_i|\le C_k \varepsilon .
\end{equation}
Indeed, in units of $Y_0$ the difference from the zero graph satisfies a uniformly elliptic linear equation with bounded coefficients in each interior $C^k$ norm, as in the proof of \eqref{A-eq:height}. Rescaling gives \eqref{B-eq:est} for every fixed $k$. On fixed caps the corresponding $C^k$ bound is $O_k(\varepsilon)$.

\subsubsection{Longitude flux on the exterior graphs}\label{B-sub:long}
As $H=0$, the angular flux $\Flux_M$ in \eqref{C-eq:flux} is constant. By coarea its value on any regular meridian is
\begin{equation}\label{B-eq:flux}
 \Flux_M=\int_{M\cap\{\theta=\mathrm{const}\}}q\sqrt{1-Z^2}\dd l .
\end{equation}
Each great sphere contributes $2$ to the flux of the limiting pair.
Beyond $|y|=L\varepsilon$ the error relative to the reference spheres is $O(\varepsilon/L+\varepsilon^2)$ uniformly in the meridian. Indeed in the collar the density $q\sqrt{1-Z^2}\sqrt{g_{yy}}$ equals one at the zero graph. Its linear term vanishes by reflection in the reference sphere, so \eqref{B-eq:est} bounds the error by $C\varepsilon^2/y^2$.
At a pole write the graph as $\cos u(\cos\rho\,\Gamma+\sin\rho\,m_i)+\sin u\,n_i$. The density in $|\dd\rho|$ is
\[
 \frac{\cos\rho\,(\cos^2u+u_\rho^2)}
 {\sqrt{1+\sec^2u\,(u_\rho^2+\sec^2\rho\,u_\theta^2)}} .
\]
Its difference from $\cos\rho$ is $O(\cos\rho\,\varepsilon^2)$ by the smooth cap estimates. The transition at fixed $y$ changes the cutting latitude by $O(\varepsilon^2)$ as well.

Choose the signs of the rays and the order of the spheres so that in the oriented bisector coordinates
\[
 m_1=(\cos\varphi,\sin\varphi),\qquad m_2=(\cos\varphi,-\sin\varphi),\qquad
 n_i=(-m_{i,2},m_{i,1}).
\]
Here $0<\varphi<\pi/2$ and the fitted half-angle $\varphi_g$ tends to $\pi/4$. Interchanging the bisectors in \eqref{eq:scherk} amounts to relabelling and shifting the phase. With $m=\cos^2\varphi$, $k=\sin^2\varphi$, \eqref{C-eq:entropy} gives
\[
 W_1'(\varphi)=\sin(2\varphi)\log(m/k),\qquad
 W_1(\pi/4)=\log 2,\qquad W_1'(\pi/4)=0 .
\]

\subsubsection{End heights and the number of saddles}\label{B-sub:saddles}
On an exterior graph $U=f\cdot n_i$ and $y=f\cdot m_i$ solve $(\Delta_M+2)v=0$. Green's formula on the cap bounded by $y=\pm L\varepsilon$ gives
\begin{equation}\label{B-eq:wr}
 \int_{y=\pm L\varepsilon}(U\partial_\eta y-y\partial_\eta U)\dd l=0 .
\end{equation}
Choose the conormal in the increasing $y$ direction on \emph{both} cuts. In graph variables the integrand per $\dd \theta$ is exactly
\begin{equation}\label{B-eq:wrgraph}
 \sqrt{\det g}\left\{g^{yy}(U-yU_y)-y g^{y\theta}U_\theta\right\}.
\end{equation}
Consider a Scherk surface of primitive period $2\pi a$ in rescaled coordinates, translated by $b\in\R^2_\perp$. Its signed heights on the two ends parallel to the $i$th reference sphere are
\begin{equation}\label{B-eq:offset}
 b\cdot n_i\ \pm a\mu_i(\varphi)+O(e^{-cL}),\qquad
 \mu_1=-\sqrt{mk}\log(k/m)=\tfrac12 W_1^\prime(\varphi),\quad\mu_2=-\mu_1 .
\end{equation}
In the units of \eqref{eq:scherk}, $u-v=\log(k/m)+O(e^{-cL})$ on the first-quadrant end and $x\cdot n_1=-\sqrt{mk}(u-v)$. Reflection gives the remaining signs. The bounds hold with derivatives in the rotating frame, including differentiation in $\varphi$ near $\pi/4$, by implicit differentiation of \eqref{eq:scherk} after division by the growing exponential. Polynomial factors in $L$ are absorbed by decreasing $c$. Since $(\log(k/m))'=2/\sqrt{mk}$, we have $\mu_1'(\pi/4)=-2$ and $\mu_2'(\pi/4)=2$.

The field $q^2\nabla_M\theta=(qT)^\top$ extends across $q=0$. Each cap meets $q=0$ transversely at one point. If $P$ denotes projection of the tangent plane there onto $\R^2_\parallel$ and $J_0$ is rotation by $\pi/2$ in that plane, the linearization is $P^*J_0P$. Its determinant is $(\det P)^2>0$, so each pole has index $+1$. Elsewhere on the exterior graphs $\theta$ is a coordinate. On \eqref{eq:scherk} the critical points of $z$ satisfy $x_1=x_2=0$, $\cos z=m-k$. These are nondegenerate saddles, two per primitive period with alternating signs of $Z$.
All remaining zeros lie in $r=O(\varepsilon)$. On any convergent rescaled window, $C^2$ convergence preserves the nondegenerate saddles one for one, and $C^1$ convergence excludes other zeros on compact subsets. Since we can center a rescaled interval of more than two periods at any longitude, no saddle can be missing and the signs of $Z$ alternate. Poincar\'e--Hopf gives $4-(2-2g)=2g+2$ saddles. Orient $M$ by one exterior graph. We mark the $g+1$ saddles with $Z>0$ and list their longitudes $\sigma_j$ in cyclic order. Then
\begin{equation}\label{B-eq:count}
 p_j=\frac{\sigma_{j+1}-\sigma_j}{2\pi \varepsilon}=1+o(1),\qquad
 \sigma_{g+2}=\sigma_1+2\pi,\qquad \sum_{j=1}^{g+1}(p_j-1)=0.
\end{equation}
Uniformity in $j$ follows by centering at any sequence of marked saddles and using the separation $2\pi$ of consecutive like-signed saddles in the limit.

\subsection{Transverse height estimates}\label{B-sec:trans}
The same first variation compares the graph heights with zero and with the heights of a rotated Lawson surface.

\begin{definition}[Normalized heights]
For the comparison with Lawson take $0<\delta=\delta_g\to0$. Identify corresponding reference spheres by rotations fixing $K$ pointwise and suppose the two half-angles differ by $O(\delta)$. Let $U_i^{\mathrm L}$ be the Lawson heights in their own frames. For an increasing degree-one circle diffeomorphism $\psi$ put
\begin{equation}\label{B-eq:w}
 w_i(\theta,y)=\frac{U_i(\theta,y)-U_i^{\mathrm L}(\psi(\theta),y)}{\varepsilon\delta}.
\end{equation}
For comparison with the spheres take $\delta=1$, $\psi(\theta)=\theta$ and $U_i^{\mathrm L}=0$. In both cases extend $w_i$ by zero to $|y|<B\varepsilon$ for fixed large $B$. On the caps use signed geodesic heights at the same base point, with one rigid alignment in the Lawson comparison.
\end{definition}

We use the following comparison bounds.
\begin{enumerate}
\item On $B\varepsilon\le Y_0\le r_0$ we have $|w_i|+Y_0|Dw_i|+Y_0^2|D^2w_i|\le C$. On the fixed caps the $w_i$ are uniformly bounded. Every sequence admits a subsequence converging locally uniformly on the open hemispheres, including the poles, to solutions of $(\Delta_{S_i^\infty}+2)w_i^\infty=0$ satisfying \eqref{B-eq:gauge} on the limiting spheres.
\item In the relative case $|\psi'-1|\le C\delta$, and
\begin{equation}\label{B-eq:rapid}
 Y_0^k|D^k U_i^{\mathrm L}|\le C_{k,m}\varepsilon(\varepsilon/Y_0)^m
\end{equation}
for each fixed $k,m$, with $D$ denoting coordinate differentiation. Align the ordered transverse bisectors once and set $h(\theta)=\psi(\theta)-\theta$ using a lift of $\psi$. At $\theta_*$ rotate the Lawson surface through $-h(\theta_*)$ in $\R^2_\parallel$, fixing $\R^2_\perp$ pointwise. The angle is taken modulo the Lawson period $2\pi\varepsilon$. The rotated height at longitude $\theta$ is $U_i^{\mathrm L}(\theta+h(\theta_*),y)$. Thus replacing $\psi$ by $\psi-h(\theta_*)$ for this copy preserves \eqref{B-eq:w} and gives $|\psi(\theta)-h(\theta_*)-\theta|\le C\delta|\theta-\theta_*|$.
\item Cut the inner strip at $y=\pm B\varepsilon$ on its four ends. Its area over an interval of length $O(\varepsilon)$ is $O_B(\varepsilon^2)$. In the relative comparison subdivide it by regular meridians into cells of longitude width comparable to $\varepsilon$. The corresponding reference cuts have longitudes given by $\psi$. For each cell choose a longitude $\eta$ within $O(\varepsilon)$ of the cell. After the axial rotation through $-h(\eta)$ the corresponding cells, including their boundaries, admit identifications differing from the identity by $O_B(\delta)$ in $C^1$ in rescaled coordinates.
\end{enumerate}

\begin{lemma}[Transverse first variation]\label{B-lem:trans}
Assume the three comparison bounds above. Let $\Phi\in C_c^\infty(B_1(0))$ be even in its second variable and set $\phi(\theta,y)=\Phi((\theta-\theta_0)/d,y/d)$. For $2B\varepsilon\le d\le d_0$, with $d_0$ fixed sufficiently small, one has on each reference sphere
\begin{equation}\label{B-eq:test}
 \left|\int w_i(\Delta_{S_i}+2)\phi\dd \theta\dd y\right|
 \le C_B\frac{\varepsilon}{d}\left(1+\log\frac{d}{\varepsilon}\right).
\end{equation}
The constant depends on finitely many derivatives of $\Phi$. The area element of the reference sphere in these coordinates is $\dd \theta\dd y$.
\end{lemma}
\begin{proof}
By evenness $\phi(\theta,r)$ is smooth in $\theta$ and $\zeta=r^2/2$. For $a\in\R^2_\perp$ of norm at most one set $x_a=a\cdot x$. Test stationarity with the projection onto $TS^3$ of
\begin{equation}\label{B-eq:V}
 V=\phi a-\frac{\phi_\theta}{q}x_a T .
\end{equation}
In the following formula all gradients on the right are intrinsic to the surface. Direct differentiation, using $T'=-\Gamma$, $q^2=1-2\zeta$, gives the stationarity integrand
\begin{align}
 F&=\operatorname{tr}_{TM}DV-2f\cdot V \notag\\
 &=\phi_\zeta\nabla\zeta\cdot\nabla x_a
   -x_a\phi_{\theta \theta}|\nabla \theta|^2
   -x_a(\phi_{\theta\zeta}+2\phi_\theta/q^2)\nabla\zeta\cdot\nabla \theta-2\phi x_a .
 \label{B-eq:F}
\end{align}
The terms with $\phi_\theta\nabla \theta\cdot\nabla x_a$ cancel identically. Thus $|F|\le Cr/d^2$ on every tangent plane in the support. The same estimate holds for differentiation with respect to the tangent plane, and a longitude derivative contributes at most a further factor $C/d$ when the plane is transported by axial rotation.

On a graph let $G=\sqrt{\det g}$. Write $a_m=a\cdot m_i$, $a_n=a\cdot n_i$. The constant and linear parts of $GF$ in $(U,U_\theta,U_y)$ are
\begin{align}
 F_0&=a_m y\left[(1-y^2)\phi_\zeta-\frac{\phi_{\theta \theta}}{1-y^2}-2\phi\right],\label{B-eq:F0}\\
 F_1&=a_n\left[(1-y^2)\phi_y U_y-
                  \left(\frac{\phi_{\theta \theta}}{1-y^2}+2\phi\right)U\right].\label{B-eq:F1}
\end{align}
Indeed $G$ and the graph metric have zero first variation at the plane, $\zeta=(y^2+U^2)/2$ and $x_a=a_m y+a_nU$. In particular the constant term is odd and cancels separately for each pair of exterior graphs before any change of longitude. The factor $1/q$ in \eqref{B-eq:V} removes the $U_\theta$ term from \eqref{B-eq:F1}.

We divide the first variation by $\varepsilon\delta$ before passing to the limit.
\begin{enumerate}
\item On the inner strip the absolute estimate follows from $|F|\le C_B\varepsilon/d^2$ and the area bound $O_B(\varepsilon d)$. For the relative estimate subtract the first variation of the single Lawson copy rotated through $-h(\theta_0)$. Its cuts correspond to the map $\theta\mapsto\psi(\theta)-h(\theta_0)$, which fixes $\theta_0$ and has derivative $1+O(\delta)$. For every cell meeting either test support we thus have $|\eta-\theta_0|\le C(d+\varepsilon)$ in a common lift. To compare with this single copy, compose each local identification with the axial rotation through
\[
 h(\eta)-h(\theta_0),\qquad |h(\eta)-h(\theta_0)|\le C\delta(d+\varepsilon)\le C d\delta .
\]
This rotation preserves the transverse coordinates and area. In the rotating frame the transverse coordinates therefore differ by $O_B(\varepsilon\delta)$, the tangent planes and area ratios by $O_B(\delta)$ and the longitudes by $O_B(d\delta)$. We use these identifications only to change variables in the integral. As $|D_xF|\le C_B/d^2$ there, \eqref{B-eq:F} bounds the difference of the pulled-back densities by $C_B\varepsilon\delta/d^2$. The changes of variables carry the boundary cuts to the displaced cuts. Summing over $O(d/\varepsilon)$ cells gives $O_B(\varepsilon/d)$ after normalization.
\item On the exterior graphs write $\psi$ for the adjusted longitude map of the same copy in the relative comparison. Cancel \eqref{B-eq:F0} on each pair of exterior graphs before changing the reference longitude to $\psi(\theta)$. Put $P=(U/Y_0,U_\theta,U_y)$. For small $P$ the first two $P$ derivatives of $GF$ are bounded by $CY_0/d^2$, also after differentiation in the frame and scaled longitude. Indeed $x=Y_0(\operatorname{sign}(y)m_i+P_1n_i)$, $\nabla\zeta$ contains a factor $Y_0$ and the remaining coefficients in \eqref{B-eq:F} are smooth bounded functions after extracting $Y_0/d^2$. Both triples are $O(\varepsilon/Y_0)$ and their difference is $O(\varepsilon\delta/Y_0)$ by \eqref{B-eq:w} and $\psi'=1+O(\delta)$. Taylor's formula bounds the difference of the remainders beyond \eqref{B-eq:F1} by
\[
 C\,\frac{\delta \varepsilon^2}{Y_0 d^2}.
\]
This includes the frame, test weight and Jacobian changes of relative size $O(\delta)$ on the anchored interval. Integration gives the logarithmic term of \eqref{B-eq:test}.
\item In \eqref{B-eq:F1} replace the reference frame, weight and Jacobian by those of the actual graph. Before normalization the pointwise error is at most
$C \delta \varepsilon d^{-2}(\varepsilon/Y_0)^2$ by \eqref{B-eq:rapid}. This contributes $O(\varepsilon/d)$. There is no differentiation in $\theta$ of the pulled-back reference in \eqref{B-eq:F1}. Now integrate the difference in $y$ by parts. At the cut $|\phi_y(\theta,\pm B\varepsilon)|\le C_B\varepsilon/d^2$, giving $O_B(\varepsilon/d)$. The interior term is exactly
\[
 -\sum_i(a\cdot n_i)\int w_i
 \left[\partial_y((1-y^2)\phi_y)+(1-y^2)^{-1}\phi_{\theta \theta}+2\phi\right]\dd \theta\dd y .
\]
\end{enumerate}
The integrals of the first variations vanish for the two minimal surfaces separately. Take $a$ dual to either of the two independent normals to obtain \eqref{B-eq:test}.
\end{proof}

\subsubsection{A dyadic estimate for the mean height}\label{B-sub:means}
Let $\varepsilon\to0$ in~\eqref{B-eq:test} at fixed $d$. The omitted strip has vanishing measure. Dominated convergence and a partition of unity along $K$ give the weak spherical equation for every even test. The even part of $w_i^\infty$ therefore solves $(\Delta+2)w=0$ on $S_i^\infty$. It is a linear combination of the two coordinates in the plane of $K$. Their weighted Gram matrix is positive definite, and the odd part contributes nothing to their moments in~\eqref{B-eq:gauge}. Hence
\begin{equation}\label{B-eq:even}
 w_i^\infty(\theta,y)+w_i^\infty(\theta,-y)=0 .
\end{equation}

Take a smooth radial nonnegative bump $\kappa$ of integral one supported in the disk of radius $1/2$. Put $\kappa_d=d^{-2}\kappa(\,\cdot\,/d)$ and
\[
 A_i(d,\theta_0)=\int w_i(\theta,y)\kappa_d(\theta-\theta_0,y)\dd \theta\dd y .
\]
There is a smooth radial function supported in the unit disk with flat Laplacian $\kappa-\kappa_2$. Indeed its radial derivative at radius $u$ is $u^{-1}\int_0^u v(\kappa(v)-\kappa_2(v))\dd v$, which vanishes outside the support. Choose the exterior constant zero. At scale $d$ the difference between the spherical operator in \eqref{B-eq:test} and the flat Laplacian on this test is $O(1)$, supported on area $O(d^2)$. Hence
\begin{equation}\label{B-eq:dyadic}
 |A_i(d,\theta_0)-A_i(2d,\theta_0)|
 \le C_B\left[\frac{\varepsilon}{d}\left(1+\log\frac{d}{\varepsilon}\right)+d^2\right] .
\end{equation}
For fixed $0<\delta_0<d_0$ and $L>2B$ sum over $d=2^kL\varepsilon$ to reach $[\delta_0/2,\delta_0]$. The final mean tends uniformly to zero. Otherwise we could pass to a subsequence along which the centers and radii converge but the means stay bounded away from zero. Since the kernel is radial, the limiting mean vanishes by~\eqref{B-eq:even}, a contradiction. We obtain
\begin{equation}\label{B-eq:tel}
 \limsup_{\varepsilon\to0}\sup_{\theta_0}|A_i(L\varepsilon,\theta_0)|
 \le C_B\left[\frac{1+\log L}{L}+\delta_0^2\right] .
\end{equation}
First let $L\to\infty$ and then let $\delta_0\downarrow0$. The dyadic sum is uniform in the center $\theta_0$.

\begin{lemma}[Detection of translations]\label{B-lem:center}
Suppose that along a sequence of longitudes $\theta_0$ the rescaled heights $w_i(\theta_0+\varepsilon z,\varepsilon Y)$ converge on the signed ends to functions of the form
\begin{equation}\label{B-eq:ends}
 b\cdot n_i+\operatorname{sign}(Y)\lambda_i+
 O\big((1+|z|+|Y|)^k e^{-c|Y|}\big).
\end{equation}
Then $b=0$.
\end{lemma}
\begin{proof}
By~\eqref{B-eq:count} every longitude lies within $O(\varepsilon)$ of a marked saddle. It therefore suffices to consider limits centered at marked saddles. Let $\varepsilon\to0$ for fixed $L$ in the mean at radius $L\varepsilon$. Since the limiting heights are bounded, the strip $|Y|<\sqrt L$ contributes at most a constant times its weight, hence $O(L^{-1/2})$. Outside it the odd terms cancel and the error in \eqref{B-eq:ends} is bounded by $C(1+L)^k e^{-c\sqrt L}$. Thus the limiting mean tends to $b\cdot n_i$ as $L\to\infty$. Equation~\eqref{B-eq:tel} gives $b\cdot n_i=0$ for both $i$.
\end{proof}

\subsubsection{Boundary estimates on the four exterior graphs}\label{B-sub:barrier}
To control the odd part we use the minimal graph equation on each side separately. Assume $|\psi''|\le C\delta/\varepsilon$ in the relative comparison. In either case,
\begin{equation}\label{B-eq:lap}
 |\Delta_{\mathrm{flat}} w_i|\le C(1+\varepsilon^2/Y_0^4),\qquad B\varepsilon\le Y_0\le r_0 .
\end{equation}
Here and below estimates up to a smaller $r_0$ suffice. To verify this, the area density in \eqref{A-eq:graph} is
\begin{equation}\label{B-eq:area}
 G(U,DU)=\sqrt{1+U_y^2-(U-yU_y)^2+U_\theta^2/(1-y^2-U^2)} .
\end{equation}
On a disk of radius comparable to $Y_0$, use $Y_0$ as unit for coordinates and heights. In these variables the Euler equation $\operatorname{div}G_p-G_U=0$ is the flat Laplacian plus a smooth remainder whose derivative in the graph two-jet is bounded by
$C(Y_0^2+(\varepsilon/Y_0)^2)$. In fact the round coefficients differ from the Euclidean ones by $O(Y_0^2)$ with derivatives, and the Euclidean minimal graph operator has no quadratic term at zero. The jets are $O(\varepsilon/Y_0)$ by \eqref{B-eq:est}, and their difference is $O(\varepsilon\delta/Y_0)$. For the reference composed with $\psi$, at the evaluation point compare its jet with that of a rigid longitude shift taking $\theta$ to $\psi(\theta)$. By \eqref{B-eq:rapid} the extra jet error is bounded by
\[
 C_m (\varepsilon\delta/Y_0)(1+Y_0/\varepsilon)(\varepsilon/Y_0)^m
\]
using $\psi'-1$ and $\psi''$. Taking $m\ge 3$ absorbs this in the same estimate. Returning to physical coordinates and dividing by $\varepsilon\delta$ proves \eqref{B-eq:lap}.

Suppose
\begin{equation}\label{B-eq:boundary}
 \lim_{L\to\infty}\limsup_{\varepsilon\to0}\sup_{\theta,i,\pm}|w_i(\theta,\pm L\varepsilon)|=0 .
\end{equation}
For $L\varepsilon\le Y_0\le\delta_0$ let $E_L$ be the maximum of the inner boundary values in absolute value for the given surface. Comparison for the flat Laplacian on the periodic strip gives
\begin{align}
 |w_i(\theta,y)|&\le E_L+C\frac{Y_0-L\varepsilon}{\delta_0-L\varepsilon}
 +C\int_{L\varepsilon}^{\delta_0} \min(Y_0-L\varepsilon,u-L\varepsilon)(1+\varepsilon^2/u^4)\dd u \notag\\
 &\le E_L+C\frac{Y_0-L\varepsilon}{\delta_0-L\varepsilon}+C(\delta_0^2+L^{-2}).
 \label{B-eq:barrier}
\end{align}
The integral has second derivative $-(1+\varepsilon^2/Y_0^4)$ and its singular part is bounded by $\varepsilon^2\int_{L\varepsilon}^\infty(u-L\varepsilon)u^{-4}\dd u=1/(6L^2)$. At points with $Y_0\to0$ and $Y_0/\varepsilon\to\infty$, first let $\varepsilon\to0$ at fixed $L,\delta_0$, then $L\to\infty$ and $\delta_0\downarrow0$. This gives $w_i\to0$. Taking the exterior limit at fixed $Y_0$ and then $Y_0\downarrow0$ also gives continuous zero trace.
By \eqref{B-eq:even}, $w_i^\infty$ is odd. Multiply any odd test $\phi$ by an even cutoff vanishing on $|y|<t$ and equal to one for $|y|>2t$. Since $\phi=O(|y|)$, derivatives of the cutoff contribute at most $C/t$ on a strip of area $O(t)$. Their pairing with $w_i^\infty$ is $O(\sup_{|y|\le2t}|w_i^\infty|)=o(1)$. Even tests pair to zero. Thus $(\Delta_{S_i^\infty}+2)w_i^\infty=0$ on the full sphere. Its odd first harmonics are multiples of $y$, and the $y$ moment in \eqref{B-eq:gauge} forces the coefficient to vanish.

Take $\delta=1$ and the zero reference height. The local area bound, \eqref{B-eq:est}, the linearization of the minimal equation on fixed caps and \eqref{B-eq:gauge} give the comparison bounds. Since $\mu_i(\pi/4)=0$, \eqref{B-eq:offset} gives \eqref{B-eq:ends} with $\lambda_i=0$. Lemma~\ref{B-lem:center} eliminates every transverse translation. For fixed $L$ extract a Scherk limit at longitudes approaching the supremum in \eqref{B-eq:boundary}. The uniform exponential end estimate gives that condition as $L\to\infty$. Hence $U_i=o(\varepsilon)$ on the caps and whenever $|y|/\varepsilon\to\infty$. Only the axial phase remains free.

\subsection{Local comparison with Lawson}\label{B-sec:relative}

We compare the two surfaces near successive marked saddles. For each genus we choose an isometry taking the intersection circle of $\xi_{1,g}$ to $K$ and the ordered bisectors of its reference planes to those of the fitted pair.

\subsubsection{The reference geometry}\label{B-sub:reference}
We use the coordinates and symmetries of Kapouleas-Wiygul~\cite[Lemmas~4.3 and~4.6(i)]{KW}. Composing the half-turn about the meridian edge at $(k-\tfrac12)\pi\varepsilon$ with the reflection at $k\pi\varepsilon$, in this order, gives a map which reflects across the corresponding reference sphere and sends $\theta$ to $\theta+\pi\varepsilon$. Its square is the rotation through $2\pi\varepsilon$. The meridian edges on each sphere are spaced by $\pi\varepsilon$. On the exterior graphs of $\xi_{1,g}$ we obtain
\begin{equation}\label{B-eq:glide}
 U_i^{\mathrm L}(\theta+\pi \varepsilon,y)=-U_i^{\mathrm L}(\theta,y) .
\end{equation}
The signed geodesic heights satisfy the same identity. At each latitude their Fourier coefficients of orders $0,\pm1$ vanish. Since $\omega_0(p\cdot m_i)$ is constant on each latitude and the first harmonics have only these modes, \eqref{B-eq:gauge} holds for every rigid longitude rotation of $\xi_{1,g}$.
We identify the Scherk limit using Charlton-Heller-Heller-Traizet~\cite[Proposition~19]{CHHT}. The common intersection of the $g+1$ longitude reflection spheres in part (3) is $K^\perp$. Its polar circle is $K$, fixing longitude up to rotation and reversal. Parts (4) and (6) give smooth convergence off $K$ to the orthogonal pair. By \eqref{eq:Lawson} the area tends to $8\pi$. Thus the integral varifolds converge to that pair without residual mass. Monotonicity up to a fixed radius followed by shrinking that radius bounds the density at infinity of every Euclidean blow-up centered on $K$ by two.
At scale $\varepsilon$ part (5) gives Scherk patches on the slit parameter domain. The limiting Weierstrass formula there uses the domain coordinate as Gauss parameter. Changing the dilation factor from $g$ to $g+1$ does not change the limit. The Gauss map on the primitive quotient is a diffeomorphism onto the four-punctured sphere by Section~\ref{A-sec:scherk}. Thus the omitted slits have area zero on the quotient. The rotations give all lifts by multiples of $2\pi$. The limiting stationary varifold consequently dominates the Scherk varifold. Subtraction leaves a nonnegative stationary varifold of density zero at infinity, hence zero by monotonicity. Density-one regularity gives smooth convergence on compact sets. Rotations reduce every choice of longitude to a bounded period interval. The half-turn about $K$ preserves each limit, so its axis has zero transverse displacement.

At a scale $\rho\to0$ with $\rho/\varepsilon\to\infty$ the meridian edges fill the two planes in the limiting support. Monotonicity and upper semicontinuity give density at least one throughout the support of a stationary integral varifold. By rectifiability the approximate tangent plane agrees almost everywhere on each plane with that plane itself. Hence the limiting varifold dominates the sum of the two planes. Subtract the two planes and apply the same density argument.
Smooth convergence away from the line on these intermediate scales, the compact Scherk limits and the fixed caps give four single graphs down to $B\varepsilon$ for large $B$. Indeed local graphical uniqueness on every rescaled annulus continues the graphs from the exterior. Bounded slopes and the meridian zeros give heights $O(\varepsilon)$, hence \eqref{B-eq:est}. Every derivative of $U_i^{\mathrm L}$ is anti-periodic in $\theta$. Iterating $\sup_\theta|F|\le\pi\varepsilon\sup_\theta|\partial_\theta F|$ proves \eqref{B-eq:rapid}. On the caps use the smooth rotation field followed by interior estimates to obtain arbitrarily high powers of $\varepsilon$ in every fixed $C^k$ norm up to the poles.

\subsubsection{The size of the comparison}\label{B-sub:D}
Let $R_j$ fix $\R^2_\perp$ pointwise and rotate a chosen marked saddle of $\xi_{1,g}$ to longitude $\sigma_j$. Orient both surfaces by corresponding exterior graphs. The sign of $Z$ fixes the Scherk phase modulo $2\pi$. Since the transverse centers vanish, $M$ and $R_j\xi_{1,g}$ have the same limit on each fixed rescaled window about $\sigma_j$. Use $R_1\xi_{1,g}$ for the heights $U_i^{\mathrm L}$ and denote its marked longitudes by $\sigma_j^0=\sigma_1+2\pi(j-1)\varepsilon$. For $\theta\in[\sigma_j,\sigma_{j+1}]$ set
\begin{equation}\label{B-eq:f}
 \psi(\theta)=\theta+\sigma_j^0-\sigma_j+
 \big[2\pi \varepsilon-(\sigma_{j+1}-\sigma_j)\big]\,
 \chi\left(\frac{\theta-\sigma_j}{\sigma_{j+1}-\sigma_j}\right)
\end{equation}
with $\chi$ smooth, zero near $0$ and one near $1$. By \eqref{B-eq:count} this defines a smooth circle diffeomorphism for large $g$, with $\psi(\sigma_j)=\sigma_j^0$. Fix $B$ sufficiently large for both sets of exterior graphs.

\begin{definition}[The comparison scale]\label{B-def:difference}
Let $\delta=\delta_g$ be the maximum of the following numbers.
\begin{enumerate}
\item $|\varphi_g-\pi/4|$ and $\max_j|p_j-1|$.
\item The supremum of the absolute normal displacement of $M$ over $R_j\xi_{1,g}$, divided by $\varepsilon$, on the sets
\[
 |\theta-\sigma_j|\le 6\pi\varepsilon,\qquad r\le 3B\varepsilon,\qquad 1\le j\le g+1 .
\]
The normal graph on each such set is restricted from a larger neighborhood.
\item The supremum of $|U_i(\theta,y)-U_i^{\mathrm L}(\psi(\theta),y)|/\varepsilon$ on the four collars $B\varepsilon\le|y|\le r_0$, and the supremum of the absolute differences of the geodesic heights divided by $\varepsilon$ on the overlapping fixed caps. On the caps we compare with $R_1\xi_{1,g}$ at the same longitude.
\end{enumerate}
\noindent In the second item both surfaces are in the same ambient frame. In the third we identify the corresponding reference spheres by rotations fixing $K$ pointwise.
\end{definition}

We have $\delta\to0$. Indeed the first two errors tend to zero by convergence of the fitted spheres and~\eqref{B-eq:count}. Smooth convergence on enlarged windows gives displacement $o(\varepsilon)$ uniformly at the marked saddles. For bounded $|y|/\varepsilon$, the same holds for the heights since~\eqref{B-eq:f} differs from rigid alignment by $o(\varepsilon)$ on each marked interval. For $|y|/\varepsilon\to\infty$ and on the caps, use Section~\ref{B-sub:barrier} and~\eqref{B-eq:rapid}.

If $\delta=0$, then $\varphi_g=\pi/4$, $\sigma_j=\sigma_j^0$ and $\psi=\mathrm{id}$. By~\eqref{B-eq:glide} all copies $R_j\xi_{1,g}$ coincide and the graphs give $M=R_1\xi_{1,g}$, contrary to our choice. Thus $\delta>0$. We divide by $\varepsilon\delta$ before passing to the limit.

\begin{lemma}[Comparison of the graphs]\label{B-lem:area}
With $\delta$ as in Definition~\ref{B-def:difference}, the normalized graph differences satisfy the hypotheses of Lemma~\ref{B-lem:trans}.
\end{lemma}

\begin{proof}
Set $h(\theta)=\psi(\theta)-\theta$ using the lift in \eqref{B-eq:f}. By \eqref{B-eq:count}, consecutive marked longitudes are separated by a distance comparable to $\varepsilon$. Differentiating on each interval gives
\[
 \|h'\|_\infty+\varepsilon\|h''\|_\infty\le C \delta,\qquad
 |h(\theta)-h(\theta_*)|\le C \delta|\theta-\theta_*| .
\]
In particular $\|h\|_\infty\le C\delta$ since $h(\sigma_1)=0$. Since $h(\sigma_j)=\sigma_j^0-\sigma_j$, the axial rotation through $-h(\sigma_j)$ takes $R_1\xi_{1,g}$ to $R_j\xi_{1,g}$ by \eqref{B-eq:glide}. Modulo the Lawson period the rotations at successive saddles differ by $2\pi\varepsilon|p_j-1|$. On $m$ consecutive intervals the longitude error for a fixed alignment is therefore at most $C m\varepsilon\delta$.

\topic{The strip and its boundary.}
Fix $m$ and $L\ge B$. Use the rigid alignment at one saddle on the neighboring $m$ intervals, cut at transverse distance $L\varepsilon$. On a slightly larger region let $v$ be the normal graph function over this Lawson copy in rescaled units. Then $\|v\|_{C^0}\le C_{m,L}\delta$. In the inner strip this follows from Definition~\ref{B-def:difference} and uniform bounds on the changes of normal coordinates. For $B\le|y|/\varepsilon\le L+1$ the frame rotations contribute at most $C(L+1)|\varphi_g-\pi/4|$ in rescaled units, and the change of longitude contributes $O_m(\delta)$.
Both surfaces are minimal in the same rescaled round metric. Interpolating between their graph functions gives a uniformly elliptic linear equation for $v$ with all coefficient bounds uniform on compact subsets by smooth convergence. For concentric coordinate disks $D'\Subset D$, interior estimates give
\[
 \|v\|_{C^k(D')}\le C_{k,D',D}\|v\|_{C^0(D)}
 \le C_{m,L,k}\delta .
\]
A finite covering gives the estimate on the smaller strip, independently of the chosen saddle.

Cut at $\theta_j=\sigma_j+\pi\varepsilon/2$ and $\psi(\theta_j)$ on the reference. The limiting cuts lie midway between successive critical values and are uniformly transverse on each compact window. At the four endpoints $(\theta,y)$ are graph coordinates. Since the aligned cutting levels differ by $O(\delta)$ in rescaled units, the implicit function theorem, applied to both cutting functions at a corner, moves the arcs and endpoints by $O_{m,L}(\delta)$ in $C^2$. Extend these changes into the cells in fixed boundary collars, using the two cutting functions as coordinates near the corners. The resulting identifications differ from the normal graph parametrizations by $O_{m,L}(\delta)$ in $C^1$. For the cell between $\theta_j$ and $\theta_{j+1}$ take $\eta=\sigma_j$ and $L=B$. By \eqref{B-eq:count} the four intervals from $\sigma_{j-1}$ to $\sigma_{j+3}$ contain this cell with a margin comparable to $\varepsilon$ on either side. Thus $m=4$ suffices for every cell, and the $C^1$ bound is $O_B(\delta)$ independently of the number of cells meeting the test support.

\topic{Exterior graphs.}
Let $s=|y_*|\ge2B\varepsilon$. On a disk of radius $cs$ about $(\theta_*,y_*)$ in the collar, with $c>0$ small and fixed, put
\[
 v_*(\theta,y)=U_i(\theta,y)-U_i^{\mathrm L}(\theta+h(\theta_*),y).
\]
By \eqref{B-eq:rapid} the error in using this constant rotation is bounded by
\[
 \sup|\partial_\theta U_i^{\mathrm L}|\sup|h(\theta)-h(\theta_*)|
 \le C(\varepsilon/s)s \delta .
\]
Consequently $\|v_*\|_\infty\le C\varepsilon \delta$. The two graph equations again have the same coefficients as functions of position, height and slope. On rescaling the disk to unit size, \eqref{B-eq:est} gives uniform bounds for the coefficients of the linearized equation. On the concentric disk of half the radius,
\[
 \sum_{k=0}^2s^k|D^k v_*|\le C\varepsilon \delta .
\]
At the center, replacing the constant shift by $h(\theta)$ adds terms with $h'$ and $h''$. The largest second derivative term is bounded by
\[
 s^2\|h''\|_\infty\sup|\partial_\theta U_i^{\mathrm L}|
 \le C s^2(\delta/\varepsilon)(\varepsilon/s)^2=C\varepsilon \delta
\]
by \eqref{B-eq:rapid}. The remaining terms have the same bound. For $B\varepsilon\le s\le2B\varepsilon$ use the strip estimate. On the fixed caps compare with $R_1\xi_{1,g}$. Interior estimates on overlapping disks give a $C^2$ difference $O(\varepsilon\delta)$ up to the poles. By the rapid cap estimates changing to a local alignment introduces an error of $o(\varepsilon\delta)$, since the rotation angle modulo a period is $O(\delta)$.

After division by $\varepsilon\delta$ we obtain the required graph bounds. The linearized operator on compact subsets away from $K$ tends to $\Delta_{S_i^\infty}+2$. For the moments let $A_i$ be the rotation fixing $K$ pointwise and taking $(m_i,n_i)$ to the Lawson frame $(m_i^{\mathrm L},n_i^{\mathrm L})$. It preserves signed latitude and transports first harmonics to first harmonics. For the geodesic height $u_i^{\mathrm L}$ of $R_1\xi_{1,g}$, subtraction in \eqref{B-eq:gauge} using \eqref{B-eq:glide} gives
\[
 \int_{S_i}\omega_0(p\cdot m_i)
 \frac{u_i(p)-u_i^{\mathrm L}(A_i p)}{\varepsilon\delta}\,Y(p)\dd A_0(p)=0 .
\]
On the fixed overlap the two height coordinates satisfy $\sin u=U(\theta,\cos u\sin\rho)$. The derivative of the left side minus the right side with respect to $u$ is
\[
 \cos u+\sin u\sin\rho\,U_y(\theta,\cos u\sin\rho)=1+O(\varepsilon^2)
\]
by \eqref{B-eq:est}. The mean value theorem therefore identifies the difference in $u$ with the difference in $U$ at a common projected latitude up to a factor $1+O(\varepsilon^2)$. The change in $y=\cos u\sin\rho$ is $O(\varepsilon^2\delta)$. Interpolating the longitude introduces an error of $o(\varepsilon\delta)$ here by \eqref{B-eq:rapid}. Thus the normalized limits agree on the overlap and satisfy all six moments.
\end{proof}

\subsubsection{The Jacobi field at a marked saddle}\label{B-sub:jac}
Set $z=0$ at the marked saddle and denote by $S_\varphi$ the model \eqref{eq:scherk} with that critical value fixed, replacing $\cos z$ by $\cos(z\pm2\varphi)$ according to the saddle type. On $S=S_{\pi/4}$ let $N$ be the oriented normal, $Z_0=N\cdot e_z$ and $\tau$ translation by $2\pi e_z$. Write $\mathcal J_\varphi$ for the normal velocity at $\varphi=\pi/4$ and $\mathcal Z=f\cdot N$ for the dilation field about this saddle, where $f$ denotes the inclusion of $S$.

\begin{lemma}\label{B-lem:field}
For any sequence of marked saddles, denote the aligned normal displacement in the round metric by $v_{\rm phys}$ and in the rescaled metric by $v_{\rm scaled}=\varepsilon^{-1}v_{\rm phys}$. Along a subsequence we have
\[
 \frac{v_{\rm phys}}{\varepsilon\delta}=\frac{v_{\rm scaled}}{\delta}
 \longrightarrow\mathcal J\qquad\text{in }C^2_{\rm loc}(S)
\]
for a Jacobi field $\mathcal J$. Choose the subsequence so that the following limits exist.
\begin{equation}\label{B-eq:theta}
 \dot\varphi=\lim\frac{\varphi_g-\pi/4}{\delta},\qquad
 \lambda=\lim\frac{p_j-1}{\delta}.
\end{equation}
Then
\begin{equation}\label{B-eq:W}
 \mathcal J=\dot\varphi \mathcal J_\varphi+\lambda \mathcal Z+b\cdot N,\qquad b\in\R^2_\perp .
\end{equation}
On the respective rotated exterior graphs the rescaled limits of \eqref{B-eq:w} have the form \eqref{B-eq:ends} with $\lambda_i=\dot\varphi\mu_i'(\pi/4)$.
\end{lemma}
\begin{proof}
Both graphs in the common core solve the minimal equation in the same metric. In scaled coordinates this metric is
\[
 (1-\varepsilon^2|\mathbf x|^2)\dd z^2+|\dd\mathbf x|^2+
 \frac{\varepsilon^2(\mathbf x\cdot\dd\mathbf x)^2}{1-\varepsilon^2|\mathbf x|^2}.
\]
The common metric tends smoothly to the Euclidean metric on compact sets. Subtracting the graph equations and dividing the rescaled displacements by $\delta$, Lemma~\ref{B-lem:area} and interior estimates give smooth local convergence to a Jacobi field on $S$.
Use consistent lifts of the longitudes and put
\[
 z_{k,g}=\frac{\sigma_{j+k}-\sigma_j}{\varepsilon},\qquad
 b_{k,g}=\frac{z_{k,g}-2\pi k}{\delta},\qquad
 \gamma_g(z)=\frac{\psi(\sigma_j+\varepsilon z)-\psi(\sigma_j)-\varepsilon z}
                   {\varepsilon\delta}.
\]
Since $b_{0,g}=0$ and $|b_{k+1,g}-b_{k,g}|\le2\pi$, we may take simultaneous limits $b_{k,g}\to b_k$ for all $k\in\mathbb Z$. By~\eqref{B-eq:f} and Lemma~\ref{B-lem:area} we may also assume $\gamma_g\to\gamma$ in $C^1_{\rm loc}(\R)$ with $|\gamma'|\le C$. The identity $\psi(\sigma_{j+k})-\psi(\sigma_j)=2\pi k\varepsilon$ gives $\gamma_g(z_{k,g})=-b_{k,g}$. Since $z_{k,g}\to2\pi k$ for each fixed $k$, we obtain
\[
 \gamma(2\pi k)=-b_k,\qquad
 \sup_{2\pi k\le z\le2\pi(k+1)}|\gamma(z)+b_k|\le 2\pi C
 \quad(k\in\mathbb Z).
\]
We claim that on the $k$th period
\begin{equation}\label{B-eq:translated}
 |\mathcal J-\dot\varphi \mathcal J_\varphi-b_k Z_0|\le C
\end{equation}
with a constant independent of $k$. On the compact part of this period, Definition~\ref{B-def:difference} bounds the displacement relative to $R_{j+k}\xi_{1,g}$ by $\delta$ in rescaled coordinates. This copy differs from $R_j\xi_{1,g}$ by an axial shift of $\delta b_{k,g}$ modulo $2\pi$. For fixed $k$ its normal contribution after division by $\delta$ tends to $b_kZ_0$. The angle variation is periodic and bounded on these compact parts.

On an end write $f=ze_z+Ym_i+U_S(z,Y)n_i$. Let $D_i$ generate the rotation of $(m_i,n_i)$ as $\varphi$ varies at $\pi/4$, with $D_i e_z=0$, and let $\dot U_S$ denote the derivative of the Scherk height in this rotating frame with the saddle fixed. To obtain the normal component of a height change at fixed $(z,Y)$, we multiply by $n_i\cdot N$. This factor is bounded away from zero on the end. Subtracting the frame rotation and evaluating the Lawson height at the longitude prescribed by $\psi$ gives
\[
 W_i(z,Y):=\lim w_i(\sigma_j+\varepsilon z,\varepsilon Y)
 =\frac{\mathcal J-\dot\varphi\,D_i f\cdot N}{n_i\cdot N}
    -\gamma(z)\partial_z U_S .
\]
Since $Z_0=-(n_i\cdot N)\partial_z U_S$ and $\mathcal J_\varphi=D_i f\cdot N+(n_i\cdot N)\dot U_S$, we have
\[
 \mathcal J-\dot\varphi\mathcal J_\varphi-b_k Z_0
 =(n_i\cdot N)\big(W_i-\dot\varphi\dot U_S+(\gamma+b_k)\partial_z U_S\big).
\]
Definition~\ref{B-def:difference} gives $|W_i|\le1$. The bounds on $\gamma+b_k$ above and on $\dot U_S,\partial_z U_S$ in~\eqref{B-eq:offset} prove~\eqref{B-eq:translated} uniformly in $k$.

The angle variation is periodic and the increments of $b_k$ are bounded. Hence $\mathcal J\circ\tau-\mathcal J$ is a bounded Jacobi field and equals $v\cdot N$ by Lemma~\ref{A-lem:liouville}. Iteration of this identity gives $k\,v\cdot N=b_kZ_0+O(1)$ on the initial period by \eqref{B-eq:translated}. Thus $|v\cdot N|\le2\pi|Z_0|$. Sending points out along the ends shows that $v$ is axial since the limiting end normals span $\R^2_\perp$. Now
\[
 \mathcal Z\circ\tau-\mathcal Z=2\pi Z_0 .
\]
Subtract $\lambda_0\mathcal Z$ with $\lambda_0=(v\cdot e_z)/(2\pi)$ and $\dot\varphi\mathcal J_\varphi$. The remaining field is periodic and bounded on one period by \eqref{B-eq:translated}, since $f\cdot N$ is bounded there by the exponential end estimates. It is a translation by Lemma~\ref{A-lem:liouville}.

To determine the axial translation and $\lambda_0$, use the critical longitudes $0,2\pi$ on the finite-genus reference graph in scaled coordinates. The two Hessians have uniformly bounded inverses by smooth convergence. A normal displacement $v$ changes a critical value by $v\,dz(N_g)+O(\|v\|_{C^2}^2)$ at the reference saddle with normal $N_g$. Indeed the critical point moves by $O(\|v\|_{C^1})$ by the implicit function theorem, and the tangential derivative of $z$ vanishes there. The remainder is $O(\delta^2)$ by Lemma~\ref{B-lem:area}.
Divide the two changes of critical value by $\delta$ and then pass to the limit. At the first saddle the value is fixed, so $\mathcal J Z_0=0$ there. Both the variation of the opening angle and the dilation leave this saddle fixed. Since $Z_0^2=1$, the axial translation is zero. Taking the difference of the changes at the two saddles eliminates the periodic terms. By $\mathcal Z\circ\tau-\mathcal Z=2\pi Z_0$ we obtain
\[
 2\pi\lambda_0
 =\lim\frac{\sigma_{j+1}-\sigma_j-2\pi\varepsilon}{\varepsilon\delta}
 =2\pi\lambda .
\]
This proves \eqref{B-eq:W}.

Substituting~\eqref{B-eq:W} into the formula for $W_i$ gives
\[
 W_i=b\cdot n_i+\dot\varphi\dot U_S+
 \lambda(U_S-Y\partial_Y U_S-z\partial_z U_S)-\gamma\partial_z U_S .
\]
Since $\mu_i(\pi/4)=0$ and $|\gamma(z)|\le C|z|$, the last two terms decay exponentially in $|Y|$ up to polynomial factors in $z,Y$. Differentiating~\eqref{B-eq:offset} in the rotating frame gives the limit $\operatorname{sign}(Y)\mu_i'(\pi/4)$ for $\dot U_S$. This proves~\eqref{B-eq:ends} with the same decay for first derivatives.
\end{proof}

\subsection{The angle and period in the relative comparison}\label{B-sec:finish}

Applying Lemma~\ref{B-lem:center} to the limiting field of Lemma~\ref{B-lem:field}, we obtain $b=0$ for every sequence of marked saddles. To determine $\dot\varphi$ we use~\eqref{B-eq:wr}. Write $D_{i,g}^{\pm}(\theta,L)$ for the difference of the densities in \eqref{B-eq:wrgraph} on $M$ and $\xi_{1,g}$ at $y=\pm L\varepsilon$, divided by $\varepsilon\delta$. In the Lawson term evaluate at $\psi(\theta)$ and include its Jacobian $\psi'$. Then
\[
 \int_0^{2\pi}D_{i,g}^{\pm}(\theta,L)\,d\theta=0 .
\]
Pass to a subsequence on which the first limit in \eqref{B-eq:theta} exists. For $I_j=[\sigma_j,\sigma_{j+1}]$ and $L$ fixed and sufficiently large, we claim
\[
 \limsup_{g\to\infty}\max_j\sup_{\theta\in I_j}
 \big|D_{i,g}^{\pm}(\theta,L)\mp\dot\varphi\,\mu_i'(\pi/4)\big|
 \le C(1+L)^k e^{-cL}.
\]
Choose any sequence of marked intervals and apply Lemmas~\ref{B-lem:area} and~\ref{B-lem:field} on a fixed enlargement. In scaled variables the density divided by $\varepsilon$ is
\[
 \sqrt{\det g}\{g^{YY}(V-YV_Y)-Yg^{Yz}V_z\},
 \qquad V=U/\varepsilon,\quad Y=y/\varepsilon ,
\]
where $g$ is the rescaled graph metric. Its differential at the flat Euclidean end is $w-Yw_Y$. The normalized graph differences and their first derivatives are bounded at fixed $L$. In the limit the Scherk data differ from the flat data by $O(e^{-cL})$, and the terms from replacing $V_z^{\mathrm L}$ by $\psi'V_z^{\mathrm L}$ and inserting the Jacobian are exponentially small since $|\psi'-1|\le C\delta$. By \eqref{B-eq:ends} and its derivative estimate only the constant $\pm\dot\varphi\mu_i'(\pi/4)$ survives up to $C(1+L)^k e^{-cL}$. The bound is uniform because $|\lambda|\le1$ and the rescaled longitude is bounded on each aligned interval. A violating sequence would contradict this calculation on its convergent subsequence.

Average over the intervals with weights $|I_j|/(2\pi)$, which sum to one by \eqref{B-eq:count}. Subtracting the two resulting identities and letting $L\to\infty$ gives
\begin{equation}\label{B-eq:theta0}
 2\dot\varphi\mu_i'(\pi/4)=0 .
\end{equation}
Thus $\dot\varphi=0$. This proves \eqref{B-eq:boundary} in the relative comparison. The barrier and the moment argument of Section~\ref{B-sub:barrier} exclude every nonzero normalized height at the fixed caps or at $|y|/\varepsilon\to\infty$.

\begin{lemma}[Relative longitude flux]\label{B-lem:relativeflux}
For every sequence of marked saddles with a limit as in Lemma~\ref{B-lem:field}, the coefficient $\lambda$ satisfies
\begin{equation}\label{B-eq:relativeflux}
 \lim\frac{\Flux_M-\Flux_{\xi_{1,g}}}{\varepsilon\delta}=-4(\log 2)\lambda .
\end{equation}
\end{lemma}
\begin{proof}
Evaluate both constant fluxes at $\sigma_j+\pi\varepsilon/2$, using $R_j\xi_{1,g}$. Cut the ends in their own frames at $|y|=L\varepsilon$. Let $\mathcal F_{\varepsilon,L}$ denote the truncated flux divided by $\varepsilon$, regarded as a function of the normal graph in rescaled coordinates and of the cutting frames. The meridian is uniformly transverse for fixed $L$, including at the endpoints where the two cuts are independent. The implicit function theorem parametrizes the arcs and endpoints, and the integrand is smooth in position and first derivatives. Thus $\mathcal F_{\varepsilon,L}$ has uniformly bounded first two derivatives in the $C^4$ graph norm and frame variables. Taking the reference as zero and the change in data as $\delta V_\varepsilon$ gives
\[
 \frac{\mathcal F_{\varepsilon,L}(\delta V_\varepsilon)-\mathcal F_{\varepsilon,L}(0)}{\delta}
 =D\mathcal F_{\varepsilon,L}(0)[V_\varepsilon]+O_L(\delta).
\]
The interior estimates of Lemma~\ref{B-lem:area} give $\|V_\varepsilon\|_{C^4}\le C_L$ near the cut. The two fluxes use the same scaled metric, which converges smoothly to the Euclidean metric. Thus the differential converges to the Euclidean first variation on \eqref{B-eq:W}. The frame contribution vanishes by \eqref{B-eq:theta0}.

On the four exterior arcs keep this rigid reference. Modulo a period, the longitude given by the rigid rotation differs from $\psi(\theta)$ in~\eqref{B-eq:f} by $O(\varepsilon\delta)$ at the meridian and by $O(Y_0\delta)$ on a disk of radius comparable to $Y_0$. The constant-rotation comparison in Lemma~\ref{B-lem:area} bounds the height and slope differences by $C\varepsilon\delta$ and $C\varepsilon\delta/Y_0$, respectively. For the density $J_y(P)$ in \eqref{B-eq:flux} with $P=(U,U_\theta,U_y)$ and reference data $P_*$, we have $D_PJ_y(0)=0$ and $|D_P^2J_y|\le C$ on $L\varepsilon\le|y|\le r_0$. Hence
\[
 |J_y(P)-J_y(P_*)|\le C(|P|+|P_*|)|P-P_*|
 \le C\frac{\varepsilon}{|y|}\frac{\varepsilon\delta}{|y|}.
\]
On a cap use $(u,u_\rho,(\cos\rho)^{-1}u_\theta)$ in the polar formula. The same calculation gives $C\cos\rho\,\varepsilon^2\delta$. By the change of coordinates in Lemma~\ref{B-lem:area}, the endpoints at fixed $y$ differ in $\rho$ by $O(\varepsilon^2\delta)$, since $|\cos\rho|$ is bounded below on the overlap. Thus the sum of the four tail errors is bounded by
\[
 C\int_{L\varepsilon}^{r_0} \varepsilon^2\delta\,y^{-2}\dd y+C\varepsilon^2\delta\le C\varepsilon\delta/L+C\varepsilon^2\delta.
\]
After division by $\varepsilon\delta$ the error is at most $C/L+C\varepsilon$, independently of the size of $\delta>0$. Let $g\to\infty$ at fixed $L$. The limiting field is $\mathcal J=\lambda\mathcal Z$. In the orthonormal coordinates $A_1=x\cdot m_1$, $A_2=x\cdot m_2$ at $\varphi=\pi/4$, we have $u=A_1+A_2$, $v=A_1-A_2$. Thus~\eqref{eq:scherk} with the saddle at zero reads $\sinh A_1\sinh A_2=\cos(z\pm\pi/2)$. Write $\ell(L,c)$ for the length of $\sinh A_1\sinh A_2=c$ in $|A_1|,|A_2|\le L$. After dilation by $a$ about the saddle the section on the fixed meridian $z=\pi/2$ has truncated length
\[
 a\,\ell(L/a,c(a)),\qquad c(a)=\cos\big(\pi/(2a)\pm\pi/2\big).
\]
For fixed large $L$ the section at $a=1$ is regular and meets the cuts transversally. Thus $\ell$ is smooth near $(L,c(1))$. Since $c'(1)=0$, varying the phase makes no contribution to the derivative. The flux factor $\sqrt{1-Z_0^2}$ also has zero first variation since $Z_0=0$ there. On each of the two branches at $c=\pm1$ we have $|A_2|=\operatorname{arsinh}(1/\sinh t)$ for $t=|A_1|$, with derivative $-1/\sinh t$. Thus
\[
 \ell(L,\pm1)=2\int_{\operatorname{arsinh}(1/\sinh L)}^L\coth t\dd t
 =4\log(\sinh L).
\]
Including the motion of the endpoints, we obtain
\[
 \lambda\big(\ell(L,\pm1)-L\partial_L\ell(L,\pm1)\big)
 =4\lambda\big(\log(\sinh L)-L\coth L\big)
 \longrightarrow -4\lambda\log 2 .
\]
This proves~\eqref{B-eq:relativeflux}.
\end{proof}

\begin{proof}[Conclusion of Proposition~\ref{B-prop:area}]
At each genus choose the largest and smallest of the $g+1$ values $(p_j-1)/\delta$. After simultaneous extraction these have limits. The flux difference in \eqref{B-eq:relativeflux} is a single constant on the surface, and so the two limits agree. Their closed interval contains zero by \eqref{B-eq:count}. Thus
\begin{equation}\label{B-eq:last}
 \max_j|p_j-1|=o(\delta).
\end{equation}
The angle and spacing errors are $o(\delta)$ by \eqref{B-eq:theta0} and \eqref{B-eq:last}. Since Lemma~\ref{B-lem:center} eliminates the translation, every limiting field in \eqref{B-eq:W} vanishes. The normal displacements in Definition~\ref{B-def:difference} are therefore uniformly $o(\varepsilon\delta)$. Otherwise we could choose marked saddles for which the maximum absolute displacement on the corresponding strip is at least $c\varepsilon\delta$ for some $c>0$. Rescaling and passing to a subsequence would give a nonzero limiting Jacobi field, a contradiction.
On any fixed number of periods \eqref{B-eq:last} bounds the difference of the interpolated and locally aligned longitudes by $o(\varepsilon\delta)$. This bounds the exterior height differences for bounded $|y|/\varepsilon$. When $|y|/\varepsilon\to\infty$, the barrier \eqref{B-eq:barrier} and the cap estimates following \eqref{B-eq:theta0} give the same bound for the height differences. Every term in the maximum defining $\delta>0$ is therefore $o(\delta)$, a contradiction.
\end{proof}

\roomforproof
\subsection{Minimization in fixed genus}\label{sec:proof}
The area comparison yields the minimum and characterizes the equality case for all sufficiently large genera.

\begin{proof}[Proof of Theorem~\ref{thm:main}]
If the assertion fails for arbitrarily large genera, Bauer-Kuwert~\cite{BK} gives minimizers $f_g\colon\Sigma_g\to S^3$ whose images are not M\"obius equivalent to $\xi_{1,g}$ along a sequence $g\to\infty$. They are embedded by~\eqref{eq:Lawson} and Li-Yau~\cite{LY}. By Theorems~\ref{thm:normalization} and~\ref{thm:excluded} a centered subsequence converges weakly on $G_2(S^3)$ to $|S_1|+|S_2|$ for distinct great spheres. Thus~\eqref{C-eq:hyp} holds. Minimality and~\eqref{C-eq:excess} give
\[
 0\le\operatorname{Area}(\xi_{1,g})-\beta_g=o(\varepsilon).
\]
Write $\widetilde f_g$ for the embeddings in the coordinates of Proposition~\ref{C-thm:row}. The limiting spheres are orthogonal, all limiting periods are $2\pi$ and $\int H^2\dd A=o(\varepsilon)$. By Proposition~\ref{prop:displacement} and the final estimates in its proof, $\widetilde f_g$ satisfies the conditions of Definition~\ref{def:fourgraphs}. Indeed, for $|y_i|\ge B\varepsilon$ in the collar, the slope bound and $u_i=O(\varepsilon)$ imply $\partial_{y_i}(\cos u_i\sin y_i)\ge c>0$, giving~\eqref{A-eq:graph} after increasing $B$.

Theorem~\ref{A-thm:weak} makes $\widehat f_g=F_a\circ\widetilde f_g$ minimal. Since $|a_\perp|=O(\varepsilon)$, we have $\|F_a-F_{a_\parallel}\|_{C^k}=O_k(\varepsilon)$ by~\eqref{eq:Fa}. Lemma~\ref{lem:cap-projection} with $n_i'=n_i$ preserves the hypotheses on the graphs, angles and periods. For $\widehat M_g=\widehat f_g(\Sigma_g)$ conformal invariance and~\eqref{eq:Lawson} give
\[
 \operatorname{Area}(\widehat M_g)=\mathcal W(\widehat f_g)=\beta_g
 =8\pi-4\pi(\log 2)\varepsilon+o(\varepsilon).
\]
Since $\beta_g\le\operatorname{Area}(\xi_{1,g})$, Proposition~\ref{B-prop:area} forces equality and gives $\widehat M_g$ congruent to $\xi_{1,g}$ for all sufficiently large indices, contrary to the choice of $f_g$.
\end{proof}

\begin{proof}[Proof of Corollary~\ref{cor:monotonicity}]
Together with Charlton and Traizet~\cite[Theorem~5]{CHHT} we proved that the areas of the Lawson surfaces $\xi_{1,g}$ increase strictly with $g$. Thus for $g$ as in Theorem~\ref{thm:main} and $1\le h<g$,
\[
 \beta_h\le\operatorname{Area}(\xi_{1,h})<\operatorname{Area}(\xi_{1,g})=\beta_g .
\]
For $h=0$ use $\beta_0=4\pi$. Taking differences in~\eqref{eq:Lawson} gives
\[
 \beta_{g+1}-\beta_g=\frac{4\pi\log 2}{(g+1)(g+2)}+O(g^{-3}).\qedhere
\]
\end{proof}

\section{Minimization in a prescribed conformal class}\label{sec:prescribed}
In the free problem the decomposition into four hemispheres arises in the limit, after exclusion of a doubly covered sphere. On $\Sigma_{g,\varphi}$ a meromorphic function of degree two induces such a decomposition for every $g$. We compare the immersions on the four fixed hemispheres, whose boundary identifications depend on $\varphi$. We allow M\"obius transformations of $S^3$ of either orientation.

\subsection{The four hemispheres and the comparison of energies}\label{CMC-domain}
We first describe the domain and the quadratic form governing variations within its conformal class. Throughout this section put
\[
 n=g+1,\qquad \varepsilon=\frac1n,\qquad f=f^g_\varphi,\qquad h=f^*g_{S^3}.
\]
We use the coordinates and symmetries of Charlton-Heller-Heller-Traizet~\cite[Section~2.3 and Proposition~19]{CHHT}. The Riemann surface $\Sigma_{g,\varphi}$ is the compactification of
\begin{equation}\label{CMC-curve}
 y^n=P(z)=\frac{z^2-e^{2i\varphi}}{z^2-e^{-2i\varphi}} .
\end{equation}
Let $p_1=e^{i\varphi}$, $p_2=-e^{-i\varphi}$, $p_3=-p_1$ and $p_4=-p_2$. The zeros of $P$ are $p_1,p_3$ and its poles are $p_2,p_4$, as in~\cite[(4) and the proof of Proposition~19]{CHHT}. The equation in the statement of~\cite[Theorem~1]{CHHT} interchanges $p_3$ and $p_4$. Put $\sigma=(1,-1,1,-1)$, so that $d\log P$ has residue $\sigma_i$ at $p_i$. The projection $z$ has degree $n$. Solving for $z^2$ gives
\[
 z^2=\frac{e^{-2i\varphi}y^n-e^{2i\varphi}}{y^n-1}.
\]
Thus $y$ has degree two and branches over the points with $y^n=1$ or $y^n=e^{4i\varphi}$. All branch values lie on $|y|=1$, so each of the two complementary disks lifts to two disks.

\begin{definition}[The pullback metric]\label{CMC-metric}
On $\Sigma_{g,\varphi}$ let $h_*$ be the pullback of the unit round metric by $y$, with area element $d\mu$. The four components over $|y|\ne1$ are denoted by $D_i$, with center over $p_i$. Set $s=|\log|y||$, $\theta=\arg y$ and
\[
 x=(\operatorname{sech}s\cos\theta,\operatorname{sech}s\sin\theta),\qquad r=\tanh s .
\]
On each $D_i$ the triple $(x,r)$ parametrizes the upper hemisphere and $h_*=\operatorname{sech}^2s\,(d s^2+d\theta^2)$. Let $\mathsf H$ be the subspace of $\bigoplus_i H^1(D_i)$ with matching traces on the identified arcs. We use the same notation for vector-valued functions. Set
\[
 \|u\|_{\mathsf H}^2=\int(|\nabla u|^2+|u|^2)\,d\mu,\qquad
 \mathcal Q_*(u)=\int(\tfrac12|\nabla u|^2-|u|^2)\,d\mu .
\]
The derivatives and contractions in these formulas use $h_*$. Unsubscripted area integrals and $L^p$ norms use $d\mu$ unless a different measure is indicated.
\end{definition}

Between consecutive roots of unity the two pairings of inside and outside faces exchange at the other branch value. The arcs have relative lengths $2\varphi/\pi$ and $1-2\varphi/\pi$. The branch points have zero $H^1$ capacity. Thus bounded functions with matching traces extend in $H^1$ and the four Dirichlet integrals add.

\begin{definition}[The comparison space]\label{CMC-space}
Let $E$ be the space of real-valued functions $L$ for which there are $U\in\R^{1\times2}$ and $a_i\in\R$ satisfying
\begin{equation}\label{CMC-low}
 L|_{D_i}=U x+a_i r,\qquad \sum_{i=1}^4 a_i=0 .
\end{equation}
Let $\Pi$ denote the orthogonal projection in $L^2(d\mu)$ onto the five-dimensional space $E$. We apply it componentwise to maps into $\R^4$, so $U\in\R^{4\times2}$ and $a_i\in\R^4$. For $R>0$ put $\mathcal B_R=\{s\le R\varepsilon\}$.
\end{definition}

Write $\eta_\varphi=\min(2\varphi/\pi,1-2\varphi/\pi)$ and $\gamma_{n,\varphi}=\varepsilon(1+|\log\eta_\varphi|)$. The following estimate measures the cost of matching traces on the shorter arcs.

\begin{lemma}\label{CMC-gap}
Let $n\to\infty$ and $\gamma_{n,\varphi}\to0$. Bounded sequences in $\mathsf H$ have subsequences converging weakly in $H^1$ and strongly in $L^2$ on the four hemispheres to functions with a common trace. For $\int u\,d\mu=0$, $L=\Pi u$ and $w=u-L$,
\begin{equation}\label{CMC-gapest}
 \mathcal Q_*(u)\ge c\|w\|_{\mathsf H}^2-C\gamma_{n,\varphi}\|L\|_2^2 .
\end{equation}
\end{lemma}
\begin{proof}
A difference $v$ of traces from opposite sides vanishes on a subinterval of each period $J$ of length at least $\eta_\varphi|J|$. We have
\begin{equation}\label{eq:arc-trace}
 \int_J |v|^2\le C|J|(1+|\log\eta_\varphi|)\iint_{J^2}
 \frac{|v(t)-v(t')|^2}{|t-t'|^2}\,dt\,dt'.
\end{equation}
Starting with the interval on which $v$ vanishes, double its length inside $J$ until reaching $J$, shortening the last step if necessary. When $I$ grows to $I'$, Cauchy--Schwarz bounds the square of the difference between the two averages by a constant times the double integral in~\eqref{eq:arc-trace} over $I\times(I'\setminus I)$. The regions obtained at successive steps are disjoint. Summing the changes and estimating the deviation from the final mean proves~\eqref{eq:arc-trace}. Summation over $J$ and the trace theorem give $C\sqrt{\gamma_{n,\varphi}}\|u\|_{\mathsf H}$ as an $L^2$ bound for any trace difference, using a third face for two on the same side. Rellich compactness gives the first assertion.

For functions of total mean zero with common trace, extend the average evenly across the equator and the deviations from the average oddly. All extensions have mean zero. By~\eqref{eq:sphere-gap}, the quadratic form $\mathcal Q_*$ is nonnegative with kernel $E$. For a function orthogonal to $E$ the extensions are orthogonal to the first harmonics by~\eqref{CMC-low}, so $\mathcal Q_*$ controls the squared $\mathsf H$ norm with constant $2/7$. The same argument applies to two hemispheres with opposite radial coefficients.
In particular, if $z_j\perp\{1,E\}$ is bounded in $\mathsf H$ and all its weak limits have common trace, then
\begin{equation}\label{eq:gap-limit}
 \mathcal Q_*(z_j)\ge c\|z_j\|_{\mathsf H}^2-o(1).
\end{equation}
Indeed $\mathcal Q_*-c\|\cdot\|_{\mathsf H}^2$ is lower semicontinuous by strong $L^2$ convergence and is nonnegative on such limits for $0<c\le2/7$. Applying this to $w/\|w\|_{\mathsf H}$ when $w\ne0$ gives a uniform positive lower bound for the quotient.
Integration by parts gives $\mathcal Q_*(L)=0$ and the mixed term in $\mathcal Q_*(L+w)$ is
\begin{equation}\label{CMC-cross}
 -\sum_i a_i\cdot\int_{\partial D_i}w_i\,d\theta .
\end{equation}
Since $\sum_i a_i=0$, the trace estimate bounds this by $C\sqrt{\gamma_{n,\varphi}}\|L\|_2\|w\|_{\mathsf H}$. Young's inequality proves \eqref{CMC-gapest}.
\end{proof}

For a smooth conformal immersion $\widetilde f\colon\Sigma_{g,\varphi}\to S^3$ write $\mathbf H_{\widetilde f}=H_{\widetilde f}N_{\widetilde f}$, $dA_{\widetilde f}=\rho_{\widetilde f}\,d\mu$, $\rho_{\widetilde f}=\tfrac12|\nabla\widetilde f|^2$, and use $\|\cdot\|_{p,\widetilde f}$ for the induced norms. The coordinate equation of Section~\ref{sec:varifolds} and conformality give
\begin{equation}\label{CMC-eqmap}
 -\Delta_* \widetilde f=2\rho_{\widetilde f}(\widetilde f-\mathbf H_{\widetilde f}),\qquad
 \mathcal Q_*(\widetilde f)=\operatorname{Area}(\widetilde f)-8\pi .
\end{equation}
Here $\Delta_*$ denotes the Laplacian of $h_*$. The first identity holds weakly across the branch points of $y$. In this section we center with respect to $d\mu$. Applying~\eqref{eq:Fa} to the probability measure $\widetilde f_*(d\mu/8\pi)$ gives $\int\widetilde f\,d\mu=0$ after a conformal transformation. The reference immersion $f$ already satisfies this condition. Indeed, the symmetries of $f$ act on the domain by the deck rotation $y\mapsto e^{2\pi i/n}y$ and lifts of $z\mapsto\bar z,-\bar z$. Their ambient actions are a rotation through $\pm 2\pi/n$ in the first coordinate plane and the two reflections changing the signs of the last two coordinates. The deck action is the product of the two reflections over adjacent arcs of $|z|=1$. Their planes meet at angle $\pi/n$, and crossing the arcs in succession gives one turn about the simple zero $p_1$. All three symmetries preserve $h_*$, since the lifts of $\pm\bar z$ send $y$ to $1/\bar y$ up to a phase. They also permute the four faces transitively.

\begin{lemma}\label{lem:weights}
Let $Y\colon\Sigma_{g,\varphi}\to S^3$ be conformal and put $Y_0=\Pi Y$. If $\|Y-Y_0\|_{\mathsf H}\le\tau=o(1)$, the Gram matrix of the three columns of $Y_0$ on each hemisphere is $I_3+O(\tau)$ and
\begin{equation}\label{CMC-dual}
 \int|\rho_Y-1|\,|\psi|\,d\mu\le C\tau(\|\psi\|_2+\|\psi\|_{2,Y}) .
\end{equation}
If also $\|\mathbf H_Y\|_{2,Y}=o(1)$, then for every $\psi\in\mathsf H$,
\begin{equation}\label{CMC-weights}
 \|\psi\|_{4,Y}\le C\|\psi\|_{\mathsf H},\qquad
 \int|\rho_Y-1||\psi|^2\,d\mu\le C\sqrt\tau\|\psi\|_{\mathsf H}^2 .
\end{equation}
\end{lemma}
\begin{proof}
Since $|Y|=1$, the homogeneous quadratic polynomial $|Y_0|^2-|x|^2-r^2$ has $L^1$ norm $O(\tau)$ on each hemisphere. Norm equivalence gives the Gram estimate and $|\nabla Y_0|^2=2+O(\tau)$. Now
\[
 2(\rho_Y-1)=|\nabla Y_0|^2-2+
 \ip{\nabla(Y+Y_0)}{\nabla(Y-Y_0)} .
\]
Cauchy--Schwarz gives~\eqref{CMC-dual}, in particular $\|\rho_Y-1\|_1\le C\tau$. Applying it instead to $|\rho_Y-1|\,d\mu$ bounds the last integral in~\eqref{CMC-weights} by $C\sqrt\tau(\|\psi\|_{4,Y}^2+\|\psi\|_4^2)$. By~\eqref{D-eq:sobolev} and conformal invariance of the Dirichlet integral,
\[
 \|\psi\|_{4,Y}^2\le C(\|\nabla\psi\|_2^2+\|\psi\|_{2,Y}^2).
\]
Replacing $dA_Y$ by $d\mu$ in the last term and using the Sobolev inequality on the fixed hemispheres, we absorb $C\sqrt\tau\|\psi\|_{4,Y}^2$. Smooth approximation of bounded truncations gives the result for $\psi\in\mathsf H$.
\end{proof}

\begin{definition}[Harmonic correction]\label{CMC-replacement}
For $L\in E$ as in~\eqref{CMC-low}, set
\[
 B_a(z)=-\sum_i a_i\log|z-p_i|,\qquad
 V_L|_{D_i}=\varepsilon(B_a-a_i n s),\qquad Z_L=L+V_L .
\]
\end{definition}

The logarithms cancel at infinity since $\sum_i a_i=0$. On $D_i$ the difference $B_a-a_i n s$ extends harmonically over $p_i$ since $ns=|\log|P||$. The traces of $V_L$ agree. The conormal derivatives of $B_a$ cancel across each seam and the outer derivative of $s$ is $-1$. Thus
\begin{equation}\label{eq:correction-pair}
 \int\ip{\nabla V_L}{\nabla w}\,d\mu
 =\sum_i a_i\cdot\int_{\partial D_i}w_i\,d\theta,\qquad
 (-\Delta_*-2)Z_L=-2V_L .
\end{equation}
The first identity holds for all $w\in\mathsf H$ by removing disks of vanishing capacity about the branch points. The second follows weakly by~\eqref{CMC-cross}.

\subsubsection{Energy comparison with a CMC immersion}\label{CMC-comparison}
For the comparison in a fixed class, let $\widetilde f^*g_{S^3}=e h$, $u=\widetilde f-f$, $H=H_f$, $N=N_f$, $S=\mathrm{II}_f^\circ$ and $T=\mathbf H_{\widetilde f}-HN$. We raise indices with $h$ and write
\[
 \mathcal Q_f(u)=\int\big(\tfrac12|du|_h^2-|u|^2\big)\,dA_h .
\]

\begin{lemma}\label{CMC-common}
For a CMC immersion $f$ and any immersion $\widetilde f$ conformal for $h$, with all integrals taken against $dA_h$,
\begin{equation}\label{CMC-identity}
\begin{split}
 \mathcal W(\widetilde f)-\mathcal W(f)
  ={}&\int e|T|^2+\mathcal Q_f(u)+2H\int(e-1)N\cdot u\\
 &-\frac{H^2}{2}\int|du|_h^2
  -\frac H2\int S^{ij}\partial_i u\cdot\partial_j u .
\end{split}
\end{equation}
\end{lemma}
\begin{proof}
Expand the square and integrate $\Delta_h\widetilde f=2e(\mathbf H_{\widetilde f}-\widetilde f)$ against $HN$. The difference of energies less $\int e|T|^2$ is
\[
 (1-H^2)\int(e-1)+2H\int eN\cdot u+
 H\int\mathrm{II}^{ij}\partial_i f\cdot\partial_j u .
\]
Taking the trace and the contraction with $S$ in $(df+du)^\top(df+du)=eh$ gives
\[
 e-1=\ip{df}{du}_h+\tfrac12|du|_h^2,\qquad
 2S^{ij}\partial_i f\cdot\partial_j u=-S^{ij}\partial_i u\cdot\partial_j u .
\]
Substitute $\mathrm{II}=Hh+S$ and integrate by parts using $2f\cdot u=-|u|^2$ to obtain $\int\ip{df}{du}_h=-\int(2HN\cdot u+|u|^2)$. This proves~\eqref{CMC-identity}.
\end{proof}

\subsubsection{The difference of the area densities}\label{sec:area-difference}
The comparison in~\eqref{CMC-identity} requires an estimate for the difference of the area densities that remains uniform as the immersions approach one another.

For $\|\widetilde f-f\|_{\mathsf H}\le d\le1$ with $d>0$, set $v=(\widetilde f-f)/d$, $L=\Pi v$ and $w=v-L$. Put $f_0=\Pi f$ and $\eta=f-f_0$, and suppose $\|\eta\|_{\mathsf H}\le\tau$. Since $2f\cdot v+d|v|^2=0$, the quadratic polynomial $2f_0\cdot L+d|L|^2$ has $L^1$ norm at most $C(\tau+\|w\|_{\mathsf H})$ on each hemisphere. Write this polynomial as $\xi^\top A\xi$ with $\xi=(x,r)$ and $A$ symmetric. By equivalence of norms, $|A|\le C(\tau+\|w\|_{\mathsf H})$. Since the tangent projection on the unit sphere is $I-\xi\xi^\top$, the sum of the first two terms on the right below equals $\tfrac12(\tr A-\xi^\top A\xi)$ and satisfies the same bound.
\begin{equation}\label{eq:density-difference}
\begin{split}
 \frac{\rho_{\widetilde f}-\rho_f}{d}
 ={}&\ip{\nabla f_0}{\nabla L}+\tfrac d2|\nabla L|^2+
 \ip{\nabla\eta}{\nabla L}\\
 &+\tfrac12\ip{\nabla f+\nabla \widetilde f+d\nabla L}{\nabla w}.
\end{split}
\end{equation}
By Cauchy--Schwarz,
\begin{equation}\label{eq:density-test}
 \int\frac{|\rho_{\widetilde f}-\rho_f|}{d}|\psi|\,d\mu
 \le C(\tau+\|w\|_{\mathsf H})
 (\|\psi\|_2+\|\psi\|_{2,f}+\|\psi\|_{2,\widetilde f}).
\end{equation}

\subsection{Comparison on compact parameter intervals}\label{sec:constrained}
On compact intervals conformality fixes the angle between the limiting hemispheres. Its linearization then determines the difference of the immersions up to an infinitesimal rotation.

\begin{proposition}\label{thm:constrained}
For every compact interval $I\subset(0,\pi/2)$ there is a $g_I$ such that the conclusion of Theorem~\ref{thm:prescribed} holds for $g\ge g_I$ and $\varphi\in I$.
\end{proposition}

All estimates below are uniform for $\varphi\in I$ and $n$ large. With $W_1$ as in \eqref{C-eq:entropy}, Charlton-Heller-Heller-Traizet~\cite[Sections~6.2--6.3]{CHHT} give
\begin{equation}\label{CMC-energy}
 |H_f|\le C\varepsilon,\qquad
 \mathcal W(f)=8\pi-4\pi \varepsilon W_1(\varphi)+O(\varepsilon^2)\le 8\pi-c_I \varepsilon .
\end{equation}
Here $c_I>0$ since $W_1$ is positive on $I$ and the expansion in $\varepsilon/2$ is uniform there.

\begin{lemma}\label{CMC-compact}
Suppose $\int \widetilde f\,d\mu=0$ and $\mathcal W(\widetilde f)\le\mathcal W(f)+o(\varepsilon)$. Writing $\widetilde f_0=\Pi \widetilde f$ we have
\begin{equation}\label{CMC-est0}
 \|\widetilde f-\widetilde f_0\|_{\mathsf H}+\|\mathbf H_{\widetilde f}\|_{2,\widetilde f}+\|\rho_{\widetilde f}-1\|_1\le C\sqrt \varepsilon .
\end{equation}
\end{lemma}
\begin{proof}
By~\eqref{CMC-energy} and~\eqref{CMC-eqmap},
$\mathcal Q_*(\widetilde f)+\|\mathbf H_{\widetilde f}\|_{2,\widetilde f}^2\le-\tfrac12 c_I\varepsilon$.
Apply~\eqref{CMC-gapest} with $\gamma_{n,\varphi}=O_I(\varepsilon)$ and $\|\widetilde f_0\|_2^2\le8\pi$, then Lemma~\ref{lem:weights} with $\tau=C\sqrt\varepsilon$.
\end{proof}

\subsubsection{Conformality on one period}\label{CMC-cell}
On each face of the quotient the harmonic function $B_a-a_i n s$ has uniformly bounded supremum and Dirichlet energy for bounded coefficients and $\varphi\in I$. Pullback multiplies the energy by $n$, hence~\eqref{eq:correction-pair} gives
\begin{equation}\label{CMC-Z}
 \|Z_L-L\|_\infty\le C\varepsilon,\quad
 \|Z_L-L\|_{\mathsf H}\le C\sqrt \varepsilon,\quad
 \|(-\Delta_*-2)Z_L\|_\infty\le C\varepsilon .
\end{equation}

\begin{lemma}\label{CMC-testing}
Let $\widetilde f$ satisfy the hypotheses of Lemma~\ref{CMC-compact}. Suppose $Y$ is bounded in $\mathsf H$ along a sequence $n\to\infty$ and for all $\psi\in\mathsf H$
\begin{equation}\label{CMC-test}
 \left|\int\ip{\nabla Y}{\nabla\psi}\,d\mu\right|
 \le C\big(\|\psi\|_2+\|\psi\|_{2,f}+\|\psi\|_{2,\widetilde f}\big)+o(1)\|\psi\|_{\mathsf H}.
\end{equation}
Then a subsequence converges strongly in $H^1$ on the four hemispheres. For every fixed $R$, $\int_{\mathcal B_R}|\nabla Y|^2\,d\mu=o(1)$ along the full sequence.
\end{lemma}
\begin{proof}
By Lemma~\ref{CMC-gap} a weak limit $Y_\infty$ has common trace and hence belongs to $\mathsf H$ for every $n$. Test~\eqref{CMC-test} with $\psi=Y-Y_\infty$. The right hand side tends to zero by strong $L^2$ convergence and~\eqref{CMC-weights}. Since $\int\ip{\nabla Y_\infty}{\nabla\psi}\,d\mu\to0$ by weak convergence, $\|\nabla\psi\|_2\to0$. Absolute continuity of the integral gives the assertion on $\mathcal B_R$ along this subsequence, and the same argument applies to every subsequence.
\end{proof}

Set $Z=Z_{\widetilde f_0}$. Subtracting $-\Delta_*Z$ from~\eqref{CMC-eqmap} gives
\[
 -\Delta_*(\widetilde f-Z)=2(\widetilde f-Z)+2(\rho_{\widetilde f}-1)\widetilde f
 -2\rho_{\widetilde f}\mathbf H_{\widetilde f}+(\Delta_*+2)Z .
\]
By~\eqref{CMC-est0},~\eqref{CMC-Z} and~\eqref{CMC-dual}, $Y=(\widetilde f-Z)/\sqrt\varepsilon$ satisfies~\eqref{CMC-test}. Lemma~\ref{CMC-testing} therefore gives
\begin{equation}\label{CMC-core}
 \int_{\mathcal B_R}|\nabla(\widetilde f-Z_{\widetilde f_0})|^2\,d\mu=o(\varepsilon).
\end{equation}

\label{CMC-differential}We now express conformality on each lift of a disk in the quotient sphere. Pass to a subsequence on which $\varphi$ and the coefficients of $\widetilde f_0$ converge, and denote the limiting data again by $\varphi,U,a_i$. By Lemma~\ref{CMC-compact},
\begin{equation}\label{CMC-orth}
 U^\top U=I_2,\qquad U^\top a_i=0,\qquad |a_i|=1,\qquad \sum_i a_i=0 .
\end{equation}
Write $b_U(\theta)=U(-\sin\theta,\cos\theta)^\top$. On a simply connected coordinate disk compactly contained in the limiting punctured sphere choose a branch of $\log P$ and write
$y=\exp(\varepsilon\log P+2\pi i k/n)$, $0\le k<n$. In the $z$-coordinate, $2\partial Z_{\widetilde f_0}/\varepsilon$ differs by $o(1)$ from the differential
\begin{equation}\label{CMC-diff}
 \Omega(U,a;\theta)=-\sum_i(a_i+i\sigma_i b_U(\theta))\,\frac{d z}{z-p_i},
 \qquad \theta=2\pi k/n .
\end{equation}
The error is uniform on compact subsets and in $k$. Indeed the chosen logarithms may be taken uniformly bounded there. We have $d\arg y=\varepsilon\operatorname{Im}d\log P$ there, $\operatorname{sech}s=1+O(\varepsilon^2)$, and $\tanh s-s=O(\varepsilon^3)$ with the same orders for their first $z$-derivatives.
Every such disk with compact closure lies over $s\le R\varepsilon$ for some fixed $R$. Write $\widetilde f_k$ for the restriction to sheet $k$ over such a disk $D$. Conformal invariance of the Dirichlet integral and \eqref{CMC-core} give
\[
 \frac1n\sum_{k=0}^{n-1}\left\|\frac{2\partial \widetilde f_k}{\varepsilon}
 -\Omega(U,a;2\pi k/n)\right\|_{L^2(D)}^2
 \le \frac C{n\varepsilon^2}\int_{\mathcal B_R}|\nabla(\widetilde f-Z_{\widetilde f_0})|^2\,d\mu+o(1)=o(1).
\]
Products therefore converge in averaged $L^1$. Since $\partial \widetilde f\cdot\partial \widetilde f=0$ for the complex bilinear product, the Riemann sums for the absolute value of $\Omega\cdot\Omega$ give
\begin{equation}\label{CMC-null}
 \Omega(U,a;\theta)\cdot\Omega(U,a;\theta)=0
\end{equation}
for every $\theta$. The same argument applies to products of two rescaled differentials provided each differential satisfies the $L^2$ estimate above.

\begin{lemma}\label{CMC-angles}
Under \eqref{CMC-orth} and \eqref{CMC-null}, either $a_i=\sigma_i a$ for a unit vector $a$, or
\begin{equation}\label{CMC-angle}
 a_3=-a_1,\qquad a_4=-a_2,\qquad a_1\cdot a_2=\cos(2\varphi).
\end{equation}
Only \eqref{CMC-angle} can occur for the competitors in Lemma~\ref{CMC-compact}.
\end{lemma}
\begin{proof}
Four unit vectors of sum zero in a plane form opposite pairs. Indeed, two unit vectors with nonzero sum are determined up to order by this sum. Apply this to $a_1,a_2$ and $-a_3,-a_4$. If the sum is zero they are already paired. If two opposite vectors have opposite signs $\sigma_i$, their residues in \eqref{CMC-diff} are opposite. The other two residues are then also opposite. Nullity forces the two resulting null vectors to be orthogonal. Taking both indices of sign $+1$ shows that the corresponding unit vectors have inner product one. This gives $a_i=\sigma_i a$.

In the other pairing put $D=a_1\cdot a_2$. The simple pole condition at $p_1$ in \eqref{CMC-null} reads
\begin{equation}\label{CMC-pole}
 \frac{D+1}{p_1-p_2}-\frac1{p_1}+\frac{1-D}{p_1+p_2}=0 .
\end{equation}
Thus $D=-(p_1^2+p_2^2)/(2p_1p_2)=\cos(2\varphi)$.

In the first case the limiting radial part is the pullback of a spherical coordinate. The contribution of these limiting coefficients to \eqref{CMC-cross} vanishes exactly, since each inside trace is paired with an outside trace. For the actual coefficients subtract $\sigma_i a$ from each $a_i$ in \eqref{CMC-cross}. The differences sum to zero and tend to zero. The trace estimate thus bounds the remaining term by $o(\sqrt \varepsilon)\|\widetilde f-\widetilde f_0\|_{\mathsf H}$. Lemma~\ref{CMC-gap} on the orthogonal complement gives $\mathcal Q_*(\widetilde f)\ge-o(\varepsilon)$, contradicting \eqref{CMC-energy} and \eqref{CMC-eqmap}.
\end{proof}

Apply this argument to both $f$ and $\widetilde f$. The two columns of $U$ together with $a_1,a_2$ have the same limiting Gram matrix for both immersions. It is nonsingular since $\sin(2\varphi)>0$. Thus the limiting systems agree up to an element of $O(4)$. Minimize $\|\widetilde f-f\|_2$ over this group acting on $\widetilde f$. Then
\begin{equation}\label{CMC-aligned}
 \|\widetilde f-f\|_{\mathsf H}\to0,\qquad
 \int(\widetilde f-f)\cdot Kf\,d\mu=0\quad(K^\top=-K).
\end{equation}
Indeed, the minimum tends to zero by the Gram matrix argument. Equation~\eqref{CMC-est0} gives convergence in $\mathsf H$ since all norms on $E$ are equivalent. Differentiating the squared distance gives orthogonality. When the limiting columns span only a three-plane we minimize in the component of $O(4)$ containing the chosen identification of the limiting frames. The action on three independent columns determines the fourth in that component, so the minimizing isometries converge to this identification.

\subsubsection{Estimates for the CMC immersion}\label{CMC-estimates}
We first estimate the change from $\mathcal Q_*$ to $\mathcal Q_f$, then bound $\kappa=|S|_h$ away from the equator.

\begin{lemma}\label{CMC-Qf}
Let $f=f^g_\varphi$ and $f_0=\Pi f$. Suppose
\[
 \|f-f_0\|_{\mathsf H}+|H|\le C\tau,\qquad
 | \operatorname{Area}(f)-8\pi|\le C\tau^2,\qquad \tau\to0 .
\]
For $\|u\|_{\mathsf H}\le1$ and $w=u-\Pi u$,
\begin{equation}\label{eq:measure-comparison}
 |\mathcal Q_f(u)-\mathcal Q_*(u)|
 \le C\big(\tau^2+\tau\|w\|_{\mathsf H}+\sqrt\tau\|w\|_{\mathsf H}^2\big).
\end{equation}
In particular, on compact parameter intervals, if $\int u\,d\mu=0$ then
$\mathcal Q_f(u)\ge c\|w\|_{\mathsf H}^2-C\varepsilon$.
\end{lemma}
\begin{proof}
Put $\zeta=\rho_f-1$. By Lemma~\ref{lem:weights}, $\int|\zeta|\,|\psi|\dd\mu\le C\tau\|\psi\|_{\mathsf H}$. We first show
\begin{equation}\label{CMC-mom}
 \left|\int\zeta |L|^2\dd\mu\right|\le C\tau^2\|L\|_2^2\quad (L\in E).
\end{equation}
Testing~\eqref{CMC-eqmap} against $x_j$ and using $-\Delta_*x_j=2x_j$ gives
$\int\zeta f x_j\dd\mu=H\int\rho_f N x_j\dd\mu$.
For the columns $U_i$ of the horizontal coefficient of $f_0$,
\[
 U_i=x_i f_0+df_0(\nabla x_i),\qquad
 N\cdot\big(x_i f+df(\nabla x_i)\big)=0 .
\]
Since $|U_i\cdot N|\le |f-f_0|+|\nabla(f-f_0)|$, we obtain $\int |U_i\cdot N|\dd\mu\le C\|f-f_0\|_{\mathsf H}=O(\tau)$. Replacing $d\mu$ by $\rho_f\,d\mu$ changes the integral by at most $|U_i|\|\zeta\|_1=O(\tau)$. Pair the identity for $\int\zeta f x_j\dd\mu$ with $U_i$ and replace $f$ on the left by $f_0$ using~\eqref{CMC-dual}. This gives $\int\zeta (U_i\cdot f_0)x_j\dd\mu=O(\tau^2)$. The deck rotation preserves each face, $\zeta$, $r$ and $\dd\mu$, and rotates $x$ through $2\pi/n$. Hence $\int_{D_k}\zeta r x\dd\mu=0$ on each face $D_k$. Since $|f|=1$ and $\|f-f_0\|_2=O(\tau)$, the Gram matrix of the $U_i$ is $I+O(\tau)$ as in Lemma~\ref{lem:weights}. Hence the $x_i x_j$ moments are $O(\tau^2)$. The four $r^2$ moments agree by symmetry and $r^2=1-|x|^2$, proving~\eqref{CMC-mom}.
Expanding $|u|^2=|\Pi u+w|^2$, estimate the pure projection by~\eqref{CMC-mom}, the mixed term by~\eqref{CMC-dual} and the remainder by~\eqref{CMC-weights}. This proves~\eqref{eq:measure-comparison}. On compact intervals take $\tau=\sqrt\varepsilon$ by~\eqref{CMC-energy} and~\eqref{CMC-est0}, and use Young's inequality in~\eqref{CMC-gapest}.
\end{proof}

\begin{lemma}\label{CMC-curv}
There are $C,R_0$ independent of $n$ such that
\begin{equation}\label{CMC-decay}
 \varepsilon\kappa\le C,\qquad
 \sup_{\{s\ge R\varepsilon\}}\varepsilon\kappa\le C e^{-(R-R_0)/2}\quad(R\ge R_0),
 \qquad \int \varepsilon\kappa\,d\mu\le C\varepsilon .
\end{equation}
\end{lemma}
\begin{proof}
We first bound the curvature on $\mathcal B_R$ for fixed $R$. Set
\[
 D(z)=(z^2-e^{2i\varphi})(z^2-e^{-2i\varphi}),\qquad
 K_R=\{e^{-R}\le |P(z)|\le e^R\}.
\]
We use the Scherk parametrization of Section~\ref{B-sub:reference} at angle $\varphi$. Over $K_R$ the metric $n^2 h$ is asymptotic in $C^\infty$ to the Scherk metric with length factor
\[
 \ell(z)=\frac{2\sin(2\varphi)(1+|z|^2)}{|D(z)|}
\]
in the coordinate $z$, with Gauss map $z$. Charlton-Heller-Heller-Traizet~\cite[proof of Proposition~19(5) and Remark~6]{CHHT} compute the differential with respect to $t$. Multiplication by $nt\to1/2$ gives the factor above and period $2\pi$. For each limiting angle, cover $K_{R+1}$ by finitely many disks joined to the base point in the punctured sphere. The same disks cover $K_R$ at nearby angles. Smooth dependence of the frame and of the Iwasawa splitting gives convergence with all derivatives, uniformly on $I$ by compactness. The deck action identifies all lifts.

By the Gauss equation $(\varepsilon\kappa)^2=2\big((1+H^2)/n^2-K_{n^2h}\big)$. Smooth convergence of the rescaled metric therefore bounds $\varepsilon\kappa$ on $\mathcal B_R$. On its boundary the length factor in the variable $y$ or $1/y$ is bounded above and below, since $d\log P=4i z\sin(2\varphi)\,d z/D(z)$ has no zero there. Furthermore,
\[
 \frac1n\int_{\mathcal B_R} \kappa^2\,dA_f
 =\int_{K_R}\frac{8\,d^2z}{(1+|z|^2)^2}+o(1),\qquad
 \frac1n\int \kappa^2\,dA_f=\frac{2\mathcal W(f)+8\pi(g-1)}n\longrightarrow8\pi .
\]
These are the Gauss map calculation of Section~\ref{C-sub:localcount} restricted to $K_R$ and the mass formula following Definition~\ref{def:curvmeasure}. The omitted disks have radii $O_I(e^{-R})$ around the four punctures in the $z$-sphere, so the first integral tends uniformly to $8\pi$. Fix $R_0$ so that on each remaining disk $\int \kappa^2\,dA_f/(2n)\le\pi/4$ for large $n$.

On one of the disks let $\zeta=y$ or $1/y$, $b=e^{-R_0/n}$, $h=\lambda^2|d\zeta|^2$, and $q\,d\zeta^2$ be the Hopf differential. It is holomorphic by Codazzi. The deck rotation preserves the normal, being a rotation preserving the orientations of the domain and target. Thus $q(\omega\zeta)\omega^2=q(\zeta)$ for $\omega=e^{2\pi i/n}$. The boundary estimate and the maximum principle give
\begin{equation}\label{CMC-hopf}
 |q(\zeta)|\le Cn|\zeta/b|^{n-2},\qquad \kappa=C_0|q|\lambda^{-2},
\end{equation}
where $C_0$ is the constant determined by the convention for $q$.

It remains to give a uniform lower bound for $\lambda$. The deck symmetry gives $u=-\log\lambda=U(w)$ for $w=(\zeta/b)^n$. By the Gauss equation,
\[
 -\Delta_{\R^2}u=(\kappa^2/2-1-H^2)\lambda^2\le \kappa^2\lambda^2/2 .
\]
If $\gamma=n^{-1}w_*(\kappa^2\,dA_f/2)$, the disk Green formula gives
\[
 U(w)\le C+P_\gamma(w),\qquad
 P_\gamma(w)=\int_{\mathbb D}G_{\mathbb D}(w,a)\,d\gamma(a),\qquad
 G_{\mathbb D}(w,a)=\frac1{2\pi}\log\left|\frac{1-\bar a w}{w-a}\right| .
\]
Indeed the sum of the Green kernels over the $n$ rotations of a pole in the $\zeta$-disk is $G_{\mathbb D}$ at the corresponding quotient points, by $\prod_{k=0}^{n-1}(Z-\omega^k a)=Z^n-a^n$. Averaging over the rotations gives the factor $1/n$ in $\gamma$. For $m=\gamma(\mathbb D)\le\pi/4$, Jensen's inequality gives, when $m>0$,
\[
 e^{8P_\gamma(w)}\le \frac1m\int_{\mathbb D}
 (2/|w-a|)^{4m/\pi}\,d\gamma(a).
\]
The integral of the right hand side is bounded independently of $n$, since $4m/\pi\le1$. The case $m=0$ is immediate. By \eqref{CMC-hopf} and change of variables,
\[
 \frac{d\gamma}{d^2w}\le C |w|^{-2/n} e^{2U(w)} .
\]
The first factor is bounded in $L^4$ for $n\ge5$ and the second by the exponential estimate. Thus the density is bounded in $L^2$, and Cauchy-Schwarz in the Green formula bounds $\sup U$. This proves $\lambda\ge c>0$. Now $|\zeta/b|^{n-2}=e^{-(n-2)(s-R_0/n)}$, giving the second bound of \eqref{CMC-decay}. Integration against $\operatorname{sech}^2s\,ds\,d\theta$ gives the last one.
\end{proof}

\subsubsection{The normalized difference of the immersions}\label{CMC-normalized}
To estimate the normalized difference on $\mathcal B_R$, let $n\to\infty$, assume the hypotheses of Lemma~\ref{CMC-compact} and choose $d\to0$ with $0<d$ and $\|\widetilde f-f\|_{\mathsf H}\le d$. Set
\[
 v=(\widetilde f-f)/d,\qquad L=\Pi v,\qquad w=v-L,\qquad
 \beta^2=\varepsilon+\|w\|_{\mathsf H}^2 .
\]
Then $\int v\,d\mu=0$ and $\|v\|_{\mathsf H}\le1$.

\begin{lemma}\label{CMC-diffcore}
If $\big(\mathcal W(\widetilde f)-\mathcal W(f)\big)_+=o(\varepsilon d^2)$, then
\begin{equation}\label{CMC-relative}
 \|w\|_{\mathsf H}^2+\frac{\|\mathbf H_{\widetilde f}-HN\|_{2,\widetilde f}^2}{d^2}\le C\varepsilon,\qquad
 \int_{\mathcal B_R}|\nabla(v-Z_L)|^2\,d\mu=o(\varepsilon)
\end{equation}
for every fixed $R$.
\end{lemma}
\begin{proof}
Put $J=\|\mathbf H_{\widetilde f}-HN\|_{2,\widetilde f}/d$. Divide~\eqref{CMC-identity} by $d^2$. Since $2(e-1)=\ip{d\widetilde f+df}{du}_h$, Cauchy--Schwarz and~\eqref{CMC-weights} give $\int|e-1||u|\,dA_f\le C\|\nabla u\|_2(\|u\|_{2,f}+\|u\|_{2,\widetilde f})\le Cd^2$. Applying Lemma~\ref{CMC-Qf} by homogeneity yields
\begin{equation}\label{CMC-beta}
 J^2+c\|w\|_{\mathsf H}^2\le C\varepsilon+C\int \varepsilon\kappa|\nabla v|^2\,d\mu.
\end{equation}
The last integral is $O(\varepsilon+\|w\|_{\mathsf H}^2)$ by Lemma~\ref{CMC-curv} and $|\nabla L|\le C$. Thus $J\le C\beta$.

We verify \eqref{CMC-test} for $Y=(v-Z_L)/\beta$, bounded in $\mathsf H$ by \eqref{CMC-Z} and $\beta\ge\sqrt\varepsilon$. Subtract the equations \eqref{CMC-eqmap} to obtain
\begin{equation}\label{CMC-eqdiff}
\begin{split}
 -\Delta_* v={}&2\rho_f v+
 2\frac{\rho_{\widetilde f}-\rho_f}{d}(\widetilde f-HN)\\
 &-2\rho_{\widetilde f}\frac{\mathbf H_{\widetilde f}-HN}{d}.
\end{split}
\end{equation}
The pairing of $2\rho_f v-2Z_L$ with $\psi$ is bounded by $C\beta(\|\psi\|_2+\|\psi\|_{2,f})$. Indeed write $\rho_f v-Z_L=\rho_f w+(\rho_f-1)L+L-Z_L$ and use \eqref{CMC-dual}. The pairing of the mean curvature difference is bounded by $2J\|\psi\|_{2,\widetilde f}$.
For the middle term apply~\eqref{eq:density-test} with $\tau=C\sqrt\varepsilon$ by~\eqref{CMC-est0}. Subtracting $-\Delta_* Z_L$ in~\eqref{CMC-eqdiff} and dividing by $\beta$ gives~\eqref{CMC-test}.
Lemma~\ref{CMC-testing} gives $\int_{\mathcal B_R}|\nabla Y|^2\,d\mu=o(1)$ for fixed $R$. By \eqref{CMC-decay}, first taking the limit in $n$ and then letting $R\to\infty$, we obtain
\[
 \int \varepsilon\kappa|\nabla Y|^2\,d\mu=o(1).
\]
Also $\int \varepsilon\kappa|\nabla Z_L|^2\,d\mu\le C\varepsilon$ by \eqref{CMC-Z}, the bounded gradient of $L$ and \eqref{CMC-decay}. Substituting $v=Z_L+\beta Y$ into \eqref{CMC-beta} yields
\[
 J^2+c\|w\|_{\mathsf H}^2\le C\varepsilon+o(1)\beta^2.
\]
Absorption gives $\beta^2=O(\varepsilon)$ and proves \eqref{CMC-relative}.
\end{proof}

\begin{proof}[Proof of Proposition~\ref{thm:constrained}]
If the proposition fails, M\"obius invariance gives a sequence $n\to\infty$, $\varphi\in I$ and competitors with $\mathcal W(\widetilde f)\le\mathcal W(f)$ such that $\widetilde f\ne A\circ f$ for every M\"obius transformation $A$ of $S^3$. Centering and alignment in~\eqref{CMC-aligned} only postcompose $\widetilde f$ with such transformations. Thus $d=\|\widetilde f-f\|_{\mathsf H}$ is positive and tends to zero. Lemma~\ref{CMC-diffcore} applies.
Pass to limits of $\varphi$ and the coefficients of $f_0$ and $L$, writing $(U,a)$ and $(V,b)$ for the limiting coefficients. By \eqref{CMC-relative}, $v$ converges strongly in $H^1$ on each hemisphere to $Vx+b_i r$, with total $\mathsf H$ norm one. The first coefficients satisfy \eqref{CMC-orth} and \eqref{CMC-angle}. The identity $2f\cdot v+d|v|^2=0$ gives
\begin{equation}\label{CMC-linear}
 U^\top V+V^\top U=0,\qquad
 U^\top b_i+V^\top a_i=0,\qquad a_i\cdot b_i=0,\qquad\sum_i b_i=0 .
\end{equation}
Subtract the two conformality equations and divide by $d$. This gives
\[
 2\partial f\cdot\partial v+d\,\partial v\cdot\partial v=0 .
\]
By \eqref{CMC-core} for $f$, \eqref{CMC-relative} for $v$ and the averaged product estimate following \eqref{CMC-diff}, the limiting differentials obey
\begin{equation}\label{CMC-polar}
 \Omega(U,a;\theta)\cdot\Omega(V,b;\theta)=0 .
\end{equation}

By \eqref{CMC-linear} the skew matrix $K=VU^\top-UV^\top-U(U^\top V)U^\top$ satisfies $KU=V$. Subtract the infinitesimal rotation $(KU,Ka)$ from $(V,b)$. This preserves \eqref{CMC-linear} and \eqref{CMC-polar} by skew symmetry. We may now take $V=0$. All $b_i$ lie in the plane perpendicular to $\operatorname{im}U$ and satisfy $b_i\perp a_i$. Since $a_1,a_2$ are independent, $b_1+b_3=-(b_2+b_4)$ lies in the intersection of two distinct lines. Thus $b_3=-b_1$ and $b_4=-b_2$.
The simple pole at $p_1$ in \eqref{CMC-polar} is the linearization of \eqref{CMC-pole}. It gives
\[
 \left(\frac1{p_1-p_2}-\frac1{p_1+p_2}\right)
 (b_1\cdot a_2+a_1\cdot b_2)=0.
\]
The prefactor is nonzero. The map taking $a_1,a_2$ to $b_1,b_2$ is therefore skew on their plane. Restoring the first rotation, the limiting field is $K_0(Ux+a_i r)$ for a single skew matrix $K_0$. But \eqref{CMC-aligned} divided by $d$, with $K=K_0$, says that this field has zero squared $L^2$ norm. This contradicts its unit $\mathsf H$ norm.
\end{proof}

\subsection{Conformal parameter and energy of the CMC family}\label{sec:parameter}
The modulus of the elliptic double cover branched over $p_1,\ldots,p_4$ determines the cylinder length. We use it to estimate the CMC energy and its derivative.

\subsubsection{The rectangular modulus}
On the quotient sphere of~\eqref{CMC-curve} consider the quadratic differential
\begin{equation}\label{eq:rectangle-q}
 q=\frac{dz^2}{(z^2-e^{2i\varphi})(z^2-e^{-2i\varphi})}.
\end{equation}
By the Schwarz-Christoffel formula $\int\sqrt q$ maps the unit disk to a rectangle. On $z=e^{i\theta}$ one has
\[
 q=-\frac{d\theta^2}{2(\cos 2\theta-\cos 2\varphi)} .
\]
Write $K$ for the complete elliptic integral
\[
 K(k)=\int_0^{\pi/2}\frac{du}{\sqrt{1-k^2\sin^2u}} .
\]
The substitutions $\cos\theta=\cos\varphi\sin v$ and $\sin\theta=-\sin\varphi\sin v$ give the lengths $K(\cos\varphi)$ and $K(\sin\varphi)$ of the arcs $p_1p_2$ and $p_2p_3$ in the metric $|q|$, respectively. Taking the first side horizontal gives the modulus $ib$ with
\[
 b=b(\varphi)=\frac{K(\sin\varphi)}{K(\cos\varphi)} .
\]
Since $K'(k)>0$ for $0<k<1$, we have $b'(\varphi)>0$. Interchanging the sides replaces $b$ by $1/b$.

\begin{definition}\label{def:domains}
For $b=b(\varphi)$ write $X_b=\Sigma_{g,\varphi}$ and $f_b=f^g_\varphi$. The degree $n$ map in~\eqref{CMC-curve} identifies $X_b$ with the branched cover of
\[
 \big(\mathbb C/(2\mathbb Z+2ib\mathbb Z)\big)/\{\pm1\}
\]
with monodromies $1,-1,1,-1$ in $\mathbb Z/n\mathbb Z$ at the images of $0,1,1+ib,ib$, respectively.
\end{definition}

The map $\varphi\mapsto b(\varphi)$ takes $(0,\pi/2)$ onto $(0,\infty)$ and $b(\pi/4)=1$. Put $\varphi'=\pi/2-\varphi$. Writing $P_\varphi$ for the rational function in~\eqref{CMC-curve}, we have $P_{\varphi'}(iz)=1/P_\varphi(z)$. Hence
\[
 \iota\colon X_b\longrightarrow X_{1/b},\qquad (z,y)\longmapsto(iz,1/y)
\]
is a biholomorphism. The Willmore energies at the two angles agree, as observed in~\cite[proof of Proposition~36]{CHHT}. Indeed, in the notation of~\cite[Proposition~18(1)--(2)]{CHHT}, the constant Fourier coefficients satisfy
\[
 x_{2,0}(t,\varphi')=-x_{3,0}(t,\varphi),\qquad
 x_{3,0}(t,\varphi')=-x_{2,0}(t,\varphi).
\]
The same symmetries preserve $\mathcal K=\sum_j x_j^2$, since it is constant in the spectral parameter. Thus $t\sqrt{\mathcal K}=1/(2n)$ selects the same small $t$ at both angles. The expression $\cos\varphi\,x_{2,0}-\sin\varphi\,x_{3,0}$ is unchanged, so~\cite[Proposition~19(2)]{CHHT} gives $\mathcal W(f_b)=\mathcal W(f_{1/b})$.

It therefore suffices to prove Theorem~\ref{thm:prescribed} for $b\ge1$. Indeed, if $b<1$ and $\mathcal W(\widetilde f)\le\mathcal W(f_b)$, then both $\widetilde f\circ\iota^{-1}$ and $f_b\circ\iota^{-1}$ have energy at most $\mathcal W(f_{1/b})$. By the theorem at $1/b$ each is a M\"obius transform of $f_{1/b}$. Composing with $\iota$ gives $\widetilde f=A\circ f_b$ for some M\"obius transformation $A$ of $S^3$.

\subsubsection{The Hopf differential}
The symmetries of $f_b$ diagonalize the trace-free second fundamental form in the flat coordinate for every $b$.

\begin{lemma}\label{lem:rect-hopf}
Let $\pi_z\colon\Sigma_{g,\varphi}\to\mathbb{CP}^1$ be the projection to the $z$-sphere in~\eqref{CMC-curve}. For some real constant $c_{g,\varphi}$,
\[
 \mathrm{II}_{f_b}^{\circ}=c_{g,\varphi}\operatorname{Re}(\pi_z^*q),
\]
where $q$ is given by~\eqref{eq:rectangle-q}.
\end{lemma}
\begin{proof}
The holomorphic Hopf differential is invariant under the deck group and hence descends away from the branch values. Near the point over $p_i$ write it as $Q(\zeta)\,d\zeta^2$ in a coordinate with $\zeta^n=z-p_i$. For a primitive $n$th root of unity $\omega$ we have $Q(\omega\zeta)\omega^2=Q(\zeta)$. Thus any nonzero Taylor coefficient of degree $m$ satisfies $n\mid(m+2)$. In particular $Q$ vanishes to order at least $n-2$, so the descended differential has at most a simple pole at $p_i$ for every $\varphi$. The quotient by $q$ is holomorphic on the sphere, hence constant. By reflection across the real axis this constant is real. For $H\ne0$ the mean curvature vector determines the normal up to a fixed sign, and at the minimal member the assertion follows by continuity.
\end{proof}

\subsubsection{Uniform expansion of the CMC energy}\label{sec:fam}
As $b\to\infty$ the leading coefficient of $8\pi-\mathcal W(f_b)$ tends to zero. We retain its angular dependence in the estimates for the Taylor remainder and its derivative. With $W_1$ as in~\eqref{C-eq:entropy}, set
\[
 E_g(b)=\mathcal W(f_b),\qquad
 \alpha=\pi/2-\varphi,\qquad b=\frac{K(\cos\alpha)}{K(\sin\alpha)},
 \qquad h(b)=W_1(\alpha(b)).
\]
\begin{theorem}\label{thm:uniform}
For sufficiently large $n$ and all $1\le b<t\le\infty$, with $h(\infty)=0$ and $E_g(\infty)=8\pi$,
\begin{equation}\label{eq:diff}
 \left|\frac{n(E_g(t)-E_g(b))}{4\pi(h(b)-h(t))}-1\right|
 \le\frac{C}{n^2(1+b)} .
\end{equation}
\end{theorem}

\begin{proposition}\label{prop:zeta}
For all sufficiently large $n$ set $Z_n=\sum_{j\ge1}\zeta(2j+1)n^{-2j}$. Uniformly as $\alpha\downarrow0$,
\begin{equation}\label{eq:zeta}
 \frac n{4\pi}(8\pi-E_g(b))
 = W_1(\alpha)+2\alpha^2 Z_n
     +O\big(n^{-2}\alpha^3(1+|\log\alpha|)^2\big).
\end{equation}
The derivative in $\alpha$ of the error is bounded by $Cn^{-2}\alpha^2(1+|\log\alpha|)^2$.
\end{proposition}

\begin{proof}
We use the monodromy equations of Charlton-Heller-Heller-Traizet~\cite{CHHT}, taking $\alpha$ as the angle by symmetry. We retain their notation for the matrices $m_j$, loops $x_j$, parameter $t$, Sym angle $\theta$, principal solutions $P,Q$ at $1,i$ and half-traces $p,q$. Write $x_{j,0}$ for a constant Fourier coefficient,
\[
 \mathcal K=\sum x_j^2,\qquad \sigma=t\sqrt{\mathcal K},\qquad
 y=\alpha\log\alpha,\qquad
 F=\frac{\cos\alpha\,x_{2,0}-\sin\alpha\,x_{3,0}}{\sqrt{\mathcal K}} .
\]
By their Propositions~18, 19 and~27, $F$ is analytic in $(\sigma,\alpha,y)$ near zero, odd in $\sigma$ on the physical curve, and $F=1-E_g(b)/(8\pi)$ at $\sigma=1/(2n)$. The coefficient of $\sigma$ in this expansion is $W_1$ as in~\eqref{C-eq:entropy}. At $\alpha=y=0$ the loops are
\[
 x_1=a=\tfrac i2(\lambda^{-1}-\lambda),\qquad
 x_2=0,\qquad x_3=d=-\tfrac12(\lambda^{-1}+\lambda),\qquad
 \theta=\pi/2,\qquad \mathcal K=1.
\]

\topic{The regular path.}
The implicit solution of the monodromy equations gives $x_2=\alpha P_2$ with $P_2$ analytic. Indeed on $[0,i]$ the poles stay away from the path and the solution for $x_2$ vanishes at zero angle for every choice of the remaining parameters. On this path the potential is $O(t\alpha)$. Hence the expansion of the half-trace in their Proposition~12 gives $q/(2\pi t\alpha)=P_2+O(t\alpha)$. The limit on the unit circle is real, vanishes at $i$ and has negative part $-\lambda^{-1}/2$. Hence $P_2(t,0,0)=d$.
The second term of the ordered integral gives, at fixed small $t$,
\[
 \frac{q}{2\pi t}=x_2+2iad\,t\alpha^2+o(\alpha^2).
\]
For the sign, the limiting coefficient forms after division by $t\alpha$ in directions $m_1,m_3$ are $a\,\mathrm dU$ and $d\,\mathrm dV$, where
\[
 U=-4i/(z^2-1)-4i,\qquad V=-4iz/(z^2-1).
\]
In $q=i(Q_{11}Q_{21}+Q_{12}Q_{22})$ the quadratic contribution is $4ad\,t^2\alpha^2\int_0^i V\,dU$, and the integral is $32i\int_0^1 x^2(1+x^2)^{-3}dx=i\pi$. Reality and vanishing at $e^{i\theta}$ now give
\begin{equation}\label{eq:q}
 x_{2,0}=\sin\alpha\cos\theta+t\alpha^2+o(\alpha^2).
\end{equation}
Indeed $2iad=(\lambda^{-2}-\lambda^2)/2$ and the negative part of $x_2$ is fixed.

\topic{The path to the coalescing poles.}
On $0\le z\le1$ put $v=2\arctan(2z\sin\alpha/(1-z^2))$ and $D_v^2=\sin^2(v/2)+\sin^2\alpha\cos^2(v/2)$. In the variable $v$ the three forms of the potential become
\[
 \omega_3=i\,dv,\quad
 \omega_1=i\cos\alpha\,\frac{\sin(v/2)}{D_v}\,dv,\quad
 \omega_2=-\cos\alpha\,\frac{\cos(v/2)}{D_v}\,dv.
\]
Set $A=a m_1+d m_3$. Use as unperturbed solution $\exp(itv(x_1m_1+x_3m_3))$ and write $P=(I+U_1)\exp(i\pi t(x_1m_1+x_3m_3))$. Variation of constants for the right frame equation gives
\[
\begin{aligned}
 U_1={}&-2it\alpha a m_1+2t\alpha d\log(\alpha/2)m_2\\
 &-t\alpha d\int_0^\pi\cot(v/2)
 \big(e^{itvA}m_2e^{-itvA}-m_2\big)\,dv+o(\alpha).
\end{aligned}
\]
To justify the expansion, the $L^1$ norm of the perturbation is $O(\alpha(1+|\log\alpha|))$ for bounded $t$. Products of two perturbations are $o(\alpha)$. The integral of $\omega_1-i\,dv$ is $-2i\alpha$ and its first absolute moment is $O(\alpha^2(1+|\log\alpha|))$. Also $\int\omega_2=2\log\tan(\alpha/2)$. After subtracting $m_2$ the integrand has an extra factor $O(v)$, so dominated convergence applies. Analyticity permits replacement of $x_2/\alpha$ by $d$ and the conjugating matrix by its central value in these first order terms.

Put $k=2t$ and
\[
 J(k)=\int_0^\pi\cot(v/2)
 \left(1-\frac{\sin(k(\pi-v))}{\sin(k\pi)}\right)dv,\qquad
 L=\log\alpha-\log2+\tfrac12J(k).
\]
At $P_0=e^{i\pi t A}$ the derivatives of $p=P_{11}P_{21}-P_{12}P_{22}$ in the directions $m_j P_0$ are $0,2ia\sin(2\pi t),-2i\cos(2\pi t)$. Also
\[
 e^{itvA}m_2 e^{-itvA}=\cos(kv)m_2+\sin(kv)(a m_3-d m_1).
\]
The unperturbed half-trace is $x_3\sin(2\pi t\sqrt{x_1^2+x_3^2})/\sqrt{x_1^2+x_3^2}$. Therefore for some real $\ell(t)$,
\[
 \frac{p}{\sin(2\pi t)}
 =x_3+\ell(t)(\mathcal K-1)d+4iad\,t\alpha L+o(\alpha).
\]
Here $\mathcal K$ is real and constant as a loop. Since $4iad=\lambda^{-2}-\lambda^2$, reality of $p$ and the fixed negative part of $x_3$ imply
\[
 x_3=d+x_{3,0}+2t\alpha L\lambda^2+o(\alpha).
\]
Evaluating $\mathcal K$ at $\lambda=\pm1$, where $a=0$ and $d=\mp1$, gives $x_{3,0}=-2t\alpha L+o(\alpha)$ and $\mathcal K=1+o(\alpha)$. Evaluating $p$ at $e^{i\theta}$ gives $\theta-\pi/2=4t\alpha L+o(\alpha)$. By~\eqref{eq:q},
\[
 F=t\alpha^2(1-2L)+o(\alpha^2).
\]

\topic{Uniform estimates for the sum.}
Integrating by parts and using continuity at zero, we obtain $J(0)=2\log2$. In the difference we use the Abel sums of $\cot(v/2)=2\sum_{m\ge1}\sin(mv)$ and find
\[
 J(k)-J(0)=2\sum_{m\ge1}\left(\frac1m-\frac{m}{m^2-k^2}\right)
 =-2\sum_{j\ge1}\zeta(2j+1)k^{2j},\qquad |k|<1.
\]
The difference multiplying the cotangent vanishes at zero. The Abel kernels are bounded by $C/v$ there, and the integrals of the individual sine terms follow by integration by parts. This justifies the passage to the limit. We can replace $t$ by $\sigma$ in the displayed angular coefficients since $\mathcal K=1+o(\alpha)$.
Finally $F/\alpha$ is analytic in $(\sigma,\alpha,y)$ since $x_2$ is divisible by $\alpha$. It vanishes at $\alpha=y=0$. The two linear coefficients in $(\alpha,y)$ are determined by the expansion just found, since $y=\alpha\log\alpha$. For $|2\sigma|<1$ put $Z(\sigma)=\sum_{j\ge1}\zeta(2j+1)(2\sigma)^{2j}$, so that $Z(1/(2n))=Z_n$. Subtract $\sigma W_1(\alpha)+2\sigma\alpha^2 Z(\sigma)$ from $F$. The remainder divided by $\alpha$ vanishes to order two in $(\alpha,y)$ and to order three in $\sigma$, by parity and the known first coefficient. Here $W_1/\alpha$ has an analytic extension in $(\alpha,y)$ by separating $\log\sin\alpha=\log\alpha+\log(\sin\alpha/\alpha)$. Identities of analytic germs on $y=\alpha\log\alpha$ hold in both variables by comparing the lowest homogeneous terms. Taylor's theorem and the chain rule prove both assertions.
\end{proof}

\begin{proof}[Proof of Theorem~\ref{thm:uniform}]
Near zero $W_1'=\sin(2\alpha)\log(\cot^2\alpha)$ is comparable to $\alpha(1+|\log\alpha|)$. The derivative of the correction in~\eqref{eq:zeta} is $O(\alpha/n^2)$. On compact angle intervals away from zero the error after the linear term in $\sigma$ is $O(\sigma^3)$ in $C^2$. Both derivatives vanish at $\pi/4$ by symmetry, and $W_1''(\pi/4)=-4$. This controls the relative derivative error there as well. Since $\pi b/2=\log(4/\alpha)+O(\alpha^2|\log\alpha|)$ by~\cite[Section~19.12]{DLMF}, the relative derivative error is bounded by $C/(n^2(1+b))$ everywhere. Integrate with the positive weight $-h'$ to obtain~\eqref{eq:diff}.
\end{proof}

In particular, by~\eqref{eq:zeta} and the elliptic integral expansion,
\begin{equation}\label{eq:bend}
 8\pi-E_g(b)=\frac{64\pi}{n}e^{-\pi b}
 \left(\pi b+1-2\log4+2 Z_n
   +O\big(b^2 e^{-\pi b}+n^{-2}b^2 e^{-\pi b/2}\big)\right).
\end{equation}

\subsection{A sharp bound for the Willmore energy deficit}\label{sec:geo}
For small $b/n$ a harmonic correction and the axial flux through the cylinders bound the deficit from $8\pi$.

\begin{theorem}\label{thm:comp}
There are absolute constants $c,C>0$ and $n_0$ such that for $n\ge n_0$, $1\le b\le cn$ and any smooth conformal immersion $\widetilde f\colon X_b\to S^3$,
\begin{equation}\label{eq:bound}
 8\pi-\mathcal W(\widetilde f)\le C\frac b n e^{-\pi b}.
\end{equation}
If $b\to\infty$ and $b/n\to0$, then
\begin{equation}\label{eq:sharp}
 8\pi-\mathcal W(\widetilde f)
 \le(64\pi^2+o(1))\frac b n e^{-\pi b}.
\end{equation}
\end{theorem}

The leading term in~\eqref{eq:sharp} agrees with~\eqref{eq:bend}. It suffices to consider $\mathcal W(\widetilde f)<8\pi$ and sequences with $n\to\infty$ and $b/n\to0$. Indeed, if no constants in~\eqref{eq:bound} existed, taking $c=1/j$ and $C=n_0=j$ would give such a sequence with unbounded ratio of the deficit to $(b/n)e^{-\pi b}$.

\subsubsection{The four hemispheres and the flat cylinders}
Set $T=\pi b/2$ and $\delta=e^{-T}$. The elliptic integral expansion gives $\alpha\asymp\delta$ and $\alpha=4\delta(1+O(b\delta^2))$ as $b\to\infty$. In Definition~\ref{CMC-metric} write $l=|\log|y||$ and $R=\tanh l$ in place of $s$ and $r$, respectively, reserving $s$ for the axial coordinate.

Normalize the horizontal circles to have circumference $2\pi$. Removing the two horizontal seams of the doubled rectangle gives the cylinder
\[
 -T<s<T,\qquad \theta\in\R/(2\pi\mathbb Z).
\]
At $s=T$ the endpoints at $\theta=0,\pi$ represent $p_1,p_2$. At $s=-T$ they represent $p_4,p_3$. The sides are folded by $\theta\mapsto-\theta$ at each end. The preimage consists of $n$ open cylinders since the branch monodromies on each side sum to zero. The real axis $\operatorname{Im} z=0$ on the quotient, including infinity, corresponds to $s=0$. Indeed conjugation interchanges the two horizontal sides, matching their endpoints, and has the midcircle as its fixed set. The faces $D_1,D_2$ lie over $s>0$ and $D_3,D_4$ over $s<0$, since $|P|=1$ on the two coordinate axes.
Set $L_0=\log |P|$. On the double of the cylinder its Laplacian consists of point charges of size $4\pi$ with opposite signs at each pair of endpoints. The factor two comes from branching of the elliptic double cover. The angular mean is zero by reflection and interchange of the zeros and poles under $z\mapsto-\bar z$. For $|s|\le T-1$,
\begin{equation}\label{eq:log}
 |\nabla L_0|\le C e^{|s|-T},\qquad
 d\mu\le C\varepsilon^2 e^{2(|s|-T)}\,ds\,d\theta
\end{equation}
on each lift. Moreover the first harmonic of $L_0$ is
\begin{equation}\label{eq:first}
 -4\frac{e^{s-T}-e^{-s-T}}{1+e^{-2T}}\cos\theta .
\end{equation}
To see both claims, sum the periodic translates of the one dimensional Green functions for the nonzero Fourier modes. The pair at $T$ contributes $-4 e^{-m|s-T|}\cos(m\theta)/m$ for positive odd $m$ and zero for even $m$. The pair at $-T$ contributes the opposite sign and the period is $4T$. Summing the geometric series of images gives~\eqref{eq:first}. The area estimate follows from $d\log y=\varepsilon\,d\log P$.

\subsubsection{Energy of the harmonic correction}\label{sec:correction}
Here $\gamma_{n,\varphi}=O(\varepsilon b)=o(1)$, so Lemma~\ref{CMC-gap} applies. For $L$ as in~\eqref{CMC-low}, write $D=a_1+a_2$, $J=a_1+a_4$, $B=B_a$ and $V=V_L$ as in Definition~\ref{CMC-replacement}.

\begin{lemma}\label{lem:corr}
The correction satisfies
\begin{equation}\label{eq:exact}
 \|\nabla V\|_2^2=
 \frac{4\pi}{n}\left(
 |D|^2\log\frac1{\sin\alpha}+|J|^2\log\frac1{\cos\alpha}\right).
\end{equation}
For bounded coefficients of $L$ put $M=\sqrt{\varepsilon b}|D|+\sqrt\varepsilon\,\delta$. Then $\|V\|_2=o(M)$ along the sequence.
\end{lemma}
\begin{proof}
Let $\eta=(1,1,-1,-1)$ and $\gamma=(1,-1,-1,1)$. The center values are
\[
 V(p_i)=\varepsilon\left(\eta_i D\log(1/\sin\alpha)
                 +\gamma_i J\log(1/\cos\alpha)\right).
\]
For example, on the first face $B-a_1 n l$ equals
\[
 -D\log|z-p_2|+(D+J)\log|z-p_3|-J\log|z-p_4| .
\]
The three distances from $p_1$ are $2\sin\alpha,2,2\cos\alpha$. The other evaluations follow by the same formula with permuted labels. Test~\eqref{eq:correction-pair} with $w=V$ and use the mean value identity on each disk. Since $\sum\eta_i a_i=2D$ and $\sum\gamma_i a_i=2J$, this proves~\eqref{eq:exact}.

The nonconstant angular frequencies of $V$ are multiples of $n$ by deck invariance. The angular Poincar\'e inequality and the center values give
\[
 \|V\|_2\le C\varepsilon(b|D|+\delta^2)+C\varepsilon\|\nabla V\|_2=o(M).
\]
\end{proof}

Center the competitor $F$ with respect to $d\mu$ as in Section~\ref{CMC-domain}. Write $\rho=\rho_F$, $L=\Pi F$ and $w=F-L$. The coefficients of $L$ are bounded.

\begin{lemma}\label{lem:prelim}
If $\mathcal W(F)\le8\pi$, then
\begin{equation}\label{eq:prelim}
 \|w\|_{\mathsf H}+\|\mathbf H_F\|_{2,F}+\|\rho-1\|_1\le C M ,
 \qquad 8\pi-\mathcal W(F)\le C M^2 .
\end{equation}
Here the middle norm uses induced area. If $b\to\infty$ and $|D|=O(\delta)$, then
\begin{equation}\label{eq:precise}
 8\pi-\mathcal W(F)\le
 2\pi\varepsilon |D|^2\log(1/\sin\alpha)
 +o(\varepsilon b\delta^2).
\end{equation}
\end{lemma}
\begin{proof}
By~\eqref{CMC-eqmap},~\eqref{CMC-cross} and~\eqref{eq:correction-pair},
\[
 8\pi-\mathcal W(F)+\|\mathbf H_F\|_{2,F}^2
 =-\mathcal Q_*(w)+\int\ip{\nabla V}{\nabla w}\,d\mu
 \le -c\|w\|_{\mathsf H}^2+CM\|w\|_{\mathsf H},
\]
where we used Lemma~\ref{CMC-gap} and~\eqref{eq:exact}. This proves~\eqref{eq:prelim} by Lemma~\ref{lem:weights} with $\tau=CM$.

Put $m_0=\sqrt{\varepsilon b}\,\delta$. When $|D|=O(\delta)$ we have $M=O(m_0)$. Completing the square gives
\[
 \mathcal Q_*(F)=\mathcal Q_*(w-V)-\tfrac12\|\nabla V\|_2^2-2\int w\cdot V\,d\mu+\|V\|_2^2.
\]
The last two terms are $o(m_0^2)$ by Lemma~\ref{lem:corr} and~\eqref{eq:prelim}. The projections of $w-V$ onto constants and the five dimensional space are $o(m_0)$ in $\mathsf H$, while $\|w-V\|_{\mathsf H}=O(m_0)$. The gap gives $\mathcal Q_*(w-V)\ge-o(m_0^2)$. Use~\eqref{eq:exact} and $\log(1/\cos\alpha)=O(\delta^2)$.
\end{proof}

\subsubsection{Axial flux and angular decay}\label{sec:flux}
Let $b\to\infty$. To control $D$ we estimate the axial flux across the middle of the cylinders. Put $\Omega_a=\{|s|<a\}$. In flat coordinates we integrate against $ds\,d\theta$ and sum over all lifts unless indicated otherwise.
Write $dA_F=\rho_c\,ds\,d\theta$. The immersion equation and conformality give
\begin{equation}\label{eq:pde}
 -\Delta F=G,\qquad G=2\rho_c(F-\mathbf H_F),\qquad
 \rho_c=|F_s|^2=|F_\theta|^2,\quad F_s\cdot F_\theta=0.
\end{equation}
For the next estimates we require only $A_F=\|F-\Pi F\|_{\mathsf H}+\|\mathbf H_F\|_{2,F}=o(1)$. By~\eqref{eq:log}, on $\Omega_{T-1}$,
\begin{equation}\label{eq:cylarea}
 \|\nabla F\|_2\le C(\sqrt\varepsilon+A_F),\quad
 \int e^{-|s|}\rho_c\le C(\varepsilon\delta+A_F^2),\quad
 \int e^{-|s|}|G|\le C(\varepsilon\delta+A_F^2).
\end{equation}
For the weighted bound integrate $\varepsilon e^{2(|s|-T)-|s|}$ and use the squared gradient estimate for $w$. The last bound follows by Cauchy--Schwarz.

\begin{lemma}\label{lem:decay}
Let $Y$ be a conformal immersion on one cylinder with $\int_{\Omega_{T-1}}(1+|\mathbf H_Y|^2)\,dA_Y$ sufficiently small. For a test function supported in $B\subset\Omega_{T-1}$ and $I(t)=\int_{\Omega_t}|\nabla Y|^2$,
\begin{equation}\label{eq:cylinder-sob}
 \|\zeta\|_{2,Y}\le C\operatorname{Area}_Y(B)^{1/2}\|\nabla\zeta\|_2,\qquad
 I(t)\le e^{-c(T-1-t)} I(T-1)\quad(0<t<T-1).
\end{equation}
\end{lemma}
\begin{proof}
Small area allows us to absorb $\|\zeta\|_{1,Y}$ in~\eqref{D-eq:sobolev}. Cauchy--Schwarz gives the first inequality. Applying the same $L^1$ gradient bound to smooth approximations of $\mathbf1_{\Omega_t}$ gives
$\sqrt{I(t)}\le C\operatorname{Length}_Y(\partial\Omega_t)\le C\sqrt{I'(t)}$
by conformality. Integration gives the second inequality.
\end{proof}

Conformality reduces the flux estimate to the angular bound

\begin{equation}\label{eq:central}
 \int_{\Omega_1}|F_\theta|\le C\big(\delta+\sqrt n\,\delta A_F+A_F^2\big).
\end{equation}
Write $F^\perp$ for the difference between $F$ and its angular mean on each lift. Choose a cutoff $\chi_0$ equal to one on $\Omega_{T-3}$ and zero outside $\Omega_{T-2}$ with its first two derivatives bounded. To recover $\chi_0 F^\perp$ from $-\Delta(\chi_0 F^\perp)$ on the infinite cylinder, we invert $-\Delta$ separately on each nonconstant angular Fourier mode. For mode $m\ne0$ the kernel is $e^{-|m||s|}/(2|m|)$. The gradient kernel has size bounded by $C/(|s|+\operatorname{dist}(\theta,2\pi\mathbb Z))$ near the origin and by $Ce^{-|s|}$ for $|s|\ge1$. This follows by summing the geometric series for the positive and negative modes. Its integral in the target band $|s|<1$ is bounded by $Ce^{-|s'|}$ for a source at height $s'$.
The contribution of $\chi_0G$ is bounded by~\eqref{eq:cylarea}. The cutoff derivative terms contain $F^\perp,\nabla F^\perp$ on the outer strips. They contribute at most
\[
 C\delta\sqrt n(\sqrt\varepsilon+A_F).
\]
Here angular Poincar\'e bounds the $L^2$ norm of $F^\perp$ on these strips.
Combining these bounds gives~\eqref{eq:central}.

Let $\chi_1(s)$ increase smoothly from $-1$ to $1$ on $(-1,1)$, constant outside. Its extension over the end seams is smooth. Test the immersion equation with $\chi_1$. Since the two sides are the pairs of faces indicated above,
\[
 \int\chi_1 L\,d\mu=2\pi D+O(\varepsilon\delta^2).
\]
This uses $\int_{D_i}R\,d\mu=\pi$ and $\int_{D_i}x\,d\mu=0$. Replacing $L\,d\mu$ by $F\,dA_F$ and including the mean curvature term introduces an error of $O(A_F)$ by~\eqref{CMC-dual}. Thus
\begin{equation}\label{eq:flux}
 4\pi D=\sum_{\text{lifts}}\int \chi_1'(s)
 F_s\,ds\,d\theta+O(A_F+\varepsilon\delta^2).
\end{equation}
\begin{lemma}\label{lem:flux}
If $b\to\infty$, $b/n\to0$ and $\mathcal W(F)\le8\pi$, then $|D|\le C\delta$.
\end{lemma}
\begin{proof}
Use $|F_s|=|F_\theta|$ in~\eqref{eq:central} and~\eqref{eq:flux}. By~\eqref{eq:prelim}, $A_F\le CM$ with $M=\sqrt{\varepsilon b}|D|+\sqrt\varepsilon\,\delta=o(1)$. Substitution gives
\[
 |D|\le C\delta+C(\sqrt{\varepsilon b}+\sqrt b\,\delta)|D|.
\]
Both coefficients of $|D|$ tend to zero, proving the assertion.
\end{proof}

\subsubsection{The first Fourier modes}\label{sec:sharp}
We determine the first Fourier modes of the differential on the central band of each cylinder, both for an immersion and for the normalized difference of two immersions. In the holomorphic coordinate $z_c=s+i\theta$ let $\mathcal D=\partial_s-i\partial_\theta$. On the rectangular cylinder $\log P$ has single valued branches since the monodromy around the pair is zero. Choose branches with imaginary part bounded independently of $T$ on $|s|\le T-1$. Indeed the mean is constant and the nonconstant modes are bounded by the series for~\eqref{eq:log} and its harmonic conjugate. Label the lifts by $\theta_j=2\pi j/n$ so that $\arg y=\theta_j+\varepsilon\operatorname{Im}\log P$. Use the same branch on both ends.

\begin{definition}\label{def:band-data}
Write $L_Y=\Pi Y$, $w_Y=Y-L_Y$ and denote the coefficients of $L_Y$ by $U_Y,a_i(Y)$. Set $D_Y=a_1(Y)+a_2(Y)$, $r_j=(\cos\theta_j,\sin\theta_j)^\top$, $t_j=(-\sin\theta_j,\cos\theta_j)^\top$ and $b_j(Y)=U_Yt_j$. On lift $j$ let $\bar Y_j$ denote the angular mean and put
\[
 \mathcal B_j(Y)=\tfrac12\int_{-1}^1\bar Y_j'(s)\,ds,\qquad
 m_j(Y)=\mathcal B_j(Y)/(4\varepsilon\delta).
\]
For each sign and each integer $0\le k<T-2$ take the band $k\le\pm s<\min(k+1,T-2)$, including the last partial band. Put $l_k=\delta e^k$ and $P_k=\sqrt\varepsilon\,l_k$. If $C_{k,j}$ is the $j$th lift of band $k$, we use the flat metric and write
\[
 \|u\|_{2,k}^2=\sum_{j=0}^{n-1}\int_{C_{k,j}}|u|^2\dd s\dd\theta .
\]
We suppress the sign in the index $k$ and count both signs in sums over the bands.

Enlarge each band by $1/2$ at both ends to obtain an open band $I_k$ in $|s|<T-1$. These bands have bounded overlap. Choose smooth cutoffs $\eta_k(s)$ with uniformly bounded $C^1$ norms such that $\sum_k\eta_k=1$ on the support of $\chi_0$ used in the proof of~\eqref{eq:central}. We may arrange that $\supp\eta_k$ lies at distance at least $1/4$ from the ends of $I_k$, even for the last partial band. With $H^{-1}(I_k)$ the dual of $H^1_0(I_k)$ in the flat metric, put
\[
 g_k^2=\sum_{j=0}^{n-1}\|\eta_k(-\Delta Y_j)\|_{H^{-1}(I_k)}^2,\qquad
 S_Y=\sum_k g_k/l_k .
\]
\end{definition}

\begin{lemma}\label{lem:cylindermodes}
For $\|Y\|_{\mathsf H}\le C$, on $|s|<1$ we have, suppressing $Y$ in the coefficients,
\begin{equation}\label{eq:modes}
 \frac{\mathcal D Y_j}{4\varepsilon\delta}
 =m_j+(a_1+i b_j)e^{z_c}+(a_3+i b_j)e^{-z_c}+E_j ,
\end{equation}
where
\begin{equation}\label{eq:mode-error}
 \left(\frac1n\sum_j\|E_j\|_2^2\right)^{1/2}
 \le C\left(\frac{S_Y+\|w_Y\|_{\mathsf H}}{\sqrt\varepsilon}
     + |D_Y|+\varepsilon+\delta\right).
\end{equation}
On the bands inside $|s|\le T-3$,
\begin{equation}\label{eq:band-angular}
 \|\nabla Y^\perp\|_{2,k}
 \le C l_k(\sqrt\varepsilon+\|w_Y\|_{\mathsf H}+S_Y).
\end{equation}
\end{lemma}
\begin{proof}
As in the proof of~\eqref{eq:central}, we recover $\chi_0Y^\perp$ by inverting $-\Delta$ on each nonconstant angular Fourier mode. When pairing $\eta_j(-\Delta Y)$ with a test function on the full cylinder, multiply the test by an auxiliary cutoff supported in $I_j$ and equal to one on $\supp\eta_j$. The margin of $1/4$ gives a uniform $C^1$ bound for this cutoff. Thus the localized source, also after multiplication by $\chi_0$, acts on $H^1$ tests with norm at most $Cg_j$. It contributes at most $Ce^{-|j-k|}g_j$ to the gradient norm on band $k$ of the same sign and $Ce^{-(j+k)}g_j$ on the other side. For bands with indices at distance at most two, test against the solution and use angular Poincar\'e. For more distant bands, the kernel and its derivatives in both variables have this exponential bound by summing the modes. Since $e^{-|j-k|}l_j\le l_k$, the total is at most $Cl_k S_Y$. The cutoff derivatives contribute $Cl_k(\sqrt\varepsilon+\|w_Y\|_{\mathsf H})$ by~\eqref{eq:log} and angular Poincar\'e. This proves~\eqref{eq:band-angular}.

On the two cutoff strips replace $Y^\perp$ by the nonconstant modes of
\[
 P_j^+=\varepsilon(-a_1 L_0+b_j\operatorname{Im}\log P),\qquad
 P_j^-=\varepsilon(-a_3 L_0+b_j\operatorname{Im}\log P).
\]
Indeed $a_2=-a_1+D_Y$ and $a_4=-a_3-D_Y$. Expanding $\tanh l$ and $x$ gives a gradient error for $L_Y$ of order $\varepsilon|D_Y|+\varepsilon^2$ on each strip, also across the seams in the weak sense. By angular Poincar\'e the total error satisfies
\begin{equation}\label{eq:strip-modes}
 \left(\sum_j\|E_j^{\rm out}\|_{H^1}^2\right)^{1/2}
 \le C(\|w_Y\|_{\mathsf H}+\sqrt\varepsilon\,|D_Y|+\varepsilon^{3/2}).
\end{equation}
Propagation to the middle multiplies this bound by $O(\delta)$. For a harmonic mode $e^{ms}$ with $m>0$, the cutoff derivatives on the positive strip reproduce exactly that growing mode on the central band. This follows by applying the inverse on the line to $e^{ms}$ cut off only at the positive end. The decaying mode makes zero contribution from this strip, since the integral of $(\chi_0''-2m\chi_0')e^{-2ms}$ over that strip is zero. On the negative strip the roles reverse. Only the growing mode from each end remains. The modes of order at least two contribute $O(\sqrt\varepsilon\,\delta^2)$ in the summed gradient norm. The first modes in~\eqref{eq:first} give~\eqref{eq:modes} up to the factor $(1+e^{-2T})^{-1}$, since $\mathcal D\operatorname{Im}\log P=-i\mathcal D L_0$.
For the angular mean, test its equation with the primitive of $\bar Y_j'-\mathcal B_j(Y)$ vanishing at both ends of $[-1,1]$. The summed norm of this fluctuation is at most $C\delta S_Y$. Dividing the errors by $4\varepsilon\delta\sqrt n$ proves~\eqref{eq:mode-error}.
\end{proof}

We shall also use the estimate
\begin{equation}\label{eq:transport}
 \frac1n\sum_j\|w_{Y,j}\|_{2,|s|<1}^2
 \le C(n+T/n)\|w_Y\|_{\mathsf H}^2 .
\end{equation}
On an outer cutoff strip $d\mu\ge c\varepsilon^2\,ds\,d\theta$ by the series for~\eqref{eq:first}. Indeed the first derivative mode has size comparable to $e^{|s|-T}$, and the sum of the higher odd modes is $O(e^{3(|s|-T)})$ there. This gives the first term. Integration in $s$ and Cauchy--Schwarz give the second.

\begin{corollary}\label{cor:immersion-modes}
Suppose $b,n\to\infty$ and a conformal immersion $F$ satisfies
\[
 A_F\le C(\sqrt{\varepsilon b}+\varepsilon b)\delta,\qquad |D_F|=o(1).
\]
Then $\|\nabla F\|_{2,k}\le CP_k$ and $n^{-1}\sum_j\|E_j\|_2^2=o(1)$ in~\eqref{eq:modes}. Moreover,
\begin{equation}\label{eq:mean-square}
 \frac1n\sum_j\left||m_j|^2-2(1-a_1\cdot a_3)\right|=o(1).
\end{equation}
\end{corollary}
\begin{proof}
On the enlarged bands the Dirichlet norm is at most $Cp_k$ with $p_k=P_k+A_F$ by~\eqref{eq:log}. For tests $\zeta_j\in H^1_0(I_k)$ with $\sum_j\|\zeta_j\|_{H^1(I_k)}^2\le1$, the area bound on each lift and~\eqref{eq:cylinder-sob} give $\sum_j\|\eta_k\zeta_j\|_{2,F_j}^2\le Cp_k^2$. The induced $L^2$ norm of $F-\mathbf H_F$ over all lifts of $I_k$ is at most $C p_k$ since $A_F\le p_k$. Testing~\eqref{eq:pde} and applying Cauchy--Schwarz gives $g_k\le Cp_k^2$. Thus
\[
 S_F\le C\sum_k p_k^2/l_k\le C(\varepsilon+A_F^2/\delta)=O(\varepsilon).
\]
Here $A_F^2/\delta\le C\varepsilon(b+\varepsilon b^2)\delta=o(\varepsilon)$. Since $A_F=o(\sqrt\varepsilon)$, Lemma~\ref{lem:cylindermodes} and $|F_s|=|F_\theta|$ give both estimates, using the projection bound directly on the outer strips. In particular $n^{-1}\sum_j |m_j|^2$ is bounded. In $\mathcal D F_j\cdot\mathcal D F_j=0$ the terms involving $E_j$ after rescaling tend to zero in averaged $L^1$ by Cauchy--Schwarz. The constant Fourier coefficient of the remaining square is $|m_j|^2+2(a_1+i b_j)\cdot(a_3+i b_j)$. Lemma~\ref{lem:weights} gives~\eqref{eq:mean-square}.
\end{proof}

\begin{lemma}\label{lem:sharp}
Suppose $F$ is centered with respect to $d\mu$ and $\mathcal W(F)\le8\pi$. If $b\to\infty$ and $b/n\to0$, then
\[
 |D|\le(8+o(1))\delta .
\]
\end{lemma}
\begin{proof}
Lemmas~\ref{lem:prelim} and~\ref{lem:flux} give $|D|=O(\delta)$ and $A_F=O(\sqrt{\varepsilon b}\,\delta)=o(\delta)$. By Corollary~\ref{cor:immersion-modes} the mean of $|m_j|$ is at most $2+o(1)$. In~\eqref{eq:flux} the derivative $\chi_1'$ has integral two and the nonconstant modes in~\eqref{eq:modes} integrate to zero. By Cauchy--Schwarz the errors $E_j$ contribute at most $C\delta(n^{-1}\sum_j\|E_j\|_2^2)^{1/2}=o(\delta)$. Hence
\[
 D=4\delta\,\frac1n\sum_j m_j+o(\delta).
\]
\end{proof}

\begin{proof}[Proof of Theorem~\ref{thm:comp}]
Since $D$ is bounded,~\eqref{eq:prelim} gives $8\pi-\mathcal W(F)\le C\varepsilon b$. A sequence violating~\eqref{eq:bound} must therefore satisfy $b\to\infty$. By Lemma~\ref{lem:flux}, $M=O(\sqrt{\varepsilon b}\,\delta)$. Substituting in~\eqref{eq:prelim} contradicts the choice of sequence.
For~\eqref{eq:sharp}, insert the estimate of Lemma~\ref{lem:sharp} in~\eqref{eq:precise} and use $\log(1/\sin\alpha)=\pi b/2+O(1)$. The coefficient is $2\pi\cdot64\cdot\pi/2=64\pi^2$.
\end{proof}

\subsection{Energy comparison for intermediate cylinder lengths}\label{sec:nearend}
The error in~\eqref{eq:sharp} may exceed the energy difference between the two immersions. We compare them directly, retaining the mean axial derivative in the energy identity.

\begin{proposition}\label{prop:joint}
Let $n\to\infty$, $b\to\infty$ and $b/n\to0$. If smooth conformal immersions $\widetilde f\colon X_b\to S^3$ satisfy $\mathcal W(\widetilde f)\le E_g(b)$, then for each sufficiently large index there is a M\"obius transformation $A$ of $S^3$ such that $\widetilde f=A\circ f_b$ on $X_b$.
\end{proposition}

\subsubsection{The two limiting immersions}
We keep the notation of Section~\ref{sec:geo} and set $\mu_0=\sqrt{\varepsilon b}\,\delta$.
Write $U=U_f$ and $a_i=a_i(f)$ for $f=f_b$. Center the competitor $F$ with respect to the same measure $d\mu$ as $f$.

\begin{lemma}\label{lem:jointalign}
Under the hypotheses of Proposition~\ref{prop:joint}, after an isometry we have
\begin{equation}\label{eq:newalign}
 \|F-f\|_{\mathsf H}+\delta^{-1}|D_F-D_f|\longrightarrow0,\qquad
 \int(F-f)\cdot Kf\,d\mu=0\quad(K^\top=-K).
\end{equation}
After extraction, for $f$ and $F$ the limiting coefficients have the form
\[
 (a_1,a_2,a_3,a_4)=(a,-a,-a,a),\qquad
 \lim\frac{D_f}{8\delta}=p,\qquad [U,a,p]\in O(4).
\]
Here and below in formulas for the limit we use the limiting value of $U$.
\end{lemma}
\begin{proof}
The inequalities~\eqref{eq:precise} and~\eqref{eq:zeta} and Lemma~\ref{lem:sharp} give $|D_Y|/(8\delta)\to1$ for $Y=f,F$. Indeed the deficit is at least $8\pi-E_g(b)=(64\pi^2+o(1))\varepsilon b\delta^2$ and the coefficient of $|D_Y|^2$ in the upper bound is $(\pi^2+o(1))\varepsilon b$. Pass to a subsequence with $D_Y/(8\delta)\to p_Y$. By~\eqref{eq:mean-square} and the flux identity in Lemma~\ref{lem:sharp}, the mean of $m_j$ tends to $2p_Y$ and the mean of $|m_j|^2$ is at most $4+o(1)$. Consequently $a_3+a_1\to0$ and $n^{-1}\sum_j|m_j-2p_Y|^2\to0$. The first Fourier coefficients of the nullity relation in~\eqref{eq:modes} give $p_Y\perp a_1$ and $p_Y\perp U_Yt$ for every unit vector $t$ in the limit. The two limiting frames therefore agree up to an orthogonal map.
Apply the alignment in~\eqref{CMC-aligned} to these frames. By~\eqref{eq:prelim} this gives~\eqref{eq:newalign}, including convergence of $(D_F-D_f)/\delta$ since the fourth columns agree in the limit.
\end{proof}

\subsubsection{The CMC metric on the long cylinders}
On the open cylinders write $h=\lambda^2(ds^2+d\theta^2)$. For sequences with the limiting frame obtained above, only the estimate for the angular oscillation of $\lambda^2$ requires $b/n\to0$.

\begin{lemma}\label{lem:jointmetric}
Let $b,n\to\infty$ and $f=f_b$. Suppose that for $\tau=(\sqrt{\varepsilon b}+\varepsilon b)\delta$,
\begin{equation}\label{eq:metric-assumptions}
 A_f=O(\tau),\qquad |D_f|=O(\delta+\tau),\qquad
 \frac1n\sum_j|m_j(f)-2p|^2\to0,
\end{equation}
and the limiting coefficients are $(a,-a,-a,a)$ with $[U,a,p]\in O(4)$. Then $S=q_b(ds^2-d\theta^2)$ for a real constant $q_b$ and
\begin{equation}\label{eq:multiplier}
 |H|\sim4\pi\varepsilon b\delta,\qquad
 -Hq_b\sim32\pi\varepsilon^2 b\delta^2,\qquad |q_b|\sim8\varepsilon\delta.
\end{equation}
For some fixed integer $R_*\ge6$, $\lambda\asymp\varepsilon l_k$ on each band $k$ inside $|s|\le T-R_*$. If in addition $b/n\to0$, then
\begin{equation}\label{eq:metriccyl}
 \sum_{k=0}^{\lfloor T-R_*\rfloor}
 \sup_{k\le |s|\le k+1,\,|s|\le T-R_*}
 \frac{\osc_\theta\lambda^2}{\varepsilon^2l_k^2}\le C .
\end{equation}
On the complement $E_0$ of $|s|\le T-R_*$, in both cases,
\begin{equation}\label{eq:metricext}
 |H||S|_h\le C b\delta^2,\qquad
 \int_{E_0}|H||S|_h\,d\mu\le C\varepsilon b\delta^2 .
\end{equation}
\end{lemma}

\begin{proof}
Lemma~\ref{lem:rect-hopf} gives the stated form of $S$. For the complementary angle $\alpha$ the expansion in~\cite[proof of Proposition~35]{CHHT} gives
\[
 \frac{\theta(t,\alpha)-\pi/2}{t}=(4+o(1))\alpha\log\alpha
 \qquad(t,\alpha\to0^+).
\]
The quotient extends analytically in $(t,\alpha,\alpha\log\alpha)$ since $\theta(0,\alpha)=\pi/2$. Replacing $\alpha$ by $\pi/2-\alpha$ replaces $\theta$ by $\pi-\theta$. Thus $|H|=|\cot\theta|$, $t\sim\varepsilon/2$ and $\alpha\sim4\delta$ give the first equivalence in~\eqref{eq:multiplier}. For a variation $df(X)+\psi N$ we have $\dot h=\mathcal L_X h-2\psi\mathrm{II}$. Since $\Div_h S=0$ by Codazzi,~\eqref{eq:firstvariationH} gives
\[
 \dot{\mathcal W}=H\int\psi|S|_h^2\,dA_h
 =-\tfrac H2\int S:\dot h\,dA_h .
\]
To vary $b$ by $h_0$, map each cylinder by $(s,\theta)\mapsto(s+h_0 u(s),\theta)$, where $u=\pm\pi/2$ near the respective ends and $\chi=u'$ is supported in $|s|<1$. These translations respect the identifications at the ends since $T=\pi b/2$. Up to a multiple of the metric the variation of the pullback is $2\lambda^2\chi\,ds^2$. Contracting with $S$ and using $\int\chi\dd s=\pi$ on each of the $n$ lifts gives
\[
 E_g'(b)=-2\pi^2 nHq_b .
\]
The derivative formula for $K$ and Legendre's relation~\cite[(19.4.1) and (19.7.1)]{DLMF} give
\[
 \frac{db}{d\alpha}
 =-\frac{\pi}{2\sin\alpha\cos\alpha\,K(\sin\alpha)^2}
 =-\frac{2}{\pi\alpha}+O(\alpha).
\]
Since $W_1'(\alpha)\sim4\alpha\log(1/\alpha)$, the derivative estimate in Proposition~\ref{prop:zeta} yields
\[
 E_g'(b)\sim -4\pi\varepsilon W_1'(\alpha)\frac{d\alpha}{db}
 \sim64\pi^3\varepsilon b\delta^2.
\]
In particular $-Hq_b>0$ for large $b,n$, and the remaining equivalences in~\eqref{eq:multiplier} follow.

\topic{Local estimates.}
On the lift of any disk on which $\int|\nabla f|^2=o(1)$ in a flat coordinate, the derivatives of every positive order on a smaller disk are bounded by $C_j\|\nabla f\|_2$, for disks of fixed size. Indeed the CMC equation in $\R^4$ has right side
\[
 -|\nabla f|^2 f+2H\,*(f\wedge f_s\wedge f_\theta)
\]
up to the orientation sign. Differentiating and absorbing terms, we obtain $\Delta|\nabla f|^2\ge-C|\nabla f|^4$. On the unit disk choose a point maximizing $(1-|x|)^2|\nabla f(x)|^2$. Let $r$ be its distance to the boundary and $e$ the value of $|\nabla f|^2$ there. On the disk of radius $r/2$ about this point we have $|\nabla f|^2\le4e$, hence $\Delta|\nabla f|^2\ge-16Ce^2$. Apply the mean value inequality at radius $\min(r/2,c/\sqrt e)$ with $c$ small. We find that $e\min(r^2,c^2/e)\le C'\int|\nabla f|^2$. For small energy this bounds the maximum by $C'\int|\nabla f|^2$. Interior elliptic estimates now control the higher derivatives.

By~\eqref{eq:log},~\eqref{eq:metric-assumptions} and deck equivariance of $f$ and $\Pi f$, the squared Dirichlet norm on one enlarged band at distance at least three from the ends is bounded by $C(\varepsilon^2l_k^2+\varepsilon\tau^2)$ per lift. At fixed distance from an end the gradients of $f/\varepsilon$ and $\Pi f/\varepsilon$ differ in $L^2$ by $O(\tau/\sqrt\varepsilon)=o(1)$ on compact sets away from the folded vertices. In the limit the two adjacent coefficients are opposite. Hence the limiting derivative is that of $-a_i\log|P|+b_j\operatorname{Im}\log P$ in the notation of Definition~\ref{def:band-data}, with the limiting harmonic functions at the chosen end and $i=1$ or $3$. The same assertion holds through the folded side by continuation in the doubled coordinate. These harmonic functions converge smoothly off the vertices by the series for~\eqref{eq:first}, or by subtracting the singular logarithms first. In the end coordinate $\zeta=e^{s-T+i\theta}$ the limiting holomorphic function at the positive end, up to a constant, is $2\log((1-\zeta)/(1+\zeta))$. At the other end the analogous formula has the opposite sign. Their differentials have no zero on the end bands away from the vertices. The local estimates give the asserted smooth convergence and lower bounds there.

\topic{The interior bands.}
On a single lift we invert $-\Delta$ on each nonconstant angular Fourier mode as in the proof of~\eqref{eq:central}. The local estimates bound the source on band $j$ by $C(\varepsilon^2l_j^2+\varepsilon\tau^2)$ in supremum norm. The gradient kernel has bounded local integral and $\sum_j e^{-|j-k|}l_j^2\le C l_k$, so the contribution on band $k$ is $O(\varepsilon^2 l_k+\varepsilon\tau^2)$. By deck equivariance the strip error in~\eqref{eq:strip-modes} is $O(\sqrt\varepsilon\,\tau+\varepsilon |D_f|+\varepsilon^2)$ per lift, multiplied by $O(l_k)$ on propagation. Thus on a positive band the angular derivative divided by $4\varepsilon\delta e^s$ equals the negative imaginary part of $(a_1+i b_j)e^{i\theta}$ on lift $j$, with error
\[
 C(\varepsilon+\tau/\sqrt\varepsilon+\tau^2/\delta+|D_f|+l_k+e^{-2k}).
\]
The last two terms account for higher harmonics and the opposite end. Their sums over $k$ are bounded by geometric series. On negative bands use $a_3$ and the opposite frequency. The Gram error is $O(\tau)$ by Lemma~\ref{lem:weights}. The first four terms and $\tau$ tend to zero. Taking $R_*$ and then $k$ large gives the pointwise bounds away from the center. Since the leading vectors have equal lengths and are orthogonal up to $O(\tau)$, the same errors bound $\osc_\theta\lambda^2/(\varepsilon^2l_k^2)$. For~\eqref{eq:metriccyl} we also sum the errors over $O(b)$ bands. When $b/n\to0$, we have $b\varepsilon=o(1)$ and $\tau/\sqrt\varepsilon=O(\sqrt b\,\delta)$. Hence
\[
 b\big(\tau+\varepsilon+\tau/\sqrt\varepsilon+\tau^2/\delta+|D_f|\big)=o(1)
\]
by~\eqref{eq:metric-assumptions} and $\delta=e^{-\pi b/2}$.

On bounded central bands Corollary~\ref{cor:immersion-modes} and~\eqref{eq:metric-assumptions} give the catenoid differential with length factor $2\cosh s$ after division by $4\varepsilon\delta$. Indeed the proof of~\eqref{eq:mode-error} applies on any fixed band with a constant depending on its width. The mean derivative there differs from its central average by the same primitive estimate. The deck rotation intertwines the rotations on the columns of $U_f$ and fixes the perpendicular plane, since its determinant there is one and it fixes the nonzero vector $a_1(f)$. Using the actual projected columns and choosing the perpendicular unit vector tending to $p$, the error norms agree on every lift. For each fixed $R>0$, deck equivariance and Corollary~\ref{cor:immersion-modes} give
\[
 \|\nabla f_j\|_{2,|s|<R}^2
 =\frac1n\sum_{i=0}^{n-1}\|\nabla f_i\|_{2,|s|<R}^2
 \le C_R\varepsilon^2\delta^2 .
\]
Applying the local derivative estimates on a slightly larger central cylinder now gives smooth convergence of the rescaled differentials on every lift. This proves the central bounds.

\topic{The end disks.}
The complement of the interior bands outside four disks $|y|<e^{-R/n}$ or $|1/y|<e^{-R/n}$ in the respective faces has $\mu$-area $O_R(\varepsilon)$. Here $R$ is fixed and large. On the part of $E_0$ outside these disks the preceding convergence near either end gives $\lambda\asymp_R\varepsilon$. Indeed $|\log |P||\le R$ excludes fixed neighborhoods of the folded vertices. On each disk write $h=\lambda_y^2|dy|^2$ in the disk coordinate, using $1/y$ when appropriate. On the boundary $\lambda_y\asymp_R1$ since $d\log P$ has no zero there. In this coordinate the Hopf coefficient satisfies
\[
 |q_y|\le C_R n\delta\,|y/e^{-R/n}|^{n-2}
\]
by~\eqref{eq:multiplier}, the boundary change of variable and deck symmetry. The total integral of $|S|_h^2$ divided by $n$ tends to $8\pi$ by Gauss-Bonnet. The central limit on one lift is a catenoid, whose full integral is $8\pi$ by integration of $2\operatorname{sech}^2s\,ds\,d\theta$ over the cylinder. Thus the normalized curvature mass on the end disks tends to zero. The Green function argument of Lemma~\ref{CMC-curv} applies with the same boundary and mass bounds, since the extra factor $\delta$ in the Hopf estimate only improves the density bound. Thus $\lambda_y\ge c_R$. Integrating the radial power proves~\eqref{eq:metricext}.
\end{proof}

For the present sequence~\eqref{eq:metric-assumptions} follows from~\eqref{eq:prelim} and the proof of Lemma~\ref{lem:jointalign}.

\subsubsection{Normalization and the metric terms}
Suppose along a subsequence that $\widetilde f\ne A\circ f_b$ for every M\"obius transformation $A$ of $S^3$. Since centering and the alignment in~\eqref{eq:newalign} act only on the target, $F\ne f$ as maps on $X_b$. We set
\begin{equation}\label{eq:jointnorm}
 d=\|F-f\|_{\mathsf H}+\delta^{-1}|D_F-D_f|,\quad
 v=(F-f)/d,\quad L=\Pi v,\quad w=v-L .
\end{equation}
Then $d>0$, $d\to0$ by Lemma~\ref{lem:jointalign}, $\|v\|_{\mathsf H}\le1$ and $|D_v|\le\delta$. Define
\[
 W=\|w\|_{\mathsf H},\qquad
 Z=(\mathbf H_F-HN)/d,\qquad J=\|Z\|_{2,F},\qquad
 P_*=\sqrt\varepsilon+(1+\sqrt{\varepsilon b})(W+J).
\]
We estimate $W$ and $J$ simultaneously.

\begin{lemma}\label{lem:jointweights}
Writing $\rho_Y=dA_Y/d\mu$ for $Y=f,F$, we have
\begin{equation}\label{eq:jointweights}
 \int \frac{|\rho_F-\rho_f|}{d}|\zeta|\,d\mu
 \le C(W+\mu_0)\|\zeta\|_{\mathsf H},\qquad
 \mathcal Q_f(v)\ge c W^2-C\mu_0^2 .
\end{equation}
\end{lemma}
\begin{proof}
For $Y=f,F$ use Lemma~\ref{lem:weights} with $\tau=C\mu_0$ by~\eqref{eq:prelim}. The first assertion follows from~\eqref{eq:density-test}.
For the second, $\|\nabla V_L\|_2=O(\mu_0)$ by~\eqref{eq:exact} and $|D_v|\le\delta$. Hence~\eqref{CMC-cross},~\eqref{eq:correction-pair} and Lemma~\ref{CMC-gap} give $\mathcal Q_*(v)\ge cW^2-C\mu_0^2$. Apply~\eqref{eq:measure-comparison} with $\tau=C\mu_0$, since $\operatorname{Area}(f)=E_g(b)/(1+H^2)=8\pi+O(\mu_0^2)$ by~\eqref{eq:bend} and~\eqref{eq:multiplier}.
\end{proof}

\subsubsection{Angular derivatives of the normalized difference}
We separate the first growing harmonic on the bands of Definition~\ref{def:band-data}, truncated at $|s|=T-R_*$. Here $P_*$ is as above, with no restriction on $b/n$.

\begin{lemma}\label{lem:jointbands}
Suppose $f,F$ satisfy the hypotheses of Corollary~\ref{cor:immersion-modes}, $v=(F-f)/d$, $0<d\le1$ and $\|v\|_{\mathsf H}\le1$. On each such band there is a vector valued function $B_k$ of the form $e^{\pm s}(c_j\cos\theta+d_j\sin\theta)$ on lift $j$, with the sign of the band, such that
\begin{equation}\label{eq:jointbands}
 \sup_k l_k^{-1}\|\nabla B_k\|_{2,k}
 +\sum_k l_k^{-1}\|\nabla(v^\perp-B_k)\|_{2,k}\le C P_* .
\end{equation}
Here $\|\cdot\|_{2,k}$ is the flat norm on the indicated band. The constants are independent of $b,n$.
\end{lemma}
\begin{proof}
For $Y=f,F$, Corollary~\ref{cor:immersion-modes} gives $\|\nabla Y\|_{2,k}\le CP_k$. The same bound holds on the enlarged bands $I_k$ since adjacent values of $P_k$ are comparable. On any part of $I_k$ beyond $|s|=T-2$ we use~\eqref{eq:log} and $A_Y=o(\sqrt\varepsilon)$, since there $P_k\asymp\sqrt\varepsilon$. Put
\[
 e_k=\|\nabla w\|_{2,I_k}+\|w\|_{2,f;I_k}+\|Z\|_{2,F;I_k},
 \qquad \sum_k e_k^2\le C(W^2+J^2)
\]
by~\eqref{CMC-weights}. In flat coordinates write $dA_Y=\rho_{c,Y}\,ds\,d\theta$. Equation~\eqref{CMC-eqdiff} becomes
\begin{equation}\label{eq:jointpde}
 -\Delta v=2\rho_{c,f}v+
 2\frac{\rho_{c,F}-\rho_{c,f}}{d}(F-HN)-2\rho_{c,F}Z.
\end{equation}
Its local dual norm is at most $CP_k(P_k+e_k)$. Indeed, $\|\nabla v\|_{2,I_k}+\|v\|_{2,f;I_k}\le C(P_k+e_k)$ by~\eqref{eq:log}. For the density term use
\[
 \frac{|\rho_{c,F}-\rho_{c,f}|}{d}
 \le C(|\nabla F|+|\nabla f|)|\nabla v|
\]
and $\|\zeta\|_{2,Y}\le CP_k\|\nabla\zeta\|_2$ from~\eqref{eq:cylinder-sob} for tests supported on the band. Cauchy--Schwarz over the $O(b)$ bands gives
\begin{equation}\label{tail:inv}
 S_v\le C\sum_k P_k(P_k+e_k)/l_k
 \le C\sqrt\varepsilon\big(\sqrt\varepsilon+\sqrt b\,(W+J)\big).
\end{equation}
The cutoff derivatives contribute $O(\sqrt\varepsilon+W)$ by angular Poincar\'e. Thus including these terms in the source bounds $a_j$ for $\chi_0 v^\perp$ gives
\begin{equation}\label{eq:jsum}
 \sum_j a_j/l_j\le C P_* .
\end{equation}
On the positive band $k$ retain in $B_k$ the first angular harmonics of the contributions from positive bands $j\ge k+3$. They grow as $e^s$ by the kernel formula. After division by $l_k$ their norm is at most $C\sum_{j\ge k+3}a_j/l_j$. All remaining harmonics from those bands gain a factor $e^{-(j-k)}$ in this bound. The nearer positive bands $j\le k+2$ contribute at most $C e^{-2(k-j)_+}a_j/l_j$ each. The opposite bands contribute at most $C e^{-2k}a_j/l_j$ each. These latter three bounds are summable in $k$ for every $j$. Applying~\eqref{eq:jsum} proves~\eqref{eq:jointbands}. The negative bands use $e^{-s}$ instead.
\end{proof}

\subsubsection{The axial and angular energies}
Estimating the curvature term in absolute value would lose a factor equal to the cylinder length. We keep the mean axial derivative on the central band and use the cancellation between the axial and angular energies.

\begin{lemma}\label{lem:jointrel}
The normalized differences satisfy
\begin{equation}\label{eq:jointrel}
 W+J\le C\sqrt{\varepsilon b}\,\delta,\qquad
 \|\nabla v\|_{2,|s|\le R}\le C_R\sqrt\varepsilon\,\delta
\end{equation}
for each fixed $R$.
\end{lemma}
\begin{proof}
Let $\bar v$ denote the circle average on each lift. On the interior bands the curvature term in~\eqref{CMC-identity} divided by $d^2$ is
\[
 \int \omega\big(|v_s|^2-|v_\theta|^2\big)\,ds\,d\theta,
 \qquad \omega=-Hq_b/(2\lambda^2)>0 .
\]
On each fixed central band $\lambda/(4\varepsilon\delta)\to2\cosh s$ by the proof of Lemma~\ref{lem:jointmetric}, so~\eqref{eq:multiplier} gives $\omega/b\to(\pi/4)\operatorname{sech}^2s$. On all interior bands we have $\omega\asymp b e^{-2k}$ and $\osc_\theta\omega\le C b e^{-2k}\eta_k$ with $\sum\eta_k\le C$ by~\eqref{eq:metriccyl}. We claim that the integral is at least
\begin{equation}\label{eq:goodterm}
 c b \sum_k e^{-2k}\|\bar v_s\|_{2,k}^2-C b\delta^2 P_*^2 .
\end{equation}
Indeed the angular integrals of $|(B_k)_s|^2$ and $|(B_k)_\theta|^2$ agree at every height. The contribution of $B_k$ alone is thus bounded in absolute value by $C b e^{-2k}\eta_k\|\nabla B_k\|_{2,k}^2$. In the mixed term of $\bar v_s$ and $v_s^\perp$ one may subtract the angular mean of the weight. We absorb half of the positive mean term with an error bounded by $C b e^{-2k}\eta_k^2\|\nabla v^\perp\|_{2,k}^2$. The remaining errors are bounded by
\[
 C b e^{-2k}\|\nabla(v^\perp-B_k)\|_{2,k}
           \big(\|\nabla B_k\|_{2,k}+\|\nabla v^\perp\|_{2,k}\big).
\]
Sum using~\eqref{eq:jointbands} and $e^{-k}l_k=\delta$. On $E_0$,~\eqref{eq:metricext} and $|\nabla L|\le C$ in $h_*$ give a lower bound $-C b\delta^2(\varepsilon+W^2)$.

Divide~\eqref{CMC-identity} by $d^2$. The left hand side is nonpositive by hypothesis. The term containing $e-1$ is bounded by $C|H|(W+\mu_0)$ by~\eqref{eq:jointweights}, and $H^2\le C\mu_0^2$. We obtain
\[
 J^2+cW^2+c b \sum_k e^{-2k}\|\bar v_s\|_{2,k}^2
 \le C\mu_0^2+C b\delta^2 P_*^2 .
\]
Since $b\delta^2(1+\sqrt{\varepsilon b})^2=o(1)$, the terms involving $W^2+J^2$ on the right are absorbed. It follows also that $P_*\le C\sqrt\varepsilon$ because $(1+\sqrt{\varepsilon b})\sqrt b\,\delta\to0$. Use~\eqref{eq:jointbands} once more to obtain~\eqref{eq:jointrel}.
\end{proof}

\subsubsection{The linearized equation on the limiting catenoid}
We linearize conformality in the common flat coordinates and identify the limiting variation on the central band of each cylinder.

\begin{proof}[Proof of Proposition~\ref{prop:joint}]
Pass to a subsequence with $U_v\to V$ and $a_i(v)\to c_i$. With $U,a,p$ as in Lemma~\ref{lem:jointalign},~\eqref{eq:jointrel} gives strong $H^1$ convergence of $v$ on each hemisphere to $Vx+c_i R$. Since $2f\cdot v+d|v|^2=0$, $\sum c_i=0$ and $|D_v|\le\delta$,
\begin{equation}\label{eq:jointlin}
 U^\top V+V^\top U=0,\quad U^\top c_i+V^\top a_i=0,\quad
 a_i\cdot c_i=0,\qquad c_2=-c_1,\quad c_4=-c_3 .
\end{equation}
Here the limiting $a_i$ are $(a,-a,-a,a)$.

\topic{The angular modes.}
Write $b_j=Ut_j$, $b'_j=Vt_j$ with the limiting matrices. On each central band we have
\begin{equation}\label{eq:jointmodes}
\begin{aligned}
 \frac{\mathcal D f_j}{4\varepsilon\delta}
   &=2p+(a+i b_j)e^{z_c}+(-a+i b_j)e^{-z_c}+o(1),\\
 \frac{\mathcal D v_j}{4\varepsilon\delta}
   &=m'_j+(c_1+i b'_j)e^{z_c}\\
   &\quad+\big(c_3+i b'_j\big)e^{-z_c}+o(1).
\end{aligned}
\end{equation}
For either expansion, let $R_j$ denote the remainder on the $j$th lift. Then
\[
 \frac1n\sum_{j=0}^{n-1}\|R_j\|_{L^2(|s|<1)}^2\longrightarrow 0 .
\]
The first expansion follows from~\eqref{eq:modes} and Lemma~\ref{lem:jointalign}. For the second, apply Lemma~\ref{lem:cylindermodes} with $Y=v$. By~\eqref{eq:jointrel} and~\eqref{tail:inv}, $S_v+W=o(\sqrt\varepsilon)$ and $|D_v|\le\delta$. Replacing $U_v,a_i(v)$ by their limits adds $o(1)$ to the rescaled coefficients. The vectors $m'_j=m_j(v)$ satisfy $n^{-1}\sum_j|m'_j|^2\le C$ by~\eqref{eq:jointrel}.

\topic{Conformality.}
Using the complex bilinear product, subtract the conformality equations to obtain
\begin{equation}\label{eq:lin-null}
 2\mathcal D f\cdot\mathcal D v+d\,\mathcal D v\cdot\mathcal D v=0.
\end{equation}
Divide by $(4\varepsilon\delta)^2$. By~\eqref{eq:jointmodes} and Cauchy--Schwarz the product of the two leading Laurent polynomials tends to zero in averaged $L^1$. Angular integration on the central band gives the same conclusion for each coefficient. The real part of the sum of the coefficients of $e^{z_c}$ and $e^{-z_c}$ is independent of $j$, since the terms containing $m'_j$ add to $2i b_j\cdot m'_j$. Hence
\begin{equation}\label{eq:sum-first}
 2p\cdot(c_1+c_3)=0 .
\end{equation}
By~\eqref{eq:jointlin}, $c_1+c_3$ is also orthogonal to $\operatorname{im}U$ and $a$, so $c_3=-c_1$. The variation $[V,c_1]$ of the orthonormal frame $[U,a]$ preserves its Gram matrix to first order. Extending the frame by $p$ gives a skew matrix $K$ with $KU=V$ and $Ka_i=c_i$ for all $i$. Testing~\eqref{eq:newalign} with $K$ after division by $d$ gives $\sum_i\int_{D_i}|K(Ux+a_iR)|^2\dd\mu=0$. Thus $V=0$, $c_i=0$ and $\|v\|_{\mathsf H}\to0$.

\topic{The remaining mean flux.}
The constant and first coefficients now give
\[
 p\cdot m'_j=o(1),\qquad a\cdot m'_j=o(1),\qquad b_j\cdot m'_j=o(1)
\]
in mean absolute value. By~\eqref{eq:transport}, $f_j-Ur_j$ and $v_j$ tend to zero in averaged $L^2$ on the central band, since $(n+T/n)\mu_0^2=o(1)$ and the coefficients of $\Pi v$ tend to zero. The identity
\[
 f\cdot\mathcal D v
   =-v\cdot\mathcal D f-d\,v\cdot\mathcal D v
\]
divided by $4\varepsilon\delta$ gives $U(\cos\theta_j,\sin\theta_j)^\top\cdot m'_j=o(1)$ in mean absolute value. The four directions form an orthonormal basis, so $n^{-1}\sum_j|m'_j|\to0$.

Finally subtract the two immersion equations tested against $\chi_1$ from~\eqref{eq:flux} and divide by $d$. The error in replacing the mass term by $4\pi D_v$ is $O(W+\mu_0+\varepsilon\delta^2)$ by~\eqref{eq:jointweights}, and the mean curvature term is $O(J+|H|(W+\mu_0))$. Both are $o(\delta)$ since $b/n\to0$. We conclude from~\eqref{eq:jointmodes} that
\[
 D_v=4\delta\,\frac1n\sum_j m'_j+o(\delta)=o(\delta).
\]
This contradicts $1=\|v\|_{\mathsf H}+|D_v|/\delta$ and proves the proposition.
\end{proof}

\subsection{Convergence to a doubly covered sphere}\label{sec:tail}
When $b/n$ is bounded away from zero, the Dirichlet integral alone no longer controls how much the averages of the immersion on the two sheets differ. We use the immersion equation to show that the four limiting maps agree on the equator. We then center each sheet separately to estimate the axial flux. Consider a sequence satisfying
\begin{equation}\label{tail:setting}
\begin{gathered}
 n=g+1\to\infty,\qquad b/n\ge c_0>0,\\
 \widetilde f\colon X_b\longrightarrow S^3,\qquad
 8\pi-\mathcal W(\widetilde f)\ge c_1(b/n)e^{-\pi b},
\end{gathered}
\end{equation}
where the immersions are smooth and conformal and $0<c_1<64\pi^2$ is fixed. By~\eqref{eq:bend} the reference maps also satisfy this bound for large $n$. Let $F$ be the competitor centered with respect to $d\mu$ and put $f=f_b$. We use the same flat coordinates for both immersions.

\begin{definition}\label{tail:scales}
In the notation of Definition~\ref{def:band-data} set
\[
 \ell=b/n,\qquad m=\ell\delta,\qquad M=A_F+|D_F|.
\]
\end{definition}

Constants may depend on $c_0,c_1$. Since $n\le b/c_0$, every fixed power of $n$ or $b$ times $\delta$ tends to zero. The two sheets $s>0$ and $s<0$ correspond to the pairs $(D_1,D_2)$ and $(D_3,D_4)$, respectively.

\subsubsection{Recovering the traces}
To determine the trace of the limit on each sheet, we average the maps over circles at a fixed distance from the corresponding ends of the cylinders.

\begin{lemma}\label{tail:sample}
Let $Y$ be bounded in $\mathsf H$ along the sequence. After extraction the restrictions converge weakly in $H^1$ on the four hemispheres and the traces converge strongly in $L^2$. The two limiting traces on each sheet agree. Fix $A\ge4$. Label the lifts by $\theta_j=2\pi j/n$ as in~\eqref{eq:modes}. Make step functions on the circle by assigning to the interval of length $2\pi/n$ centered at $\theta_j$ the mean of $Y$ on lift $j$ at $s=\pm(T-A)$. These converge in $L^2$ to the two limiting traces, respectively.
\end{lemma}
\begin{proof}
The long pairings cover all but a fraction $O(\delta)$ of the equator. Compactness of the trace in $L^2$ gives the first assertion. In the unit band centered at $T-A$,~\eqref{eq:first} and the higher modes give a fixed rectangle where $\log|P|$ has one sign and $|d\log P|$ is bounded above and below by positive constants. Its lift lies in a boundary box of side $C_A/n$ about $\theta_j$. After shrinking the rectangle and dilating the box by $n$, the parametrization has uniformly bounded distortion and the image has area comparable to one. The same holds at the opposite end. Poincar\'e and the trace inequality on the unit band compare the circle mean to the mean on the rectangle. The scaled inequalities on the box compare the latter to the interval average $t_j^\pm$ of the trace. Summing the squared errors and using bounded overlap gives
\[
 \frac1n\sum_j |\bar Y_j(\pm(T-A))-t_j^\pm|^2\le \frac{C_A}{n}\|Y\|_{\mathsf H}^2,
\]
where the bar denotes the circle mean. Strong trace convergence proves the claim.
\end{proof}

\begin{lemma}\label{tail:precompact}
Along~\eqref{tail:setting}, $M\to0$. Every subsequence has a further subsequence on which $F$ tends strongly in $\mathsf H$ to
\[
 Ux+a_i R,\qquad U^\top U=I,\quad U^\top a_i=0,\quad
 |a_i|=1,\qquad a_2=-a_1,\quad a_4=-a_3.
\]
\end{lemma}
\begin{proof}
The area bound gives boundedness in $\mathsf H$. At most $8\pi/\eta$ cylinders have $\int_{\Omega_{T-1}}(1+|\mathbf H_F|^2)\,dA_F>\eta$ for a fixed small $\eta>0$. On every other cylinder the averages of $F$ over the circles $s=\pm(T-A)$ differ by at most $C\sqrt{I_j(T-1)}$, where $I_j$ is the Dirichlet integral on lift $j$. This follows from Cauchy--Schwarz on successive unit bands and the geometric decay in Lemma~\ref{lem:decay}. On the exceptional cylinders the difference is at most two. Squaring these bounds and summing over the cylinders gives $O(1)$. Since each interval has length $2\pi/n$, the two step functions in Lemma~\ref{tail:sample} have the same $L^2$ limit. Thus the four limiting maps agree on the equator.
The limiting map has unit length and mean zero. By the reflection argument of Lemma~\ref{CMC-gap} its Dirichlet integral is at least $16\pi$. Lower semicontinuity and the area bound give equality. Thus the limit lies in $E$, convergence is strong in $\mathsf H$, and $\|\mathbf H_F\|_{2,F}\to0$. The unit length condition gives the Gram relations.

Now $A_F=o(1)$, so~\eqref{eq:cylarea} allows us to sum~\eqref{eq:cylinder-sob} over all cylinders. The central flux is $O(\sqrt n\,e^{-c'T})=o(1)$ since $n\le b/c_0$. Equation~\eqref{eq:flux} yields $a_1+a_2=0$, hence $a_3+a_4=0$.
\end{proof}

\subsubsection{The difference of the sheet averages}
To estimate the change in the circle mean, we integrate its second derivative against a triangular weight. The weight is small near the ends of the cylinders.
With $A=5$ and the notation of Definition~\ref{def:band-data}, put $\mathcal J_j(Y)=\bar Y_j(T-A)-\bar Y_j(-T+A)$ and $\|z\|_{\rm av}=n^{-1}\sum_j|z_j|$. When the second derivative of the circle mean is a measure, integration gives
\begin{equation}\label{tail:triangle}
 \|\mathcal J(Y)-2(T-A)\mathcal B(Y)\|_{\rm av}
 \le \frac Cn\sum_j\int_{-T+A}^{T-A}(T-|s|)\,d|\bar Y_j''|(s).
\end{equation}
Indeed subtract the average of the derivative over $[-1,1]$ from the derivative at each height and interchange the two integrations. Outside $[-1,1]$ the integration length is at most $T-|s|$ and inside it is at most $2T$.

\begin{lemma}\label{tail:jump}
For the centered maps one has
\begin{equation}\label{tail:jump0}
 \|\mathcal J(w_F)-2(T-A)\mathcal B(F)\|_{\rm av}=o(M+m).
\end{equation}
\end{lemma}
\begin{proof}
Set $h_0(s)=T-|s|$. In applying~\eqref{tail:triangle}, use $w_F$ only on the two intervals $1<|s|<T-A$. On the central interval use $F$. In fact, integration from the two inner endpoints gives the bound
\begin{align*}
 &|\mathcal J_j(w_F)-2(T-A)\mathcal B_j(F)|\\
 &\quad\le \int_{1<|s|<T-A}h_0\,d|\bar w_{F,j}''|
 +2T\int_{-1}^1| \bar F_j''|\,ds\\
 &\qquad+|\bar L_{F,j}(1)-\bar L_{F,j}(-1)|
 +T\sum_{\pm}|\bar L_{F,j}'(\pm1)|.
\end{align*}
Here the extra terms are the endpoint data of $L_F$.
Let $\rho_*$ be the flat density of $d\mu$, and let $\rho_{c,F}$ be the pulled-back induced density in the same coordinates. On the union of the bands $|s|\le T-A$, Lemma~\ref{lem:decay} and~\eqref{eq:log} give
\begin{equation}\label{tail:weighted}
 \int h_0^2(\rho_{c,F}+\rho_*)\,ds\,d\theta
 \le C(\varepsilon+M^2).
\end{equation}
The initial energy on $|s|\le T-1$ is $O(\varepsilon+M^2)$ by projection. Also
\[
 \|\nabla F\|_{2,|s|\le2}\le C e^{-\gamma' T}(\sqrt\varepsilon+M).
\]
All integrals are summed over lifts.
Away from the seams $-\Delta L_F=2\rho_* L_F$. In the distributional equation the additional measures on a paired seam have coefficient of magnitude $|a_i(F)+a_j(F)|$ times equatorial length. This is the boundary term in~\eqref{CMC-cross}. On $1<|s|<T-A$ these are long pairings only. The coefficient has magnitude $|D_F|$ and the equatorial length element on each lift is at most $C\varepsilon e^{|s|-T}|ds|$. The weighted total variation divided by $n$ is therefore $O(\varepsilon |D_F|)$. To see the seam locations, the fixed set of $z\mapsto-\bar z$ is folded over the arcs $\theta=\pi/2,3\pi/2$ in the rectangle, and the real axis is $s=0$. The length bound also follows by differentiating $\arg y$ in~\eqref{eq:log}.

For the absolutely continuous part, subtract $2\rho_* L_F$ from $2\rho_{c,F}(F-\mathbf H_F)$. Use $\rho_{c,F} F-\rho_* L_F=\rho_*w_F+(\rho_{c,F}-\rho_*)F$. The terms with $\mathbf H_F$ and $w_F$ contribute at most $C(\sqrt\varepsilon+M)M$ in weighted $L^1$ by~\eqref{tail:weighted} and Cauchy--Schwarz. The Gram error is $O(M)$ since $|F|=1$. In the density difference the cross term is bounded by $C(|\nabla F|+|\nabla L_F|)|\nabla w_F|$. Thus the total weighted error is at most $C(\sqrt\varepsilon+M)M+CT\varepsilon\delta^2$.
On the central interval the additional term $2\rho_* L_F$ contributes at most $CT\varepsilon\delta^2$. To estimate the endpoint data expand $x$ at angle $\theta_j+\varepsilon\operatorname{Im}\overline{\log P}$, where the overline denotes the angular mean. The first order change has mean zero, since the mean of $\operatorname{Im}\log P$ is constant and its oscillation is $O(\delta)$ there. In the radial term on the positive side write $a_i R=-\varepsilon a_1\log|P|+O(\varepsilon\delta |D_F|+\varepsilon^3\delta^3)$, and use $a_3$ on the negative side. The mean of $\log|P|$ vanishes. The same estimates hold for the derivatives at $s=\pm1$. Thus the endpoint terms are bounded by
\[
 CT(\varepsilon\delta |D_F|+\varepsilon^2\delta^2).
\]
This proves~\eqref{tail:jump0}.
\end{proof}

\subsubsection{A uniform spectral gap}
For the spectral estimate it suffices that the rescaled jump of the traces tend to zero in measure.

\begin{lemma}\label{tail:gap}
Suppose $w$ has mean zero, $\Pi w=0$, $\|w\|_{\mathsf H}=O(r)$ with $r>0$, and $\mathcal J(w)/r\to0$ in measure on the circle. Then
\[
 \mathcal Q_*(w)\ge c\|w\|_{\mathsf H}^2-o(r^2).
\]
For $L=Ux+a_iR$ with bounded coefficients, $\sum_i a_i=0$ and $|a_1+a_2|=O(r)$,
\[
 \mathcal Q_*(L+w)\ge c\|w\|_{\mathsf H}^2-o(r^2)
              -C\sqrt\varepsilon\,\delta r.
\]
\end{lemma}
\begin{proof}
Lemma~\ref{tail:sample} and the hypothesis on $\mathcal J(w)$ give a common trace for every weak limit of $w/r$. Apply~\eqref{eq:gap-limit}.

In~\eqref{CMC-cross} the terms with $a_1+a_2$ multiply an integral of a difference of traces on opposite sheets and hence are $o(r^2)$. The remaining differences $w_1-w_2$ and $w_3-w_4$ vanish on the long arcs. For either difference $z$ and a short interval $I$ of length $O(\varepsilon\delta)$ compare with an adjacent interval $I'$ of equal length on which $z=0$. Then
\[
 \int_I |z|^2\le C |I|\int_I\int_{I'}
       \frac{|z(x)-z(y)|^2}{|x-y|^2}\,dx\,dy .
\]
Summing and using Cauchy--Schwarz on the short arcs gives $\|z\|_1\le C\sqrt\varepsilon\,\delta r$. The pure term $\mathcal Q_*(L)$ vanishes.
\end{proof}

\begin{proposition}\label{tail:size}
Along~\eqref{tail:setting} one has
\[
 \|F-\Pi F\|_{\mathsf H}+\|\mathbf H_F\|_{2,F}+|D_F|
     \le C(b/n)e^{-\pi b/2}.
\]
\end{proposition}
\begin{proof}
Suppose $M/m\to\infty$ on a subsequence and set $\sigma=\int_{\Omega_1}|\nabla F|$ in the flat metric. We claim that $\ell\sigma=o(M)$. If $M\ge e^{-\gamma'T/2}$, this follows from the central decay in Lemma~\ref{tail:jump} and $n\le b/c_0$. Otherwise $\ell M\to0$. Since $A_F\le M$, conformality and~\eqref{eq:central} give
\[
 \ell\sigma\le C(m+\sqrt n\,m M+\ell M^2)=o(M).
\]
Since $T\|\mathcal B(F)\|_{\rm av}\le C\ell\sigma$, Lemma~\ref{tail:jump} gives $\mathcal J(w_F)/M\to0$ in mean. Apply Lemma~\ref{tail:gap} with $r=M$. From
\[
 \mathcal Q_*(F)+\|\mathbf H_F\|_{2,F}^2=\mathcal W(F)-8\pi\le0
\]
we obtain $A_F=o(M)$. Equation~\eqref{eq:flux} now gives $|D_F|\le C(\sigma+A_F+\varepsilon\delta^2)=o(M)$, a contradiction.
\end{proof}

\subsubsection{The limiting differential on the cylinders}
The nonconstant Fourier modes determine the angle between the two sheets. The difference of their traces enters the calculation of the constant mode.
In~\eqref{eq:modes} use the limiting coefficients $U,a_i$ from Lemma~\ref{tail:precompact} and $b_j=Ut_j$.

\begin{lemma}\label{tail:modes}
The step functions with values $m_j=m_j(F)$ converge along a subsequence strongly in $L^2$ to a function $m_\infty\in H^{1/2}(S^1,\R^4)$. On $|s|<1$,
\begin{equation}\label{tail:exp}
 \frac1n\sum_j(\|E_j\|_2^2+\|F_j-Ur_j\|_2^2)\to0 .
\end{equation}
\end{lemma}
\begin{proof}
Proposition~\ref{tail:size} allows us to apply Corollary~\ref{cor:immersion-modes}. Replacing the projected coefficients by their limits adds $o(1)$ uniformly to the errors. By conformality and the band bound,
\begin{equation}\label{tail:central}
 |m_j|\le C(1+\|E_j\|_2),\qquad
 \|\nabla F\|_{2,|s|<R}\le C_R\sqrt\varepsilon\,\delta
\end{equation}
for fixed $R$. By~\eqref{eq:transport} we have $\frac1n\sum_j\|w_{F,j}\|_{2,|s|<1}^2=O((n+T/n)m^2)=o(1)$. The projection converges uniformly there to $Ur_j$.
By~\eqref{tail:jump0},
\[
 \left\|\mathcal J(w_F)/m-4\pi(m_j)_j\right\|_{\rm av}=o(1).
\]
The factor is $8(T-A)/b=4\pi+o(1)$. The first term converges in $L^2$ to a difference of $H^{1/2}$ traces by Lemma~\ref{tail:sample} applied to $w_F/m$. The squares $|m_j|^2$ are uniformly integrable by~\eqref{tail:central} and~\eqref{tail:exp}. This gives the claimed strong convergence.
\end{proof}

\subsubsection{The energy on each sheet}
To exclude a vanishing axial mode we compare with the area of a sphere on each half of the domain. The boundaries of the two halves consist of the circles $s=0$.

\begin{lemma}\label{tail:mean}
The limit in Lemma~\ref{tail:modes} has nonzero integral.
\end{lemma}
\begin{proof}
On each of the two halves $\Omega^\pm=\{\pm s>0\}$ choose a conformal transformation $G_\pm$ of $S^3$ so that $Y_\pm=G_\pm F$ has zero mean for $d\mu$ on that half. Take $G_\pm=F_{-c_\pm}$ from~\eqref{eq:Fa}, with $|c_\pm|\le Cm$. Indeed $\int_{\Omega^+}F\,d\mu=\pi D_F+O(M)$ and the negative half has the opposite integral. The derivative of the centering integral at zero is $\int_{\Omega^\pm}(I-F\otimes F)\,d\mu$. On $\Omega^+$ the limiting derivative has eigenvalue $8\pi/3$ on the span of the columns of $[U,a_1]$ and $4\pi$ on its orthogonal complement. On $\Omega^-$ the same statement holds with $a_3$ in place of $a_1$. The second derivatives are uniformly bounded.
We claim
\begin{equation}\label{tail:area}
 \operatorname{Area}(Y_\pm;\Omega^\pm)\ge 4\pi-C\varepsilon\delta^2 .
\end{equation}
On either pair project $Y_\pm$ onto the functions taking values $Ux+aR$ and $Ux-aR$ on its two faces. The orthogonal remainder $z$ has mean zero. The long arcs give a common limiting trace on this pair. Applying~\eqref{eq:gap-limit} to the normalized remainder yields $\mathcal Q_*(z)\ge c\|z\|_{H^1}^2$. The mixed term is supported on the short arcs and bounded by $C\sqrt\varepsilon\,\delta\|z\|_{H^1}$ by the interval estimate in Lemma~\ref{tail:gap}. Completing the square gives~\eqref{tail:area} since $\mathcal Q_*(Y_\pm)=\operatorname{Area}(Y_\pm;\Omega^\pm)-4\pi$ on the pair.

The logarithmic length factor of~\eqref{eq:Fa} is $\omega_\pm(y)=\log\rho_{c_\pm}-\log(1+c_\pm\cdot y)=-c_\pm\cdot y+O(m^2)$ in $C^2(S^3)$. By the Gauss equation and the conformal invariance of $|\mathrm{II}^\circ|^2dA$ in Section~\ref{sec:varifolds}, the Willmore integrand changes by $-\Delta_h(\omega_\pm\circ F)\,dA_h$ for $h=F^*g_{S^3}$. Integrating on each half gives
\[
 \mathcal W(Y_\pm;\Omega^\pm)-\mathcal W(F;\Omega^\pm)
 =\pm\sum_j\int_0^{2\pi}
       \partial_s(\omega_\pm\circ F_j)(0,\theta)\,d\theta .
\]
Replacing the derivative at zero by its average over $[-1,1]$ introduces an error bounded by
\[
 C m \int_{|s|<1}(1+|\mathbf H_F|)\,dA_F
 \le C m(\varepsilon\delta^2+m\sqrt\varepsilon\,\delta)=o(m\delta).
\]
Indeed after angular integration its derivative is the integral of the flat Laplacian, and we use the immersion equation and~\eqref{tail:central}. The quadratic error in the conformal factor now contributes at most $Cm^2\sqrt n\,\sqrt\varepsilon\,\delta=o(m\delta)$. Adding the two inequalities~\eqref{tail:area} gives
\[
 8\pi-\mathcal W(F)
 \le C\varepsilon\delta^2
       + C m\left|\sum_j\mathcal B_j(F)\right|+o(m\delta).
\]
Since $\varepsilon\delta^2/(m\delta)=1/b$ and the sum is $4\delta\,n^{-1}\sum_j m_j$, the lower bound $c_1m\delta$ in~\eqref{tail:setting} proves the assertion.
\end{proof}

\begin{proposition}\label{tail:sphere}
Under~\eqref{tail:setting}, after passage to a subsequence there is a frame $[U,a,p]\in O(4)$ such that
\[
 \begin{gathered}
 F|_{D_i}\longrightarrow Ux+a_iR\quad\text{strongly in } H^1(D_i,\R^4),\\
 (a_1,a_2,a_3,a_4)=(a,-a,-a,a),\qquad m_\infty=2p .
 \end{gathered}
\]
In particular the induced integral varifolds converge weakly on the Grassmann bundle $G_2(S^3)$ to the great sphere $S^3\cap p^\perp$ with multiplicity two.
\end{proposition}
\begin{proof}
Pass to the limit in $F\cdot\mathcal D F=0$ and $\mathcal D F\cdot\mathcal D F=0$, using respectively one and two factors of $4\varepsilon\delta$ in the denominator. Lemma~\ref{tail:modes} gives convergence of the products in $L^1$ after viewing the lift index as a step function. For almost every $\gamma$, putting $r=(\cos\gamma,\sin\gamma)^\top$ and $t=(-\sin\gamma,\cos\gamma)^\top$, the constant and first coefficients give
\[
 m_\infty\perp Ur,Ut,a_1,a_3,\qquad
 |m_\infty|^2=2(1-a_1\cdot a_3).
\]
By Lemma~\ref{tail:mean} the right hand side is positive. Thus $a_1$ and $a_3$ must be dependent since the normal complement of $U$ has dimension two. It follows that $a_3=-a_1$ and $m_\infty$ takes only the two values $\pm2p$ for a fixed unit $p$.

For a function $z$ with these two values, $|z(x)-z(y)|^2=4|z(x)-z(y)|$. Finiteness of its $H^{1/2}$ seminorm gives
\[
 \int_0^1\frac{\|z(\cdot+h)-z\|_{L^1}}{h^2}\,dh<\infty .
\]
Along some $h\downarrow0$ the $L^1$ norm of the difference quotient tends to zero. The distributional derivative vanishes, so we can choose the sign of $p$ with $m_\infty=2p$. Each pair of limiting hemispheres covers the same great sphere once. In local coordinates, strong $H^1$ convergence implies $L^1$ convergence of the area two-vectors. The area densities are uniformly integrable, so we may test the associated unoriented planes against continuous functions and pass to the limit. This gives the convergence in Definition~\ref{def:varifold}.
\end{proof}

\subsection{Energy comparison on long cylinders}\label{sec:tailrel}
For $b\ge c_0n$ we bound the energy difference from below by $c/b$ times the squared $\mathsf H$ distance to the CMC immersion modulo isometries.

\begin{proposition}\label{tail:relative}
Fix $c_0>0$ and $0<c_1<64\pi^2$. There exist $c>0$ and $n_0$ such that for $n\ge n_0$, $b\ge c_0n$ and smooth conformal immersions $\widetilde f\colon X_b\to S^3$ with $8\pi-\mathcal W(\widetilde f)\ge c_1(b/n)e^{-\pi b}$,
\begin{equation}\label{tail:distance}
 \mathcal W(\widetilde f)-E_g(b)\ge
 \frac{c}{b}\min_{O\in O(4)}\|OF-f_b\|_{\mathsf H}^2.
\end{equation}
Here $F$ is the centered immersion of Section~\ref{sec:tail}.
\end{proposition}

By Proposition~\ref{tail:size}, $A_f+|D_f|=O(m)$. Lemma~\ref{tail:modes} and Proposition~\ref{tail:sphere} give the remaining hypotheses of Lemma~\ref{lem:jointmetric}. We use its pointwise estimates and~\eqref{eq:metricext} for $f=f_b$.

\subsubsection{Normalization of the difference}
Suppose~\eqref{tail:distance} fails. Take $n\to\infty$ and competitors as in~\eqref{tail:setting} with
\[
 \mathcal W(F)-E_g(b)<\frac{\eta_n}{b}
       \min_{O\in O(4)}\|OF-f\|_{\mathsf H}^2,
 \qquad \eta_n\downarrow0 .
\]
The minimum is positive, since otherwise the energies agree. Proposition~\ref{tail:sphere} applies to both $F$ and $f$. After matching the limiting frames, choose the isometries as in~\eqref{CMC-aligned}. Thus $F-f\to0$ in $\mathsf H$ and $F-f$ is $L^2(d\mu)$-orthogonal to every $Kf$ with $K^\top=-K$.

\begin{definition}\label{tail:norm}
Put $\kappa_b=b^{-1/2}$ and set
\begin{align*}
 d={}&\|F-f\|_{\mathsf H}\\
 &+\kappa_b^{-1}\big(\|w_{F-f}\|_{\mathsf H}+|D_{F-f}|
                        +\|\mathbf H_F-HN\|_{2,F}\big),\\
 v={}&(F-f)/d,\qquad Z=(\mathbf H_F-HN)/d,\\
 L={}&\Pi v,\qquad w=v-L,\qquad W=\|w\|_{\mathsf H},\qquad J=\|Z\|_{2,F}.
\end{align*}
\end{definition}

Proposition~\ref{tail:size} and $|H|\le Cm$ bound the second line in the definition of $d$ by $C\sqrt b\,m=o(1)$. Thus $0<d\to0$ by~\eqref{CMC-aligned}. We have
\begin{equation}\label{tail:excess}
 \frac{\mathcal W(F)-E_g(b)}{d^2}\le\eta_n\kappa_b^2,\qquad
 \kappa_b=O_{c_0}(\sqrt\varepsilon),
\end{equation}
and
\begin{equation}\label{tail:unit}
 1=\|v\|_{\mathsf H}+(W+|D_v|+J)/\kappa_b.
\end{equation}
After extraction let $V,c_i$ be the limits of $U_v,a_i(v)$. Since $W+|D_v|\to0$ and $2f\cdot v+d|v|^2=0$, the relations~\eqref{eq:jointlin} hold.

\subsubsection{The angular modes and the circle means}
We estimate the rescaled derivatives on the bands of Definition~\ref{def:band-data}.
The energy estimate then determines their limits on the central band $|s|<1$ of most cylinders.

\begin{lemma}\label{tail:diffmodes}
Along the sequence chosen above,
\begin{equation}\label{tail:ang}
 \|\nabla F\|_{2,k}+\|\nabla f\|_{2,k}
       +\|\nabla v^\perp\|_{2,k}\le C P_k .
\end{equation}
On each cylinder put
\[
 m'_j=\mathcal B_j(v)/(4\varepsilon\delta),\qquad
 G_j=\mathcal D v_j/(4\varepsilon\delta)-m'_j .
\]
On $|s|<1$ one has
\begin{equation}\label{tail:tight}
 \frac1n\sum_j\big(\|G_j\|_2^2+\|v_j\|_2^2\big)\le C,
 \qquad
 \lim_{K\to\infty}\limsup_{n\to\infty}
       \frac{\#\{j:|m'_j|>K\}}{n}=0 .
\end{equation}
If $W+J+|D_v|=o(\kappa_b)$, the second expansion in~\eqref{eq:jointmodes} holds with these $m'_j$ and the remainders satisfy $\frac1n\sum_j\|R_j\|_{L^2(|s|<1)}^2\to0$.
\end{lemma}
\begin{proof}
Proposition~\ref{tail:size} gives the hypotheses of Corollary~\ref{cor:immersion-modes} for both $F$ and $f$. Since $W+J\le b^{-1/2}$, we have $P_*\le C\sqrt\varepsilon$. Lemma~\ref{lem:jointbands} therefore bounds $\|\nabla v^\perp\|_{2,k}$ by $CP_k$ on the bands contained in $|s|\le T-R_*$. On each remaining band of Definition~\ref{def:band-data} we have $l_k\ge e^{-R_*-1}$. Since subtraction of the angular mean decreases the Dirichlet integral,~\eqref{eq:log} and~\eqref{tail:unit} give
\[
 \|\nabla v^\perp\|_{2,k}\le \|\nabla L\|_{2,k}+W
 \le CP_k+\kappa_b\le C_{R_*,c_0}P_k .
\]
Together with Corollary~\ref{cor:immersion-modes} this proves~\eqref{tail:ang} on all bands. The estimates for the induced measures follow from~\eqref{CMC-dual},~\eqref{CMC-weights} and~\eqref{eq:density-test} with $\tau=Cm$. In particular,
\begin{equation}\label{tail:weights}
 \int\frac{|\rho_F-\rho_f|}{d}|\zeta|\,d\mu\le C(W+m)\|\zeta\|_{\mathsf H}.
\end{equation}

By~\eqref{tail:inv}, $S_v=O(\sqrt\varepsilon)$. Lemma~\ref{lem:cylindermodes} gives $\frac1n\sum_j\|G_j\|_2^2\le C$. Since $(n+T/n)W^2=O(1)$, we obtain the same bound for $v_j$ from~\eqref{eq:transport}. This proves the first assertion of~\eqref{tail:tight}.

If the second assertion in~\eqref{tail:tight} fails, then on a subsequence a fixed positive fraction of the lifts has $|m'_j|\to\infty$ uniformly. By the first assertion and Chebyshev's inequality we can choose one of these lifts at each index with bounded $\|G_j\|_2+\|v_j\|_2$. We can also require that the central values and rescaled differentials of $f,F$ converge in $L^2$ to their common limits by Lemma~\ref{tail:modes} and Proposition~\ref{tail:sphere}. Pass to limits of $\theta_j$ and $m'_j/|m'_j|$. Divide the exact identities
\[
 (\mathcal D F+\mathcal D f)\cdot\mathcal D v=0,\qquad
 f\cdot\mathcal D v=-v\cdot\mathcal D F
\]
by $(4\varepsilon\delta)^2|m'_j|$ and $4\varepsilon\delta|m'_j|$, respectively. The products converge in $L^1$. The first identity gives orthogonality of the limiting real unit vector to $p,a,Ut$ and the second to $Ur$, with $r,t$ the limiting radial and angular directions. These four vectors are an orthonormal basis.

If $W+J+|D_v|=o(\kappa_b)$, then $S_v+W=o(\sqrt\varepsilon)$ by~\eqref{tail:inv}. Equation~\eqref{eq:mode-error} now gives the asserted expansion.
\end{proof}

\begin{lemma}\label{tail:diffjump}
We have $\mathcal J(w)/\kappa_b\to0$ in measure and
\begin{equation}\label{tail:form}
 \mathcal Q_f(v)\ge cW^2-o(\kappa_b^2).
\end{equation}
\end{lemma}
\begin{proof}
We first show
\begin{equation}\label{tail:reljump}
 \|\mathcal J(w)-2(T-A)\mathcal B(v)\|_{\rm av}=o(\kappa_b),
 \qquad A=5.
\end{equation}
Integrate from the two inner endpoints as in Lemma~\ref{tail:jump}. The term along the long seam is bounded by $C\varepsilon|D_v|$, and the endpoint terms are bounded by $CT(\varepsilon\delta|D_v|+\varepsilon^2\delta^2)$.
Write $\dot\rho_c=(\rho_{c,F}-\rho_{c,f})/d$ in this proof. After subtraction of $2\rho_*L$ the regular part of the mean source is the angular average of
\[
 2\rho_{c,f} w+2(\rho_{c,f}-\rho_*)L
 +2\dot\rho_c(F-HN)-2\rho_{c,F}Z .
\]
Its $L^1$ norm with weight $h_0=T-|s|$ is $o(\kappa_b)$, even before division by $n$. The first and last terms are bounded by $C(\sqrt\varepsilon+m)(W+J)$ by~\eqref{tail:weighted} and~\eqref{CMC-weights}. The second is bounded by $C(\sqrt\varepsilon+m)m$ as in Lemma~\ref{tail:jump}. Multiplication of~\eqref{eq:density-difference} by $\rho_*$ gives
\begin{align*}
 |\dot\rho_c|\le C\big(& (W+m)\rho_*+
 |\nabla w_f||\nabla L|\\
 &+(|\nabla F|+|\nabla f|+|\nabla L|)|\nabla w|
 \big).
\end{align*}
Since $|\nabla L|\le C\sqrt{\rho_*}$, the weighted integral is bounded by
\[
 C(\sqrt\varepsilon+m)(W+m)+CT\varepsilon\delta^2=o(\kappa_b)
\]
by~\eqref{tail:weighted} and~\eqref{tail:central}. The last term includes the central contribution of $2\rho_*L$, as in Lemma~\ref{tail:jump}. This proves~\eqref{tail:reljump}.
By~\eqref{tail:tight} the step functions $m'_j$ are bounded in measure. Since
\[
 2(T-A)\mathcal B_j(v)/\kappa_b
   =\frac{8(T-A)\varepsilon\delta}{\kappa_b}\,m'_j,\qquad
 \frac{T\varepsilon\delta}{\kappa_b}=O(\sqrt b\,m)\to0,
\]
this term tends to zero in measure. Equation~\eqref{tail:reljump} gives the assertion about $\mathcal J(w)$. In fact the convergence is strong in $L^2$ by Lemma~\ref{tail:sample}. Apply Lemma~\ref{tail:gap} with $r=\kappa_b$.
Finally $\left|\mathcal Q_f(v)-\mathcal Q_*(v)\right|\le C\sqrt m=o(\kappa_b^2)$ by~\eqref{CMC-weights}. This proves~\eqref{tail:form}.
\end{proof}

\subsubsection{The signed comparison}
The mean axial derivative controls the change of flux even when the cylinder length grows faster than the genus.

\begin{proof}[Proof of Proposition~\ref{tail:relative}]
After division of~\eqref{CMC-identity} by $d^2$, we retain the positive axial term only on $|s|<1$. Since $\omega\asymp b e^{-2k}$ on each interior band by Lemma~\ref{lem:jointmetric}, Jensen's inequality and~\eqref{tail:ang} give
\begin{align*}
 \int_{|s|\le T-R_*}\omega(|v_s|^2-|v_\theta|^2)
 &\ge c b\|\bar v_s\|_{2,|s|<1}^2
           -C\sum_k b e^{-2k}\varepsilon l_k^2\\
 &\ge c b\|\bar v_s\|_{2,|s|<1}^2-C b^2\varepsilon\delta^2 .
\end{align*}
All integrals here use flat measure on all lifts. On the complement~\eqref{eq:metricext} bounds the negative contribution by $Cb\delta^2(\varepsilon+W^2)$.
By~\eqref{tail:weights}, the term involving $e-1$ is bounded by $Cm(W+m)$. The remaining term with $H^2$ is bounded by $Cm^2$. By~\eqref{tail:form} and~\eqref{tail:excess} we have
\[
 J^2+cW^2+c b\|\bar v_s\|_{2,|s|<1}^2
 \le o(\kappa_b^2)+C\big(b^2\varepsilon\delta^2+b\delta^2 W^2
                              +m(W+m)\big)=o(\kappa_b^2).
\]

Test~\eqref{CMC-eqdiff} with $\chi_1$. As in~\eqref{eq:flux}, using~\eqref{tail:weights}, we obtain
\[
 4\pi|D_v|\le C\big(\sqrt n\|\bar v_s\|_{2,|s|<1}
                   +W+J+m+\varepsilon\delta^2\big)=o(\kappa_b)
\]
since $n/b\le1/c_0$.
Now $W+J+|D_v|=o(\kappa_b)$. By~\eqref{tail:tight} we can fix $K$ so that $|m'_j|\le K$ on at least half the lifts for all sufficiently large $n$. By Lemmas~\ref{tail:modes} and~\ref{tail:diffmodes} and Proposition~\ref{tail:sphere}, both errors in~\eqref{eq:jointmodes} tend to zero in mean square over the lifts. We can therefore choose a lift with $|m'_j|\le K$ on which both errors tend to zero in $L^2$. The quadratic term in~\eqref{eq:lin-null} after rescaling tends to zero in $L^1$. As~\eqref{eq:sum-first} is independent of the lift, we again obtain $c_3=-c_1$. Orthogonality in~\eqref{CMC-aligned} eliminates the limiting rotation. Thus $\|v\|_{\mathsf H}\to0$, contradicting~\eqref{tail:unit}.
\end{proof}

\begin{proof}[Proof of Theorem~\ref{thm:prescribed}]
By the reduction in Section~\ref{sec:parameter} it suffices to treat $b\ge1$. If the theorem fails, M\"obius invariance gives a sequence $n\to\infty$ and smooth conformal immersions $\widetilde f\colon X_b\to S^3$ with $\mathcal W(\widetilde f)\le E_g(b)$ such that $\widetilde f\ne A\circ f_b$ for every M\"obius transformation $A$ of $S^3$. Proposition~\ref{thm:constrained} rules out a bounded subsequence of $b$, and Proposition~\ref{prop:joint} then rules out a subsequence with $b/n\to0$. Hence $b\to\infty$ and $\liminf b/n>0$. By~\eqref{eq:bend} we may apply Proposition~\ref{tail:relative} with $c_1=32\pi^2$. Write $F=C\circ\widetilde f$ for the centered immersion. Since $\mathcal W(\widetilde f)\le E_g(b)$, the minimum in~\eqref{tail:distance} is zero. Compactness of $O(4)$ gives $OF=f_b$ for some $O\in O(4)$. Thus $\widetilde f=(O\circ C)^{-1}\circ f_b$ on $X_b$, a contradiction.
\end{proof}

\section{A counterexample at fixed extremal length}\label{sec:extremal}
For $b\ge1$ the minimum extremal length of a system of $g+1$ disjoint, pairwise nonhomotopic, essential simple closed curves on $X_b$ determines $b$. For each sufficiently large genus $g$ and all sufficiently large $b$ depending on $g$, we construct a surface of the same genus and the same minimum extremal length as $X_b$ with strictly smaller Willmore energy than $f_b$.

\begin{definition}\label{def:extremal}
Let $X$ be a compact Riemann surface of genus $g\ge2$ and let $\Gamma$ range over systems of $n=g+1$ disjoint, pairwise nonhomotopic, essential simple closed curves on $X$. Set
\[
 \operatorname{Ext}_X(\Gamma)
 =\sup_\rho\frac{\big(\sum_{\gamma\in\Gamma}\ell_\rho(\gamma)\big)^2}
                    {\operatorname{Area}_\rho(X)},\qquad
 s(X)=\frac{2n}{\min_\Gamma\operatorname{Ext}_X(\Gamma)} .
\]
Here $\rho$ ranges over conformal metrics of finite positive area and $\ell_\rho(\gamma)$ is the infimum of the lengths of curves freely homotopic to $\gamma$.
\end{definition}

The minimum is attained. Indeed, testing with a fixed hyperbolic metric bounds the sum of the geodesic lengths on each sublevel set, and only finitely many closed geodesics have bounded length. If the curves are cores of disjoint annuli of moduli $M_1,\ldots,M_n$, then
\begin{equation}\label{eq:ext-annuli}
 \operatorname{Ext}_X(\Gamma)\le\sum_{j=1}^n M_j^{-1}.
\end{equation}
In flat coordinates on the $j$-th annulus of circumference one and height $M_j$, integration over horizontal circles gives $M_j\ell_\rho(\gamma_j)^2\le\operatorname{Area}_\rho(A_j)$, where $A_j$ denotes the annulus. Summing and applying Cauchy--Schwarz gives~\eqref{eq:ext-annuli}.

\begin{lemma}\label{lem:ext-rectangle}
For $b\ge1$ the surface of Definition~\ref{def:domains} satisfies $s(X_b)=b$.
\end{lemma}
\begin{proof}
Pull back the flat metric of the quotient of $\mathbb C/(2\mathbb Z+2ib\mathbb Z)$ by $z\mapsto-z$. The horizontal cylinders have circumference $2$ and height $b$. Cutting along their cores gives two spheres with $n$ boundary components. Indeed, each half covers a disk with two totally ramified points of opposite monodromy, hence has $n$ boundary components and Euler characteristic $2-n$. Thus the cores are admissible and~\eqref{eq:ext-annuli} gives $\min_\Gamma\operatorname{Ext}_{X_b}(\Gamma)\le 2n/b$.
Every essential closed curve has length at least $2$ in this metric. By compactness, its free homotopy class contains a shortest representative. If the representative avoids the cone points, its projection develops to a straight segment. Since the geodesic closes smoothly, the isometry identifying the endpoints preserves the tangent vector. This isometry is a nonzero translation in $2\mathbb Z+2ib\mathbb Z$, since a half-turn reverses the tangent. Otherwise each segment between successive visits to cone points develops to a segment joining distinct points of $\mathbb Z+ib\mathbb Z$ and has length at least one. A single such segment returning to the same cone point has displacement in $2\mathbb Z+2ib\mathbb Z$ and length at least two. The flat area is $2nb$. To test with smooth positive metrics, write the flat metric as $\rho^2 h$ for a smooth background metric $h$ in the conformal class. In a ramification coordinate $\zeta$ the flat metric is a smooth positive multiple of $|\zeta|^{n-2}|d\zeta|^2$. Hence $\rho$ is continuous and admits smooth positive approximations from above converging uniformly to $\rho$. All essential curves still have length at least two in these metrics, and the areas tend to $2nb$. Thus every admissible system has extremal length at least $(2n)^2/(2nb)=2n/b$.
\end{proof}

\begin{proposition}\label{prop:ext-counter}
For every sufficiently large $g$ there is $b_g\ge1$ such that for every $b\ge b_g$ there exist a compact Riemann surface $Y$ of genus $g$ and a conformal embedding $f\colon Y\to S^3$ with
\[
 s(Y)=s(X_b)=b,\qquad \mathcal W(f)<\mathcal W(f_b).
\]
\end{proposition}
\begin{proof}
Use the conformal parametrization $(p,u)\mapsto(\operatorname{sech}u\,p,\tanh u)$ of the twice punctured $S^3$ by $S^2\times\R$. In the product metric the sectional curvature of a tangent plane with unit normal $N$ is $\langle N,\partial_u\rangle^2$. The Gauss equation, Gauss--Bonnet and conformal invariance of $|\mathrm{II}^\circ|^2dA$ give, for a closed immersion,
\begin{equation}\label{eq:ext-product}
 \mathcal W(f)=\int_Y\big(H^2+\langle N,\partial_u\rangle^2\big)\,dA ,
\end{equation}
where $H$, $N$ and $dA$ are computed in the product metric.

Let $R=1/(4\sqrt n)$. Since $n\operatorname{Area}(B_{4R})\le\pi$, there exist $n$ points on $S^2$ at pairwise distances greater than $4R$. Let $\chi\colon[0,\infty)\to[0,1]$ be smooth, equal to one on $[0,1]$ and zero on $[2,\infty)$. For $0<a<R/2$ set
\[
 q(r)=\sin a\,\chi(r/R),\qquad
 u_a(r)=\int_a^r\frac{q(x)}{\sqrt{\sin^2 x-q(x)^2}}\,dx ,
 \qquad a\le r\le2R .
\]
In each disk of radius $2R$ take the two graphs $u=\pm u_a(r)$, where $r$ is the spherical distance from its center. Outside the disks extend them by the constants $\pm u_a(2R)$. The graphs join smoothly at $r=a$, since $u_a(a+x^2)$ for $x\ge0$ extends to a smooth odd function of $x$ with nonzero derivative at zero. Gluing two spheres with $n$ disks removed gives a conformal embedding $\widetilde f_a\colon Y_a\to S^3$ of genus $n-1$, where $Y_a$ carries the induced conformal structure.
On the upper graph, with the appropriate choice of normal,
\[
 2H=\frac1{\sin r}\frac{d}{dr}
       \left(\frac{\sin r\,u_a'}{\sqrt{1+(u_a')^2}}\right)
    =\frac{q'(r)}{\sin r},\qquad
 \langle N,\partial_u\rangle^2dA
    =\sqrt{1-\frac{q(r)^2}{\sin^2 r}}\,\sin r\,dr\,d\theta .
\]
The graph is minimal for $a<r<R$. On $R<r<2R$ its area is at most $CR^2$ and $|H|\le C\sin a/R^2$. Comparing both graphs with the two horizontal spheres in~\eqref{eq:ext-product} and using $1-\sqrt{1-x}\ge x/2$ gives, with $L=\log(R/a)$,
\begin{equation}\label{eq:ext-gain}
 \begin{aligned}
 8\pi-\mathcal W(\widetilde f_a)
 &\ge 2\pi n\sin^2 a\int_a^R\frac{dr}{\sin r}
             -C n\frac{\sin^2 a}{R^2}\\
 &\ge n\sin^2 a\left(2\pi L-C/R^2\right).
 \end{aligned}
\end{equation}

The $n$ waists form an admissible system on $Y_a$. The annulus obtained by joining the two graphs over $a\le r<R$ has modulus
\[
 M_a=\frac1\pi\int_a^R\frac{\sqrt{1+(u_a')^2}}{\sin r}\,dr
     =\frac1\pi\int_a^R\frac{dr}{\sqrt{\sin^2 r-\sin^2 a}}
     \ge \frac L\pi .
\]
Consequently $b_a:=s(Y_a)\ge2M_a\ge 2L/\pi$ by~\eqref{eq:ext-annuli}. For $L$ large, $x e^{-\pi x}$ decreases on $[2L/\pi,\infty)$. Hence~\eqref{eq:bend} gives
\[
 8\pi-E_g(b_a)\le\frac Cn b_a e^{-\pi b_a}
 \le \frac{C L a^2}{n R^2}=16C L a^2 ,
\]
where $C$ is independent of $n$ and $a$. By~\eqref{eq:ext-gain},
\[
 \liminf_{a\downarrow0}\frac{8\pi-\mathcal W(\widetilde f_a)}{a^2 L}
 \ge 2\pi n .
\]
It follows that $\mathcal W(\widetilde f_a)<E_g(b_a)$ for every sufficiently large $n$ and all sufficiently small $a>0$ depending on $n$.

Finally, $b_a$ is continuous for $a>0$. Indeed, after identifying nearby surfaces in this smooth family, the induced metrics are bilipschitz equivalent with constants tending to one. Comparing lengths and areas for the same conformal densities gives multiplicative bounds tending to one for all the extremal lengths, uniformly in $\Gamma$. As $b_a\to\infty$ when $a\downarrow0$, every sufficiently large $b$ occurs. The conclusion follows from Lemma~\ref{lem:ext-rectangle}.
\end{proof}

{\linespread{0.93}\selectfont

}
\end{document}